\documentclass[11pt,letterpaper]{article}
\usepackage{textcomp}
\DeclareFontFamily{TS1}{cmr}{}
\DeclareFontShape{TS1}{cmr}{m}{n}{<->ssub*lmr/m/n}{}
\usepackage{amsmath,amssymb,amsthm,mathtools,microtype,indentfirst}
\usepackage[hmargin=0.92in,vmargin=0.84in]{geometry}
\usepackage{enumitem,booktabs,array,needspace,tikz,multicol}
\usetikzlibrary{arrows.meta,positioning,calc,decorations.pathreplacing,fit,shapes.geometric}
\colorlet{linkBlue}{blue}
\usepackage[colorlinks=true,allcolors=linkBlue,linktoc=all,bookmarksnumbered=true]{hyperref}
\hypersetup{pdftitle={Total Coloring of Multigraphs},
pdfauthor={Guantao Chen, Frederic Folz and Songling Shan}}
\newtheoremstyle{paperplain}
  {6pt plus 2pt minus 2pt}{6pt plus 2pt minus 2pt}
  {\itshape}{}{\bfseries}{.}{.5em}{}
\theoremstyle{paperplain}
\newtheorem{theorem}{Theorem}[section]
\newtheorem{lemma}[theorem]{Lemma}
\newtheorem{proposition}[theorem]{Proposition}

\newtheorem{localclaim}{Claim}[section]

\AddToHook{env/localclaim/before}{\Needspace{7\baselineskip}}

\newtheorem{conjecture}[theorem]{Conjecture}
\setlist[enumerate]{beginpenalty=10000}
\setlist[enumerate,1]{label=(\arabic*),topsep=4pt,itemsep=2pt,parsep=0pt,partopsep=0pt}
\AtBeginDocument{%
  \setlength{\abovedisplayskip}{6pt plus 2pt minus 2pt}%
  \setlength{\belowdisplayskip}{6pt plus 2pt minus 2pt}%
  \setlength{\abovedisplayshortskip}{2pt plus 1pt}%
  \setlength{\belowdisplayshortskip}{4pt plus 1pt minus 1pt}%
}
\numberwithin{equation}{section}
\title{Total Coloring of Multigraphs}
\author{Guantao Chen\thanks{\raggedright Department of Mathematics and Statistics, Georgia State
University, Atlanta, GA 30303, USA. Email: \href{mailto:gchen@gsu.edu}{\texttt{gchen@gsu.edu}}.}\quad
Frederic Folz\thanks{Altifina Discovery Lab, 66802 \"Uberherrn, Germany.
Email: \href{mailto:research@altifina.com}{\texttt{research@altifina.com}}.}\quad
Songling Shan\thanks{\raggedright Department of Mathematics and Statistics, Auburn University,
Auburn, AL 36849, USA. Email: \href{mailto:szs0398@auburn.edu}{\texttt{szs0398@auburn.edu}}.
Partially supported by NSF grant DMS-2451895.}}
\date{December 15, 2026}
\definecolor{ofInk}{RGB}{35,39,43}
\definecolor{ofRed}{RGB}{177,48,58}
\definecolor{ofBlue}{RGB}{43,91,151}
\definecolor{ofRegionFill}{RGB}{244,247,250}
\definecolor{ofRegionBorder}{RGB}{151,165,179}
\definecolor{defColor}{RGB}{185,25,70}
\newcommand{\defn}[1]{\textcolor{defColor}{\textbf{\boldmath #1}}}
\newcommand{\defq}[1]{{\color{defColor}\boldsymbol{#1}}}
\tikzset{
  of diagram/.style={x=1cm,y=1cm,font=\small,
    line cap=round,line join=round,
    every node/.style={text=ofInk,inner sep=2pt,outer sep=0pt}},
  of vertex/.style={circle,draw=none,fill=ofInk,
    inner sep=0pt,minimum size=3.6pt,outer sep=0pt,label distance=2pt},
  of edge/.style={draw=ofInk,line width=.8pt},
  of red/.style={of edge,draw=ofRed,line width=.95pt},
  of blue/.style={of edge,draw=ofBlue,line width=.95pt,
    dash pattern=on 3pt off 2pt},
  of gap/.style={preaction={draw=white,line width=3.4pt,solid}},
  of bundle/.style={of edge,line width=1.6pt},
  of region/.style={draw=ofRegionBorder,fill=ofRegionFill,
    line width=.55pt,rounded corners=3pt},
  of set/.style={draw=ofRegionBorder,fill=white,line width=.55pt,
    rounded corners=2pt,minimum width=.85cm,minimum height=.48cm},
  of panel/.style={font=\small,inner sep=0pt},
  of arrow/.style={of edge,line width=.65pt,
    -{Stealth[length=4.5pt,width=4pt]}}
}

\newcommand{\stephead}[2]{%
  \Needspace{5\baselineskip}
  \begin{center}
    \bfseries Step #1: #2
  \end{center}}
\newcommand{\parhead}[1]{\subsubsection*{#1}}
\colorlet{figink}{ofInk}
\colorlet{figred}{ofRed}
\colorlet{figblue}{ofBlue}
\colorlet{figgray}{ofRegionBorder}
\colorlet{figfill}{ofRegionFill}
\definecolor{figteal}{HTML}{237B6A}
\definecolor{figbrown}{HTML}{A16820}
\tikzset{
 vtx/.style={of vertex},
 wvtx/.style={circle,draw=ofInk,fill=white,line width=.6pt,inner sep=0pt,minimum size=4pt},
 edge/.style={of edge}, redge/.style={of red}, bedge/.style={of blue},
 gedge/.style={draw=ofRegionBorder,line width=.8pt},
 gdash/.style={gedge,dash pattern=on 3pt off 2pt},
 tedge/.style={draw=figteal,line width=.95pt},
 oedge/.style={draw=figbrown,line width=.95pt,densely dotted},
 fbox/.style={draw=ofRegionBorder,fill=ofRegionFill,rounded corners=3pt,
   line width=.55pt,align=center,inner sep=4pt,font=\footnotesize},
 vset/.style={of region}}

\makeatletter
\renewcommand{\@fnsymbol}[1]{\ensuremath{\ifcase#1\or *\or\dagger\or\ddagger\else\@ctrerr\fi}}
\renewcommand{\@maketitle}{%
  \begin{center}
    {\LARGE\@title\par}\vspace{.65em}
    {\normalsize\@author\par}\vspace{.5em}
    {\normalsize\@date\par}
  \end{center}\vspace{.3em}}
\makeatother
\begin{document}
\maketitle
\begin{abstract}
A total coloring of a graph assigns distinct colors to any two
adjacent or incident elements of its vertex and edge sets.
Let \(G\) be a loopless multigraph with maximum degree \(\Delta\)
and maximum edge multiplicity \(\mu\). Let \(\chi'(G)\) and
\(\chi''(G)\) denote its chromatic index and total chromatic number,
respectively. We prove that there is an absolute constant \(\Delta_0\)
such that \(\chi''(G)\le\Delta+2\) whenever \(\mu\le2\) and
\(\Delta\ge\Delta_0\). In particular, this proves the Total Coloring
Conjecture of Behzad and Vizing for simple graphs of sufficiently
large maximum degree, with no restriction on their order.

We also prove that \(\chi''(G)\le\Delta+\max\{4,\mu\}\) for every
multigraph \(G\). Together the two results confirm Vizing's conjecture
\(\chi''(G)\le\Delta+\mu+1\) whenever \(\Delta\ge\Delta_0\) or \(\mu\ge3\).
The bounds \(\Delta+2\) for \(\mu=2\) and \(\Delta+\mu\) for
\(\mu\ge4\) are sharp for arbitrarily large \(\Delta\).
The second result rests on an extension theorem: for \(k\ge\chi'(G)+3\),
every proper vertex \(k\)-coloring of \(G\) extends to a total \(k\)-coloring.
Finally, for bounded \(\mu\) and sufficiently large \(\Delta\), we prove
\(\chi''(G)\le\max\{\Delta+2,\chi'(G)+1\}\).
\end{abstract}

\noindent\textbf{Keywords.} Total coloring, multigraph, maximum edge multiplicity,
precoloring extension.

\begingroup\footnotesize
\pdfbookmark[1]{Contents}{papercontents}
\setlength{\columnsep}{1.5em}
\raggedcolumns
\begin{multicols}{2}[\section*{\normalsize Contents}]
\makeatletter
\renewcommand{\l@section}[2]{\addvspace{.35em}\@dottedtocline{1}{0em}{1.6em}{#1}{#2}}
\@starttoc{toc}
\makeatother
\end{multicols}
\endgroup
\clearpage

\section{Introduction}\label{sec:start}

All graphs are finite and loopless. We allow parallel edges and
distinguish their individual copies. For a multigraph \(G\), write
\(e(G)=|E(G)|\). For distinct \(x,y\in V(G)\), let
\(\defq{\mu_G(x,y)}\) be the number of edges joining \(x\) and \(y\).
Write \(\defq{\mu(G)}\) for the maximum of these numbers and
\(\defq{\Delta(G)}\) for the maximum degree of \(G\). Both are zero
if \(E(G)=\emptyset\).

A \defn{total \(k\)-coloring} of \(G\) assigns colors from \([k]=\{1,\dots,k\}\)
to the vertices and edges of \(G\) so that adjacent vertices receive
distinct colors, adjacent edges receive distinct colors, and no edge
has the color of either endvertex. The least such \(k\) is the
\defn{total chromatic number} \(\defq{\chi''(G)}\) of \(G\).
The \defn{chromatic index} \(\defq{\chi'(G)}\) is the least \(k\) for
which \(G\) has a proper edge \(k\)-coloring.

The colors on a vertex and its incident edges are pairwise
distinct, and every total coloring restricts to a proper edge
coloring. Hence every nonempty multigraph \(G\) satisfies
\(\chi''(G)\ge\max\{\Delta(G)+1,\chi'(G)\}\).
Vizing~\cite{vizing} proved that
\(\chi'(G)\le\Delta(G)+\mu(G)\) and proposed the following
bound for total coloring.

\Needspace{5\baselineskip}
\begin{conjecture}[Vizing~\cite{vizing68}]\label{conj:tcc}
Every multigraph \(G\) satisfies
\(\chi''(G)\le\Delta(G)+\mu(G)+1\).
\end{conjecture}

\Needspace{6\baselineskip}
Since \(\mu(G)\le1\) for every simple graph \(G\), Vizing's conjecture
implies the following \defn{Total Coloring Conjecture}, proposed
independently by Behzad~\cite{behzad} and Vizing~\cite{vizing68}.

\begin{conjecture}\label{conj:simple}
Every simple graph \(G\) satisfies \(\chi''(G)\le\Delta(G)+2\).
\end{conjecture}

For the history of this conjecture, see~\cite[Chapter~9, Problem~15]{fanbook}.
Rosenfeld~\cite{rosenfeld} and Vijayaditya~\cite{vijayaditya}
independently proved Conjecture~\ref{conj:simple} for simple graphs of
maximum degree at most three. Kostochka~\cite{kostochka,kost}
proved the bound \(\chi''(G)\le\Delta(G)+2\) for multigraphs of
maximum degree four or five. For \(4\le\Delta(G)\le7\), the
bound \(\chi''(G)\le\lfloor3\Delta(G)/2\rfloor\) for multigraphs
also gives \(\chi''(G)\le\Delta(G)+3\)
(see~\cite[(2) and Section~6]{kost}).

For planar graphs, results of Borodin~\cite{borodin} and of
Sanders and Zhao~\cite{sz}, among others, left only the case of
maximum degree six. In two recent preprints, Wu and Peng treated
this case first for planar graphs~\cite{wpplanar} and then for
all simple graphs~\cite{wpsix}. For other classes of graphs,
see the survey of Geetha, Narayanan and Somasundaram~\cite{survey}.

Let \(G\) be a simple graph of order \(n\) and maximum degree
\(\Delta\). Yap, Wang and Zhang~\cite{ywz} proved
Conjecture~\ref{conj:simple} for \(\Delta\ge n-4\), and Yap and
Chew~\cite{yc} extended the result to \(\Delta\ge n-5\).
Hilton and Hind~\cite{hh} proved it for \(\Delta\ge 3n/4\).
For every \(\varepsilon>0\) and all sufficiently large \(n\),
Dalal, McDonald and Shan~\cite{dms} proved the conjecture for
regular graphs of degree at least \((1+\varepsilon)n/2\), and
Henderschedt, McDonald and Shan~\cite{hms} proved it for graphs
of minimum degree at least \((1+\varepsilon)n/2\). More recently,
Chen, Folz and Shan~\cite{conform} proved the conjecture for
all sufficiently large \(n\) when \(\Delta\ge(n-1)/2\).

The preceding results for dense graphs require a lower bound on
the degree in terms of the order. For simple graphs of sufficiently
large maximum degree \(\Delta\) and arbitrary order, Hind, Molloy
and Reed~\cite{hmr} proved that
\(\chi''(G)\le\Delta+8\log^8\Delta\). Molloy and Reed~\cite{mr}
subsequently obtained the bound \(\Delta+10^{26}\).

Our first result reduces the additive constant to two and allows
parallel edges of multiplicity two. In particular, it proves
Conjecture~\ref{conj:simple} for all simple graphs of sufficiently
large maximum degree. Our second result holds for every multigraph.

\Needspace{5\baselineskip}
\begin{theorem}\label{thm:two}
There exists a positive integer \(\Delta_0\) such that if \(G\) is a
multigraph with \(\mu(G)\le2\) and \(\Delta(G)\ge\Delta_0\), then
\(\chi''(G)\le\Delta(G)+2\).
\end{theorem}

\Needspace{5\baselineskip}
\begin{theorem}\label{thm:higher}
Every multigraph \(G\) satisfies
\(\chi''(G)\le\Delta(G)+\max\{4,\mu(G)\}\).
\end{theorem}

Let \(\Delta_0\) be the absolute constant in Theorem~\ref{thm:two}.
Together, Theorems~\ref{thm:two} and~\ref{thm:higher} confirm
Conjecture~\ref{conj:tcc} whenever \(\Delta(G)\ge\Delta_0\) or
\(\mu(G)\ge3\). In the latter case Theorem~\ref{thm:higher}
alone suffices and saves one color when \(\mu(G)\ge4\).

The bound of Theorem~\ref{thm:two} for maximum multiplicity two and
the bound of Theorem~\ref{thm:higher} for every maximum multiplicity at least four
are sharp for arbitrarily large maximum degree. For positive integers \(s\) and \(r\), replace each edge of
\(K_{2s+1}\) by \(r\) parallel edges to obtain \(G\).
Since \(e(G)=rs(2s+1)\) and a matching in \(G\) has size at most \(s\),
\[
 \chi''(G)\ge\chi'(G)\ge r(2s+1)=\Delta(G)+r.
\]
Thus Theorem~\ref{thm:two} is sharp for \(r=2\), and
Theorem~\ref{thm:higher} is sharp for each \(r\ge4\).
Taking \(r=3\) shows why Theorem~\ref{thm:two} cannot include
multigraphs of maximum multiplicity three.

The total chromatic number can also be compared with the chromatic index.
Recall that \(\chi''(G)\ge\chi'(G)\). When \(\chi'(G)\) is much larger than \(\Delta(G)\), the vertices
may require no additional color. Goldberg~\cite{goldberg84} conjectured that
\(\chi''(G)=\chi'(G)\) for every multigraph \(G\) with \(\chi'(G)\ge\Delta(G)+3\).
Call \(G\) \defn{edge-chromatic critical} if \(\chi'(H)<\chi'(G)\) for every proper
subgraph \(H\) of \(G\). The Goldberg--Seymour conjecture asserts that
\(\chi'(G)\le\max\{\Delta(G)+1,\lceil\max_X 2e(G[X])/(|X|-1)\rceil\}\), where the maximum is over all odd sets \(X\subseteq V(G)\) with \(|X|\ge3\). It is
now a theorem of Chen, Jing and Zang~\cite{cjz}. Goldberg observed that it implies
\(\chi''(G)=\chi'(G)\) for every edge-chromatic critical multigraph \(G\) with
\(\chi'(G)\ge\Delta(G)+2\). Assuming the Goldberg--Seymour conjecture, Cao, Chen and
Jing~\cite{ccj} proved that \(\chi''(G)=\chi'(G)\) whenever
\(\chi'(G)\ge\max\{\Delta(G)+2,|V(G)|+1\}\), and consequently
whenever \(\chi'(G)\ge\Delta(G)+2\) and \(G\) has a spanning edge-chromatic
critical subgraph. Since that conjecture is now a theorem, both conclusions hold unconditionally.
Chen and Hao~\cite{chenhao} proved Goldberg's conjecture asymptotically: \(\chi''(G)=\chi'(G)\)
whenever \(\Delta(G)\) is sufficiently large and \(\chi'(G)\ge\Delta(G)+10\Delta(G)^{35/36}\).

Our proof of Theorem~\ref{thm:higher} also compares the total chromatic
number with the chromatic index. The main tool is an extension result.
Suppose that we are given a proper vertex \(k\)-coloring of \(G\).
To extend it to a total \(k\)-coloring, we must color each edge
with a color different from those on its two ends. More generally,
let each vertex forbid at most one color on its incident edges.
Adjacent vertices may forbid the same color. Peng and
Wu~\cite[Theorem~1.1]{pw} obtained an extension result with five
colors in addition to the chromatic index. We need only three.

\Needspace{5\baselineskip}
\begin{theorem}\label{thm:extend}
Let \(G\) be a multigraph and let \(k\ge\chi'(G)+3\) be an integer.
For each \(v\in V(G)\), let \(S(v)\subseteq[k]\) with \(|S(v)|\le1\).
There is a proper edge \(k\)-coloring \(\varphi\) of \(G\) such that
\(\varphi(e)\notin S(u)\cup S(v)\) for every edge \(e=uv\).
In particular, every proper vertex \(k\)-coloring of \(G\) extends
to a total \(k\)-coloring of \(G\).
\end{theorem}

Since \(\chi'(G)\ge\Delta(G)\), we can color the vertices greedily
from \([\chi'(G)+3]\). Theorem~\ref{thm:extend} then gives
\(\chi''(G)\le\chi'(G)+3\). In Section~\ref{sec:main} we combine
Theorem~\ref{thm:extend} with the Goldberg--Seymour theorem to prove
Theorem~\ref{thm:higher}.

For bounded maximum multiplicity and sufficiently large maximum degree,
we improve the bound \(\chi''(G)\le\chi'(G)+3\) to \(\Delta(G)+2\) when \(\chi'(G)=\Delta(G)\),
and to \(\chi'(G)+1\) when \(\chi'(G)>\Delta(G)\).

\Needspace{6\baselineskip}
\begin{theorem}\label{thm:fixed}
For every positive integer \(\mu_0\) there exists a positive integer
\(\Delta_0(\mu_0)\) such that every multigraph \(G\) with \(\mu(G)\le \mu_0\)
and \(\max\{\Delta(G),\chi'(G)-1\}\ge\Delta_0(\mu_0)\) satisfies
\[
 \chi''(G)\le\max\{\Delta(G)+2,\chi'(G)+1\}.
\]
\end{theorem}

For sufficiently large \(\Delta(G)\), Theorem~\ref{thm:two}
already gives this bound when \(\mu(G)\le2\). Theorem~\ref{thm:higher}
suffices when \(\chi'(G)\ge\Delta(G)+\max\{4,\mu(G)\}-1\).
For example, let \(\mu(G)=3\) and write \(\Delta=\Delta(G)\).
If \(\chi'(G)=\Delta+3\), then Theorem~\ref{thm:higher} gives
\(\Delta+4=\chi'(G)+1\) colors. For the other possible values
of \(\chi'(G)\), Theorem~\ref{thm:fixed} improves the bound to
\(\Delta+2\) colors when \(\chi'(G)\le\Delta+1\) and to
\(\Delta+3\) colors when \(\chi'(G)=\Delta+2\).
In particular, if \(\mu(G)\le\mu_0\), \(\Delta(G)\ge\Delta_0(\mu_0)\) and
\(\chi'(G)\ge\Delta(G)+3\), then \(\chi''(G)\le\chi'(G)+1\), one more
than the value in Goldberg's conjecture.

The term \(\Delta(G)+2\) in Theorem~\ref{thm:fixed} is necessary.
For \(s\ge1\), we have \(\chi'(K_{s,s})=s\). In a total
\((s+1)\)-coloring each vertex would have to receive the unique
color missing on its incident edges. Each matching misses equally
many vertices in the two partite sets. Thus a color used on one
vertex would also occur on a vertex in the opposite partite set,
contrary to their adjacency.

We do not give explicit values of \(\Delta_0\) and \(\Delta_0(\mu_0)\).

\subsection{Notation}\label{sec:notation}

Let \(G\) be a multigraph and \(G^s\) its underlying simple graph. For \(v\in V(G)\), write
\(d_G(v)\) for its degree and \(N_G(v)\) for its set of neighbors.
We count each parallel edge in \(d_G(v)\) and each neighbor once in
\(N_G(v)\). For \(X\subseteq V(G)\), let
\(N_G(X)=\bigcup_{v\in X}N_G(v)\) and \(N_G[X]=X\cup N_G(X)\).
In particular, the closed neighborhood of \(v\) is
\(N_G[v]=\{v\}\cup N_G(v)\).

For disjoint \(X,Y\subseteq V(G)\), let \(E_G(X,Y)\) be the set
of edges joining \(X\) and \(Y\), and let \(e_G(X,Y)=|E_G(X,Y)|\).
We omit braces around singletons. Thus \(E_G(x,y)\) consists of the
\(\mu_G(x,y)\) edges joining \(x\) and \(y\). For \(v\notin X\),
\(e_G(v,X)=e_G(\{v\},X)\) counts the edges from \(v\) to \(X\),
whereas \(|N_G(v)\cap X|\) counts its neighbors in \(X\).
The bipartite graph \(G[X,Y]\) has partite sets \(X,Y\) and edge
set \(E_G(X,Y)\).

Let \(G[X]\) be the subgraph induced by \(X\), and write
\(e_G(X)=e(G[X])\).
The \defn{edge-cut} \(\defq{\partial_G(X)}=E_G(X,V(G)\setminus X)\)
consists of the edges with exactly one end in \(X\). For
\(F\subseteq E(G)\), let \(G-F\) be the spanning subgraph with
edge set \(E(G)\setminus F\), and let \(d_F(v)\) count the edges
of \(F\) incident with \(v\). We omit a graph subscript when
the graph is clear.

An \defn{\(r\)-factor} of \(G\) is a spanning \(r\)-regular subgraph.
A walk specifies the edge used at each step, so parallel edges give
distinct choices. Two parallel edges form a cycle of length two.
For a matching \(M\), let \(V(M)\) be the set of its endvertices.
We say that \(M\) \defn{covers} \(X\) if \(X\subseteq V(M)\).
An edge of \(M\) covering a vertex of \(X\) may have its other end
outside \(X\).

A partial edge coloring of \(G\) properly colors a subset of
\(E(G)\). A color is \defn{missing at} a vertex \(v\) if no edge
incident with \(v\) has this color. We often interchange color \(i\)
and the uncolored edges along an alternating path \(P\). We remove
\(i\) from the colored edges of \(P\) and give it to the uncolored
edges of \(P\). Each internal vertex loses and gains one edge of
color \(i\). At either end where we add an edge of color \(i\),
we require \(i\) to be missing before the interchange.

For integers \(a,b\), write \([a,b]=\{i\in\mathbb Z:a\le i\le b\}\)
and \([b]=[1,b]\). In particular, \([0]=\emptyset\).
For real weights and probabilities we use the usual real intervals.
We write \((a)^+=\max\{a,0\}\).
We use \(\mathbf1_X\) for the indicator function of \(X\) and
\(\mathbf1_{\mathcal E}\) for the indicator of an event \(\mathcal E\).
Logarithms without a specified base are natural.

\subsection{Organization of the remainder of the paper}
In Section~\ref{sec:prelim} we collect the preliminary results,
including a theorem on edge colorings with a prescribed set of colors
at each vertex, used in the proofs of Theorems~\ref{thm:two} and~\ref{thm:fixed}.
In Section~\ref{sec:main} we deduce Theorem~\ref{thm:higher} from
the Goldberg--Seymour theorem and Theorem~\ref{thm:extend}.
We prove Theorem~\ref{thm:extend} in Section~\ref{sec:extension}.
In Section~\ref{sec:tools} we outline the proof of Theorem~\ref{thm:two} and deduce it from
eight auxiliary results and this theorem.
We prove the eight auxiliary results in
Sections~\ref{sec:extract}--\ref{sec:large}, in the order in which we use them.
In Section~\ref{sec:fixed} we adapt this proof to establish
Theorem~\ref{thm:fixed}. The main change is needed because, for larger
multiplicity, a dense set of vertices can have size close
to \(\Delta(G)/\mu_0\).

The main results of this paper have been formally verified in Lean 4 (v4.12.0). The complete
formalization is available on GitHub at \url{https://github.com/Altifina-Dev/total-coloring/tree/main/multigraphs}.

\section{Preliminaries}\label{sec:prelim}

This section collects the tools used in more than one later section.
The first three subsections concern edge colorings. We reduce to
regular multigraphs and recall the Goldberg--Seymour theorem, prove a
lemma that balances how many vertices of prescribed sets each color
covers, and state the theorem on edge colorings with a prescribed set
of colors at each vertex used at the end of the proofs of
Theorems~\ref{thm:two} and~\ref{thm:fixed}. We then recall Hall's
theorem and the max-flow min-cut theorem. The last three subsections
concern random constructions. We give the probability estimates,
prove a lemma for dividing a set of colors, and bound sums,
covariances and moments in random experiments in which one choice
affects few others.

\subsection{Regular multigraphs and edge colorings}

A total coloring of a multigraph restricts to a total coloring of
each of its subgraphs. The following lemma allows us to assume
regularity in the proofs of Theorems~\ref{thm:two}
and~\ref{thm:fixed}.

\Needspace{6\baselineskip}
\begin{lemma}\label{lem:regular}
Every multigraph \(G\) is an induced subgraph of a \(\Delta(G)\)-regular multigraph \(H\)
with \(\mu(H)\le\max\{1,\mu(G)\}\) and
\(\chi'(H)=\chi'(G)\).
\end{lemma}
\begin{proof}
Let \(k=\chi'(G)\ge\Delta(G)\) and fix an edge \(k\)-coloring of \(G\).
Take two disjoint copies with the same coloring. For every vertex
of degree less than \(\Delta(G)\), join its two copies by an edge. The
same set of at least \(k-\Delta(G)+1\ge1\) colors is missing at both copies. Give the new
edge any of these colors. The new edges form a matching, and all
join vertices in different copies. Thus the coloring remains proper
and each new edge has multiplicity one.

Repeat with the resulting multigraph. At each step the minimum
degree increases by one until all degrees are \(\Delta(G)\). The
original copy of \(G\) remains induced. The final multigraph \(H\)
has an edge \(k\)-coloring, and \(\chi'(H)\ge\chi'(G)\) since \(G\subseteq H\). Hence \(\chi'(H)=\chi'(G)\).
\end{proof}

We use the following form of the Goldberg--Seymour theorem
in the first two steps of the proof of Theorem~\ref{thm:higher} and
in the proofs of Theorems~\ref{thm:two} and~\ref{thm:fixed}.

\Needspace{5\baselineskip}
\begin{theorem}[Chen, Jing and Zang~\cite{cjz}]\label{thm:gs}
Let \(F\) be a multigraph and \(r\ge\Delta(F)+1\) an integer.
If \(2e_F(X)\le r(|X|-1)\) for every odd set \(X\subseteq V(F)\)
with \(|X|\ge3\), then \(\chi'(F)\le r\).
\end{theorem}

\subsection{Balancing coverage counts}\label{sec:counts}

The next lemma recolors an edge coloring so that the colors cover
nearly the same numbers of vertices of prescribed sets. It is a
consequence of the balancing lemma of Chen, Folz
and Shan~\cite[Lemma~2.1]{overfull}. We use it in
Sections~\ref{sec:balance}, \ref{sec:fresh} and~\ref{sec:fixed}.
For a matching \(M_i\) of color \(i\) and a vertex set \(S\), write
\(h_i(S)=|V(M_i)\cap S|\), the number of vertices of \(S\) covered
by \(M_i\).

\Needspace{5\baselineskip}
\begin{lemma}\label{lem:counts}
Let \(H\) have a proper edge coloring with \(t\ge1\) colors. Let
\(\mathcal U\) be a family of disjoint vertex sets, some of them
paired, with each set in at most one pair. We can recolor \(H\)
with the same colors so that the quantities
\[
 h_i(S)\quad(S\in\mathcal U),\qquad
 h_i(A)-h_i(B)\quad((A,B)\text{ a pair})
\]
each have range at most two as \(i\) varies.
For any two colors we can group the nontrivial path components
of the union of their color classes
so that interchanging the colors on any collection of groups
preserves these bounds. Each group has at most two path ends
outside the sets in \(\mathcal U\). The grouping can be repeated
after every such change.
\end{lemma}

\begin{proof}
Give each vertex in a set a sign and count covered vertices with
these signs. We use the following case of~\cite[Lemma~2.1]{overfull}.
If in each set the signed counts have an integral mean and all
have the parity of the mean, we can recolor to make every signed
count equal to its mean. Indeed, in that lemma take \(U=\emptyset\)
and use the positive and negative vertices of each set as its
two parts. The signed and unsigned counts have the same parity.
Place all remaining vertices, if any, in one further set. Its
coverage parity is constant since every matching covers an even
number of vertices.

We first explain how to arrange the mean and parity conditions
for a single set. Let \(\sigma_i\) be its signed count for color \(i\).
Write \(\sum_{i=1}^t \sigma_i=ta+b\) with \(0\le b<t\).
If at least \(b\) counts have parity opposite to \(a\), let \(a'=a\).
Otherwise let \(a'=a+1\). Let
\(I=\{i\in[t]:\sigma_i\not\equiv a'\pmod 2\}\) and
\(d=ta'-\sum_i \sigma_i\).
In the first case \(|I|\ge b=|d|\), and in the second
\(|I|>t-b=|d|\). Also \(|I|\equiv d\pmod 2\).

Add two new disjoint stars, placing just their centers in the
set and giving these centers opposite signs. For exactly
\((|I|+d)/2\) colors of \(I\) add an edge of that color from
the positive center to a new leaf. For each remaining color of
\(I\) do the same at the negative center. This changes the sum
by \(d\) and reverses the parity of precisely the counts indexed by
\(I\). The new mean is \(a'\) and each new count has its parity.
After any proper recoloring, the two centers together contribute
at most one in absolute value to each signed count.

Start with all vertices of each \(S\in\mathcal U\) positive and
apply this construction to \(h_i(S)\). For each pair \((A,B)\),
place the leaves of its four stars in one more set. Give the leaves
at \(A\) their centers' signs and those at \(B\) the opposite signs.
Apply the same construction to this set, leaving its new leaves
outside all sets, as are the leaves for unpaired sets.
Now apply the cited lemma to the enlarged graph.

For \(S\in\mathcal U\), let \(a'_S\) be the target mean and
\(k_i(S)\) the signed contribution of its two centers after
recoloring. Then \(h_i(S)=a'_S-k_i(S)\). In the set of leaves
for \((A,B)\) the signed count is \(k_i(A)-k_i(B)+k'_i\), where
\(k'_i\) is the contribution of the two centers added to this set
of leaves. This count too is independent of \(i\). Hence
\(h_i(A)-h_i(B)\) is a constant plus \(k'_i\). Since \(k_i(S)\)
and \(k'_i\) lie in \(\{-1,0,1\}\), both ranges are at most two.

Keep the stars while interchanging two colors. Only the ends of
the two-colored paths can change the signed counts. At an end in
a signed set the change for the first color is \(1\) or \(-1\),
and the change for the second color is its negative. Interchanging
the two colors everywhere preserves the counts, so in each signed
set we can pair the ends with opposite changes. Link the paths
whose ends are paired. Each path has just two ends, so each
connected group of paths has at most two unpaired ends. Interchanging the colors on
a whole group preserves every signed count. Since the stars are disjoint from \(H\), restricting each group to \(H\) gives the
required grouping. We may repeat the pairing after each interchange.
\end{proof}

We also use the following observation in the same sections.
If integers \(\sigma_1,\ldots,\sigma_t\) have range at most two, then
\begin{equation}\label{eq:range}
 \sum_{i=1}^t|\sigma_i|\le\max\left\{t,\left|\sum_{i=1}^t \sigma_i\right|\right\}.
\end{equation}
Indeed, if both signs occur then all entries belong to
\(\{-1,0,1\}\). Otherwise the absolute values sum to the
absolute value of the sum.

\subsection{Realizing prescribed palettes}\label{sec:lists}

The last step in the proofs of Theorems~\ref{thm:two} and~\ref{thm:fixed} colors the remaining edges of a dense multigraph so that the
set of colors at each vertex is a prescribed set, called its \defn{palette}. The following
form of a theorem of Chen, Folz and Shan~\cite[Theorem~5.1]{overfull}
does this when there are many walks of a fixed length between the required
pairs of vertices and few colors are absent from each palette. We use it with \(t=2\) in Section~\ref{sec:tools}
and with \(t=\max\{4,\mu_0\}\) in Section~\ref{sec:fixed}.

\Needspace{5\baselineskip}
\begin{theorem}\label{thm:lists}
For each positive integer \(t\), real \(b>0\) and odd integer
\(\ell\ge3\), there exist
\(\eta_0=\eta_0(t,b,\ell)>0\) and a positive integer \(m_0=m_0(t,b,\ell)\) with the following property.
Let \(q\) be a positive integer and let \(H\) be a multigraph
with \(\mu(H)\le t\).
In the ordinary case let \(m=|V(H)|\). In the bipartite case let
\(A,B\) be the two nonempty partite sets of \(H\) and let
\(m=\max\{|A|,|B|\}\). Suppose \(m\ge m_0\).
For each \(x\in V(H)\), let \(\mathcal P(x)\subseteq[q]\) be a palette of
\(d_H(x)\) colors. For \(i\in[q]\), let \(V_i=\{x\in V(H):i\in \mathcal P(x)\}\).
Suppose that the following conditions hold.
\begin{enumerate}[label=(\roman*)]
\item In the ordinary case \(|V_i|\) is even for every \(i\).
In the bipartite case \(|V_i\cap A|=|V_i\cap B|\) for every \(i\).
\item In the ordinary case there are at least \(bm^{\ell-1}\) walks
of length \(\ell\) in \(H\) from \(x\) to \(y\) for all
\(x,y\in V(H)\), including \(x=y\). In the bipartite case the same
bound holds for \(x\) and \(y\) in different partite sets.
Walks using different copies of a parallel edge are distinct.
\item At each vertex at most \(\eta_0m\) colors of \([q]\) are absent
from its palette. For each color at most \(\eta_0m\) vertices omit the
color in the ordinary case, and at most \(\eta_0m\) vertices in each
partite set omit it in the bipartite case.
\end{enumerate}
Under these assumptions \(H\) has a proper edge \(q\)-coloring in which the set of colors
at each vertex \(x\) is \(\mathcal P(x)\).
\end{theorem}

\begin{proof}
In~\cite[Theorem~5.1]{overfull}, whose parameters we denote as in that paper, take \(r=t\), \(\rho=1/t\),
walk length \(\ell\) and \(q\) colors. Every adjacent
pair in \(H\) has multiplicity at least \(\rho r=1\).
For a fixed sequence of \(\ell+1\) vertices there are at most
\(t^\ell\) choices of the edges of a walk. Thus (ii) gives at
least \((b/t^\ell)m^{\ell-1}\) distinct vertex sequences for
every required pair, and we may use the coefficient
\(\min\{1,b/t^\ell\}\).
Let \(\varepsilon,m_0\) be the resulting constants and take
\(\eta_0=\varepsilon\). Condition~(i) gives the required parity
or equality. By~(iii) at most \(\varepsilon r m\) colors are absent
at each vertex. For any color, at most \(\varepsilon m\)
vertices omit it in the ordinary case, and at most \(\varepsilon m\)
vertices in each partite set omit it in the bipartite case. The result follows.
\end{proof}

\subsection{Matchings and flows}\label{sec:hall}

We use Hall's theorem in the following form. A bipartite graph
\(H\) with partite sets \(A,B\) has a matching covering \(A\)
if and only if \(|N_H(X)|\ge|X|\) for every \(X\subseteq A\).
In particular, \(H\) has such a matching if its edges have
nonnegative weights summing to one at every vertex of \(A\) and to
at most one at every vertex of \(B\). Indeed, summing the weights of
the edges at \(X\) gives \(|X|\le |N_H(X)|\).
To allow a vertex of \(B\) to be used \(t\) times, we replace it by
\(t\) copies with the same neighbors.
We will often use the following consequence. Suppose that
\(|A|=|B|=m\), each vertex of \(A\) has at least \(a\) neighbors,
and each vertex of \(B\) has at least \(b\) neighbors. If \(a+b\ge m\), then
\(H\) has a perfect matching. Indeed, a nonempty \(X\subseteq A\)
with \(|X|\le a\) has at least \(a\) neighbors. If \(|X|>a\),
then every vertex of \(B\) has a neighbor in \(X\).

We also use the max-flow min-cut theorem. In a finite network with
nonnegative capacities the maximum value of a flow equals the minimum
capacity of a cut separating the source and the sink. With integral
capacities a maximum flow can be chosen integral.

\subsection{Probability estimates}\label{sec:probability}

In the proofs of Theorems~\ref{thm:two} and~\ref{thm:fixed}, the order of \(G\) can
grow faster than any function of \(\Delta=\Delta(G)\). Thus we
control the probabilities of failure locally. All bounds are
uniform over the indicated vertices, vertex sets and colors. We use
the following conditional form of the Lov\'asz Local Lemma
of Erd\H os and Spencer~\cite{es}. We state it with a possibly
different set of exceptional indices for each event.

\Needspace{5\baselineskip}
\begin{lemma}\label{lem:lll}
Let \(\mathcal E_1,\ldots,\mathcal E_k\) be events. For each
\(i\in[k]\) let \(\Gamma(i)\subseteq[k]\setminus\{i\}\).
Suppose that whenever \(S\subseteq[k]\setminus(\Gamma(i)\cup\{i\})\)
and the conditioning event has positive probability,
\[
 \Pr\Bigl(\mathcal E_i\,\Bigm|\,\bigcap_{j\in S}\overline{\mathcal E_j}\Bigr)
 \le p_i.
\]
If there exist \(t_1,\ldots,t_k\in[0,1)\) such that
\(p_i\le t_i\prod_{j\in\Gamma(i)}(1-t_j)\) for every \(i\),
then \(\Pr(\bigcap_{i=1}^k\overline{\mathcal E_i})>0\).
\end{lemma}
\begin{proof}
For completeness we justify the version in which the relation
\(j\in\Gamma(i)\) need not be symmetric. We show by induction on
\(|S|\) that
\(\Pr(\mathcal E_i\mid\bigcap_{j\in S}\overline{\mathcal E_j})\le t_i\) for \(i\notin S\)
whenever the conditioning event has positive probability.
Let \(A=S\cap\Gamma(i)\) and \(B=S\setminus A\). Conditional on
avoiding the events indexed by \(B\), the probability of \(\mathcal E_i\)
is at most \(p_i\). If \(A=\emptyset\), this suffices.
Otherwise expose the events in \(A\) one at a time. By induction,
the conditional probability of avoiding them all is at least
\(\prod_{j\in A}(1-t_j)\). Thus the required probability is at most
\(p_i/\prod_{j\in A}(1-t_j)\le t_i\). Applying this bound successively
to all events gives a positive probability of avoiding them all.
\end{proof}
When the events are determined by independent trials, we take
\(\Gamma(i)\) to consist of the other events sharing a trial with
\(\mathcal E_i\). If \(|\Gamma(i)|\le d\) and \(p_i\le p\) for
all \(i\), then \(t_i=2p\) suffices whenever \(2p<1\) and
\(2pd\le1/2\), since \((1-2p)^d\ge1-2pd\).
In particular, a probability smaller than every inverse power
of \(\Delta\) suffices when \(d\) is polynomial in \(\Delta\).
This is why we bound both the number of trials in each test and
the number of tests involving each trial.

\begingroup\emergencystretch=3em
For a sum of independent variables in \([0,1]\) with mean \(m\)
we use the Chernoff bound \({2\exp[-t^2/(2m+2t)]}\) for the two-sided
tail at distance \(t>0\).
For independent trials we use the bounded differences
inequality~\cite[Lemma~2.3]{overfull}. If changing trial \(i\)
changes a function by at most \(a_i\) and \(\sum_i a_i^2>0\),
the two-sided tail at distance \(t>0\) from its mean is at most
\(2\exp(-2t^2/\sum_i a_i^2)\).
The same bound holds if the conditional expectation at exposure
\(i\) ranges over an interval of length at most \(a_i\), by the
martingale form of Hoeffding's inequality. For a uniform permutation
we bound this range by coupling two choices by a transposition.
\par\endgroup

We also use a bound for successive indicator variables \(I_j\).
Let \(p_j\) be the conditional probability that \(I_j=1\), given
the preceding trials. If \(\sum_jp_j\le m\) in every outcome, then
for \(s>0\),
\[
 \mathbb E\exp\Bigl(s\sum_j I_j\Bigr)\le\exp\bigl((\mathrm e^s-1)m\bigr).
\]
Indeed, the conditional expectation of \(\mathrm e^{sI_j}\) is
\(1+(\mathrm e^s-1)p_j\le\exp((\mathrm e^s-1)p_j)\). By successive conditioning,
the product of the factors \(\exp(sI_j-(\mathrm e^s-1)p_j)\) has expectation
at most one. This proves the bound. We may stop at any step by
setting all subsequent indicators equal to zero.

A family of tests has \defn{polynomial incidence} if each
test involves at most polynomially many objects and each object
occurs in at most polynomially many tests. The polynomials in \(\Delta\) may
depend on the fixed parameters. This permits arguments involving
all paths of a bounded length even when that length is chosen
after most other constants.

\subsection{Dividing a set of colors}\label{sec:division}

When we divide a set of colors into two parts, one random choice
may decide which part contains each of two specified colors.
The following lemma controls several weighted sums at the same
time. We use it in Sections~\ref{sec:balance} and~\ref{sec:fresh}.

\Needspace{5\baselineskip}
\begin{lemma}\label{lem:divide}
Let \(g_0=10^8\) and \(g\ge g_0\). Let a finite set of elements be given,
and let each element be sent to one of two halves according to the
product of a fixed sign and an independent fair random sign, where each
random sign is used for at most two elements. Let a finite family of
tests assign weights in \([0,1]\) to the elements, and call the sum of
the weights of the elements of a test the total of the test. Suppose
that every test has total at most \(g+100g^{3/4}\), and that, for every
integer \(j\ge0\), every element has weight in \((2^{-j-1},2^{-j}]\) in
at most \(100g\,2^{4j}\) tests. Then the random signs can be chosen so
that, in each of the two halves, every test has total at most
\(g/2+100(g/2)^{3/4}\).
\end{lemma}

\begin{proof}
Since \(g\ge10^8\), we have \(100g^{3/4}\le g\). Hence every test has total
at most \(2g\). Fix a test and an
integer \(j\ge0\), and consider the \(t_j\) elements whose weights in
the test lie in \((2^{-j-1},2^{-j}]\). Let \(\mathcal E\) be the event
that the total weight of those of these \(t_j\) elements sent to the first half
deviates from half their total weight by more than
\[
 2^{-j}\bigl(g^{-1/4}t_j+g^{3/4}(j+1)\bigr);
\]
the deviation in the second half has the same absolute value. After
multiplication by \(2^j\), at most \(t_j\) random signs matter and each
changes the sum by at most two. The threshold becomes
\(g^{-1/4}t_j+g^{3/4}(j+1)\), whose square is at least
\(g^{-1/2}t_j^2+2g^{1/2}t_j(j+1)\). Hence the bounded differences
inequality of Section~\ref{sec:probability}, with at most \(t_j\) changes of size
at most two, gives
\[
 \Pr(\mathcal E)\le2\exp\Bigl(-\frac{t_j}{2\sqrt g}-\sqrt g(j+1)\Bigr).
\]

Give \(\mathcal E\) the weight \(\exp(-\sqrt g(j+1)/4)\) in
Lemma~\ref{lem:lll}, where two events are neighbors if they depend on
a common sign. A sign controls at most two elements, and each element
lies at scale \(j\) in at most \(100g\,2^{4j}\) tests. Hence the
weights of the events depending on one sign sum to at most
\[ 200g\sum_{j\ge0}2^{4j}\exp(-\sqrt g(j+1)/4)\le400g\,\mathrm e^{-\sqrt g/4}\le\frac{1}{20\sqrt g},
\]
since \(\sqrt g\ge10^4\) implies \(2^4\mathrm e^{-\sqrt g/4}\le1/2\) and
\(8000g^{3/2}\le\mathrm e^{\sqrt g/4}\). Since all weights are below \(1/2\), and \(1-a\ge\mathrm e^{-2a}\) for \(0\le a\le1/2\), the product in
Lemma~\ref{lem:lll} for an event depending on \(t_j\) signs is at least
\(\exp(-t_j/(10\sqrt g))\). The bound on \(\Pr(\mathcal E)\) above is at
most the weight of \(\mathcal E\) times this product, since
\(2\exp(-3\sqrt g/4)\le1\). Thus with positive
probability no event occurs. Summing over \(j\), we find that the total of a test in either half deviates from half its total by at most
\[
 \sum_{j\ge0}2^{-j}\bigl(g^{-1/4}t_j+g^{3/4}(j+1)\bigr)\le8g^{3/4},
\]
because \(\sum_j2^{-j}t_j\) is at most twice the total, which is at most
\(2g\), and \(\sum_{j\ge0}2^{-j}(j+1)=4\). Therefore, each half has
total at most
\(g/2+100g^{3/4}/2+8g^{3/4}\le g/2+100(g/2)^{3/4}\), since
\(100(2^{-3/4}-1/2)>8\).
\end{proof}

\subsection{Experiments with local influence}\label{sec:experiments}

In Sections~\ref{sec:holders} and~\ref{fx:walks} we select paths by random experiments in rounds. In such an experiment a change
of one random variable can spread only along short sequences of
conflicting objects, each of which has a successful trial. We first
make this property precise and show that experiments in rounds have it.
We then prove three consequences: a bound on sums over such sequences,
a bound on covariances and a bound on high central moments.

An \defn{experiment with local influence} consists of the following
data.
\begin{enumerate}
\item A finite set \(\mathcal Q\) of \defn{objects}, and independent
random variables \(X_Q\), \(Q\in\mathcal Q\), with values in arbitrary
probability spaces. A \defn{run} is a choice
\(\mathbf x=(x_Q)_{Q\in\mathcal Q}\) of values, and we write
\(\mathbf X=(X_Q)_{Q\in\mathcal Q}\) for the random run.
\item For every object \(Q\), a set \(O_Q\) of values of \(X_Q\) and a
number \(p_Q\) with \(\Pr(X_Q\in O_Q)\le p_Q\le1\). The object \(Q\) is
\defn{open} in a run \(\mathbf x\) if \(x_Q\in O_Q\); thus whether \(Q\)
is open depends only on its own variable.
\item A symmetric relation \(\sim\) on \(\mathcal Q\), with no object
related to itself, the \defn{conflict relation}, and a number \(d_{\rm conf}\ge1\), the conflict
bound, such that
\begin{equation}\label{exp:conflict}
 \sum_{Q':\,Q'\sim Q}p_{Q'}\le d_{\rm conf}\qquad\text{for every }Q\in\mathcal Q .
\end{equation}
\item For every object \(Q\), a function \(h_Q\) of the run, the
\defn{history} of \(Q\), with \(h_Q(\mathbf x)=0\) whenever \(Q\) is not
open in \(\mathbf x\).
\end{enumerate}

A \defn{conflict sequence} from \(S_0\) to \(S_j\) is a sequence
\(S_0,S_1,\dots,S_j\) of distinct objects, where \(j\ge0\), such that
\(S_{i-1}\sim S_i\) for every \(i\in[j]\); its length is \(j\).
Let \(\mathbf x\) and \(\tilde{\mathbf x}\) be runs that differ only in
the value of one object \(Q\). We say that a conflict sequence from
\(Q\) is open for \(\mathbf x\) and \(\tilde{\mathbf x}\) if each of its
objects is open in \(\mathbf x\) or in \(\tilde{\mathbf x}\); for an
object other than \(Q\) this means that it is open in \(\mathbf x\). The
experiment has \defn{influence length} at most \(\ell_0\) if the
following holds for all such \(\mathbf x\), \(\tilde{\mathbf x}\) and
\(Q\): for every object \(S\) with \(h_S(\mathbf x)\ne
h_S(\tilde{\mathbf x})\) there is a conflict sequence from \(Q\) to
\(S\) of length at most \(\ell_0\) that is open for \(\mathbf x\) and
\(\tilde{\mathbf x}\). In particular, if \(Q\) is open in neither run,
then all histories agree in the two runs.

\parhead{Experiments in rounds}

Let \(\mathcal Q\) be a finite set of objects with a symmetric conflict
relation \(\sim\), and let \(t'\ge0\) be an integer. In an
\defn{experiment in rounds}, each of \(t'\) rounds gives every object a
\defn{trial} and a \defn{thinning coin}, each of which succeeds with a
probability fixed in advance, and all trials and coins are independent.
For every object \(Q\) and every round, an event is given, the
\defn{availability} of \(Q\) in that round, which depends only on the
selections in the earlier rounds of \(Q\) and of the objects
conflicting with \(Q\). An object \defn{attempts} in a round if it is
available and its trial succeeds. An attempt \defn{survives} if no
object conflicting with it attempts in the same round, and the object
is \defn{selected} in this round if its attempt survives and its
thinning coin succeeds. The variable \(X_Q\) of an object consists of
its trials and coins in all rounds, \(Q\) is open if at least one of
its trials succeeds, and its history is its \defn{record}, the list of
the rounds in which it attempts and in which it is selected; the
history is zero if \(Q\) is not open.

\Needspace{5\baselineskip}
\begin{lemma}\label{lem:rounds}
Let \(\mathbf x\) and \(\tilde{\mathbf x}\) be runs of an experiment in
\(t'\) rounds that differ only in the variable of one object \(Q_0\).
Then every object whose record differs between the two runs is joined
to \(Q_0\) by a conflict sequence of length at most \(2t'\) that is open
for \(\mathbf x\) and \(\tilde{\mathbf x}\). Consequently, if numbers
\(p_Q\le1\) bound the probabilities that the objects are open and
satisfy \eqref{exp:conflict} for some \(d_{\rm conf}\ge1\), then the
experiment is an experiment with local influence of influence length
at most \(2t'\).
\end{lemma}

\begin{proof}
We use induction on \(t'\). For \(t'=0\) all records are empty. Let
\(t'\ge1\), and let \(Q\) be an object whose record differs between the
runs. If the records of \(Q\) in the first \(t'-1\) rounds differ, the
induction hypothesis gives a conflict sequence of length at most
\(2(t'-1)\). Hence we may assume that they agree, so that the records
of \(Q\) in round \(t'\) differ.

The record of \(Q\) in round \(t'\) is determined by three things: the
variable of \(Q\); the availability of \(Q\), which depends only on the
selections in earlier rounds of \(Q\) and of the objects conflicting
with \(Q\); and whether some object conflicting with \(Q\) attempts in
round \(t'\). Since the records of \(Q\) in round \(t'\) differ, \(Q\)
attempts in at least one run. Hence \(Q\) is open in that run. If
\(Q=Q_0\), the sequence consisting of \(Q_0\) alone has the required
properties. Let \(Q\ne Q_0\), so that the variable of \(Q\) is the same
in both runs.

If \(Q\) attempts in only one run, then its availability differs. Since
the records of \(Q\) in the earlier rounds agree, some object \(Q'\)
conflicting with \(Q\) has different records in the earlier rounds. By
the induction hypothesis, there is an open conflict sequence of length at most
\(2(t'-1)\) from \(Q_0\) to \(Q'\), and appending \(Q\) gives a sequence
of length at most \(2t'-1\).

Otherwise \(Q\) attempts in both runs and is selected in only one.
Since its coin is the same, some object \(Q'\) conflicting with \(Q\)
attempts in one run but not in the other, and \(Q'\) is open. If
\(Q'=Q_0\), the sequence \(Q_0,Q\) has the required properties.
Otherwise the variable of \(Q'\) is the same in both runs, so the
availability of \(Q'\) differs, and some object \(Q''\) that equals
\(Q'\) or conflicts with \(Q'\) has different records in the earlier
rounds. Appending \(Q'\), if \(Q''\ne Q'\), and then \(Q\) to an open
conflict sequence of length at most \(2(t'-1)\) from \(Q_0\) to \(Q''\)
gives a sequence of length at most \(2t'\).

In each case consecutive objects conflict and every object of the
sequence is open in one of the runs, but an object may occur twice.
Deleting the part between two occurrences of the same object gives a
conflict sequence from \(Q_0\) to \(Q\) of no greater length with the
same properties. The last assertion is the definition of influence
length, applied to the records as histories.
\end{proof}

\parhead{Sums over linked objects}

The covariance and moment bounds reduce to sums over a bounded number
of objects, each linked to an earlier one by a relation of small total
weight. The objects of such a sum may coincide, and we organize the sum
by the pattern of coincidences. We state the bound once.

\Needspace{5\baselineskip}
\begin{lemma}\label{lem:linkedsum}
Let \(\bar p_T\ge0\) be a number for every object \(T\), let \(j\ge0\),
and let \(I\) be a set of positions in \(\{0,\dots,j\}\) with \(0\in
I\); its elements are the \defn{roots}. For every root \(i\) let
\(u_i\) be a function from \(\mathcal Q\) to \([0,1]\) with
\(\sum_T\bar p_Tu_i(T)\le m_i\). For every other position \(i\) let a
position \(i^-<i\), its \defn{parent}, a set \(\mathcal R_i\) of ordered
pairs of objects, and a nonnegative number \(d_i\) be given such that
\(\sum_{T':\,(T,T')\in\mathcal R_i}\bar p_{T'}\le d_i\) for every object
\(T\). Then
\[
 \sum\ \prod_{i\in I}u_i(T_i)\prod_{T\in\{T_0,\dots,T_j\}}\bar p_T
 \le(j+1)^{j+1}\,m_0\prod_{i\in I\setminus\{0\}}\max(1,m_i)
 \prod_{i\notin I}\max(1,d_i),
\]
where the sum is over all sequences \(T_0,\dots,T_j\) of objects with
\((T_{i^-},T_i)\in\mathcal R_i\) for every \(i\notin I\), and the second
product is over the distinct objects of the sequence. More precisely,
let \(\mathcal B\) be a partition of \(\{0,\dots,j\}\), and call a
position a \defn{first occurrence} if it is the least element of its
class. Then the part of the sum over the sequences with \(T_i=T_{i'}\)
exactly when \(i\) and \(i'\) lie in the same class of \(\mathcal B\) is
at most the product of the numbers \(m_i\) over the roots \(i\) that
are first occurrences and of the numbers \(d_i\) over the other first
occurrences \(i\).
\end{lemma}

\begin{proof}
Fix \(\mathcal B\). For a sequence with this pattern of equalities, the
distinct objects are the objects at the first occurrences, so its
term is \(\prod_{i\in I}u_i(T_i)\prod_{i}\bar p_{T_i}\), where the second
product is over the first occurrences \(i\). We sum first over \(T_j\),
with \(T_0,\dots,T_{j-1}\) fixed. If \(j\) is not a first occurrence,
then \(T_j\) equals the object at the least position of its class, so
there is at most one choice, and the factors of position \(j\)
contribute at most one, since \(u_j\le1\) if \(j\) is a root. If \(j\)
is a root and a first occurrence, then the factors
\(u_j(T_j)\bar p_{T_j}\) sum to at most \(m_j\). If \(j\) is a first occurrence and not a root, then \(T_j\) ranges over
objects \(T\) with \((T_{j^-},T)\in\mathcal R_j\), and the factors
\(\bar p_{T_j}\) sum to at most \(d_j\); here we ignore the requirement
that \(T_j\) differ from the earlier objects, which only adds
nonnegative terms. What remains is a sum of the same kind for the
positions \(0,\dots,j-1\) and the restriction of \(\mathcal B\), so the
second assertion follows by induction on \(j\). Position \(0\) is a
first occurrence for every \(\mathcal B\). A partition of \(\{0,\dots,j\}\) is
determined by mapping each position to the least element of its class,
so there are at most \((j+1)^{j+1}\) partitions, and the first
assertion follows.
\end{proof}

\parhead{Covariances}

The next lemma bounds the covariance of two functions of the run by
sums over conflict sequences that join the objects seen by the two
functions.

\Needspace{5\baselineskip}
\begin{lemma}\label{lem:pathcov}
Consider an experiment with local influence of influence length at
most \(\ell_0\). Let \(\mathcal Q_f\) and \(\mathcal Q_g\) be sets of
objects, and let \(f\) and \(g\) be functions of the run with values in
\([0,1]\) such that \(f(\mathbf x)=f(\tilde{\mathbf x})\) whenever
\(h_S(\mathbf x)=h_S(\tilde{\mathbf x})\) for all \(S\in\mathcal Q_f\),
and similarly for \(g\) and \(\mathcal Q_g\). Then
\[
 \bigl|\operatorname{Cov}\bigl(f(\mathbf X),g(\mathbf X)\bigr)\bigr|
 \le(\ell_0+1)\sum_{j=0}^{2\ell_0}\ \sum\ \prod_{T\in\{T_0,\dots,T_j\}}2p_T ,
\]
where the inner sum is over all sequences \(T_0,\dots,T_j\) of objects
with \(T_0\in\mathcal Q_f\), \(T_j\in\mathcal Q_g\) and
\(T_{i-1}\sim T_i\) for every \(i\in[j]\), and the product is over the
distinct objects of the sequence.
\end{lemma}

\begin{proof}
Let \(\mathbf X'\) be an independent copy of \(\mathbf X\), and list the
objects as \(Q_1,\dots,Q_{|\mathcal Q|}\). For \(i\in[|\mathcal Q|]\) let \(\mathbf X^i\) be the
run that agrees with \(\mathbf X\) except at \(Q_i\), where it takes
the value \(X'_{Q_i}\). For \(0\le i\le|\mathcal Q|\) let \(\mathbf Y^i\) be the
run that agrees with \(\mathbf X'\) at \(Q_1,\dots,Q_i\) and with
\(\mathbf X\) at the other objects. Since \(g(\mathbf Y^{|\mathcal Q|})=g(\mathbf
X')\) is independent of \(\mathbf X\),
\[
 \operatorname{Cov}\bigl(f(\mathbf X),g(\mathbf X)\bigr)
 =\mathbb E\bigl[f(\mathbf X)\bigl(g(\mathbf X)-g(\mathbf X')\bigr)\bigr]
 =\sum_{i=1}^{|\mathcal Q|}\mathbb E\bigl[f(\mathbf X)\bigl(g(\mathbf Y^{i-1})-g(\mathbf Y^i)\bigr)\bigr].
\]
Interchanging the values \(X_{Q_i}\) and \(X'_{Q_i}\) does not change
the joint law of \(\mathbf X\) and \(\mathbf X'\). It replaces
\(\mathbf X\) by \(\mathbf X^i\) and interchanges \(\mathbf Y^{i-1}\)
and \(\mathbf Y^i\). Hence the \(i\)th term also equals
\(\mathbb E[f(\mathbf X^i)(g(\mathbf Y^i)-g(\mathbf Y^{i-1}))]\), and
the average of the two expressions gives
\[
 \mathbb E\bigl[f(\mathbf X)\bigl(g(\mathbf Y^{i-1})-g(\mathbf Y^i)\bigr)\bigr]
 =\tfrac12\,\mathbb E\bigl[\bigl(f(\mathbf X)-f(\mathbf X^i)\bigr)
   \bigl(g(\mathbf Y^{i-1})-g(\mathbf Y^i)\bigr)\bigr].
\]
Since \(f\) and \(g\) take values in \([0,1]\), the absolute value of
the right side is at most half the probability that
\(f(\mathbf X)\ne f(\mathbf X^i)\) and
\(g(\mathbf Y^{i-1})\ne g(\mathbf Y^i)\).

Suppose that both of these hold. The runs \(\mathbf X\) and
\(\mathbf X^i\) differ only at \(Q_i\), and some object of
\(\mathcal Q_f\) has different histories in them. Hence there is a
conflict sequence \(\mathcal S\) of length at most \(\ell_0\) from \(Q_i\) to an
object of \(\mathcal Q_f\) that is open for \(\mathbf X\) and
\(\mathbf X^i\). Similarly, \(\mathbf Y^{i-1}\) and \(\mathbf Y^i\)
differ only at \(Q_i\), and there is a conflict sequence \(\mathcal S'\) of
length at most \(\ell_0\) from \(Q_i\) to an object of \(\mathcal Q_g\)
that is open for \(\mathbf Y^{i-1}\) and \(\mathbf Y^i\). Every value
in these four runs is a value of \(\mathbf X\) or of \(\mathbf X'\).
Therefore, every object \(T\) of \(\mathcal S\) or \(\mathcal S'\) satisfies
\(X_T\in O_T\) or \(X'_T\in O_T\). This event has probability at most
\(2p_T\), and these events are independent for distinct objects \(T\).
By the union bound over \(\mathcal S\) and \(\mathcal S'\),
\[
 \bigl|\operatorname{Cov}\bigl(f(\mathbf X),g(\mathbf X)\bigr)\bigr|
 \le\frac12\sum_{i=1}^{|\mathcal Q|}\ \sum_{\mathcal S,\mathcal S'}\ \prod_{T\in\mathcal S\cup\mathcal S'}2p_T ,
\]
where \(\mathcal S\) and \(\mathcal S'\) run over the conflict sequences of length at
most \(\ell_0\) from \(Q_i\) to \(\mathcal Q_f\) and to \(\mathcal
Q_g\), respectively. Reading \(\mathcal S\) backwards and then \(\mathcal S'\) without
its first object gives a sequence \(T_0,\dots,T_j\) as in the lemma,
with \(j\le2\ell_0\), in which \(Q_i\) occupies one of the \(j+1\)
positions. Hence each such sequence arises from at most
\(j+1\le2\ell_0+1\) choices of \(i\), \(\mathcal S\) and \(\mathcal S'\), and the lemma
follows.
\end{proof}

\parhead{High moments}

For the moment bound, a change of one variable may also affect
quantities computed from the histories of related objects. For example, in Section~\ref{sec:holders}
whether a selected path is deleted depends on which paths conflicting with it were also selected. We therefore allow a second
relation.

\Needspace{5\baselineskip}
\begin{lemma}\label{lem:pathmoments}
Consider an experiment with local influence with conflict bound
\(d_{\rm conf}\) and influence length at most \(\ell_0\). Let \(\approx\) be a
second symmetric relation on \(\mathcal Q\), and let \(d_{\rm rel}\ge1\) be
such that \(\sum_{Q':\,Q'\approx Q}p_{Q'}\le d_{\rm rel}\) for every object
\(Q\). For every object \(Q\) let its \defn{output} \(y_Q\) be a
function of the histories of \(Q\) and of the objects \(Q'\approx Q\),
with \(y_Q(\mathbf x)=0\) whenever \(Q\) is not open in \(\mathbf x\).
If every output is the history of its object, we take \(d_{\rm rel}=1\). Let
\(f\) be a function of the run, and let \(\omega_Q\) be weights with
\(0\le\omega_Q\le\omega_{\max}\le1\) and \(\sum_Qp_Q\omega_Q\le m_{\rm sum}\) for
some \(m_{\rm sum}\ge1\), such that
\begin{equation}\label{exp:lipschitz}
 |f(\mathbf x)-f(\tilde{\mathbf x})|\le
 \sum_{Q:\,y_Q(\mathbf x)\ne y_Q(\tilde{\mathbf x})}\omega_Q
 \qquad\text{for all runs }\mathbf x,\tilde{\mathbf x}.
\end{equation}
For \(k\ge1\) let \(j_k=k(2\ell_0+3)\),
\[
 \Lambda_k=(\ell_0+1)^{2k}\,j_k^{j_k}\,(k+1)^{j_k}\,4^k\,m_{\rm sum}^k\,d_{\rm conf}^{2k\ell_0},
\]
\(\Phi_1=\Lambda_1/2\), and \(\Phi_k=\max\bigl(2\Phi_{k-1}^{k/(k-1)},(2k^2)^k\Lambda_k\bigr)\)
for \(k\ge2\). Then \(Z=f(\mathbf X)\) satisfies, for every integer
\(k\ge1\),
\[
 \mathbb E|Z-\mathbb EZ|^{2k}\le \Phi_k(\omega_{\max}d_{\rm rel}^2)^k .
\]
If every output is the history of its object, let \(\Phi'_k\) be defined
as \(\Phi_k\) with \(d_{\rm conf}+1\) and \(m_{\rm sum}+1\) in place of \(d_{\rm conf}\) and \(m_{\rm sum}\).
Then, conditional on any event \(\mathcal E\) of positive probability
that is determined by the variable of one object,
\[
 \mathbb E\bigl[|Z-\mathbb EZ|^{2k}\bigm|\mathcal E\bigr]
 \le2^{2k-1}\Bigl(\Phi'_k+\bigl((\ell_0+1)d_{\rm conf}^{\ell_0}\bigr)^{2k}\Bigr)\omega_{\max}^k .
\]
\end{lemma}

\begin{proof}
The proof has five parts. We bound a change of \(f\) by sums over
routes, bound the moments of the resampling variance by
Lemma~\ref{lem:linkedsum}, prove the Efron--Stein inequality, obtain
the moments by induction on \(k\), and finally treat the conditional
version. By \eqref{exp:lipschitz}, changing the variables one at a time
changes \(f\) by at most \(|\mathcal Q|\sum_Q\omega_Q\) in total, so
\(Z\) is bounded and all its moments are finite.

\emph{Routes.} Let \(\mathbf x\) and \(\tilde{\mathbf x}\) be runs that
differ only at an object \(Q\). A \defn{route} from \(Q\) is a sequence
\(S_0,\dots,S_j,R\) such that \(S_0,\dots,S_j\) is a conflict sequence
from \(Q\) of length \(j\le\ell_0\), and its last object \(R\), the
end of the route, satisfies
\(R=S_j\) or \(R\approx S_j\); if the outputs are the histories, we
require \(R=S_j\). The route is open for \(\mathbf x\) and
\(\tilde{\mathbf x}\) if all its objects are open in \(\mathbf x\) or in
\(\tilde{\mathbf x}\). Suppose that \(y_R(\mathbf x)\ne y_R(\tilde{\mathbf
x})\). Then \(R\) is open in \(\mathbf x\) or in \(\tilde{\mathbf x}\),
since otherwise both outputs are zero. Moreover, some object \(S\) with
\(S=R\) or \(S\approx R\) has different histories in the two runs, so
there is a conflict sequence from \(Q\) to \(S\) of length at most
\(\ell_0\) that is open for \(\mathbf x\) and \(\tilde{\mathbf x}\).
Appending \(R\) gives an open route from \(Q\) with end \(R\). By
\eqref{exp:lipschitz},
\begin{equation}\label{exp:routes}
 |f(\mathbf x)-f(\tilde{\mathbf x})|\le\sum_{(S_0,\dots,S_j,R)}\omega_R ,
\end{equation}
where the sum is over the open routes \(S_0,\dots,S_j,R\) from \(Q\).

\emph{The resampling variance.} Let \(\mathbf X^1,\dots,\mathbf X^k\) be
independent copies of \(\mathbf X\), independent of \(\mathbf X\). For
an object \(Q\) and \(i\in[k]\) let \(\mathbf X^{Q,i}\) be the run that
agrees with \(\mathbf X\) except at \(Q\), where it takes the value
\(X^i_Q\). Let \(Z^{(Q)}=f(\mathbf X^{Q,1})\) and
\[
 Z_0=\sum_{Q\in\mathcal Q}\mathbb E\bigl[(Z-Z^{(Q)})^2\bigm|\mathbf X\bigr].
\]
The conditional expectation given \(\mathbf X\) does not change if the
copy \(\mathbf X^1\) is replaced by \(\mathbf X^i\), and given
\(\mathbf X\) the runs \(\mathbf X^{Q_1,1},\dots,\mathbf X^{Q_k,k}\) are
independent, since they use different copies. Hence
\[
 \mathbb EZ_0^k=\sum_{Q_1,\dots,Q_k}\mathbb E\prod_{i=1}^k
   \bigl(f(\mathbf X)-f(\mathbf X^{Q_i,i})\bigr)^2 .
\]
By \eqref{exp:routes}, each factor is at most the sum of
\(\omega_{R_i}\omega_{R'_i}\) over pairs of routes from \(Q_i\) that are
open for \(\mathbf X\) and \(\mathbf X^{Q_i,i}\), with ends \(R_i\) and
\(R'_i\). We call a choice of \(Q_1,\dots,Q_k\) and of two routes from
each \(Q_i\) a \defn{configuration}. If the routes of a configuration
are open, then every object \(T\) of the configuration satisfies
\(X_T\in O_T\), or \(X^i_T\in O_T\) for some \(i\) with \(Q_i=T\). This
event has probability at most \((k+1)p_T\), and these events are
independent for distinct objects \(T\). Using also
\(\omega_{R'_i}\le\omega_{\max}\), we obtain
\[
 \mathbb EZ_0^k\le\omega_{\max}^k\sum\ \prod_{i=1}^k\omega_{R_i}
   \prod_{T}(k+1)p_T ,
\]
where the sum is over all configurations and the second product is over
the distinct objects of the configuration.

Fix the lengths of the \(2k\) conflict sequences in the routes; there
are at most \((\ell_0+1)^{2k}\) choices. We list the objects of a
configuration as positions in the following order. For
\(i=1,\dots,k\), we list first the end \(R_i\) of the first route from
\(Q_i\), then the objects of its conflict sequence backwards, ending
with \(Q_i\), and then the objects of the second route after \(Q_i\),
ending with its end \(R'_i\). Figure~\ref{fig:routes} shows this order. Each position \(R_i\) is a root, with the
weight \(u(T)=\omega_T\). Every other position has the preceding
position as its parent. Two consecutive objects of a conflict sequence
are related by \(\sim\), with the bound \(d_{\rm conf}\) from
\eqref{exp:conflict}. An end and its neighbor in the list are equal or
related by \(\approx\), with the bound \(1+d_{\rm rel}\le2d_{\rm rel}\). There are
\(k\) roots, at most \(2k\ell_0\) positions related to their parents
by \(\sim\), and \(2k\) positions equal or related by \(\approx\) to their
parents, so at most \(k(2\ell_0+3)\) positions.
Lemma~\ref{lem:linkedsum} with \(\bar p_T=(k+1)p_T\), so that the
root bound is \((k+1)m_{\rm sum}\) and the two types of nonroot
positions have the bounds
\((k+1)d_{\rm conf}\) and \(2(k+1)d_{\rm rel}\), respectively, gives
\begin{equation}\label{exp:psi}
 \mathbb EZ_0^k\le \Lambda_k(\omega_{\max}d_{\rm rel}^2)^k,
\end{equation}
with \(\Lambda_k\) as in the statement.

\begin{figure}[htbp]
\centering
\begin{tikzpicture}[of diagram,x=1cm,y=1cm,font=\small,
  lab/.style={font=\footnotesize,inner sep=1pt},
  rel/.style={of arrow,shorten >=3pt,shorten <=3pt},
  nrel/.style={of arrow,densely dotted,shorten >=3pt,shorten <=4pt}]
\foreach \k/\n in {0/R_i,1/S_2,2/S_1,3/Q_i,4/S'_1,5/S'_2,6/R'_i}{
  \coordinate (p\k) at (\k*1.9,0);
  \node[below=4pt] at (p\k) {\(\n\)};}
\draw[nrel] (p0)--node[lab,above]{\(=\) or \(\approx\)}(p1);
\draw[rel] (p1)--node[lab,above]{\(\sim\)}(p2);
\draw[rel] (p2)--node[lab,above]{\(\sim\)}(p3);
\draw[rel] (p3)--node[lab,above]{\(\sim\)}(p4);
\draw[rel] (p4)--node[lab,above]{\(\sim\)}(p5);
\draw[nrel] (p5)--node[lab,above]{\(=\) or \(\approx\)}(p6);
\foreach \k in {1,...,6}{\node[vtx] at (p\k) {};}
\node[vtx] at (p0) {};
\node[circle,draw=ofInk,line width=.6pt,minimum size=8pt,inner sep=0pt] at (p0) {};
\draw[decorate,decoration={brace,amplitude=5pt,mirror},line width=.5pt]
  ($(p0)+(0,-.65)$)--node[below=6pt,lab]{first route, read backwards}($(p3)+(0,-.65)$);
\draw[decorate,decoration={brace,amplitude=5pt,mirror},line width=.5pt]
  ($(p3)+(.12,-1.15)$)--node[below=6pt,lab]{second route without \(Q_i\)}($(p6)+(0,-1.15)$);
\end{tikzpicture}
\caption{The positions listed for one index \(i\) in the proof of
Lemma~\ref{lem:pathmoments}, here with two conflict sequences of
length two. The list starts at the end \(R_i\) of the first route,
which is a root (circled), runs backwards along its conflict sequence
\(S_0=Q_i,S_1,S_2\), and then follows the second route to its end
\(R'_i\). Each arrow points from a position to the next one, whose
parent it is. The objects at the ends of a solid arrow are related by
\(\sim\), and those at the ends of a dotted arrow are equal or related
by \(\approx\).}\label{fig:routes}
\end{figure}
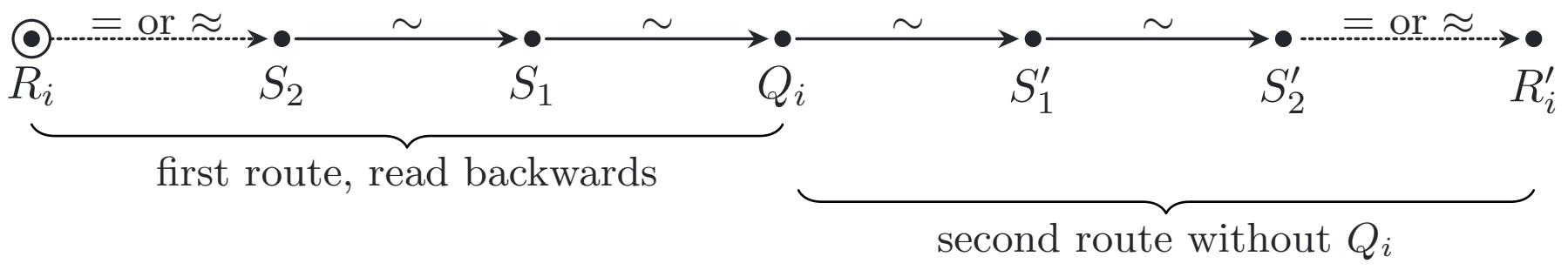

\emph{The Efron--Stein inequality.} We show that every bounded
function \(g\) of the run satisfies
\begin{equation}\label{exp:es}
 \operatorname{Var}g(\mathbf X)\le\frac12\sum_{Q\in\mathcal Q}
   \mathbb E\bigl(g(\mathbf X)-g(\mathbf X^{Q,1})\bigr)^2 .
\end{equation}
List the objects as \(Q_1,\dots,Q_{|\mathcal Q|}\), let \(\mathcal F_i\) be the
information given by \(X_{Q_1},\dots,X_{Q_i}\), and let
\(D_i=\mathbb E[g\mid\mathcal F_i]-\mathbb E[g\mid\mathcal F_{i-1}]\),
where \(g=g(\mathbf X)\). These increments sum to \(g-\mathbb Eg\), and
\(\mathbb E[D_iD_{i'}]=0\) for \(i<i'\), as one sees by conditioning on
\(\mathcal F_i\). Hence \(\operatorname{Var}g=\sum_i\mathbb ED_i^2\).
Let \(g_i\) be the function obtained from \(g\) by integrating out
\(X_{Q_i}\). It does not depend on \(X_{Q_i}\), and \(X_{Q_i}\) is
independent of the other variables, so
\(\mathbb E[g_i\mid\mathcal F_i]=\mathbb E[g\mid\mathcal F_{i-1}]\). Thus
\(D_i=\mathbb E[g-g_i\mid\mathcal F_i]\), and Jensen's inequality gives
\(\mathbb ED_i^2\le\mathbb E(g-g_i)^2\). For fixed values of the other
variables, the average of \((g-g_i)^2\) over \(X_{Q_i}\) is the
variance of \(g\) as a function of \(X_{Q_i}\). The variance of a
bounded function of a random variable equals half the expected square
of the difference between its values at the variable and at an
independent copy. Applied with the copy \(X^1_{Q_i}\) of \(X_{Q_i}\),
this gives
\(\mathbb E(g-g_i)^2=\frac12\mathbb E(g(\mathbf X)-g(\mathbf
X^{Q_i,1}))^2\), and \eqref{exp:es} follows.

\emph{Higher moments.} Let \(Y=Z-\mathbb EZ\),
\(Y^{(Q)}=Z^{(Q)}-\mathbb EZ\) and \(b_k=\mathbb EY^{2k}\). For
\(k=1\), \eqref{exp:es} with \(g=f\) and \eqref{exp:psi} give
\(b_1\le\frac12\mathbb EZ_0\le\frac12\Lambda_1\omega_{\max}d_{\rm rel}^2\). Let
\(k\ge2\), and apply \eqref{exp:es} to \(g=Y^k\). For real numbers
\(a\) and \(b\) we have
\(|a^k-b^k|\le k|a-b|\max(|a|,|b|)^{k-1}\), and hence
\[
 \bigl(Y^k-(Y^{(Q)})^k\bigr)^2\le k^2(Z-Z^{(Q)})^2
   \bigl(Y^{2k-2}+(Y^{(Q)})^{2k-2}\bigr).
\]
The pair \((\mathbf X,\mathbf X^{Q,1})\) has the same law as
\((\mathbf X^{Q,1},\mathbf X)\), so the two terms on the right have the
same expectation. Summing over \(Q\) and using Hölder's inequality with
the exponents \(k\) and \(k/(k-1)\),
\[
 \operatorname{Var}(Y^k)\le k^2\,\mathbb E\bigl[Z_0\,Y^{2k-2}\bigr]
 \le k^2(\mathbb EZ_0^k)^{1/k}b_k^{1-1/k}
 \le k^2\Lambda_k^{1/k}\,\omega_{\max}d_{\rm rel}^2\,b_k^{1-1/k}.
\]
Moreover, \((\mathbb EY^k)^2\le(\mathbb E|Y|^k)^2\le b_{k-1}^{k/(k-1)}\)
by Lyapunov's inequality, since \(k\le2k-2\). Hence
\[
 b_k=\operatorname{Var}(Y^k)+(\mathbb EY^k)^2
 \le k^2\Lambda_k^{1/k}\,\omega_{\max}d_{\rm rel}^2\,b_k^{1-1/k}+b_{k-1}^{k/(k-1)} .
\]
We use induction on \(k\). By the induction hypothesis,
\(b_{k-1}\le \Phi_{k-1}(\omega_{\max}d_{\rm rel}^2)^{k-1}\). If
\(b_k\ge2b_{k-1}^{k/(k-1)}\), then
\(b_k\le2k^2\Lambda_k^{1/k}\omega_{\max}d_{\rm rel}^2\,b_k^{1-1/k}\), that is,
\(b_k\le(2k^2)^k\Lambda_k(\omega_{\max}d_{\rm rel}^2)^k\). Otherwise
\(b_k<2b_{k-1}^{k/(k-1)}\le2\Phi_{k-1}^{k/(k-1)}(\omega_{\max}d_{\rm rel}^2)^k\). In both
cases \(b_k\le \Phi_k(\omega_{\max}d_{\rm rel}^2)^k\).

\emph{Conditioning on one variable.} Let the outputs be the histories,
and let \(\mathcal E\) be an event of positive probability determined
by the variable of an object \(Q_0\). Conditional on \(\mathcal E\) the
variables remain independent, and only the law of \(X_{Q_0}\) changes.
Hence the hypotheses hold conditionally with \(p_{Q_0}\) replaced by
one, so with \(d_{\rm conf}+1\) and \(m_{\rm sum}+1\) in place of \(d_{\rm conf}\) and \(m_{\rm sum}\),
and the first assertion gives
\(\mathbb E[|Z-\mathbb E[Z\mid\mathcal E]|^{2k}\mid\mathcal E]\le
\Phi'_k\omega_{\max}^k\). To compare the means, let \(\tilde{\mathbf X}\) agree
with \(\mathbf X\) except at \(Q_0\), where \(\tilde X_{Q_0}\) is
independent of \(\mathbf X\) and has the conditional law of
\(X_{Q_0}\) given \(\mathcal E\). Then \(\mathbb E[Z\mid\mathcal
E]=\mathbb Ef(\tilde{\mathbf X})\). By \eqref{exp:routes},
\(|f(\tilde{\mathbf X})-f(\mathbf X)|\) is at most \(\omega_{\max}\) times
the number of conflict sequences from \(Q_0\) of length at most
\(\ell_0\) that are open for \(\mathbf X\) and \(\tilde{\mathbf X}\).
Every object other than \(Q_0\) of such a sequence is open in
\(\mathbf X\), and summing over the objects of the sequence one at a
time with \eqref{exp:conflict} shows that the expected number of such
sequences of length \(j\) is at most \(d_{\rm conf}^j\). Hence
\(|\mathbb E[Z\mid\mathcal E]-\mathbb EZ|\le(\ell_0+1)d_{\rm conf}^{\ell_0}\omega_{\max}\),
and
\[
 \mathbb E\bigl[|Z-\mathbb EZ|^{2k}\bigm|\mathcal E\bigr]
 \le2^{2k-1}\Bigl(\Phi'_k\omega_{\max}^k+\bigl((\ell_0+1)d_{\rm conf}^{\ell_0}\bigr)^{2k}\omega_{\max}^{2k}\Bigr),
\]
which is at most the stated bound, since \(\omega_{\max}\le1\).
In applications the experiment itself does not change under this
conditioning; in particular, all probabilities used by the experiment
are computed in the unconditional law.
\end{proof}

\section[Proof of Theorem~\ref*{thm:higher}]{Proof of Theorem~\ref{thm:higher}}\label{sec:main}

Let \(G\) be a multigraph and write \(k=\Delta(G)+\max\{4,\mu(G)\}\).
If \(\chi'(G)\le k-3\), we may color the vertices greedily and apply
Theorem~\ref{thm:extend}. By Theorem~\ref{thm:gs}, the only
obstruction to this approach is an odd set spanning too many edges.
The proof has three steps. In Step~1 we contract a disjoint family
of such sets and color the resulting multigraph by
Theorems~\ref{thm:gs} and~\ref{thm:extend}. In Step~2 we expand one
contracted set \(S\) and add to \(G[S]\) a new vertex whose edges
represent the edges of \(\partial_G(S)\) and the vertices of \(S\). In Step~3 we
color the vertices of \(S\) and use an edge coloring of the resulting
multigraph to color the edges of \(G[S]\), keeping all colors outside
\(S\). The choice of the family in Step~1 makes Steps~2 and~3
possible.

\begin{proof}[Proof of Theorem~\ref{thm:higher}]
Let \(d=\Delta(G)\), \(p=\max\{4,\mu(G)\}\) and \(r=k-3=d+p-3\).
For each odd set \(S\subseteq V(G)\) define its \defn{surplus} by
\(\sigma(S)=2e_G(S)-r(|S|-1)\). A matching contains at most
\((|S|-1)/2\) edges of \(G[S]\). Thus a set of positive surplus
precludes an edge \(r\)-coloring.

\stephead{1}{coloring the contracted graph}
Choose a family \(\mathcal S\) of pairwise disjoint odd sets of
positive surplus maximizing \(\sum_{S\in\mathcal S}\sigma(S)\), allowing
the empty family. Each \(S\in\mathcal S\) has odd size \(s\ge3\)
and \(\sigma(S)\ge2\), since \(\sigma(S)\) is a positive even integer.
Write \(b=|\partial_G(S)|\). Summing degrees in \(S\) gives
\(b+\sigma(S)\le ds-r(s-1)\). Also \(r(s-1)<2e_G(S)\le ps(s-1)\).
Since \(r=d+p-3\), we obtain
\begin{equation}\label{eq:boundary}
 b+\sigma(S)\le r-(p-3)s,\qquad r<ps.
\end{equation}
Since \(r<ps\), the first inequality gives \(b<3s\).
Also \(b+s\le d+p-3-(p-4)s-2\le d-1\), since \(p\ge4\).

Contract each member of \(\mathcal S\) to one vertex, deleting
loops and keeping parallel edges. Each contracted vertex has
degree \(b\le d\), so the resulting multigraph \(G'\) has maximum
degree at most \(d\). Let \(Y\) be an odd set of vertices of \(G'\),
and let \(\mathcal A\) consist of the members of \(\mathcal S\)
represented in \(Y\). Expanding them gives a set \(U\) of \(G\).
Each expansion adds \(|S|-1\) vertices and \(e_G(S)\) internal edges.
Thus \(U\) is odd and
\[
 2e_{G'}(Y)-r(|Y|-1)=\sigma(U)-\sum_{S\in\mathcal A}\sigma(S)\le0,
\]
since otherwise replacing \(\mathcal A\) by \(U\) increases the
total surplus. Since \(r\ge d+1\), Theorem~\ref{thm:gs} gives
\(\chi'(G')\le r\). Color the vertices of \(G'\) greedily from \([k]\).
Since \(r+3=k\), Theorem~\ref{thm:extend} extends this coloring to
a total \(k\)-coloring of \(G'\).

\stephead{2}{representing vertices by edges}
We expand the contracted vertices one at a time. Fix the next set
\(S\in\mathcal S\) and write \(s=|S|\) and \(b=|\partial_G(S)|\).
We call the edges of \(\partial_G(S)\) the boundary edges of \(S\).
They still meet the vertex representing \(S\),
so their colors are distinct. We keep these colors and all colors
outside \(S\). To record the prescriptions at \(x\in S\), let
\(h_x=e_G(x,V(G)\setminus S)\). Add a vertex \(z\)
to \(G[S]\) and join it to each \(x\in S\) by \(h_x+1\) edges.
Of these, \(h_x\) represent the boundary edges at \(x\), and the
last represents \(x\). The resulting graph \(F\) has
\(d_F(z)=b+s\le d-1\) and \(d_F(x)=d_G(x)+1\).
Figure~\ref{fig:represent} illustrates the construction.

\begin{figure}[htbp]
\centering
\begin{tikzpicture}[of diagram,x=1cm,y=1cm,font=\small]
\foreach \sh/\nm in {0/G,6/F}{
\begin{scope}[xshift=\sh cm]
\draw[vset] (-1.25,-1.05) rectangle (.5,1.65);
\node[anchor=north west] at (-1.2,1.62) {\(S\)};
\coordinate (x1) at (0,1.15);
\coordinate (x2) at (0,.3);
\coordinate (x3) at (0,-.55);
\draw[edge] (x1) to[bend left=14] (x2);
\draw[edge] (x1) to[bend right=14] (x2);
\draw[edge] (x2)--(x3);
\node at (.55,-1.45) {\(\nm\)};
\end{scope}}
\draw[bedge] (0,1.15)--(1.6,1.55);
\draw[bedge] (0,1.15)--(1.6,.9);
\draw[bedge] (0,.3)--(1.6,.3);
\draw[bedge] (0,-.55)--(1.6,-.55);
\foreach \p in {(1.6,1.55),(1.6,.9),(1.6,.3),(1.6,-.55)}{\node[wvtx] at \p {};}
\foreach \yy/\l in {1.15/1,.3/2,-.55/3}{\node[vtx] at (0,\yy) {};
  \node[anchor=east] at (-.12,\yy) {\(x_{\l}\)};}
\begin{scope}[xshift=6cm]
\coordinate (z) at (2.1,.3);
\draw[bedge] (0,1.15) to[bend left=16] (z);
\draw[bedge] (0,1.15) to (z);
\draw[oedge] (0,1.15) to[bend right=16] (z);
\draw[bedge] (0,.3) to[bend left=12] (z);
\draw[oedge] (0,.3) to[bend right=12] (z);
\draw[bedge] (0,-.55) to[bend left=10] (z);
\draw[oedge] (0,-.55) to[bend right=14] (z);
\foreach \yy/\l in {1.15/1,.3/2,-.55/3}{\node[vtx] at (0,\yy) {};
  \node[anchor=east] at (-.12,\yy) {\(x_{\l}\)};}
\node[vtx] at (z) {};
\node[right=2pt] at (z) {\(z\)};
\end{scope}
\end{tikzpicture}
\caption{A schematic example for Step~2, showing only a few edges
of \(G[S]\). Left: a set \(S=\{x_1,x_2,x_3\}\) of \(\mathcal S\) with
\(h_{x_1}=2\) and \(h_{x_2}=h_{x_3}=1\) boundary edges (dashed blue).
Right: the multigraph \(F\). The new vertex \(z\) is joined to each
\(x\in S\) by \(h_x\) edges representing the boundary edges at \(x\)
(dashed blue) and by one edge representing \(x\) itself (dotted
brown). Prescribing the boundary colors and the vertex colors on the
edges at \(z\) makes the edges of \(G[S]\) at each \(x\) avoid
them.}\label{fig:represent}
\end{figure}
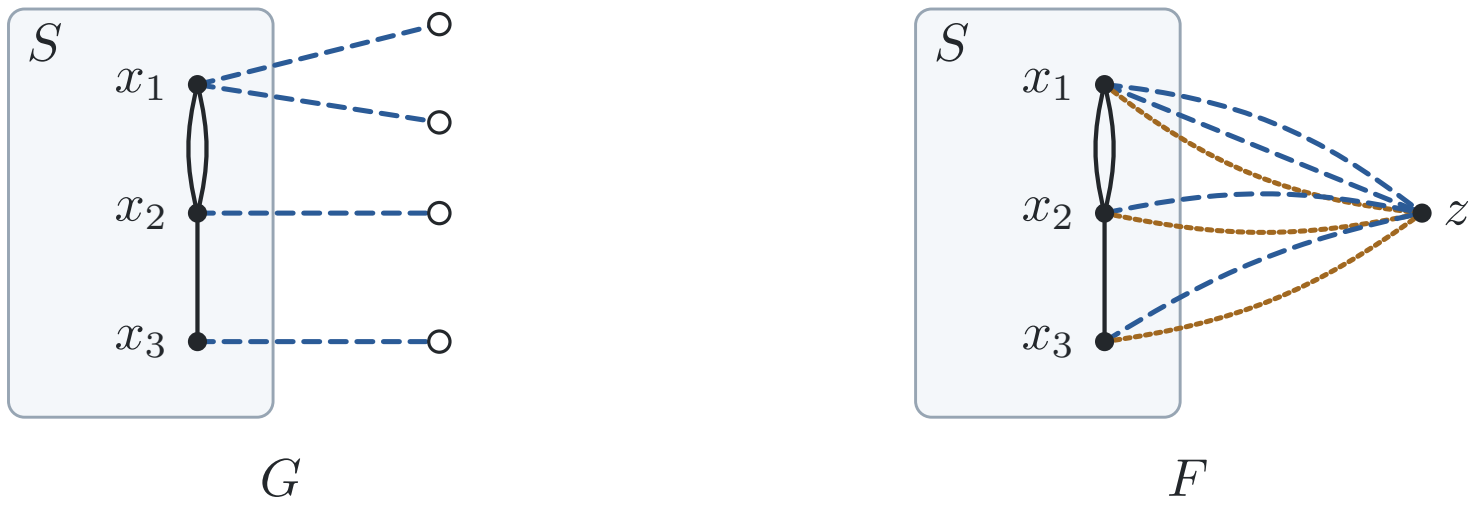

We show that \(\chi'(F)\le k\), and even \(\chi'(F)\le k-2\)
if \(b\ge2s\).
First consider an odd set \(Z\cup\{z\}\), where \(Z\subseteq S\)
and \(j=|Z|\) is even. By the choice of \(\mathcal S\),
\(\sigma(S\setminus Z)\le \sigma(S)\). Summing the degrees in \(G[S]\)
over \(Z\) counts each edge of \(G[Z]\) twice. Hence
\[
 rj\le 2\bigl(e_G(S)-e_G(S\setminus Z)\bigr)
    =2\sum_{x\in Z}\bigl(d_G(x)-h_x\bigr)-2e_G(Z).
\]
Since \(d_G(x)\le d\) and \(r\ge d+1\), we obtain
\[
 2e_F(Z\cup\{z\})=2e_G(Z)+2\sum_{x\in Z}h_x+2j
 \le (2d-r+2)j\le(d+1)j.
\]

For an odd set \(X\subseteq S\) of size \(j\ge3\), Vizing's
theorem \(\chi'(G)\le\Delta(G)+\mu(G)\le k\) gives \(2e_F(X)\le k(j-1)\).
Suppose \(b\ge2s\) and \(\sigma(X)>0\). Then
\(r(j-1)<2e_G(X)\le pj(j-1)\), so \(r<pj\). Replacing \(S\)
by \(X\) gives \(\sigma(X)\le \sigma(S)\). By~\eqref{eq:boundary} and
\(s\ge j\),
\[
 \sigma(X)\le \sigma(S)\le r-(p-1)s<j.
\]
Since \(\sigma(X)\) is integral, \(\sigma(X)\le j-1\). The same inequality
holds when \(\sigma(X)\le0\). Thus \(b\ge2s\) implies
\(2e_F(X)\le(r+1)(j-1)\) for every such \(X\).
Since \(\Delta(F)+1\le d+2\le k-2=r+1\),
Theorem~\ref{thm:gs} gives both assertions.

\stephead{3}{restoring the colors}
Let \(B\) consist of the \(b\) distinct colors on \(\partial_G(S)\)
and let \(t=k-b\ge s+p+1\). Order \(S\) so that
\(h_{x_1}\ge\cdots\ge h_{x_s}\). Give \(x_1\) the color of the
contracted vertex. It is absent from \(B\) and from all outside
neighbors of \(S\). Consider \(x_2,\ldots,x_s\) in this order.
Choose a color in \([k]\setminus B\) different from those already
chosen in \(S\) and those on the outside neighbors of \(x_i\).
If no such color exists, skip \(x_i\) for now. At least \(t-i+1\)
colors must then occur on its outside neighbors. By the ordering,
\[
 b=\sum_{j=1}^s h_{x_j}\ge i h_{x_i}\ge i(t-i+1).
\]
For \(3\le i\le s\) the last expression is at least
\(i(s+3-i)=3s+(i-3)(s-i)\ge3s\), contrary to \(b<3s\).
Thus only \(x_2\) can be skipped.

If every vertex received a color, the prescriptions on the edges
at \(z\) are pairwise distinct. Permute the colors in an edge
\(k\)-coloring of \(F\) to meet these prescriptions. At each
\(x\in S\), the internal edges now avoid both the vertex color
of \(x\) and all boundary colors at \(x\). Delete \(z\) and keep
the colors on \(G[S]\).

Suppose we skipped \(x_2\). Its outside neighbors have used
all \(t-1\) colors available when we considered \(x_2\). Hence
\(b\ge2(t-1)>2s\). Since we have assigned only \(s-1<t\)
vertex colors, choose an unassigned color \(c\in[k]\setminus B\).
By Step~2 we can color the edges of \(F\)
with the \(k-1\) colors other than \(c\). Permute them to
meet the prescriptions at \(z\), leaving the color of the edge
representing \(x_2\) unspecified, and delete \(z\).
Of the at most \(h_{x_2}\) outside neighbors of \(x_2\), at most
\(h_{x_2}-(t-1)\) have colors in \(B\). Together with the
boundary edges at \(x_2\), they forbid at most \(2h_{x_2}-(t-1)<b\) colors of \(B\).
Choose a remaining color \(c'\in B\). At most one internal
edge at \(x_2\) has color \(c'\). If there is such an edge,
recolor it with \(c\). This color occurs on no vertex of
\(S\), no edge of \(G[S]\) and no boundary edge. Now give \(x_2\)
color \(c'\).

Each restoration keeps all boundary colors and all colors outside
the set. This completes the total coloring of \(G\).
\end{proof}

\section[Proof of Theorem~\ref*{thm:extend}]{Proof of Theorem~\ref{thm:extend}}\label{sec:extension}

We fix an edge coloring of \(G\) with \(k-3\) colors, use these
colors one at a time, and finally color the remaining edges with the
three other colors. When we use a color, a vertex forbidding it cannot
be covered by the matching that receives it. On the other hand, a
vertex with as many uncolored edges as remaining permitted colors must
be covered by this matching whenever the color is permitted there.
Lemma~\ref{lem:cover} below lets us meet both requirements by changing
the matching. We keep track of the edges we postpone by orienting
them, as in Peng and Wu~\cite{pw}, so that each vertex is the tail of
at most one of them. At the end the postponed edges form a multigraph
of maximum degree at most three in which each component has at most
one cycle, and the three remaining colors suffice.

We first prove the lemma. It allows us to change a matching so that
it covers every vertex of a set \(Z\) and still misses every vertex
of a set \(W\).
For an orientation
\(R\), let \(d_R(v)=d_R^+(v)+d_R^-(v)\) be the sum of the
outdegree and indegree of \(v\).

\Needspace{6\baselineskip}
\begin{lemma}\label{lem:cover}
Let \(H\) be a multigraph and let \(T,W,Z\subseteq V(H)\), where
\(W\cap(T\cup Z)=\emptyset\).
Call a pair \((M,R)\) \defn{admissible} if \(M\) is a matching
in \(H\) with \(V(M)\cap W=\emptyset\) and \(R\) is an orientation
of \(H-M\) with maximum outdegree at most one in which every
arc has its tail in \(T\). If an admissible pair \((M_0,R_0)\)
satisfies \(d_{R_0}(v)\ge1+2\mathbf1_T(v)\) for every \(v\in Z\),
then there is an admissible pair \((M,R)\) with \(Z\subseteq V(M)\).
\end{lemma}

\begin{proof}
Choose an admissible pair \((M^*,R^*)\) maximizing \(|Z\cap V(M^*)|\).
Suppose to the contrary that some vertex of \(Z\) is uncovered.
Mark one such vertex. We count the vertices that can be marked.

Starting with \((M^*,R^*)\), write \((M,R)\) for the current pair
and \(v\) for the marked vertex. The marked vertex \(v\) belongs to \(Z\) and is uncovered by
\(M\). Hence \(d_R(v)=d_H(v)\ge d_{R_0}(v)\ge1+2\mathbf1_T(v)\).
Since \(d_R^+(v)\le\mathbf1_T(v)\), some arc of \(R\) enters \(v\). For any such arc \(u\to v\), we have
\(u\in T\) and hence \(u,v\notin W\). If \(u\) were uncovered, we
could add \(uv\) to \(M\) and delete \(u\to v\) from \(R\), contrary
to maximality. Let \(ux\in M\). Replace \(ux\) by \(uv\) in \(M\)
and \(u\to v\) by \(u\to x\) in \(R\). The new pair is admissible.
Thus \(x\in Z\), since otherwise the new matching covers more
vertices of \(Z\). Mark \(x\) in place of \(v\) and repeat.

Let \(X\subseteq Z\) consist of all vertices that can be marked,
and let \(S\) consist of the vertices outside \(X\) sending an
arc of \(R^*\) into \(X\). Each \(u\in S\) has a mate in \(X\)
under \(M^*\). Indeed, follow exchanges until the head of the arc
from \(u\) is marked. Either \(u\) has already been used as a tail
or we can use it next. Up to its first use its matching edge has
not changed, since \(u\) is never marked. Its mate then becomes
the new mark.

Let \(a\) count the arcs of \(R^*\) with head in \(X\).
We count these arcs by summing indegrees over \(X\).
For \(v\in X\) both \(d_{R_0}(v)+\mathbf1_{V(M_0)}(v)\) and
\(d_{R^*}(v)+\mathbf1_{V(M^*)}(v)\) equal \(d_H(v)\).
Since \(d^+_{R^*}(v)\le\mathbf1_T(v)\) and \(M^*\) misses the first
marked vertex, \(|X\cap V(M^*)|\le |X|-1\). Hence
\begin{align*}
 a&=\sum_{v\in X}\bigl(d_{R_0}(v)+\mathbf1_{V(M_0)}(v)
             -d^+_{R^*}(v)\bigr)-|X\cap V(M^*)|\\
  &\ge |X|+|X\cap T|+|X\cap V(M_0)|-(|X|-1)\\
  &=|X\cap T|+|X\cap V(M_0)|+1.
\end{align*}
These \(a\) edges and the \(|S|\) matching edges from \(S\) to
\(X\) all meet \(X\) and lie in \(H[S\cup X]\). In the original
pair, at most \(|X\cap V(M_0)|\) belong to \(M_0\) and at most
\(|S|+|X\cap T|\) have a tail in \(R_0\), a contradiction.
\end{proof}

\begin{proof}[Proof of Theorem~\ref{thm:extend}]
\stephead{1}{using the colors of a fixed edge coloring}
Fix a proper edge coloring of \(G\) with colors from \([k-3]\).
We call these colors \defn{old} and the other three colors
\defn{new}. We use the old colors one at a time, possibly changing
the matching that receives the current color.

Suppose that \(t\) old colors remain. Let \(L\) be the spanning subgraph of \(G\) formed by the edges
that have yet to receive their final colors. These edges are partitioned
into the \(t\) original matchings of the remaining old colors and a
directed graph \(R_0\) of maximum outdegree at most one. For each
vertex \(v\), let \(S_t(v)\) consist of the colors in \(S(v)\)
among the \(t\) remaining old colors and the three new colors.
We maintain
\begin{equation}\label{eq:degree}
             d_L(v)+|S_t(v)|\le t+3
             \qquad\text{for all }v\in V(G),
\end{equation}
and \(S_t(v)=\emptyset\) at each tail of \(R_0\). Initially
\(L=G\), \(R_0\) is empty and \(\Delta(G)\le k-3\).

Let \(i\) be the next old color. Set
\[
  T=\{v:S_t(v)=\emptyset\},\qquad W=\{v:i\in S_t(v)\}.
\]
Let \(Z\) consist of the vertices outside \(W\) for which equality
holds in~\eqref{eq:degree}. When we remove \(i\), each vertex of
\(W\) loses a forbidden color. Each vertex of \(Z\) must lose an edge.

Let \(F\) consist of the edges of the original matching of color \(i\)
incident with \(W\), and let \(M_0\) be the rest of that matching.
Let \(H\) be the spanning subgraph of \(G\) with edge set \(M_0\cup E(R_0)\), ignoring orientations.
For \(v\in Z\), at most \(t\) edges at \(v\) belong to the
remaining original matchings. Since equality holds in~\eqref{eq:degree},
\[
 d_{R_0}(v)\ge d_L(v)-t=3-|S_t(v)|\ge1+2\mathbf1_T(v).
\]
Indeed, the middle expression is three on \(T\) and two elsewhere.
Here \(W\cap(T\cup Z)=\emptyset\), \(M_0\) misses \(W\), and
all tails of \(R_0\) belong to \(T\). Thus \((M_0,R_0)\) is
admissible in \(H\). Lemma~\ref{lem:cover} gives an admissible pair
\((M,R)\) with \(Z\subseteq V(M)\). Give each edge of \(M\) color
\(i\) and delete \(M\) from \(L\). Since \(M\) misses \(W\), no
endvertex of these edges forbids \(i\). Delete \(i\) from
the remaining colors, so \(S_{t-1}(v)=S_t(v)\setminus\{i\}\).
Now~\eqref{eq:degree} holds with \(t-1\) in place of \(t\).
Indeed, each vertex at equality lost an edge or
a forbidden color. At every other vertex the old left side
was already at most \(t+2\).

Direct each edge of \(F\) from an end in \(W\), choosing either end
if both belong to \(W\), and add these edges to \(R\). The new tails
are distinct since \(F\) is a matching. None was a tail in \(R\),
and each has just lost its only forbidden color. This gives the
required partition for the next step.

\stephead{2}{using the three remaining colors}
It remains to color \(L\) with the three new colors. By
\eqref{eq:degree}, \(\Delta(L)\le3\). All remaining edges are
oriented, and the outdegree is at most one. Thus each component
has at most as many edges as vertices.

If a component contains a cycle, it has exactly one cycle and every
vertex has outdegree one. No vertex of this component forbids a
remaining color. Color the cycle properly with at most three colors,
including the case of two parallel edges. If the component is a tree,
the sum of the outdegrees is one less than its order. Root it at the
unique vertex of outdegree zero. Only the root can forbid a remaining
color, and~\eqref{eq:degree} gives it at least as many permitted
colors as incident edges. Color these edges distinctly.

In either case proceed away from the cycle or root. At each vertex
the number of new colors still unused there is at least the number
of its uncolored incident edges, and their other ends forbid none
of the new colors. This completes the edge coloring.

For the last assertion, let \(S(v)\) consist of the given color of
\(v\) for every \(v\). The resulting edge coloring avoids the color of
each endvertex on every edge, so it extends the prescribed vertex
coloring.
\end{proof}

\section[Proof of Theorem~\ref*{thm:two}]{Proof of Theorem~\ref{thm:two}}\label{sec:tools}

In this section we prove Theorem~\ref{thm:two}. We begin with an outline of the proof.

\subsection{Proof outline}\label{sec:outline}

Write \(\Delta=\Delta(G)\). By Lemma~\ref{lem:regular} we may assume
that \(G\) is \(\Delta\)-regular. In an edge \((\Delta+2)\)-coloring of
\(G\), exactly two colors are missing at each vertex, and we must
choose one of them at each vertex so that adjacent vertices receive
different colors. This need not be possible for a given edge coloring.
For example, the same two colors may be missing at three pairwise
adjacent vertices. We therefore choose the edge color classes and the
vertex colors together.

The main idea is to treat the sparse and the dense parts of \(G\)
differently. We set aside disjoint dense vertex sets, called
\defn{cores}, and call the other vertices \defn{exterior vertices}.
Most exterior vertices receive their colors from random alternating
paths, and these colors come from a set of fewer than \(\Delta\)
colors, the \emph{early colors}. This suffices because an exterior
vertex has either noticeably fewer than \(\Delta\) distinct exterior
neighbors or many pairs of nonadjacent ones, and two nonadjacent
neighbors with the same color forbid only one color at the vertex.
The remaining colors, the \emph{late colors}, finish the exterior. The
cores are colored last by Theorem~\ref{thm:lists}, which needs the
many short walks that a dense set provides.

\begin{figure}[htbp]
\centering
\begin{tikzpicture}[of diagram,x=1cm,y=1cm,font=\small]
\draw[vset] (-1.55,-1.05) rectangle (.75,1.05);
\node[anchor=north west] at (-1.5,1.0) {core};
\coordinate (x) at (.25,0);
\coordinate (a) at (-1.0,.6);
\coordinate (b) at (-1.1,-.05);
\coordinate (c) at (-.85,-.7);
\draw[redge] (x)--(a);
\draw[redge] (x)--(b);
\draw[redge] (x)--(c);
\draw[redge] (a)--(b);
\coordinate (e1) at (1.75,.65);
\coordinate (e2) at (1.75,-.65);
\draw[bedge] (x)--(e1);
\draw[bedge] (x)--(e2);
\foreach \v in {x,a,b,c}{\node[vtx] at (\v) {};}
\node[wvtx] at (e1) {};
\node[wvtx] at (e2) {};
\node at ($(x)+(-.12,-.3)$) {\(x\)};
\begin{scope}[xshift=2.7cm,yshift=-.35cm]
\def\h{.62}
\filldraw[draw=ofBlue,fill=ofBlue!14,line width=.6pt] (0,0) rectangle (2.6,\h);
\filldraw[draw=figbrown,fill=figbrown!22,line width=.6pt] (2.6,0) rectangle (3.9,\h);
\filldraw[draw=ofRegionBorder,fill=ofRegionFill,line width=.6pt] (3.9,0) rectangle (5.2,\h);
\filldraw[draw=ofRed,fill=ofRed!12,line width=.6pt] (5.2,0) rectangle (8.4,\h);
\node[font=\footnotesize,align=center,inner sep=0pt] at (1.3,\h/2) {colors of\\[-1pt]boundary edges};
\node[font=\footnotesize,align=center,inner sep=0pt] at (3.25,\h/2) {vertex\\[-1pt]color};
\node[font=\footnotesize,align=center,inner sep=0pt] at (4.55,\h/2) {unused\\[-1pt]color};
\node[font=\footnotesize] at (6.8,\h/2) {palette \(\mathcal P(x)\)};
\draw[decorate,decoration={brace,amplitude=4pt,mirror},line width=.5pt]
  (0,-.08)--node[below=5pt,font=\footnotesize]{\(\Delta-d_H(x)\)} (2.6,-.08);
\draw[decorate,decoration={brace,amplitude=4pt,mirror},line width=.5pt]
  (2.6,-.08)--node[below=5pt,font=\footnotesize]{\(1\)} (3.9,-.08);
\draw[decorate,decoration={brace,amplitude=4pt,mirror},line width=.5pt]
  (3.9,-.08)--node[below=5pt,font=\footnotesize]{\(1\)} (5.2,-.08);
\draw[decorate,decoration={brace,amplitude=4pt,mirror},line width=.5pt]
  (5.2,-.08)--node[below=5pt,font=\footnotesize]{\(d_H(x)\)} (8.4,-.08);
\draw[decorate,decoration={brace,amplitude=4pt},line width=.5pt]
  (2.6,\h+.08)--node[above=5pt,font=\footnotesize]{\(d_H(x)+2\) available colors} (8.4,\h+.08);
\end{scope}
\end{tikzpicture}
\caption{The \(\Delta+2\) colors at a vertex \(x\) of a core with
retained graph \(H\). The \(\Delta-d_H(x)\) boundary edges at \(x\)
(dashed blue) receive distinct colors. Of the remaining
\(d_H(x)+2\) available colors, one is the vertex color of \(x\),
one is its unused color, and the other \(d_H(x)\) form the
palette \(\mathcal P(x)\) for the retained edges at \(x\)
(solid red).}\label{fig:budget}
\end{figure}
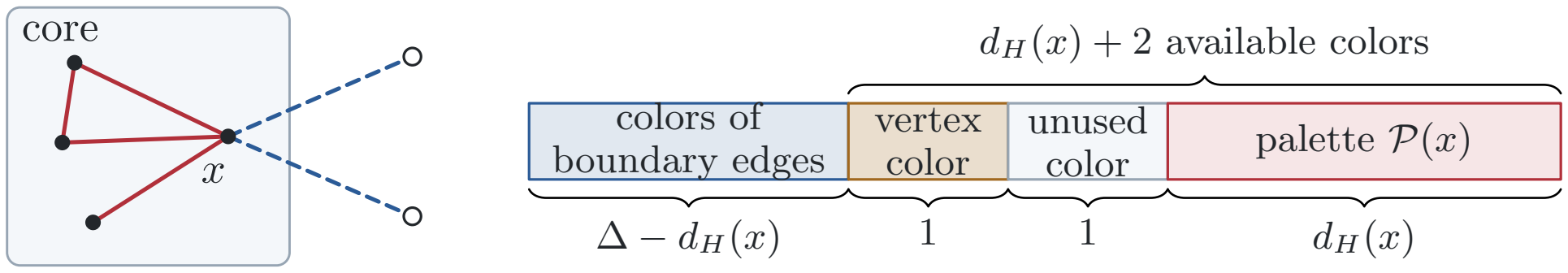

In an ordinary core we retain all its internal edges for the last
step. In a bipartite core with parts \(A\) and \(B\) we retain all
edges joining \(A\) and \(B\). Every other edge incident with a vertex
of a core is a \defn{boundary edge} of that core. Let \(H\) be the
graph of retained edges of a core. Once the \(\Delta-d_H(x)\) boundary
edges at \(x\in V(H)\) are colored, exactly \(d_H(x)+2\) colors are
\defn{available} at \(x\). One of them becomes the \defn{vertex color}
of \(x\), and a second becomes the \defn{unused color} at \(x\), which
occurs neither on \(x\) nor on an edge incident with \(x\). The other
\(d_H(x)\) colors form the palette \(\mathcal P(x)\) for the retained
edges at \(x\), as Figure~\ref{fig:budget} shows. The edges of color
\(i\) in \(H\) form a matching with endvertex set
\(V_i=\{x\in V(H):i\in\mathcal P(x)\}\), the \defn{support} of \(i\).
Hence \(|V_i|\) must be even in an ordinary core, and
\(|V_i\cap A|=|V_i\cap B|\) in a bipartite core.

The proof has seven steps.
\begin{enumerate}
\item \emph{Setting aside the dense subgraphs} (Section~\ref{sec:extract}).
We choose the cores dense enough for Theorem~\ref{thm:lists}, and so
that large exterior neighborhoods contain many nonadjacent pairs.
Replacing the retained edges by auxiliary bipartite graphs and a
matching gives a \(\Delta\)-regular multigraph in which, for every
nonempty set \(U\) of at most a fixed multiple of \(\Delta\) vertices, a
fixed positive fraction of the edges incident with \(U\) leave \(U\).
\item \emph{Preparing the color classes} (Section~\ref{sec:stages}).
We choose one matching for each early color, in stages, sampling with
uniform edge probabilities so that the edge-cut property of Step~1
nearly survives every stage. We also keep a reserve of edges for
alternating paths and protect certain boundary edges for Step~5.
\item \emph{Balancing the early colors} (Section~\ref{sec:balance}).
Interchanging pairs of early colors on alternating paths, we make the
boundary counts of each color on the two parts of a bipartite core
differ by about the difference of the part sizes, so that few omissions
equalize the two parts of each support. We also spread the vertices
missed by each color, so that the paths of Step~4 rarely meet.
\item \emph{Choosing early vertex colors}
(Sections~\ref{sec:walks} and~\ref{sec:holders}).
Alternating paths first move missing colors so that at most one early
color is missing at each exterior vertex. Interchanging along a path
that alternates between edges of color \(i\) and uncolored edges, and
starts and ends with color \(i\), makes \(i\) missing at both ends,
which can then receive color \(i\) if this keeps the vertex coloring
proper. Choosing such paths in all early colors simultaneously leaves
at most \(\varepsilon\Delta\) uncolored neighbors at each exterior
vertex, for a suitably small \(\varepsilon>0\).
\item \emph{Finishing the boundary coloring} (Section~\ref{sec:fresh}).
We color the remaining edges outside the cores with the late colors.
Two late colors are then missing at each uncolored exterior vertex.
Since such a vertex has few uncolored neighbors, repeated interchanges
of pairs of late colors let us choose one of the two at each of them.
Parallel edges allow an ordinary core of size \(m\) with
\(2m<\Delta+2\). Each color available at an odd number of its vertices
needs an omission, and each vertex allows only two, so we color the
boundary edges protected in Step~2 to keep at most \(2m\) such colors.
\item \emph{Returning to the cores}
(Sections~\ref{sec:return} and~\ref{sec:large}).
We choose the vertex colors and the unused colors so that the vertex
coloring is proper, the supports satisfy the conditions above and each
color is omitted at few vertices of each part.
\item \emph{Realizing the prescribed palettes} (Section~\ref{sec:assembly}).
Theorem~\ref{thm:lists} colors the edges of each \(H\) with precisely
the colors of \(\mathcal P(x)\) at every vertex \(x\).
\end{enumerate}

\begin{figure}[htbp]
\centering
\begin{tikzpicture}[of diagram,font=\footnotesize,
  rb/.style={fbox,text width=3.45cm,minimum height=1.45cm,execute at begin node={\hyphenpenalty=10000}}]
\node[rb] (b1) at (0,0) {Theorem~\ref{prop:pieces}\\ dense cores, \(J\), \(\mathcal G\)\\ (Section~\ref{sec:extract})};
\node[rb] (b2) at (4.3,0) {Theorem~\ref{prop:stages}\\ early color classes\\ (Section~\ref{sec:stages})};
\node[rb] (b3) at (8.6,0) {Theorem~\ref{prop:balance}\\ balanced early colors\\ (Section~\ref{sec:balance})};
\node[rb] (b4) at (12.9,0) {Theorem~\ref{prop:walks}\\ paths and transfers\\ (Section~\ref{sec:walks})};
\node[rb] (b5) at (0,-2.15) {Theorem~\ref{prop:holders}\\ paths in all early colors\\ (Section~\ref{sec:holders})};
\node[rb] (b6) at (4.3,-2.15) {Theorem~\ref{prop:fresh}\\ late colors\\ (Section~\ref{sec:fresh})};
\node[rb] (b7) at (8.6,-2.15) {Theorems~\ref{prop:tight} and~\ref{prop:large}\\ vertex and unused colors\\ (Sections~\ref{sec:return} and~\ref{sec:large})};
\node[rb] (b8) at (12.9,-2.15) {Theorem~\ref{thm:lists}\\ edges retained in the cores\\ (Section~\ref{sec:lists})};
\foreach \a/\b in {b1/b2,b2/b3,b3/b4,b5/b6,b6/b7,b7/b8}{\draw[of arrow] (\a)--(\b);}
\draw[of arrow] (b4.south)--++(0,-.38)-|(b5.north);
\end{tikzpicture}
\caption{The order in which the supporting results are applied in
the proof of Theorem~\ref{thm:two} in Section~\ref{sec:assembly}.
The first six results color all boundary edges, all edges
between exterior vertices and all exterior vertices. The last two
steps color the vertices and the retained edges of the cores.}\label{fig:roadmap}
\end{figure}
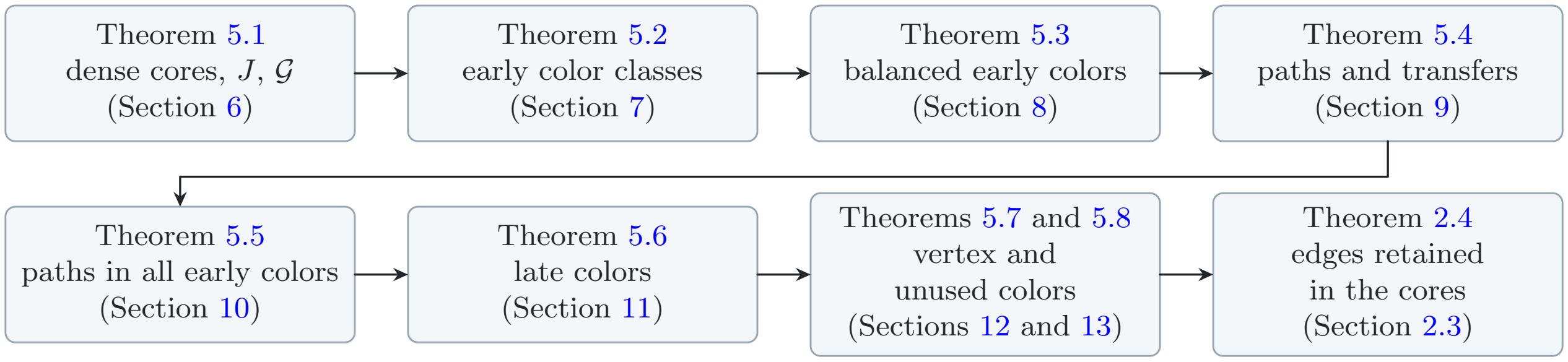

The rest of this section fixes the parameters and states the auxiliary results
in the order in which we apply them. Theorem~\ref{prop:pieces} gives the cores and a regular
multigraph in which we choose the early color classes.
Theorems~\ref{prop:stages}--\ref{prop:holders} give a partial
coloring in the early colors. Theorem~\ref{prop:fresh} completes
the coloring of the exterior and the boundary edges.
Theorems~\ref{prop:tight} and~\ref{prop:large} give the vertex colors
and unused colors in the cores. We then apply
Theorem~\ref{thm:lists} to color the retained edges. We give the
deduction in Section~\ref{sec:assembly} and prove
Theorems~\ref{prop:pieces}--\ref{prop:large} in
Sections~\ref{sec:extract}--\ref{sec:large}, respectively.
Figure~\ref{fig:roadmap} shows the order of these steps.

\subsection{Setting and order of the parameters}\label{sec:constants}

Suppose that Theorem~\ref{thm:two} fails. By Lemma~\ref{lem:regular},
there are \(\Delta\)-regular counterexamples \(G\) with
\(\mu(G)\le2\) and arbitrarily large \(\Delta\). Write
\(q=\Delta+2\). We fix the parameters below and obtain a total
\(q\)-coloring of every such \(G\) whose degree \(\Delta\) is large in terms of these parameters, a contradiction.
Throughout this proof, we write \(|V(G)|\) for the order of \(G\)
and use \(n\) as an auxiliary integer in choosing the cores.

Two choices of scale are important. First we reserve some of the
\(\Delta+2\) colors for the last stage. To compensate for having
fewer than \(\Delta\) early colors, we use two observations. A vertex of degree \(\Delta\) may have fewer than
\(\Delta\) distinct neighbors. Moreover, we give the same early color to
certain pairs of nonadjacent neighbors of a vertex, and this saves one
color at their common neighbor. The saving must be large enough
regardless of the sizes of the cores. We therefore choose the
fraction of late colors before choosing \(N\), which bounds
the sizes of the vertex sets on which we estimate edge-cuts.

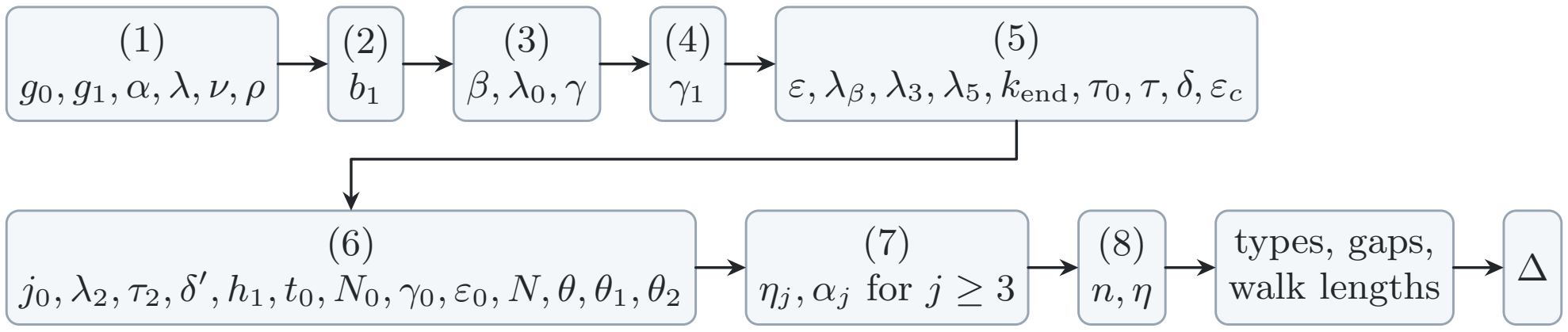
\begin{figure}[htbp]
\centering
\begin{tikzpicture}[of diagram,font=\footnotesize,node distance=.42cm,
  pb/.style={fbox,minimum height=.95cm,inner sep=3pt}]
\node[pb] (p1) {(1)\\ \(g_0,g_1,\alpha,\lambda,\nu,\rho\)};
\node[pb,right=of p1] (p2) {(2)\\ \(b_1\)};
\node[pb,right=of p2] (p3) {(3)\\ \(\beta,\lambda_0,\gamma\)};
\node[pb,right=of p3] (p4) {(4)\\ \(\gamma_1\)};
\node[pb,right=of p4] (p5) {(5)\\ \(\varepsilon,\lambda_\beta,\lambda_3,\lambda_5,k_{\rm end},\tau_0,\tau,\delta,\varepsilon_c\)};
\node[pb,below=.75cm of p1.south west,anchor=north west] (p6) {(6)\\ \(j_0,\lambda_2,\tau_2,\delta',h_1,t_0,N_0,\gamma_0,\varepsilon_0,N,\theta,\theta_1,\theta_2\)};
\node[pb,right=of p6] (p7) {(7)\\ \(\eta_j,\alpha_j\) for \(j\ge3\)};
\node[pb,right=of p7] (p8) {(8)\\ \(n,\eta\)};
\node[pb,right=of p8] (p9) {types, gaps,\\ walk lengths};
\node[pb,right=of p9] (p10) {\(\Delta\)};
\foreach \a/\b in {p1/p2,p2/p3,p3/p4,p4/p5,p6/p7,p7/p8,p8/p9,p9/p10}{\draw[of arrow] (\a)--(\b);}
\draw[of arrow] (p5.south)--++(0,-.32)-|(p6.north);
\end{tikzpicture}
\caption{The order of choice of the parameters in
Section~\ref{sec:constants}. The numbers refer to the items of the
list there, and each quantity may depend on those chosen before it.
After \(n\) we fix the finitely many types, density gaps and walk
lengths, and then we take \(\Delta\) large in terms of all of them.
The numbers \(p\) and \(r=\Delta+2-p\) of item~(4) depend on
\(\Delta\).}\label{fig:parameters}
\end{figure}

Second, the number of vertices outside the cores in a small dense
set will be controlled by \(\Delta/n\). We choose \(n\) last among the parameters,
and then we take \(\Delta\) large in terms of all of them.
In the choices below, a part means the entire vertex set of an
ordinary core or one of the specified partite sets of a bipartite
core. The list also mentions objects defined later, such as tight and small cores, cores of type \(j\), transfers and the reserve matrix.
Each requirement is recalled where it is used, so on a first reading the list may be skipped and consulted
when a parameter appears. Figure~\ref{fig:parameters} summarizes the order of choice.

\begin{enumerate}
\item Let \(g_0=10^8\) be the constant of Lemma~\ref{lem:divide}.
Let \(g_1=40(g_0+10)\). At a bipartite core whose larger part has size
\(m\), we bound the absolute discrepancy of each color by
\(g_1\lceil m/\Delta\rceil\). In a tight or small part we prescribe
each vertex color at most \(3g_1\) times.
Choose \(0<\alpha<10^{-8}\) with \(10^9\alpha(g_1+10)<1\) and
\(4\alpha\le\eta_0(2,1/10,3)\), where \(\eta_0\) is given by Theorem~\ref{thm:lists}; thus that theorem applies at multiplicity two for walks of
length three with coefficient \(1/10\) and omissions at most
\(4\alpha\) times the part size. Set \(\lambda=\alpha/4\) and
\(\nu=\lambda/20\). We use these bounds to limit how many vertices
in a part can be adjacent to exterior vertices of a single color.
Fix \(0<\rho<\lambda/100\) to measure
the discrepancy in size and the number of missing pairs in a core.
\item In Section~\ref{sec:fresh} we divide the late colors into sets
of size \(b_1=2^{80g_0^2}\).
\item Take \(\beta>0\) small and set
\[
 \lambda_0=(\log(1/\beta))^{-8},\qquad
 \gamma=10^{-13}\beta .
\]
The quantity \(100\sqrt\beta\) bounds the boundary density of the first
cores, \(\lambda_0\) is the threshold for the weights defined below, and
\(\gamma\) measures the gain in probability. Require
\(\lambda_0<\nu/16\), \(\lambda_0\le\nu^2/(16g_0^2)\), \(100\sqrt\beta<\lambda_0^3/100\), \(100\sqrt\beta<\rho\), \(\beta\le10^{-16}\nu/b_1\),
\[
 2\cdot10^5\sqrt\beta\log\frac1\beta\le\nu,\qquad
 \Bigl(\log\frac1\beta\Bigr)^8\exp\Bigl(-\frac\nu{16}\Bigl(\log\frac1\beta\Bigr)^8\Bigr)\le10^{-32}\beta^8,
\]
and \(4\cdot10^9g_1\sqrt\beta\le\lambda^2\). The two displayed inequalities are used in Section~\ref{sec:holders}, and the last one in
Section~\ref{sec:return}. These choices are possible since
\(100\sqrt\beta\,(\log(1/\beta))^{24}\to0\) as \(\beta\to0\).
\item Choose a fixed power of two \(\gamma_1\) with \(\gamma/32<\gamma_1<\gamma/8\).
Recall that \(q=\Delta+2\). Let \(p\) be the least
power of two at least \(\gamma_1 \Delta\), and \(r=q-p\). Thus \(p<2\gamma_1 \Delta\) and
\((1-\gamma/4)\Delta\le r\le \Delta\) for large \(\Delta\).
We call the colors \(1,\ldots,r\) the \defn{early colors}
and the colors \(r+1,\ldots,q\) the \defn{late colors}.
We use the early colors on matchings and on most vertices outside the cores.
We use the late colors on the remaining boundary edges and at
the remaining vertices outside the cores.
Set aside a fraction \(\gamma_1/4\) of the degree for alternating paths.
\item Set \(\varepsilon=\beta^2\) for the fraction of a neighborhood
whose vertices may need late colors, and let
\(\lambda_\beta=5000/(\gamma^2\varepsilon^2)\).
Section~\ref{sec:holders} defines positive numbers \(\lambda_3\), \(\lambda_5\) and \(k_{\rm end}\) that depend only on \(\beta\).
Take the entry tolerance \(\tau_0\), test tolerance \(\tau\)
and allowance for bipartite cores \(\delta\) so small that
\[
 \tau_0\le\min\Bigl\{\frac{\varepsilon^4\gamma^2}{2\cdot10^5\lambda_3},\frac{\varepsilon}{200\lambda_\beta k_{\rm end}\lambda_5}\Bigr\}
 \quad\text{and}\quad
 2\tau+\Bigl(\frac{9216\lambda_3}{(\varepsilon\gamma)^2}+1\Bigr)\tau_0+\lambda_\beta\delta\le\frac\varepsilon6.
\] Take \(\delta\) and the transfer allowance
\(\varepsilon_c\) so small that
\(\varepsilon_c+4\delta<10^{-4}\gamma_1\).
\item In Section~\ref{sec:walks} we bound each entry of the reserve
matrix by \(100/(\gamma_1\Delta)\). Let \(j_0\) be the least positive integer such that \(2^{-j_0}\le\lambda_0\), \(2^{j_0/2}\ge4000/\nu\) and
\(2\sum_{j\ge j_0}2^{j+1}10^{1-(\nu/400)2^{j/2}}\le1/100\); it exists since the series converges.
Choose \(\lambda_2\) so large that
\(\tau_2=2048g_0/\lambda_2\) satisfies \(\tau_2\le\min\{\nu/2,\varepsilon_c/100,10^{-5}\tau\}\) and
\(8\tau_2+2(2\tau_2)^9+400\cdot2^{2j_0}\sqrt\beta\,\tau_2<1/20\). The return probability at each nonexceptional
vertex will be at most \(1/(\lambda_2\Delta)\). Let
\[
 \delta'=\frac{\delta}{10\lambda_\beta},\qquad h_1=1+\frac{\log(100/\tau)}{\delta'},\qquad
 t_0=\min\Bigl\{\frac1{3\lambda_2},\frac{\tau_0}{4h_1}\Bigr\},\qquad N_0=\lceil4/t_0\rceil,
\]
\[
 \gamma_0=\min\Bigl\{\frac{\gamma_1^2}{6\cdot10^4\lambda_2},\frac{\tau\gamma_1}{3300h_1}\Bigr\},\qquad
 \varepsilon_0=\frac{\gamma_1}{1800N_0\lambda_2}.
\]
Finally take an integer
\(N\ge\max\{2N_0+1,\,100,\,8/\gamma_1,\,10(1+\lambda_2)(20+30/\gamma_1)/\gamma_1\}\). We test the density of sets of at most
\(N\Delta\) vertices.
For protecting boundary edges and controlling the omissions in
small cores use
\[
  \theta=\frac{1}{10^5 N^2},\qquad
  0<\theta_1<\min\left\{\frac{\theta}{100},\frac{\gamma_1}{10^5},
         \frac{\rho}{100},\frac{\lambda^2}{3\cdot10^{10}g_1}\right\},
  \qquad \theta_2=\frac{\theta_1}{10^5}.
\]
\item For every type \(j\ge3\) in Section~\ref{sec:extract}
use Theorem~\ref{thm:lists}
with coefficient \(1/j\) and each admissible length up to \(j\).
Choose the allowance per color \(\eta_j\) with \(0<\eta_j\le1/10\) and
\(3\eta_j\le\eta_0(2,1/j,\ell)\) for every odd \(\ell\) with \(3\le\ell\le j\). Then choose the allowance per vertex
\(\alpha_j>0\) with \(\alpha_j<10^{-4}\),
\((N+3)\alpha_j<\eta_j/100\) and \(2000g_1(N+3)^3\alpha_j\le\beta\rho\).
\item Choose an integer \(n\) with \(n\ge4N/\theta_1\) and \(n>10/\gamma_0\), so large that \(\eta=3N/n\) satisfies
\[
\begin{gathered}
 40N_0\eta<\frac{\gamma_0}4,\qquad \frac{90\eta}{\varepsilon_0\gamma_1}\le\frac{\varepsilon_c}{20},\qquad 4\eta\le0.49\delta',\qquad
 8\eta\le\frac{\varepsilon_0\gamma_1}{20},\qquad \frac{24\eta}{\theta\gamma_1}\le\frac1N,\\
 20\eta<\frac14,\qquad
 \eta\le\frac{\gamma_1^4}{10^{12}},\qquad 10^8\eta\le\gamma_1^2\beta,\qquad 2000g_1\eta\le\theta_2\gamma_1.
\end{gathered}
\]
\end{enumerate}

The finite list of
types, the positive density gaps and the lengths of the walks
used for making omissions depend on \(n\), but none of the requirements above involves them.
This matters because we must decide which dense cores to remove
before we can bound the walk lengths. Thus a loss compared with the
fixed gain \(\gamma\) needs a bound that does not depend on these lengths.
Finally we take \(\Delta\) large in terms of all these parameters, including the finitely many tolerances
of Theorem~\ref{thm:lists} that we use. Throughout, ``for large \(\Delta\)'' means for all \(\Delta\) exceeding a bound
that depends only on these parameters.

\subsection{Dense cores and the auxiliary multigraph}\label{sec:pieces}

\begin{figure}[htbp]
\centering
\begin{tikzpicture}[of diagram,x=1cm,y=1cm,font=\small]
\draw[vset] (-1.38,-.88) rectangle (1.38,.88);
\node at (0,1.12) {Ordinary core \(S\)};
\coordinate (a) at (-.93,.49);
\coordinate (b) at (.93,.49);
\coordinate (c) at (-.93,-.49);
\coordinate (d) at (.93,-.49);
\draw[redge] (a)--(c)--(d)--(b)--(c);
\draw[redge] (a) to[bend left=12] (b);
\draw[redge] (a) to[bend right=12] (b);
\draw[bedge] (-2.03,.49)--(a);
\draw[bedge] (d)--(2.03,-.49);
\foreach \v in {a,b,c,d}{\node[vtx] at (\v) {};}
\node[wvtx] at (-2.03,.49) {};
\node[wvtx] at (2.03,-.49) {};
\begin{scope}[xshift=6.1cm]
\draw[vset] (-1.42,-.88) rectangle (-.55,.88);
\draw[vset] (.55,-.88) rectangle (1.42,.88);
\node at (0,1.12) {Bipartite core with parts \(A,B\)};
\node at (-.99,-1.13) {\(A\)};
\node at (.99,-1.13) {\(B\)};
\coordinate (e) at (-.99,.49);
\coordinate (f) at (.99,.49);
\coordinate (g) at (-.99,-.49);
\coordinate (h) at (.99,-.49);
\draw[redge] (e)--(h)--(g)--(f);
\draw[redge] (e) to[bend left=12] (f);
\draw[redge] (e) to[bend right=12] (f);
\draw[bedge] (e)--(g);
\draw[bedge] (f)--(2.07,.49);
\foreach \v in {e,f,g,h}{\node[vtx] at (\v) {};}
\node[wvtx] at (2.07,.49) {};
\end{scope}
\end{tikzpicture}
\caption{An ordinary core \(S\) and a bipartite core with parts
\(A,B\). We retain the solid red edges, including both copies of
a parallel pair, and color the dashed blue boundary edges first.
The boundary edge within \(A\) has both ends in \(A\), and the
boundary edge from \(B\) has one end in the core.}\label{fig:pieces}
\end{figure}
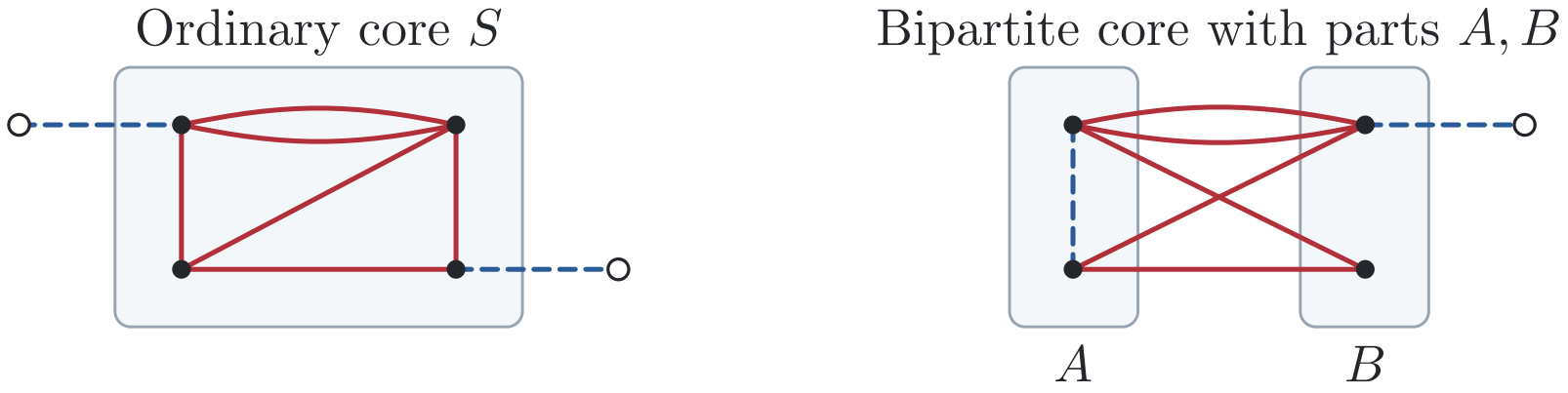

Let \(S\subseteq V(G)\). In an \defn{ordinary core} \(S\) we
retain all edges of \(G[S]\) for the last step. In a
\defn{bipartite core} \(A\cup B\) with specified disjoint parts
\(A,B\), we retain all edges of \(G[A,B]\). We regard an ordinary
core as having one part, the core itself. Thus a statement for
each part applies once to an ordinary core and separately to
\(A\) and \(B\) in a bipartite core. The subgraph of \(G\)
induced by a bipartite core need not be bipartite.
Figure~\ref{fig:pieces} shows which edges we color first.

\Needspace{5\baselineskip}
A boundary edge contributes one \defn{boundary incidence} for each
of its ends in the core. Let \(H\) be the graph of retained edges.
For a part \(S\) let \(m_S=|S|\). The number of boundary incidences
at \(S\) is \(\beta_S\Delta^2=\sum_{x\in S}(\Delta-d_H(x))\).
For an ordinary core \(S\) this is \(|\partial_G(S)|\).
For a bipartite core with parts \(A,B\), let \(U=A\cup B\). Then
\[
 \beta_A\Delta^2=2e_G(A)+e_G(A,V(G)\setminus U),\qquad
 \beta_B\Delta^2=2e_G(B)+e_G(B,V(G)\setminus U).
\]
In particular, two parallel edges within \(A\) give four incidences
at \(A\). For each color \(i\), let \(h_{S,i}\) count the boundary
incidences of color \(i\) at \(S\). In a proper coloring these
incidences are at distinct vertices of \(S\).

For an ordinary core \(S\) let \(m=m_S\). For a bipartite core let
\(m=\max\{m_A,m_B\}\) and \(s=m_A-m_B\). Counting the edges of
\(H=G[A,B]\) at each part gives
\(\Delta m_A-\beta_A\Delta^2=e(H)=\Delta m_B-\beta_B\Delta^2\), so
\begin{equation}\label{fd:balance}
 (\beta_A-\beta_B)\Delta^2=\Delta s .
\end{equation}

At a bipartite core, the \defn{discrepancy} of color \(i\) is
\(s_i=h_{A,i}-h_{B,i}-s\). We use \(s\) and \(s_i\) locally
at the core under consideration. The difference between the numbers of
vertices where \(i\) is available on \(A\) and on \(B\), in that
order, is
\[
 (m_A-h_{A,i})-(m_B-h_{B,i})=-s_i.
\]
Thus if \(s_i>0\), we must omit \(i\) at \(s_i\) more vertices of
\(B\) than of \(A\). If \(s_i<0\), the roles of \(A,B\) are reversed.
Once all boundary edges are colored, \eqref{fd:balance} gives
\(\sum_{i=1}^q s_i=\Delta s-qs=-2s\).
To equalize the two support sizes for \emph{each} color, we need at
least \(\sum_{i=1}^q|s_i|\) omissions in total.

At an ordinary core \(S\), let \(T\) consist of the colors available
at an odd number of vertices after the boundary edges are colored.
Each color in \(T\) must be omitted at least once. Since there are
two omissions per vertex, we need \(|T|\le2m\). If \(H^s\) is
complete, the vertex colors must be distinct. Suppose \(t\) of
them belong to \(T\). Omitting the vertex colors makes \(t\)
odd counts even and \(m-t\) even counts odd. The \(m\) unused
colors must therefore correct \(|T|-t+(m-t)\) odd counts, giving
\(t\ge |T|/2\).

In a simple graph a core in which every vertex has at least \(d\) neighbors
inside the core has more than \(d\) vertices, so \(m\) is close to \(\Delta\) when \(d\) is. When \(\mu(G)=2\), we can have \(m\) close
to \(\Delta/2\). The number \(2m\) can then be smaller than \(q\), and
even one exterior vertex can be adjacent to every vertex of \(H\).

To deal with this difficulty we reserve some edges at the boundary
of the core. When coloring these edges, we group some vertices of
the core together and add an extra vertex. By prescribing the degrees
of the groups and the extra vertex we can ensure that many colors
have each of the two parities. For a bipartite core we keep track
of the difference of the counts in the two partite sets. The required inequalities
continue to hold after interchanging colors on alternating paths.

We classify each core as tight, small or of type \(j\) for some
integer \(j\ge3\). The parts have
the same designation as the core. Their properties are given in the
next theorem. Let \(V_{\rm ext}\) be the set of exterior vertices.

For every tight or small part \(S\) let
\(\omega_S(x)=|N_G(x)\cap S|/\Delta\) at \(x\in V_{\rm ext}\), and zero elsewhere.
For a set \(X\), we call
\(\sum_{x\in X:\,\omega_S(x)\le\lambda_0}\omega_S(x)\) its \defn{light weight}
at \(S\). We treat the larger weights separately. Indeed, two
exterior vertices with weights greater than \(\lambda_0\) at the
same part could together be adjacent to every vertex of that part.
If both receive color \(i\), no vertex of the part can receive \(i\).
To prevent this, start the graph \(J\) with
\(G^s[V_{\rm ext}]\). For each tight or small part \(S\), join
every pair of nonadjacent exterior vertices \(x,y\) with
\(\omega_S(x),\omega_S(y)>\lambda_0\). The exterior vertex coloring must be proper on \(J\).

Removing the retained edges leaves \(d_H(x)\) missing incidences
at each vertex \(x\) of a core with retained graph \(H\). To
restore regularity without recreating a dense subgraph of small
order, we place each part \(S\) in a separate auxiliary bipartite
graph, which we call a \defn{padding graph}. Its larger partite set
will have size \(n_{\rm pad}=1000N\Delta\). We call the larger partite set the long side and the
other the short side, allowing equal sizes. We call the edges we add between these
sides \defn{virtual edges}.

\begin{figure}[htbp]
\centering
\begin{tikzpicture}[of diagram,x=1cm,y=1cm,font=\small]
\draw[vset] (-.8,-2.45) rectangle (.8,2.6);
\draw[vset] (3.05,-1.85) rectangle (4.15,1.85);
\draw[of set] (-.62,.3) rectangle (.62,2.4);
\node at (.25,-2.75) {\(X_S\)};
\node at (3.6,-2.15) {\(Z_S\)};
\node at (-.38,2.12) {\(S\)};
\foreach \a/\b in {1.85/1.45,1.85/.05,1.25/.75,1.25/-1.35,.65/1.45,.65/-.65,
  -.15/.75,-.15/.05,-.15/-1.35,-.75/1.45,-.75/-.65,-.75/.05,
  -1.35/.75,-1.35/-.65,-1.35/-1.35,-1.95/.05,-1.95/-1.35,-1.95/1.45}{
  \draw[gedge,line width=.6pt] (.25,\a)--(3.6,\b);}
\foreach \p in {(-2.6,2.1),(-2.6,1.3),(-2.6,.5)}{\node[wvtx] at \p {};}
\draw[bedge] (.25,1.85)--(-2.6,2.1);
\draw[bedge] (.25,1.85)--(-2.6,1.3);
\draw[bedge] (.25,1.25)--(-2.6,1.3);
\draw[bedge] (.25,.65)--(-2.6,.5);
\node[align=center,font=\footnotesize] at (-2.6,-.1) {exterior\\vertices};
\draw[tedge] (.25,-.75) to[bend right=55] (.25,-1.95);
\node[font=\footnotesize] at (-1.3,-1.35) {\(M_{\rm aux}\)};
\foreach \yy in {1.85,1.25,.65}{\node[vtx] at (.25,\yy) {};}
\foreach \yy in {-.15,-.75,-1.35,-1.95}{\node[wvtx] at (.25,\yy) {};}
\foreach \yy in {1.45,.75,.05,-.65,-1.35}{\node[wvtx] at (3.6,\yy) {};}
\node[font=\footnotesize] at (1.95,-2.45) {virtual edges};
\end{tikzpicture}
\caption{The padding graph \(Q_S\) of an ordinary core \(S\), with
the retained edges set aside. The long side \(X_S\) consists of
\(S\) (black) and new vertices (white), and the short side \(Z_S\)
consists of new vertices. Virtual edges (gray) join the two sides.
The boundary edges (dashed blue) keep their ends. An edge of
\(M_{\rm aux}\) (teal) joins two new vertices of \(X_S\). At a
bipartite core each part has its own padding graph, and the edges of
\(M_{\rm aux}\) join the long sides of the two padding
graphs.}\label{fig:padding}
\end{figure}
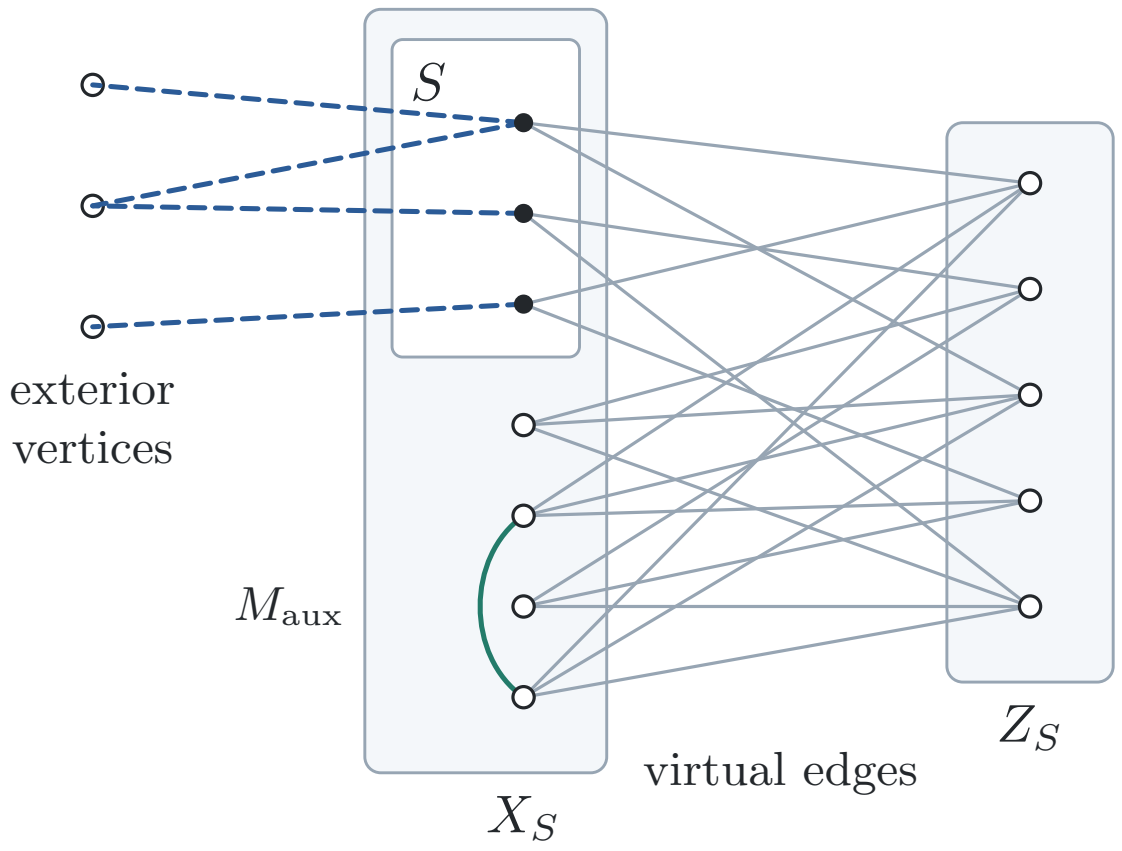

For each part \(S\), the long side \(X_S\) of its padding graph \(Q_S\)
contains \(S\), and we denote the short side by \(Z_S\).
The vertices of \(Q_S\) outside \(S\) are new. In addition
to the virtual edges we may add a matching \(M_{\rm aux}\). Each of
its edges joins two new vertices on the long side of an ordinary
padding graph or joins new vertices on the long sides of the two padding graphs
of a bipartite core. Together these edges make the resulting
multigraph \(\mathcal G\) regular. All original
boundary edges keep their ends. Write \(V\) for the union of
\(V_{\rm ext}\) and the vertex sets of the ordinary padding graphs.
Figure~\ref{fig:padding} shows a padding graph.

\Needspace{6\baselineskip}
\begin{theorem}[Dense cores]\label{prop:pieces}
There are pairwise disjoint cores in \(G\) for which the
graph \(J\) and the auxiliary multigraph \(\mathcal G\) constructed
above satisfy the following conditions. In (1) and (2) the required
pairs of ends are all ordered pairs in an ordinary core, including
equal ends, and all pairs in opposite parts of a bipartite core.
\begin{enumerate}
\item Each tight or small core has at least \(m^2/10\) walks of
length three in its retained graph between each required pair.
Every tight part \(S\) satisfies \(|m_S-\Delta|\le 2\rho \Delta\),
\(\beta_S\le100\sqrt\beta\), and every vertex of \(S\) has at most \(\alpha\Delta\)
boundary edges. Every exterior vertex has at most \((1-\lambda)\Delta\)
neighbors in \(S\). For each small part \(S\),
\(0.49\Delta\le m_S\le(1-\rho/2)\Delta\), each vertex of \(S\) has at most
\(2\theta_1 \Delta\) boundary edges, and each exterior vertex sends at most
\((1-\theta_1)\Delta\) edges to \(S\).
\item For each remaining core there is a type \(j\), with
\(3\le j\le j_{\max}\) for a fixed integer \(j_{\max}\), such that the minimum
retained degree is at least \((1-\alpha_j)\Delta\). For some odd \(\ell\)
with \(3\le\ell\le j\), the retained graph has at least
\(m^{\ell-1}/j\) walks of length \(\ell\) between each required pair.
\item Every part has size at most \((N+2)\Delta\). Except for a family
\(\mathcal A\) of tight ordinary cores, all parts \(S\) satisfy
\(\beta_S\le\eta\), where \(\eta=3N/n\).
\item We have \(\Delta(J)\le\Delta\).
Each neighborhood in \(J\) of size at least \((1-\beta/100)\Delta\)
contains at least \(\beta \Delta^2/4\) ordered pairs of distinct
nonadjacent vertices.
\item The multigraph \(\mathcal G\) is \(\Delta\)-regular with maximum
multiplicity at most two. Each padding graph has at most \(2001N\Delta\)
vertices and minimum virtual degree at least \(0.9\Delta\). For some
\(\beta_1>0\), every \(U\subseteq V(\mathcal G)\) of size at most
\(N\Delta\) satisfies \(2e_{\mathcal G}(U)\le(1-\beta_1)\Delta|U|\).
\end{enumerate}
\end{theorem}

Fix the cores, \(J\) and \(\mathcal G\) given by this construction.
We shall also use the estimates on the exterior and on unions of
bipartite cores established in Section~\ref{sec:extract}.

\subsection{Early color classes and alternating paths}\label{sec:layerstate}

For each early color \(i\) we choose a matching to receive
that color. We say that the matching \defn{misses} \(x\) if
it does not cover \(x\). We count each such pair \((x,i)\) as
one \defn{miss}. We need few misses in each
neighborhood and nearly equal totals on the two sides of each
padding graph of a bipartite core. We also need enough uncolored edges
for the alternating paths and for the last stage. Call a small
ordinary core \(S\) with \(2m_S<q\) \defn{undersized}
and let \(t_S=q-2m_S\).

\Needspace{6\baselineskip}
\begin{theorem}[Early color classes]\label{prop:stages}
There is a spanning subgraph \(\mathcal R_0\) of \(\mathcal G\)
in which each vertex has degree \(d_0\) or \(d_0-1\), where
\((\gamma_1/4)\Delta-3\le d_0\le(\gamma_1/4)\Delta\), and
\[
 \bigl|e_{\mathcal R_0}(U)-(\gamma_1/4)e_{\mathcal G}(U)\bigr|\le23\Delta^{3/4}|U|
 \qquad (|U|\le N\Delta).
\]
At each vertex of a core the numbers of boundary and virtual edges
in \(\mathcal R_0\) are within \(6\) of \(\gamma_1/4\)
times the corresponding numbers in \(\mathcal G\).
After choosing \(\mathcal R_0\), let \(\mathcal X\) be any family
of subsets of \(V\) with polynomial incidence. Suppose that each
set in \(\mathcal X\) has at most \(\Delta\) vertices and contains no
vertex on the short side of a padding graph. We can choose a set \(F\) of
\defn{protected edges} containing at least \(t_S\) boundary edges of
each undersized ordinary core \(S\), a reserve \(\mathcal R\subseteq
 \mathcal R_0\), and \(r\) edge-disjoint matchings on
\(V(\mathcal G)\) with the following properties. We index
the matchings by the early colors \(1,\ldots,r\).
\begin{enumerate}
\item The degree in \(F\) is at most \(2\log^2 \Delta\) at each vertex.
We obtain \(\mathcal R\) by removing at most \(64\log^2\Delta/(\theta\gamma_1)\)
incidences per vertex from \(\mathcal R_0\). No removed edge
belongs to \(F\) or is incident with a vertex of a padding graph of a bipartite core.
\item All edges in these matchings except virtual edges of padding graphs of bipartite cores are
edges of \(\mathcal G\). The matchings avoid \(F\cup E(\mathcal R)\). At
each vertex of a bipartite core the number of virtual incidences used is at
most the original virtual degree less the reserved virtual
degree, plus \(\Delta^{4/5}\).
\item If \(a_x\) counts the matchings missing \(x\), then
\(a_x\le \Delta^{4/5}\) everywhere and
\[
 \sum_{x\in V\cap N_{\mathcal G}(y)}a_x\le (20+30/\gamma_1)\Delta/N
 \quad\text{for every }y,\qquad
 \sum_{x\in A}a_x\le9|A|+\Delta^{4/5}\quad(A\in\mathcal X).
\]
On each side of every padding graph the sum is at most \((7N+2\cdot10^4/\gamma_1)\Delta\).
\item At each part \(S\) and each bipartite core, respectively,
\[
 \Bigl|\sum_{i=1}^r h_{S,i}-r\beta_S\Delta\Bigr|\le\Bigl(14N+\frac{5\cdot10^4}{\gamma_1}\Bigr)\Delta,\qquad
 \Bigl|\sum_{i=1}^r s_i\Bigr|\le20\eta\Delta+2\Delta^{9/10}.
\]
\end{enumerate}
\end{theorem}

The next step changes the colors on the union of the early
matchings. First delete the auxiliary vertices and edges in both
padding graphs of every bipartite core. For a part \(S\) of such a core,
each remaining matching edge meeting \(S\) is a boundary edge.
Consequently \(|V(M_i)\cap S|=h_{S,i}\), where \(M_i\) is the
remaining matching of color \(i\). At \(x\in V\) the union of
the matchings has degree \(r-a_x\). Hence every proper recoloring
of this union with the \(r\) early colors preserves the total
number \(a_x\) of misses at \(x\).

We first balance the counts at each bipartite core. We then
spread the misses of each color by random interchanges preserving
the bounds on these counts. The weights below will control
how often two walks from missed vertices meet in Section~\ref{sec:walks}.

\Needspace{5\baselineskip}
\begin{theorem}[Balanced early colors]\label{prop:balance}
For the union just described, let \(\omega\colon V\times V\to[0,1]\)
be symmetric with
\[
 \sum_{y\in V}\omega(x,y)a_y\le \Delta\qquad(x\in V,\ a_x>0).
\]
There is a proper recoloring of this union in the same \(r\)
colors with the following properties. At every bipartite core,
\[
 |s_i|\le2,\qquad \sum_{i\le r}|s_i|\le r,\qquad
 \Bigl|\sum_{i\le r}s_i\Bigr|\le20\eta\Delta+2\Delta^{9/10},\qquad h_{S,i}\le 2+\beta_S\Delta^2/r .
\]
Each color \(i\) misses at most \(2g_0\Delta^{1/3}\) vertices in each original
neighborhood restricted to \(V\) and on each side of an ordinary
padding graph. At each ordinary core \(h_{S,i}\le \beta_S\Delta+3g_0\Delta^{1/3}\).
Writing \(X_i\) for the vertices of \(V\) missed by the matching of color \(i\), we have
\[
 \sum_{y\in X_i}\omega(x,y)\le 2g_0
                                         \qquad (x\in X_i).
\]
\end{theorem}

If several early colors are missing at the same vertex, we can
use only one of them as its vertex color. Suppose that color \(i\)
is missing at \(x\), the edge \(xy\) is uncolored, and \(yz\) has
color \(i\). Uncolor \(yz\) and give \(xy\) color \(i\). Now
\(i\) is missing at \(z\) and is present at \(x\) and \(y\). Repeating
this operation moves the miss along an alternating path. We
call such a path a \defn{transfer}.

We also need paths that \emph{create} misses. By starting
and ending with a matching edge, we free the same color at both
ends. We can also end at a bipartite core and serve just one exterior
vertex. We prepare both families together. In particular we need
the transfers to leave sufficiently many of the second family
available in Section~\ref{sec:holders}.

We specify the graph in which we change the matchings. Start with
\(\mathcal G\), delete the auxiliary vertices in the padding graphs for
bipartite cores and call the resulting graph \(\mathcal H\).
Thus \(V(\mathcal H)\) consists of \(V\) and the vertices of the
bipartite cores. Its edges are the edges of \(\mathcal G[V]\)
and the original boundary edges incident with bipartite cores.
We use \(\mathcal R\) also for the restriction of the remaining
reserve to \(\mathcal H\). Recall that the degrees in
\(\mathcal R_0\) are \(d_0\) or \(d_0-1\), where
\((\gamma_1/4)\Delta-3\le d_0\le(\gamma_1/4)\Delta\). We never change a protected edge
in \(F\).

In addition to traversing edges of \(\mathcal H\), we allow a walk
to pass from one part of a bipartite core to the other without
traversing an edge. We call this a \defn{shortcut step}. It
records a pair of vertices, one in each part. It contributes no edge
to a matching when we interchange colors. The two ends have opposite
signs in the discrepancy \(s_i\). Every other step specifies an
edge of \(\mathcal H\), including its copy when there are parallel edges.

For \(i\in[r]\) let \(M_i\) be the matching of color \(i\)
given by Theorem~\ref{prop:balance} on \(\mathcal H\). We call
these the \defn{preliminary matchings}. For this color a vertex
of a bipartite core is \defn{occupied} if \(M_i\) covers it and
\defn{free} otherwise. We use two kinds of steps.
\begin{enumerate}
\item A \defn{matching step} follows an edge of \(M_i\) or joins
two free vertices in different parts of the same bipartite core.
\item A \defn{reserve step} follows an edge of \(\mathcal R\) or joins
two vertices in different parts of the same bipartite core.
\end{enumerate}
In either case the second option is a shortcut step. We include protected
edges when computing transition probabilities and later discard
walks using them. Extend \(J\) to \(V\) by making the vertices in
\(V\setminus V_{\rm ext}\) isolated, and let \(\omega_S(x)=0\) there.
We say that an alternating path is \emph{for color \(i\)} if its
matching steps refer to \(M_i\).

\Needspace{5\baselineskip}
\begin{theorem}[Paths and transfers]\label{prop:walks}
We can specify the additional sets in Theorem~\ref{prop:stages}
and the weights in Theorem~\ref{prop:balance} so that the
following three statements hold. The two families of paths in (1) and (2) use no edge of \(F\).
\begin{enumerate}
\item For each color \(i\in[r]\) there are weighted alternating
paths \(P\) with at most \(\ell_3\) reserve steps, for an integer \(\ell_3\) depending only on
the parameters of Section~\ref{sec:constants}, starting in \(V\), beginning and
ending with matching steps. A path between vertices in \(V\) has two
ends and is counted once. A path to a bipartite core has just one
end to be used in \(V\). Give it a \defn{private leaf} as a
second end. More precisely, we use a new leaf for that path
when testing its ends in \(J\), but use the original end in
the core when changing \(M_i\).
Each leaf is isolated in \(J\) and has weight zero at every part.

Write \(\mathsf F_i(x,y)\) for the sum of path weights \(f_P\) between
ends \(x,y\) for color \(i\). For \(x\in V\) the row sum including
leaves is at most one, zero at a missed vertex and at least
\(1-\tau\) otherwise. Entries between vertices in \(V\) are
symmetric and at most \(\tau_0/\Delta\). For a fixed color the total end
weight at a bipartite core is at most \(3\delta'm\), where
\(\delta'=\delta/(10\lambda_\beta)\). The total weight through a
vertex of \(\mathcal H\) is at most \(2\ell_3+2\), and through a given edge of the reserve
at most \(200\ell_3/(\gamma_1\Delta)\). For every \(d\ge0\), forbidding reserve steps on a set of
actual edges of maximum degree at most \(d\) costs at most \(100\ell_3d/(\gamma_1\Delta)\) in each row.
\item For each \(i\in[r]\) there are disjoint transfers, one starting
at each vertex in \(V\) missed by \(M_i\). No two transfers, even
for different colors, insert the same edge.
The resulting matchings are edge-disjoint. For any color the transfers
visit at most \(\Delta^{7/8}\) vertices in each original neighborhood,
ordinary padding graph or bipartite core, and they visit each vertex in
at most \(\Delta^{7/8}\) matchings. At each bipartite core let \(s_i'\)
be the discrepancy after the transfers. We have
\[
   \sum_{i\le r}|s_i'-s_i|\le\varepsilon_c m,\qquad
   |s_i'-s_i|\le (10+2g_0)\lceil m/\Delta\rceil.
\]
After the transfers, each vertex in \(V\) is missed by at most
one matching. Let \(\mathcal T\) be the set of vertices in \(V\)
missed by some matching. The vertices in \(V_{\rm ext}\) missed
by the new matching of color \(i\) form an independent set \(T_i\) in \(J\) of light weight at most \(\nu\)
at each tight or small part. Give them color \(i\) and let
\(Y_i=N_J(T_i)\).
\item For every \(x\in V\), writing \(\mathsf F_i(x,U)=\sum_{y\in U}\mathsf F_i(x,y)\),
\begin{equation}\label{walk:avg}
 \frac1r\sum_{i=1}^r
   \big(\mathbf1_{x\in Y_i}+\mathsf F_i(x,Y_i)+\mathsf F_i(x,\mathcal T)\big)\le\tau .
\end{equation}
\end{enumerate}
The paths and the test sets used in Section~\ref{sec:holders} have polynomial incidence.
\end{theorem}

We compute all weights in~\eqref{walk:avg} before making the
transfers. When we next try to free color \(i\) at \(x\), we lose
a path if \(x\in Y_i\), if its other end belongs to \(Y_i\), or
if that end already has a missing color. The three terms in
\eqref{walk:avg} bound these losses in this order.

The transfers give a vertex color to each exterior vertex missed by
an early matching. The next result uses the other paths to color
most of the remaining exterior vertices.

\Needspace{5\baselineskip}
\begin{theorem}[Paths in all early colors]\label{prop:holders}
Use the preliminary matchings, paths and transfers given by
Theorems~\ref{prop:stages}--\ref{prop:walks}. We can interchange
along a selection of these paths so that the \(r\) transferred
matchings remain edge-disjoint and miss each vertex in \(V\)
at most once. Give each missed vertex of \(V_{\rm ext}\) its missing color
as its vertex color. This gives a proper partial coloring of \(J\),
with light weight at
most \(2\nu\) per color at each tight or small part.
Each exterior vertex has at most \(\varepsilon\Delta\) uncolored neighbors in \(J\).
Each vertex of a tight or small part has at most \(\varepsilon\Delta\)
distinct uncolored exterior neighbors in \(G\).

For each vertex, at most \(\log^2 \Delta\) matchings change at that
vertex after the transfers. For each early color, at most
\(\log^2 \Delta\) selected paths meet a given part. At a bipartite
core let \(s_i'\) and \(s_i''\) be the discrepancies immediately
before and after these additional changes. We have
\[
 |s_i''-s_i'|\le2\lceil m/\Delta\rceil\quad(i\in[r]),\qquad
 \sum_{i=1}^r|s_i''-s_i'|\le4\delta m .
\]
All edges in \(F\) remain uncolored.
\end{theorem}

\subsection{Late colors, vertex colors and unused colors}\label{sec:piecestate}

Every uncolored exterior vertex is covered by all \(r\) early matchings.
Thus it has \(\Delta-r=p-2\) uncolored incident edges. After
we color them properly with the \(p\) late colors, precisely two
late colors will be missing there. We need to choose one of these
two colors at each such vertex so that the exterior vertex
coloring is proper on \(J\). We must also control the parities
in ordinary cores and the discrepancies in bipartite cores.
For this purpose we group the vertices of certain small cores
before coloring the remaining boundary edges.

Call a small core \defn{exposed} if some exterior vertex has at
least \(0.4\Delta\) distinct neighbors in one of its parts. Recall
that, at an ordinary core \(S\) of size \(m\), the set \(T\) consists
of the colors available at an odd number of vertices once the boundary
is colored. Thus \(i\in T\) if and only if \(m-h_{S,i}\) is odd. At a bipartite core
let
\[
 s_0=\frac12\sum_{i=1}^{q}|s_i|.
\]
Recall that \(s=m_A-m_B\) and \(s_i=h_{A,i}-h_{B,i}-s\).
The minimum numbers of omissions of color \(i\) needed on \(A\)
and \(B\) are \((-s_i)^+\) and \((s_i)^+\), respectively.
Since \(\sum_{i=1}^q s_i=-2s\), their totals are
\[
 \sum_{i=1}^q(-s_i)^+=\tfrac12\sum_{i=1}^q(|s_i|-s_i)=s_0+s,\qquad
 \sum_{i=1}^q(s_i)^+=\tfrac12\sum_{i=1}^q(|s_i|+s_i)=s_0-s.
\]
In particular, \(s_0\) is an integer and \(s_0\ge|s|\).

\Needspace{5\baselineskip}
\begin{theorem}[Late colors]\label{prop:fresh}
After Theorem~\ref{prop:holders} we can color the remaining
boundary and exterior edges and color the remaining exterior vertices,
keeping the early colors fixed. The resulting coloring is proper,
with the exterior vertex colors proper on \(J\), and has the following
properties.
\begin{enumerate}
\item In a tight part, exterior vertices of any one color together
have neighbors on at most \((1-\lambda+2\nu)\Delta\) vertices. In a part of
an unexposed small core the bound is \((0.4+2\nu)\Delta\).
\item For every part \(S\) and color \(i\),
\(h_{S,i}\le \beta_S\Delta+\sqrt\beta\,\Delta\). At a part of type \(j\) we also have
\(h_{S,i}\le \eta_j\Delta\).
\item At a tight or small ordinary core, \(|T|\le 2m\).
If the core is exposed then \(|T|\ge \theta_2p/2\).
\item At every bipartite core,
\[
 s_0\le0.55\Delta+0.01m,\qquad
 |s_i|\le g_1\lceil m/\Delta\rceil .
\]
At every exposed small bipartite core we have \(s_0\ge \theta_2p/2\).
\end{enumerate}
\end{theorem}

The lower bounds in the last two parts allow us to avoid colors
forbidden by exterior vertex colors at many vertices of an exposed core.

Keep the coloring of the exterior vertices and the boundary edges
fixed. At each vertex \(x\) of a core choose two distinct available
colors, one as its vertex color and one as its unused color. Only
the vertex color must differ from the colors of neighboring vertices.
The remaining available colors form the palette \(\mathcal P(x)\)
for the retained edges. For the retained graph \(H\) of a core
and \(i\in[q]\), recall that \(V_i=\{x\in V(H):i\in\mathcal P(x)\}\).
For each part \(S\) of this core, \(S\setminus V_i\) consists of
the vertices at which \(i\) is used on a boundary edge, chosen as
a vertex color or left unused. We first treat the tight and small
cores simultaneously and then the cores of type \(j\) one at a time.

\Needspace{5\baselineskip}
\begin{theorem}[Tight and small cores]\label{prop:tight}
At each vertex of each tight or small core we can choose a vertex
color and a distinct unused color from the available colors so that
the vertex coloring together with the exterior is proper.
For each retained graph \(H\), we have
\(|\mathcal P(x)|=d_H(x)\) and \(q-|\mathcal P(x)|\le \alpha\Delta+2\)
for every \(x\in V(H)\). For every \(i\in[q]\), \(|V_i|\) is even
in an ordinary core and \(|V_i\cap A|=|V_i\cap B|\) in a bipartite
core. For each part \(S\) and color \(i\), \(|S\setminus V_i|\) is
at most \(102\sqrt\beta\,\Delta\) in a tight ordinary core and at most \(3\sqrt\beta\,\Delta\)
in every other part considered here.
\end{theorem}

\Needspace{5\baselineskip}
\begin{theorem}[The remaining cores]\label{prop:large}
At each vertex of every remaining core of type \(j\) we can choose
a vertex color and a distinct unused color from the available colors
so that the vertex coloring remains proper. For each retained graph
\(H\), we have \(|\mathcal P(x)|=d_H(x)\) and
\(q-|\mathcal P(x)|\le \alpha_j\Delta+2\) for every \(x\in V(H)\).
For every \(i\in[q]\), \(|V_i|\) is even in an ordinary core and
\(|V_i\cap A|=|V_i\cap B|\) in a bipartite core. For each part
\(S\) and color \(i\), \(|S\setminus V_i|\le \eta_j\Delta+6g_1(N+3)^3/\beta\).
\end{theorem}

\subsection{Assembling the total coloring}\label{sec:assembly}

\begin{proof}[Proof of Theorem~\ref{thm:two}]
Choose the cores and \(\mathcal G\) by Theorem~\ref{prop:pieces}
and then \(\mathcal R_0\) by Theorem~\ref{prop:stages}.
As in Theorem~\ref{prop:walks}, specify \(\mathcal X\) and
choose the early matchings by Theorem~\ref{prop:stages}.
Then specify \(\omega\) and balance the matchings by
Theorem~\ref{prop:balance}.
Make the transfers of Theorem~\ref{prop:walks} and the interchanges
of Theorem~\ref{prop:holders}. Give each exterior vertex missed by
an early matching its unique missing early color. These vertex colors are proper on
the subgraph of \(J\) induced by the colored vertices.
Apply Theorem~\ref{prop:fresh} to color the remaining
exterior vertices and all remaining edges except those retained
in the cores.

Choose the vertex colors and unused colors as in
Theorems~\ref{prop:tight} and~\ref{prop:large}, in this order.
The resulting vertex coloring is proper. At each vertex the vertex color
and the unused color are distinct, and neither is the color of a boundary
edge at that vertex.

Let \(H\) be the retained graph of a core. At \(x\in V(H)\),
delete from \([q]\) the colors of its incident boundary edges,
its vertex color and its unused color. All these colors are distinct.
Thus the remaining palette satisfies
\(\lvert\mathcal P(x)\rvert=q-(\Delta-d_H(x))-2=d_H(x)\).
Our choices ensure that the support of each color has even size in
an ordinary core and meets the two parts equally in a bipartite core.

Let \(m\) be the size of the core if it is ordinary, and the
size of the larger partite set otherwise. If the core is tight or small,
Theorem~\ref{prop:pieces}(1) gives at least \(m^2/10\) walks of length
three between every required pair of ends. We have \(m\ge0.49\Delta\).
The omissions per vertex and per color are at most \(\alpha\Delta+2\) and
\(102\sqrt\beta\,\Delta\), respectively, by Theorem~\ref{prop:tight}. Both are at most \(4\alpha m\le\eta_0(2,1/10,3)m\), since
\(m\ge0.49\Delta\), \(100\sqrt\beta<\rho<\alpha/400\) and \(\Delta\) is large. For a core of type
\(j\) use the odd length \(\ell\) at most \(j\) and coefficient \(1/j\)
from Theorem~\ref{prop:pieces}(2). The bounds per vertex and per color of
Theorem~\ref{prop:large} are \(\alpha_j\Delta+2\) and
\(\eta_j\Delta+6g_1(N+3)^3/\beta\), respectively. Both are at most \(3\eta_jm\le\eta_0(2,1/j,\ell)m\), since
\(m\ge0.49\Delta\), \((N+3)\alpha_j<\eta_j/100\) and \(\Delta\) is large; only finitely many types occur, and
we have taken \(\Delta\) large in terms of all of them. Also \(m\ge m_0(2,1/j,\ell)\) and \(m\ge m_0(2,1/10,3)\) for large \(\Delta\).

Apply Theorem~\ref{thm:lists} independently to each retained graph
\(H\). At \(x\in V(H)\) its edges use exactly the colors of
\(\mathcal P(x)\), so none conflicts with the color of \(x\) or
with a boundary edge at \(x\). The cores are vertex-disjoint,
and all other edges and vertices keep their colors. This gives a
total \((\Delta+2)\)-coloring of \(G\), contrary to our choice of \(G\).
\end{proof}

\section{Choosing the dense cores}\label{sec:extract}

We prove Theorem~\ref{prop:pieces}. The choice of the cores serves
two purposes. When we color the exterior vertices, two nonadjacent
neighbors may receive the same color. We therefore need many
nonadjacent pairs in each large exterior neighborhood. We first
choose ordinary cores by considering \(G^s\).

When we choose the early matchings, we need many edges leaving
each set of at most \(N\Delta\) vertices in \(\mathcal G\).
For this purpose we count all parallel edges in \(G\). A set
spanning too many edges may now give either an ordinary core or
a bipartite core. We choose these additional cores outside the
first family.

We choose the first family in Section~\ref{sec:firstfamily} and the
other cores in Section~\ref{sec:maxcover}. In
Section~\ref{sec:comparisons} we deduce the property of large exterior
neighborhoods, and in Section~\ref{sec:padgraph} we construct
\(\mathcal G\) and prove Theorem~\ref{prop:pieces}.

\subsection{The first family}\label{sec:firstfamily}

We first find disjoint ordinary cores that are nearly complete in the
underlying simple graph \(G^s\) of \(G\). They form the family
\(\mathcal A\) of tight ordinary cores in
Theorem~\ref{prop:pieces}(3).

\Needspace{5\baselineskip}
\begin{lemma}\label{fd:first}
Suppose that \(40\sqrt\beta<\lambda\), where \(\lambda=\alpha/4\). There is a disjoint family \(\mathcal A\)
of ordinary cores in \(G\) such that, for every \(S\in\mathcal A\),
\[
 |m_S-\Delta|\le 100\sqrt\beta\,\Delta,\qquad \beta_S\le 100\sqrt\beta,\qquad
 \max_{x\in S}(\Delta-d_{G^s[S]}(x))\le \alpha\Delta .
\]
Every vertex outside \(S\) has at most \((1-\lambda)\Delta\)
neighbors in \(S\). Every set \(U\) of at most \(\Delta\) vertices
outside the family satisfies
\(2e_{G^s}(U)\le(1-50\beta)\Delta|U|\).
\end{lemma}
\begin{proof}
Choose a maximal family of pairwise disjoint nonempty sets \(X\)
with \(|X|\le\Delta\) and \(\delta(G^s[X])\ge(1-20\sqrt\beta)\Delta\).
For each \(X\), add all vertices outside the family having at least
\((1-2\lambda)\Delta\) neighbors in \(X\). A vertex cannot qualify
for two sets since \(2(1-2\lambda)>1\). Every added vertex accounts
for at least \((1-2\lambda)\Delta\) edges of \(\partial_{G^s}(X)\).
Since
\[
 |\partial_{G^s}(X)|\le\sum_{x\in X}\bigl(\Delta-d_{G^s[X]}(x)\bigr)
 \le20\sqrt\beta\,\Delta^2,
\]
we add at most \(20\sqrt\beta\,\Delta/(1-2\lambda)\) vertices to \(X\).
Each new deficit is at most \(2\lambda \Delta\), and the original deficits
can only decrease. Each original set has more than
\((1-20\sqrt\beta)\Delta\) vertices. For each enlarged set \(S\) and each \(x\in S\),
\(\Delta-d_{G[S]}(x)\le \Delta-d_{G^s[S]}(x)\), since we retain every edge
of \(G[S]\). This gives the three bounds. A vertex
of another original set has at most \(20\sqrt\beta\,\Delta\) neighbors
outside its own set. Any other vertex still outside the enlarged
set had fewer than \((1-2\lambda)\Delta\) neighbors in the original
one. The number added is below \(\lambda \Delta\), proving the neighborhood
bound in all cases.

Suppose a set \(U\) outside the enlarged family violates the last
inequality. Since \(2e_{G^s}(U)\le|U|(|U|-1)\), we have
\(|U|>(1-50\beta)\Delta\). For \(x\in U\) let
\(b_x=\Delta-d_{G^s[U]}(x)\). Then
\(\sum_{x\in U}b_x<50\beta\Delta|U|\le50\beta\Delta^2\).
Delete simultaneously the vertices with \(b_x>\sqrt{50\beta}\,\Delta\).
There are fewer than \(\sqrt{50\beta}\,\Delta\) of them, and each
remaining vertex loses at most this many neighbors. The remaining
set is nonempty and has minimum degree greater than
\((1-2\sqrt{50\beta})\Delta\) in \(G^s\), contrary to maximality.
\end{proof}

\subsection{Maximizing the number of vertices covered by the cores}\label{sec:maxcover}

Recall the constants \(N_0\), \(\gamma_0\), \(N\) and the integer
\(n\) of Section~\ref{sec:constants}; in particular \(n>10/\gamma_0\). Outside \(\mathcal A\) admit cores
in \(G\) of total size at most \(N\Delta\) each and retained minimum
degree at least \((1-1/n)\Delta\). Count the missing unordered pairs
in an ordinary core and the missing opposite pairs in a bipartite core.
Here and below a missing pair has no retained edge between its ends.
\begin{itemize}
\item Suppose \(m\le(1+\rho)\Delta\) and there are at most \(\rho \Delta^2\)
missing pairs. Admit the core, calling it \defn{tight} if
\(m\ge(1-\rho)\Delta\) and \defn{small} otherwise.
\item In every other case require a \defn{type} \(j\ge3\). This is an
integer such that the minimum retained degree is at least
\((1-\alpha_j)\Delta\) and, for some odd \(\ell\) with \(3\le\ell\le j\),
there are at least \(m^{\ell-1}/j\) retained walks of length \(\ell\) between every ordered pair of
vertices in an ordinary core, including equal ends, or between
every pair in opposite partite sets in a bipartite core. If several
values of \(j\) work, choose one of them.
\end{itemize}
The cores of \(\mathcal A\) are also called tight, with their
own bounds from Lemma~\ref{fd:first}. We retain the designation of each core and its parts when we
enlarge it.

\Needspace{5\baselineskip}
\begin{lemma}\label{fd:cover}
Let \(t\ge2\) be an integer, and let \(G\) be a
\(\Delta\)-regular multigraph of maximum multiplicity at most \(t\).
There is an integer \(j_{\max}\), depending only on \(t\), \(N\), \(n\) and the
constants \(\alpha_j\), for which the
following construction gives both density gaps below.
Choose a disjoint family of maximum total size among the admitted
cores, restricting the types \(j\) to \(3\le j\le j_{\max}\) and
keeping \(\mathcal A\) separate.

Absorb a still available vertex if it has at least
\((1-2\lambda)\Delta\) distinct neighbors in a newly chosen tight part
or at least \((1-2\theta_1)\Delta\) edges to a small part. Test the original
parts simultaneously. Add the vertex to the ordinary core or, at a
bipartite core, to the opposite partite set. Write \(V_{\rm ext}\) for the vertices left
outside all cores, the exterior.

There is a constant \(0<\beta_1\le1/2\) such that
\(2e_G(U)\le(1-\beta_1)\Delta|U|\) for every nonempty
\(U\subseteq V(G)\) of size at most \(N\Delta\) of either
of the following forms.
\begin{enumerate}
\item A subset of \(V_{\rm ext}\).
\item A union of whole cores outside \(\mathcal A\) after absorption and
at least \(\gamma_0\Delta/4\) vertices of \(V_{\rm ext}\), with no others.
\end{enumerate}
\end{lemma}

We need sets of the second form in Section~\ref{sec:walks}, where we
remove the auxiliary vertices of the bipartite cores. A small set
could then include a whole bipartite core with few edges leaving it.
The bound for sets of the second form controls such sets when they
also contain many exterior vertices.

\begin{proof}
We prove the covering assertion first. We use the double cover
argument of Chen, Folz and Shan~\cite[proof of Lemma~3.1]{overfull}.
Their bound on the order of the graph need not hold here. We
count large parts on the scale of \(\Delta\) and allow their number
to depend on \(N\).

\stephead{1}{a partition of the double cover}
Set \(i_{\max}=16tN\) and \(\delta_0=10^{-3}\). For
\(0\le i<i_{\max}\) let \(a_i=\delta_i/(200N)\), let \(\ell_i\) be the least odd
integer greater than \(N/a_i+2\), let \(j_i=\max\{\ell_i,\lceil(N/a_i)^{\ell_i-1}\rceil\}\), and choose
\[
 0<\sqrt{\delta_{i+1}}<
 \frac{1}{2(t+1)}\min\{1/n,\alpha_{j_i},a_i\}.
\]
Take \(j_{\max}=\max_{i<i_{\max}} j_i\).

Let \(H\) be induced by a nonempty set outside \(\mathcal A\) of
size at most \(N\Delta\) and average degree at least
\((1-\delta_{i_{\max}}/(2N))\Delta\). In the bipartite double cover \(D\)
of \(H\), each edge \(xy\) gives the two edges \(x^+y^-\) and
\(y^+x^-\). For \(X\subseteq V(D)\) let \(\overline X\) be obtained from \(X\) by
exchanging the signs of all its vertices. Use partitions
\(\mathcal V\) of \(V(D)\) such that \(\overline X\) is a part for every part \(X\).
Writing \(d_{\mathcal V}(x)\) for the degree within the part
containing \(x\), let
\[
 f(\mathcal V)=\sum_{x\in V(D)}(\Delta-d_{\mathcal V}(x)).
\]
The one-part partition has \(f(\mathcal V)\le\delta_{i_{\max}} \Delta^2\).

Let \(k_i\) be the maximum number of parts of size at least
\(\Delta/(8t)\) subject to \(f(\mathcal V)\le\delta_i \Delta^2\). Since
\(D\) has at most \(2N\Delta\) vertices, at most \(16tN\le i_{\max}\) parts have size at least
\(\Delta/(8t)\), and the one-part partition is allowed; hence \(i_{\max}\ge k_0\ge\cdots\ge k_{i_{\max}}\ge1\).
Choose \(i<i_{\max}\) with \(k_i=k_{i+1}\) and a partition attaining
\(k_{i+1}\). Every edge-cut within a part with both sides of
size at least \(\Delta/(4t)\) has size at least \(\delta_i \Delta^2/8\).
Indeed, refine by the division and its image under \(X\mapsto\overline X\).
If the part equals its own image, each side is split into at
most two sets, one of size at least \(\Delta/(8t)\). For two parts that are images of each other
we split both. Thus the count increases, while \(f\)
increases by at most four times the size of the edge-cut. A
smaller edge-cut would contradict the choice of \(k_i\).

\stephead{2}{counting walks}
Delete all vertices with \(d_{\mathcal V}(x)<\Delta-\sqrt{\delta_{i+1}}\Delta\).
At most \(\sqrt{\delta_{i+1}}\Delta\) vertices are deleted and the two copies of
each vertex are deleted together. In each remaining nonempty
part the minimum degree is at least \((1-(t+1)\sqrt{\delta_{i+1}})\Delta\) by the
multiplicity bound, and every edge-cut as above still has at
least \(\delta_i \Delta^2/16\) edges, since the deletion costs at
most \(\sqrt{\delta_{i+1}}\Delta^2\).

Let \(D'\) be the subgraph induced by one such part, with
partite sets \(A,B\). For \(X\subseteq A\) let \(Y\) consist
of the vertices of \(B\) sending at least
\(a_i \Delta\) edges to \(X\). If \(|X|,|A\setminus X|\ge \Delta/(4t)\),
the edge-cut of \(X\cup Y\) within the part satisfies
\[
 \delta_i \Delta^2/16\le
 \sum_{y\in Y}d_{D'}(y)-\sum_{x\in X}d_{D'}(x)+2e(D'[X,B\setminus Y])
 \le \Delta(|Y|-|X|)+((t+1)\sqrt{\delta_{i+1}}+2a_i)N\Delta^2 .
\]
Since \((t+1)\sqrt{\delta_{i+1}}<a_i\) and \(4Na_i=\delta_i/50\), this gives
\(|Y|\ge |X|+a_i \Delta\). If \(|A\setminus X|<\Delta/(4t)\), then
\(Y=B\) by the minimum degree and multiplicity bounds.

Start with the neighbors of any vertex, at least \(\Delta/(4t)\) in
number, and repeat this operation, alternating the sides.
Each side has at most \(N\Delta\) vertices, so by step \(\ell_i\)
we have the whole opposite side, counting the initial neighborhood
as step one. Each vertex reached at step \(h\) has at least
\((a_i \Delta)^{h-1}\) walks of length \(h\) from the start,
by appending the last edge.

A part equal to its own image projects to an ordinary core. For
two parts that are images of each other take the positive and negative copies of
one part as the two partite sets of a bipartite core. These
project to disjoint sets, since the other copy of each vertex
belongs to the other part. Walks lift uniquely from a specified
initial copy, also for equal ends in an ordinary core. Thus
each core has at least \(m^{\ell_i-1}/j_i\) walks between the
required ends and retained minimum degree at least
\((1-(t+1)\sqrt{\delta_{i+1}})\Delta\). It is tight, small or admitted with type \(j_i\).
Fewer than \(\Delta/n\) vertices of \(H\) remain uncovered.

\stephead{3}{using maximality}
Choose \(0<\beta_1<\min\{1/2,\delta_{i_{\max}}/(2N)\}\). Since the tested parts
are disjoint before absorption, the degree bound ensures that no
vertex qualifies for two parts. We verify both assertions using
maximality of the family \emph{before} absorption.

Suppose \(U\) violates (1). Since
\(2e_G(U)\le t|U|(|U|-1)\), we have
\(|U|>(1-\beta_1)\Delta/t>\Delta/n\).
By Steps~1 and~2 we can cover all but fewer than \(\Delta/n\)
vertices of \(U\) by admitted cores. They are disjoint from the
original family, contradicting maximality.

Suppose \(U\) violates (2). Remove the original cores whose
enlargements occur in \(U\), and apply Steps~1 and~2 to \(G[U]\).
The new cores are disjoint from the original cores we kept.
The cores removed covered at most \(|U|-\gamma_0\Delta/4\)
vertices, and the new ones cover more than \(|U|-\Delta/n\).
Since \(1/n<\gamma_0/10\), this again increases the total size.
\end{proof}

For Theorem~\ref{thm:two} we use Lemma~\ref{fd:cover} with \(t=2\).
We record the resulting bounds, including the walk estimates
after absorption. Each original part outside \(\mathcal A\)
has at most \(N\Delta\) vertices, each with at most \(\Delta/n\) boundary edges, so it
had at most \(N\Delta^2/n\) boundary incidences. Every absorbed vertex sends at least
\(\Delta/2\) of these edges to the part, so each part gains at most \(2N\Delta/n\)
vertices. Every outside vertex gains at most twice
this many edges into a part. The added vertices have boundary degree
at most \(2\lambda \Delta\) or \(2\theta_1 \Delta\), respectively. Since
\(n\ge4N/\theta_1\), \(\theta_1<\rho/100\) and \(\rho<\lambda/100\), we obtain the following.
\begin{enumerate}
\item Every tight part has maximum boundary degree at most \(\alpha\Delta\)
and every exterior vertex sees at most \((1-\lambda)\Delta\) of its
vertices. Outside \(\mathcal A\) the size of each tight part
differs from \(\Delta\) by at most \(2\rho \Delta\).
\item A small part has size between \(0.49\Delta\) and
\((1-\rho/2)\Delta\), and maximum boundary degree at most \(2\theta_1 \Delta\).
Every exterior vertex sends at most \((1-\theta_1)\Delta\) edges to it.
\item All parts outside \(\mathcal A\) have size at most \((N+2)\Delta\)
and \(\beta_S\le\eta\), where \(\eta=3N/n\): the original
boundary incidences number at most \(N\Delta^2/n\), and the at most \(2N\Delta/n\)
added vertices bring at most \(\Delta\) each.
In particular \(|s|\le\eta \Delta\) by \eqref{fd:balance}. Before absorption
the same count gives \(|s|\le N\Delta/n\), so a tight part has size within
\(\rho\Delta+3N\Delta/n\le2\rho\Delta\) of \(\Delta\). The lower bound for small
parts follows from multiplicity two and the retained minimum degree \((1-1/n)\Delta\).
\end{enumerate}

At any tight or small core outside \(\mathcal A\), let \(x,y\)
be a required pair of ends as in Theorem~\ref{thm:lists}. Both retained
neighborhoods have size at least \((1-\alpha)\Delta/2\). Among ordered pairs
from these two sets we lose at most \(\Delta\) diagonal pairs and at
most \(2\rho \Delta^2+4N\Delta^2/n\) pairs with no middle edge: at most
\(2\rho\Delta^2\) ordered missing pairs of the admitted core, and at most
\(2\cdot(2N\Delta/n)\cdot\Delta\) pairs containing an added vertex. We get at least
\[
  (1-\alpha)^2\Delta^2/4-\Delta-2\rho \Delta^2-4N\Delta^2/n\ \ge\ 0.2\Delta^2\ \ge\ m^2/10
\]
walks of length three. For \(S\in\mathcal A\) both neighborhood
sizes are at least \((1-\alpha)\Delta\) in the underlying simple graph, and each
neighbor of \(x\) is nonadjacent to at most \((100\sqrt\beta+\alpha)\Delta\) vertices of \(S\),
including itself. This gives the same walk bound. We shall apply
Theorem~\ref{thm:lists} with these bounds and with the type bounds
on the cores of type \(j\).

\subsection{Neighborhoods of exterior vertices}\label{sec:comparisons}

Recall the weights \(\omega_S(x)\) and the graph \(J\) of
Section~\ref{sec:pieces}. The bounds just proved give
\[
 \sum_S \omega_S(x)\le 1,\qquad
 \sum_{x\in V_{\rm ext}} \omega_S(x)\le \beta_S\Delta\le 100\sqrt\beta\,\Delta .
\]
For tight parts we also have \(\omega_S(x)\le1-\lambda\).

\Needspace{5\baselineskip}
\begin{lemma}\label{lem:holes}
The maximum degree of \(J\) is at most \(\Delta\). Every neighborhood
of size at least \((1-\beta/100)\Delta\) contains at least
\(\beta \Delta^2/4\) ordered pairs of distinct nonadjacent vertices
in \(J\).
\end{lemma}
\begin{proof}
If \(\omega_S(x)>\lambda_0\) for some \(S\), then
\(|N_G(x)\cap V_{\rm ext}|\le(1-\lambda_0)\Delta\). There are fewer
than \(1/\lambda_0\) such parts \(S\), and each has at most \(100\sqrt\beta\,\Delta/\lambda_0\)
vertices \(y\in V_{\rm ext}\) with \(\omega_S(y)>\lambda_0\). Hence we add
at most \(100\sqrt\beta\,\lambda_0^{-2}\Delta<\lambda_0 \Delta/100\) edges at \(x\), since \(100\sqrt\beta<\lambda_0^3/100\).
No other vertex gains a neighbor. Thus \(d_J(x)\le \Delta\) for all
\(x\), and if \(d_J(x)\ge(1-\beta/100)\Delta\), then
\(U=N_J(x)=N_G(x)\cap V_{\rm ext}\). By Lemma~\ref{fd:first} the number
of ordered pairs of distinct nonneighbors there before adding edges is
\[
 |U|(|U|-1)-2e_{G^s}(U)
   \ge |U|\bigl(|U|-1-(1-50\beta)\Delta\bigr)\ge\beta \Delta^2/2.
\]
Fix \(y\in U\). If \(y\) gains a neighbor when we form \(J\),
it has at most \((1-\lambda_0)\Delta\) exterior neighbors in \(G\).
Thus at least \(|U|-1-(1-\lambda_0)\Delta\ge\lambda_0\Delta/2\)
vertices of \(U\setminus\{y\}\) were nonadjacent to \(y\) in \(G\).
Fewer than \(\lambda_0\Delta/100\) of these become neighbors in \(J\).
Hence at least half of the
ordered pairs counted above with any given first vertex \(y\) remain nonadjacent in \(J\).
\end{proof}

\subsection{A regular graph for choosing the matchings}\label{sec:padgraph}

Recall that the long side of each padding graph has
\(n_{\rm pad}=1000N\Delta\) vertices. We first show how to add
the virtual edges while controlling the number spanned by a small
set of vertices.

\Needspace{5\baselineskip}
\begin{lemma}\label{fd:pad}
Let \(X\) be a set of \(n_{\rm pad}\) vertices with prescribed nonnegative
integer degrees \(h_x\le10^{-4}\Delta+1\) satisfying
\(\sum_{x\in X}h_x=k\Delta\) for an integer \(k\). Let \(Y\) be a
disjoint set of \(n_{\rm pad}-k\) vertices. There is a simple bipartite
graph \(H\) with partite sets \(X,Y\) such that
\(d_H(x)=\Delta-h_x\) for \(x\in X\), \(d_H(y)=\Delta\) for \(y\in Y\)
and \(2e_H(U)<0.05\Delta|U|\) whenever \(1\le |U|\le N\Delta\).
\end{lemma}
\begin{proof}
Since \(k\le n_{\rm pad}(10^{-4}\Delta+1)/\Delta\), we have \(|Y|=n_{\rm pad}-k\ge900N\Delta\).
Independently at each \(x\in X\) choose \(\Delta-h_x\) distinct
uniform neighbors in \(Y\). The degree of \(y\in Y\) is a sum of independent
indicators with mean \(\sum_x(\Delta-h_x)/|Y|=\Delta\). By the Chernoff bound with
\(t=\Delta^{2/3}\), it differs from \(\Delta\) by more than \(\Delta^{2/3}\) with probability at
most \(2\exp(-\Delta^{4/3}/(2\Delta+2\Delta^{2/3}))\le2\exp(-\Delta^{1/3}/4)\). Hence all degrees in
\(Y\) are within \(\Delta^{2/3}\) of \(\Delta\) with probability at least
\(1-2n_{\rm pad}\mathrm e^{-\Delta^{1/3}/4}>1/2\) for large \(\Delta\).

For \(A\subseteq X\) and \(B\subseteq Y\) with \(1\le t=|A|+|B|\le N\Delta\), set
\(a=\lceil0.01\Delta t\rceil\). The vertices of \(A\) make at most \(\Delta t\) choices,
and any \(a\) specified choices all land in \(B\) with probability at most
\((|B|/|Y|)^a\le(1/900)^a\), since the choices at one vertex are made without
replacement and those at different vertices are independent. Hence
\[
  \Pr\bigl(e_H(A,B)\ge a\bigr)\le\binom{\Delta t}{a}\Bigl(\frac1{900}\Bigr)^a
  \le\Bigl(\frac{100\mathrm e}{900}\Bigr)^a\le \mathrm e^{-0.011\Delta t}.
\]
There are at most \((2n_{\rm pad})^t\) pairs \((A,B)\) with \(|A|+|B|=t\), so the probability
that some pair fails is at most
\(\sum_{t\ge1}(2n_{\rm pad}\mathrm e^{-0.011\Delta})^t\le4n_{\rm pad}\mathrm e^{-0.011\Delta}<1/2\) for large \(\Delta\).
Fix a graph satisfying both estimates; every \(U\) as in the lemma then spans
fewer than \(0.01\Delta|U|\) edges.

Since \(\sum_{y\in Y}d_H(y)=\Delta|Y|\), if a vertex \(y\in Y\)
has degree greater than \(\Delta\), some \(y'\in Y\) has degree less
than \(\Delta\). Choose \(x\in N_H(y)\setminus N_H(y')\) and replace
\(xy\) by \(xy'\). Repeat until each vertex of \(Y\) has degree \(\Delta\). Each replacement preserves simplicity and all degrees in \(X\),
and decreases the sum of the positive excesses over \(\Delta\) by one.
At most \(\Delta^{2/3}\) edges are added at any vertex of \(Y\), so
\(2e_H(U)<0.02\Delta|U|+2\Delta^{2/3}|U|<0.05\Delta|U|\) for large \(\Delta\).
\end{proof}

Set aside all retained edges. For each part \(S\), add \(n_{\rm pad}-m_S\)
new vertices to \(S\) to form the long side \(X_S\) of a padding graph
\(Q_S\). Its short side \(Z_S\) has \(n_{\rm pad}-k_S\) new vertices,
where \(k_S\) is chosen below. Thus \(V(Q_S)=X_S\cup Z_S\). All \(\Delta(n_{\rm pad}-k_S)\) incidences on \(Z_S\)
will be virtual, so we need the same number of virtual incidences on
\(X_S\). Of the \(\Delta n_{\rm pad}\) incidences required there,
\(\beta_S\Delta^2\) are already on boundary edges. We therefore need
\(\Delta k_S-\beta_S\Delta^2\) further nonvirtual incidences on \(X_S\).
Place them at distinct new vertices of \(X_S\).
\begin{itemize}
\item For an ordinary core choose the least integer \(k_S\ge \beta_S\Delta\)
making this count even. For even \(\Delta\) it is already even, since
\(\beta_S\Delta^2=\Delta m_S-2e_G(S)\). Pair the fewer than \(2\Delta\) extra
incidences by edges of \(M_{\rm aux}\) within \(X_S\).
\item At a bipartite core take \(k_S=\lceil \beta_S\Delta\rceil\) on each partite set.
The two counts agree by \eqref{fd:balance}. Join the indicated
vertices in one padding graph to those in the other by edges of \(M_{\rm aux}\).
\end{itemize}
In either case \(\beta_S\Delta\le k_S<\beta_S\Delta+2\). We have \(n_{\rm pad}-m_S>2\Delta\)
vertices outside \(S\), and every long-side degree so far is at most
\(10^{-4}\Delta+1\) by the boundary degree bounds.
Apply Lemma~\ref{fd:pad} to the padding graphs separately. Each has order
at most
\(2001N\Delta\) and minimum virtual degree at least \(0.9\Delta\).
The only added edges are the virtual edges and those of \(M_{\rm aux}\).

This completes the construction of \(\mathcal G\). Every new
pair of adjacent vertices is joined by just one edge, so
\(\mu(\mathcal G)\le2\). It remains to prove the density bound.

\Needspace{5\baselineskip}
\begin{lemma}\label{fd:host}
With \(\beta_1\) as in Lemma~\ref{fd:cover},
\(2e_{\mathcal G}(U)\le(1-\beta_1)\Delta|U|\) whenever \(|U|\le N\Delta\).
\end{lemma}
\begin{proof}
Write \(X=U\cap V_{\rm ext}\) and \(Y=U\setminus X\).
The construction of the padding graphs bounds twice the number of virtual edges
in \(U\) by \(0.05\Delta|Y|\). Each vertex of \(Y\) is incident with at
most \(10^{-4}\Delta+1\) other edges. By Lemma~\ref{fd:cover},
\[
 2e_{\mathcal G}(U)\le(1-\beta_1)\Delta|X|
       +\bigl(0.05\Delta+2(10^{-4}\Delta+1)\bigr)|Y|.
\]
Since \(\beta_1\le1/2\), the coefficient of \(|Y|\) is at most \(0.06\Delta\le(1-\beta_1)\Delta\) for \(\Delta\ge10^3\).
\end{proof}

\begin{proof}[Proof of Theorem~\ref{prop:pieces}]
Take the family \(\mathcal A\) of Lemma~\ref{fd:first} and
complete it by Lemma~\ref{fd:cover}. The bounds after absorption
give (1)--(3), including the walk counts. Lemma~\ref{lem:holes}
gives (4). The construction using Lemma~\ref{fd:pad} and the
bound of Lemma~\ref{fd:host} give (5).
\end{proof}

\section{Preparing the early color classes}\label{sec:stages}

We prove Theorem~\ref{prop:stages}. We choose the early matchings in
stages. At each stage we use a probability distribution on matchings
under which every vertex has the same probability of being missed.
The difficulty in repeating this step is that the matchings could
exhaust an edge-cut, destroying the density gap of
Lemma~\ref{fd:host}. We therefore also arrange uniform \emph{edge}
probabilities. To realize their effect simultaneously on all small
sets we control the inner products of pairs of adjacency rows.

All matchings in this section are first chosen in the auxiliary
graph \(\mathcal G\) of Section~\ref{sec:extract} or in copies of it.
Recall that \(V\) excludes both padding graphs of every bipartite core.
Recall also that \(N\ge8/\gamma_1\) and that \(N\) and \(\gamma_1\) are fixed before \(n\) and \(\Delta\).
Let
\(n_0=N\Delta\). A \(k\)-regular graph \(H\) has
\defn{gap} \(b\) if \(2e_H(U)\le(1-b)k|U|\) whenever
\(U\subseteq V(H)\) and \(|U|\le n_0\). Equivalently, each such
\(U\) satisfies \(|\partial_H(U)|\ge bk|U|\).

Section~\ref{sec:uniform} gives the two tools used at each stage. In
Section~\ref{sec:evenfactor} we pass to a regular multigraph of even
degree and split off the reserved factor. Section~\ref{sec:protect}
protects boundary edges of the undersized ordinary cores.
Sections~\ref{sec:onestage} and~\ref{sec:restore} carry out one stage
and restore regularity before the next one. In
Section~\ref{sec:stagesproof} we restrict to one copy of the
construction and prove Theorem~\ref{prop:stages}.

\Needspace{9\baselineskip}
\subsection{Uniform probabilities and local rounding}\label{sec:uniform}

Each stage uses two tools. The first is a distribution on matchings of a regular multigraph that gives every
edge the same probability. The second chooses one matching from each of several such distributions so that the number
of chosen matchings missing the vertices of every tested set stays close to its mean. The distribution comes from the
following theorem of Edmonds on the matching polytope.

\Needspace{5\baselineskip}
\begin{lemma}[Edmonds~{\cite{edmonds}}]\label{lem:edmonds}
Let \(H\) be a multigraph with nonnegative edge weights. If the
weights sum to at most one at each vertex and to at most
\((|X|-1)/2\) on the edges of \(H[X]\) for every odd set \(X\),
then there is a distribution on matchings of \(H\) in which each
edge is chosen with probability equal to its weight.
\end{lemma}

To see why the theorem applies to multigraphs, write \(\omega_e\) for the weight of an edge \(e\) and give \(xy\in E(H^s)\)
weight \(\omega_{xy}=\sum_{e\in E_H(x,y)}\omega_e\). This preserves the
weight at each vertex and the weight inside each odd set. Whenever
\(xy\) is chosen, select \(e\in E_H(x,y)\) with conditional
probability \(\omega_e/\omega_{xy}\). Pairs of weight zero are never chosen.
Thus \(e\) belongs to the resulting matching with probability \(\omega_e\).

\Needspace{5\baselineskip}
\begin{lemma}\label{st:uniform}
A finite loopless \(k\)-regular multigraph \(H\) of multiplicity
at most two and gap \(b>0\), with \(k\ge2/b+2\), admits a
distribution on matchings giving each edge
probability \((1-1/n_0)/k\) and each vertex miss probability \(1/n_0\).
\end{lemma}
\begin{proof}
Let \(X\subseteq V(H)\) with \(1\le t=|X|\le n_0\).
If \(t\ge1/b\), the gap gives \(|\partial_H(X)|\ge bkt\ge k\).
If \(t<1/b\), at most two edges join each pair in \(X\), so
\[
 |\partial_H(X)|=kt-2e_H(X)\ge kt-2t(t-1)
 =k+(t-1)(k-2t)\ge k.
\]
Give every edge weight \(a=(1-1/n_0)/k\).
For an odd set \(X\) of size \(t\le n_0\),
\(2a e_H(X)\le ak(t-1)\le t-1\). If \(t>n_0\), then
\(2a e_H(X)\le t(1-1/n_0)\le t-1\). Since the weights sum to
\(1-1/n_0\) at each vertex, Lemma~\ref{lem:edmonds} gives the required
distribution.
\end{proof}

We next choose one matching from each of several distributions.
We need to control the number of edges chosen inside every set
of at most \(n_0\) vertices. There may be too many such sets
to consider separately. Instead we estimate inner products of
rows of a matrix indexed by the vertices. Only pairs of vertices
at distance at most two will enter the estimates.

\Needspace{5\baselineskip}
\begin{lemma}\label{st:round}
Let \(H\) be a finite loopless multigraph with \(\Delta(H)\le\Delta\)
and \(\mu(H)\le2\). Let \(H_1,\ldots,H_{q'}\) be edge-disjoint
spanning subgraphs of \(H\), where \(1\le q'\le\Delta\).
For each \(j\in[q']\), suppose a distribution on matchings of
\(H_j\) misses each vertex with probability \(1/n_0\). For
\(e\in E(H_j)\), let \(p_e\) be the probability that the matching
of \(H_j\) contains \(e\). Let \(p_e=0\) for the remaining edges \(e\) of \(H\).
Let a family of tests \(A\subseteq V(H)\), each of at most \(n_{\rm pad}\) vertices,
with polynomial incidence be given. If \(\Delta\) is large, then we can choose one
matching in each \(H_j\) so that their union \(L'\) and the
number \(h_x\) of chosen matchings missing each \(x\) satisfy
\[
 \begin{aligned}
 \Bigl|\sum_{x\in A}h_x-q'|A|/n_0\Bigr|&\le17\Delta^{3/4}
                                      &&\text{for every test }A,\\
 \Bigl|e_{L'}(U)-\sum_{e\in E(H[U])}p_e\Bigr|&\le7\sqrt N\,\Delta^{7/8}|U|
                                      &&(|U|\le n_0).
 \end{aligned}
\]
\end{lemma}
\begin{proof}
We include every singleton as a test. For each \(H_j\),
approximate its distribution by a list of matchings of a common length
\(k\), a power of two, taken with equal weights, so that every edge
probability and every miss probability changes by at most \(\Delta^{-4}\).
This is possible because \(H\) is finite: if the distribution gives
positive probability to \(n'\) matchings, list each matching
\(\lfloor kp\rfloor\) or \(\lceil kp\rceil\) times, where \(p\) is its probability, so
that the list has length \(k\). Every probability then changes by at most
\(n'/k\le\Delta^{-4}\) for large \(k\). We halve the length of all lists repeatedly until
\(k=1\), keeping both estimates for the averages over the lists.

\emph{One halving.} Pair the entries of each list. To merge a pair
\(M_1,M_2\) into one matching, keep the edges in \(M_1\cap M_2\), and on
each component of the symmetric difference, which is an alternating path or
an even cycle, possibly of length two, keep the edges of \(M_1\) or those of \(M_2\) according to
an independent fair sign. In expectation the merged list has the same
average edge and miss probabilities as the old one: an edge in both matchings
is kept, an edge in exactly one of them is kept with
probability \(1/2\), and a vertex missed by exactly one of them is an end of a path component and
is missed with probability \(1/2\). Before choosing the
signs, we cut long components so that each sign affects few tests. On
each component of length at least \((\Delta k)^6\), group consecutive
edges into intervals of lengths between \((\Delta k)^6\) and \(2(\Delta k)^6\), and
delete one uniformly random edge of each interval, independently, from the
matching of the pair that contains it; its two ends become missed in that
matching. The resulting components have length at most \(4(\Delta k)^6\). A test has at most
\(n_{\rm pad}\) vertices, so it meets at most \(n_{\rm pad}\Delta k\) edge occurrences in all
lists. Each of them is deleted with probability at most \((\Delta k)^{-6}\),
and deletions in different intervals are independent. Hence the
number of deletions at the test is a sum of independent indicators
with mean at most \(n_{\rm pad}(\Delta k)^{-5}\le(\Delta k)^{-3}\), and it exceeds
\(\log^2(\Delta k)\) with probability at most
\((\Delta k)^{-3\log^2(\Delta k)}\), since such a sum with mean \(m\) is
at least \(\ell\) with probability at most \(m^\ell/\ell!\). Tests and intervals have polynomial
incidence in \(\Delta k\), so Lemma~\ref{lem:lll} gives deletions satisfying
these bounds at every test.

\emph{Misses.} Let \(t\) be the number of misses at vertices of a test
\(A\) in all lists after the deletions. After merging, the expected
number is \(t/2\). Only signs of components with a missed end in \(A\)
matter, so at most \(t\) signs matter, and each changes the count by at
most two. We allow a deviation of \((\Delta k)^{3/4}\). Each deletion at \(A\)
creates at most two misses in \(A\). Dividing by the list length
\(k/2\) after merging, the deviation and the deletions change the
average number of misses in \(A\) by at most
\(\bigl(2(\Delta k)^{3/4}+2\log^2(\Delta k)\bigr)/k\le3\Delta^{3/4}k^{-1/4}\)
at this halving, for large \(\Delta\). Since
\(\sum_{i\ge1}2^{-i/4}<5.3\), the total change over all halvings is at
most \(16\Delta^{3/4}\). The initial approximation changes the average by
at most \(q'|A|\Delta^{-4}\le1\). Hence the average stays within
\(17\Delta^{3/4}\) of \(q'|A|/n_0\le\Delta n_{\rm pad}/n_0\le1000.1\Delta\). By induction on the number of
halvings, \(t\le1001\Delta k\) at every halving, and the bounded differences
inequality bounds the failure probability by
\(2\exp\bigl(-(\Delta k)^{3/2}/(2t)\bigr)\le2\exp\bigl(-\sqrt{\Delta k}/2002\bigr)\).

\emph{Edges inside small sets.} Let \(\mathsf B\) be the change caused
by the signs at one halving in the sum, over the \(H_j\), of the
average adjacency matrices of their lists; an entry of an adjacency matrix counts
the parallel edges. A pair \(M_1,M_2\) contributes
\(\mathsf B_D=(1/k)\sum_Ds_D(\mathsf M_1^D-\mathsf M_2^D)\), where \(D\) runs over the
components of the symmetric difference, \(s_D\) is the sign of \(D\), and \(\mathsf M_i^D\) is
the adjacency matrix of \(M_i\cap E(D)\). Thus \(\mathsf B\) is the sum of
independent, centered, symmetric contributions, one for each of the at most \(\Delta k/2\)
merged pairs. Each row of a contribution has absolute sum at most \(2/k\), and every
entry of \(\mathsf B\) has absolute value at most two, since the \(H_j\) are
edge-disjoint and \(\mu(H)\le2\). By independence and centering,
\[
 \sum_y|\mathbb E\,\mathsf B^2(x,y)|
 \le\frac{\Delta k}{2}\cdot\frac{4}{k^2}=\frac{2\Delta}{k}
\]
for every \(x\). Changing all signs of one pair changes each row of \(\mathsf B\) by
at most \(4/k\) in absolute sum, and so changes the inner product
\(\mathsf B^2(x,y)\) of two rows by at most \(2\cdot2\cdot4/k=16/k\), even when \(x=y\). Only the at most \(\Delta k\)
pairs meeting \(x\) or \(y\) affect \(\mathsf B^2(x,y)\). By the bounded differences
inequality, \(\mathsf B^2(x,y)\) deviates from its
mean by more than \(\Delta^{3/4}k^{-1/4}\) with probability at most
\(2\exp\bigl(-2\Delta^{3/2}k^{-1/2}/(256\Delta/k)\bigr)=2\exp\bigl(-\sqrt{\Delta k}/128\bigr)\). It suffices to test pairs \(x,y\) at
distance at most two, including \(x=y\), since \(\mathsf B^2(x,y)=0\)
otherwise. Each sign affects polynomially many tests in \(\Delta k\), and
each test involves polynomially many signs, so Lemma~\ref{lem:lll}
gives signs satisfying all miss and inner-product bounds.

Now let \(|U|\le n_0\le N\Delta\). Summing the inner products
over \(x,y\in U\) gives
\[
 \|\mathsf B\mathbf 1_U\|_2^2=\sum_{x,y\in U}\mathsf B^2(x,y)\le|U|\bigl(2\Delta/k+N \Delta^{7/4}k^{-1/4}\bigr),
\]
and the Cauchy--Schwarz inequality gives
\[
 |\mathbf 1_U^{\mathsf T}\mathsf B\mathbf 1_U|\le\|\mathbf 1_U\|_2\|\mathsf B\mathbf 1_U\|_2
 \le\bigl(\sqrt{2\Delta/k}+\sqrt N\,\Delta^{7/8}k^{-1/8}\bigr)|U| .
\]
The quadratic form \(\mathbf 1_U^{\mathsf T}\mathsf B\mathbf 1_U\) is twice the
change of the average number of edges inside \(U\). Since
\(\sum_{i\ge1}2^{-i/2}<2.5\) and \(\sum_{i\ge1}2^{-i/8}<11.1\), summing over
\(k=2,4,8,\dots\) gives a total change of at most
\(\bigl(1.25\sqrt{2\Delta}+5.55\sqrt N\,\Delta^{7/8}\bigr)|U|\le6\sqrt N\,\Delta^{7/8}|U|\).
By the singleton tests, at most \(\log^2(\Delta k)\) deletions occur at
each vertex in a halving, so the deletions change the average count by
at most \(\sum_{i\ge1}2^{-i}\log^2(2^i\Delta)\,|U|\le3\log^2\Delta\,|U|\) in
total, and the initial approximation changes it by at most
\(\Delta^{-3}|U|\). At \(k=1\) each list consists of one matching, and
both estimates hold, since \(6\sqrt N\,\Delta^{7/8}+3\log^2\Delta+\Delta^{-3}\le7\sqrt N\,\Delta^{7/8}\)
for large \(\Delta\).
\end{proof}

\subsection{An even degree and the reserved factor}\label{sec:evenfactor}

The halving arguments of this section need a regular multigraph of even degree. We first obtain one from
\(\mathcal G\), and then split it into the reserved factor, whose edges are kept for alternating paths, and a working
factor, from which we choose the early matchings.

For even \(\Delta\) take \(\widehat G=\mathcal G\). For odd \(\Delta\) use
Lemmas~\ref{fd:host}, \ref{st:uniform} and~\ref{st:round} with just
one subgraph, \(\mathcal G\) itself. Test all original
neighborhoods \(N_{\mathcal G}(y)\) and the subsets of neighbors
joined to \(y\) by two edges. The set \(X\) missed by the matching
meets each of these sets in at most \(\Delta/n_0+17\Delta^{3/4}\le18\Delta^{3/4}\) vertices. Sample a set
\(Y\) independently at rate \(\Delta^{-1/8}\), requiring deviation at
most \(\Delta^{3/4}\) from the respective means on these sets and on
both sides of every padding graph. The Chernoff bound and Lemma~\ref{lem:lll} apply
by polynomial incidence. We claim that \(\mathcal G\) has a matching
from \(X\) into \(Y\setminus X\) covering \(X\). Consider only
distinct neighbors. Each \(x\in X\) has at least \(\Delta/2\) in
\(\mathcal G\), so we expect at least \(\Delta^{7/8}/2\) in \(Y\).
After allowing for the deviation and excluding \(X\), at least
\(\Delta^{7/8}/3\) remain. Each \(y\in Y\setminus X\) has at most
\(18\Delta^{3/4}\) neighbors in \(X\). For any \(S\subseteq X\),
counting adjacent pairs from \(S\) to \(Y\setminus X\) gives
\[
 |S|\Delta^{7/8}/3\le
 18\Delta^{3/4}\,|N_{\mathcal G}(S)\cap(Y\setminus X)|,
\]
so \(|N_{\mathcal G}(S)\cap(Y\setminus X)|\ge|S|\). Hall's theorem gives the matching.

Delete both matchings. Every degree is \(\Delta-1\) except for degree
\(\Delta-2\) at the used vertices of \(Y\setminus X\). Take two disjoint
copies of the resulting graph. For each vertex of degree \(\Delta-2\)
join its two copies by an edge. The resulting multigraph
\(\widehat G\) is \((\Delta-1)\)-regular. We call these edges and all
edges added later between different copies \defn{artificial edges}.
Restricting to one copy deletes at most one such edge at each vertex,
at most \(2\Delta^{7/8}\) such edges at the vertices of any original
neighborhood and at most \(2003N\Delta^{7/8}\) at the vertices of any padding graph.

\Needspace{5\baselineskip}
\begin{lemma}\label{fd:division}
Fix a positive integer \(a\). Let \(H\) be a finite loopless
\(d\)-regular multigraph of multiplicity at most two, with
\(\log^5\Delta\le d\le \Delta\) and \(4\mid d\), and
suppose that the incidences at each vertex are partitioned into at most
\(a\) classes. If \(\Delta\) is large, then \(H\) is the union
of two edge-disjoint \(d/2\)-regular spanning subgraphs \(H_1,H_2\)
such that, at every vertex, every class has at most one more or fewer
incidences in \(H_1\) than half its size, and
\[
 |e_{H_t}(U)-e_H(U)/2|\le 2d^{3/4}|U|\qquad(t\in\{1,2\},\ |U|\le n_0).
\]
\end{lemma}
\begin{proof}
Orient \(H\) along Euler tours of its components, and replace each
vertex \(v\) by an out-copy and an in-copy, each of degree \(d/2\).
Within each copy the class sizes sum to \(d/2\), which is even because
\(4\mid d\), so the classes of odd size can be paired. Move one incidence
between the two classes of each pair; now every class at every copy has
even size. Split each copy into one vertex for each of its classes.
The resulting multigraph \(H'\) is bipartite, between out-copies and
in-copies, and all its degrees are even. Any decomposition of \(H'\)
into cycles, possibly of length two, with the edges of each cycle assigned alternately to
\(H_1\) and \(H_2\), gives each vertex of \(H'\) equally many edges in
\(H_1\) and \(H_2\). When we identify the copies again, every vertex of \(H\)
has degree \(d/2\) in both subgraphs. At a copy, the incidences of a class
in \(H_1\) differ from half its size by at most \(1/2\), because the moves changed
its size by at most one. Adding the two copies, every class differs from half
its size by at most one.

We choose the cycle decomposition as follows. Let
\(\ell=\lceil2\log_2\Delta\rceil\). Call a cycle of length at most \(2\ell\)
\defn{short}; in particular two parallel edges form a short cycle. Remove short cycles
from \(H'\) one at a time until none remain, and on each removed cycle
choose independently with probability \(1/2\) which subgraph receives
its first edge. The remaining multigraph \(H_0\) is simple and has even degrees;
decompose it into cycles and alternate arbitrarily. Every nonempty
subgraph of \(H_0\) with at most \(2aN \Delta\) vertices has a vertex of degree
at most two: otherwise, since \(H_0\) has no cycle of length at most
\(2\ell\), the vertices within distance \(\ell\) of any vertex would contain
a tree with at least \(2^{\ell}>2aN\Delta\) vertices. Hence every subgraph of
\(H_0\) with \(n'\le2aN\Delta\) vertices has at most \(2n'\) edges, as one sees by
deleting a vertex of degree at most two repeatedly. The copies of a set
\(U\subseteq V(H)\) with \(|U|=t\le n_0\) number at most \(2at\le2aN\Delta\), so
\(H_0\) has at most \(4at\) edges inside them.

For every set \(U\) of vertices with \(H[U]\) connected and \(1\le|U|=t\le n_0\), let
\(\mathcal E_U\) be the event that the number of edges of short cycles inside
\(U\) assigned to \(H_1\) deviates from half the number of such edges
by more than \(d^{3/4}t\). A short cycle with \(j\ge1\) edges inside \(U\)
contributes \(h\) or \(j-h\) to this count, each with probability \(1/2\), where \(h\)
is the number of these edges at odd positions of the cycle. Hence changing the
choice on one cycle changes the count by at most \(j\). The numbers \(j\)
are at most \(2\ell\) and sum to at most \(e_H(U)\le dt/2\), so
their squares sum to at most \(\ell dt\). By the bounded differences inequality,
\(\Pr(\mathcal E_U)\le2\exp(-2\sqrt d\,t/\ell)\). Give \(\mathcal E_U\) the weight
\(\Delta^{-10t}\) in Lemma~\ref{lem:lll}. The event \(\mathcal E_U\) depends on at
most \(dt/2\) cycles, each meeting at most \(2\ell\) vertices, and there are
at most \(\Delta^{2(i-1)}\) connected sets of \(i\) vertices containing a given vertex,
as one sees by traversing a spanning tree twice. Hence the weights of
the events sharing a cycle with \(\mathcal E_U\) sum to at most
\[
 2\ell dt\sum_{i\ge1}\Delta^{2(i-1)}\Delta^{-10i}\le4\ell dt\Delta^{-10}\le t\Delta^{-8}.
\]
Every weight is at most \(1/2\), and \(1-s\ge\mathrm e^{-2s}\) for \(0\le s\le1/2\), so the
product in Lemma~\ref{lem:lll} is at least \(\exp(-2t\Delta^{-8})\).
Since \(d\ge\log^5\Delta\) and \(\ell\le3\log\Delta\) for large \(\Delta\),
we have
\(2\sqrt d\,t/\ell\ge\frac23t\log^{3/2}\Delta\ge10t\log\Delta+2t\Delta^{-8}+\log2\),
so that \(\Pr(\mathcal E_U)\le\Delta^{-10t}\exp(-2t\Delta^{-8})\). Hence with positive
probability no event \(\mathcal E_U\) occurs; fix such choices. For a connected set \(U\) with
\(|U|=t\le n_0\), the edges inside \(U\) are the edges of short cycles inside
\(U\) and at most \(4at\) edges of \(H_0\), which change \(e_{H_1}(U)-e_H(U)/2\) by at most \(2at\). Thus
\(|e_{H_1}(U)-e_H(U)/2|\le d^{3/4}t+2at\le2d^{3/4}t\), since
\(d^{3/4}\ge2a\) for large \(\Delta\). The same holds for \(H_2\),
because \(e_{H_2}(U)=e_H(U)-e_{H_1}(U)\). For an arbitrary set \(U\) with
\(|U|\le n_0\), summing over the components of \(H[U]\) gives the stated bound.
\end{proof}

Applying Lemma~\ref{fd:division} repeatedly to a \(2^jk\)-regular
multigraph \(H\), halving \(j\) times down to an even degree \(k\ge
\log^5\Delta\), every final factor \(H'\) satisfies
\begin{equation}\label{fd:many}
 \left|\frac{2e_{H'}(U)}k-\frac{2e_H(U)}{2^jk}\right|
 \le 8|U|\sum_{i=1}^j(2^ik)^{-1/4}
 \le43k^{-1/4}|U|\qquad(|U|\le n_0),
\end{equation}
since, by Lemma~\ref{fd:division}, halving a factor of degree \(2^ik\) changes the
normalized count by at most \((4/(2^ik))\cdot2(2^ik)^{3/4}|U|=8(2^ik)^{-1/4}|U|\), and
\(\sum_{i\ge1}2^{-i/4}<5.3\).
We can also trim any even regular degree to a smaller even degree
by discarding 2-factors. Orient Euler tours as above and decompose
the regular bipartite multigraph on outgoing and incoming copies into
perfect matchings by Hall's theorem. Each of these matchings projects to a 2-factor, since it gives every vertex one outgoing and one incoming edge.

For the next split we need the proportions on particular groups
of edges as well as on the graph as a whole. At every vertex mark
the class of original boundary edges leading to undersized ordinary cores.
At every exterior vertex also distinguish each small core receiving
at least \(\theta_1\gamma_1 \Delta/100\) edges from the vertex and, for such a
bipartite core, the two partite sets separately. At a core vertex distinguish
the boundary and virtual incidences. Use the common refinement of
these classes and their complements. Since at most \(100/(\theta_1\gamma_1)\) cores
reach the stated threshold at a vertex, there are at most
\(a=400/(\theta_1\gamma_1)+4\) classes at each vertex.

\Needspace{5\baselineskip}
\begin{lemma}\label{fd:split}
After trimming fewer than \(8/\gamma_1\) incidences at each vertex, we can partition
the remaining edges of \(\widehat G\) into two regular spanning
subgraphs of even degree. The \defn{reserved factor} \(\mathcal R_0\)
has degree \(d_0\) with \((\gamma_1/4)\Delta-3\le d_0\le(\gamma_1/4)\Delta\). We choose the early matchings
in the other factor, whose degree lies between \((1-\gamma_1/4)\Delta-1-8/\gamma_1\)
and \((1-\gamma_1/4)\Delta\). Each factor \(H\), with
\(a_H=\gamma_1/4\) or \(1-\gamma_1/4\) respectively, has gap
\(\beta_1/2\) and satisfies
\[
 |e_H(U)-a_He_{\widehat G}(U)|\le23\Delta^{3/4}|U|\qquad(|U|\le n_0).
\]
On restriction to any one original copy each vertex has the degree of the factor or one
less, the estimate holds relative to \(\mathcal G\), and the class
counts of \(\mathcal R_0\) at every vertex are within \(6\) of \(\gamma_1/4\) times their counts in \(\mathcal G\).
\end{lemma}
\begin{proof}
By the choice of \(\gamma_1\), \(2^j=4/\gamma_1\) for an integer \(j\). Trim
\(\widehat G\) to the largest degree divisible by \(2^{j+1}=8/\gamma_1\), and divide to depth \(j\)
by Lemma~\ref{fd:division}, using the
classes just specified. One of the \(2^j\) final factors is \(\mathcal R_0\), and the union of
the others is the second factor. By~\eqref{fd:many}, each final factor and hence its complement
satisfies the estimate with \(\widehat G\) after trimming, with error at most
\((43/2)\Delta^{3/4}|U|\). Trimming changes \(a_He(U)\) by fewer than \(8|U|/\gamma_1\),
the two matchings deleted for odd \(\Delta\) change it by at most \(|U|\),
and the artificial edges by at most \(|U|\) more; this gives \(23\Delta^{3/4}|U|\) for large \(\Delta\).
Each class count in \(\mathcal R_0\) is within \(\sum_{i\ge1}2^{1-i}=2\) of \(2^{-j}\) times
its count after trimming. The same holds for the complement of each
class, since the total degree in the factor is exactly \(2^{-j}\)
times the trimmed degree. At a core vertex the virtual incidences
form one class, so this also controls all boundary incidences together.
Trimming changes a class count by fewer than \(8/\gamma_1\); in one
copy of \(\widehat G\) the class counts differ from those in \(\mathcal G\) by at most three, and the
restriction to that copy removes at most one artificial edge. Hence the class counts of
\(\mathcal R_0\) differ from \(\gamma_1/4\) times those in \(\mathcal G\) by less than
\(2+2+3\gamma_1/4+1<6\). Summing
Lemma~\ref{fd:host} over the copies and allowing for these errors proves the gap
assertion for large \(\Delta\), since \(a_H\ge\gamma_1/4\) is fixed. We also write
\(\mathcal R_0\) for the restriction of the reserved factor to an original copy.
\end{proof}

The restriction of the reserved factor to the designated copy is
the graph \(\mathcal R_0\) of Theorem~\ref{prop:stages}. We may now
specify \(\mathcal X\).
The small sets in \(\mathcal X\) will consist of exceptional starting
vertices for the transfers in Section~\ref{sec:walks}. Their definition
depends only on reserved edges incident with bipartite cores, which are unchanged in passing
from \(\mathcal R_0\) to \(\mathcal R\).

\subsection{Protecting boundary edges}\label{sec:protect}

At an undersized ordinary core \(S\) we have \(2m_S<q\). To obtain
\(|T|\le2m_S\), at least \(t_S=q-2m_S\) colors must be available
at an even number of vertices of \(S\). We protect \(t_S\) boundary
edges for the late colors. Section~\ref{sec:fresh} shows how the
coloring of these edges gives the required parity bound.

Removing a protected edge from the factor used for the matchings
leaves a deficit at both ends. We can fill such deficits with
edges to new copies of the graph, at the cost of a possible miss
when we restrict to one copy. At a vertex with many edges to undersized
cores this could cost too many misses in a neighborhood. We first
replace each loss there by an edge from the reserved factor.

Fix \(\mathcal X\) as in Theorem~\ref{prop:stages}. Keep both
factors of Lemma~\ref{fd:split} on \(\widehat G\), including their
edges between copies, if any. Call the factor for the matchings the
\defn{working factor}. Carry out the following choices within each
original copy, using its own split. The two splits need not agree
when \(\Delta\) is odd. Use the corresponding sets of vertices for the tests
in \(\mathcal X\) in each copy.

\Needspace{5\baselineskip}
\begin{lemma}\label{lem:protection}
One can choose \(F,\mathcal R\) with the first property of
Theorem~\ref{prop:stages} and modify the working factor on
copies to be disjoint from \(F\cup E(\mathcal R)\), regular of its
original degree and of gap at least \(\beta_1/3\).
The modification changes at most \(200\log^2\Delta/(\theta\gamma_1)\) incidences at each vertex.
The added edges between copies have the following incidence bounds.
\begin{enumerate}
\item On \(V\cap N_{\mathcal G}(y)\) for any \(y\) there are at most
\((4\theta+13\theta_1)\Delta+(24\eta \Delta+10\Delta^{3/4})/(\theta\gamma_1)\) of them.
\item On the padding graph of a part of a bipartite core there are at most \(6\eta \Delta+\Delta^{3/4}\),
on any other padding graph at most \(7(N+2)\Delta\), and on \(A\in\mathcal X\)
at most \(6|A|+\Delta^{3/4}\).
\end{enumerate}
\end{lemma}
\begin{proof}
We first choose the edges of \(F\), then replace the losses at high
vertices and restore the remaining degrees on copies.

\stephead{1}{choosing the protected edges}
Let \(S\) be an undersized ordinary core of size \(m\) and let
\(b_S=|\partial_G(S)|=\beta_S\Delta^2\). Each vertex of \(S\) has
at most \(2(m-1)\) incident edges in \(G[S]\), since \(\mu(G)\le2\).
It therefore has at least \(\Delta-2(m-1)=q-2m=t_S\) boundary
edges. Each boundary edge has just one end in \(S\), so
\[
 m t_S\le b_S\le\eta\Delta^2.
\]
Since \(m\ge0.49\Delta\), we have \(t_S\le3\eta\Delta\).
Choose \(t_S\) edges of \(\partial_G(S)\) uniformly without replacement,
independently for different cores. Let \(F\) be the union of these
choices. A given edge in \(\partial_G(S)\) is chosen at \(S\) with
probability \(t_S/b_S\le1/m\le3/\Delta\).

For this proof let \(f_x\) count all selections incident with \(x\),
including repetitions if both end parts choose the same edge.
Among vertices in \(V\) outside the padding graphs of undersized ordinary
cores, call \(x\) \defn{high} if it sends at least \(\theta \Delta\) edges
to undersized ordinary cores in total, and \defn{low} otherwise.
This includes the vertices of other ordinary padding graphs. Write \(b(x,S)\)
for the number of edges from a high vertex \(x\) into \(S\). We can
impose all of the following bounds.
\begin{enumerate}
\item Each \(f_x\le2\log^2\Delta\). In any original neighborhood the
sum of \(f_x\) over low vertices is at most \(4\theta \Delta\)
and that over vertices of undersized ordinary cores is at most
\(13\theta_1 \Delta\).
\item The sum on each padding graph of an undersized core and on each part of a bipartite core
is at most \(6\eta \Delta+\Delta^{3/4}\). It is at most \(7(N+2)\Delta\) on any other
padding graph and at most \(6|A|+\Delta^{3/4}\) on every \(A\in\mathcal X\).
\item For every undersized ordinary core \(S\),
\[
  \sum_{x\ {\rm high}} f_x b(x,S)/\Delta\le3\eta \Delta+\Delta^{3/4}.
\]
\end{enumerate}

Indeed \(\mathbb E f_x\le6\) in general, at most three at a high
vertex and \(3\theta\) at a low vertex. At a vertex of an undersized core it is at
most \(12\theta_1\), since that vertex has at most \(2\theta_1 \Delta\) boundary
incidences. For a padding graph, multiply its actual sum of boundary
incidences by \(6/\Delta\). The weighted test has mean at most
\(3b_S/\Delta\). Each test is a sum of selection indicators with
coefficients between zero and two. For any specified collection
of distinct selections the probability of making all of them is
at most the product of their marginal probabilities. This follows
by sampling without replacement within a part and independence
between parts. For \(s>0\), expand the exponential of an indicator \(I\) with
coefficient \(a\) as \(\mathrm e^{saI}=1+(\mathrm e^{sa}-1)I\). All coefficients are
nonnegative, so the exponential moment is at most the independent
one. After scaling by two, the Chernoff upper bound gives
failure probabilities smaller than every inverse power of \(\Delta\) for an excess of
\(\Delta^{3/4}\) over the means bounded above, which are at most \(6(N+2)\Delta\), and for an excess of \(\log^2\Delta\) for the
singleton tests. For large \(\Delta\) these excesses are absorbed in the stated bounds; for instance
\(3\theta\Delta+\Delta^{3/4}\le4\theta\Delta\) and \(12\theta_1\Delta+\Delta^{3/4}\le13\theta_1\Delta\). The weighted test uses only high vertices incident
with the specified part. Thus every test touches polynomially
many part samples and conversely, by the degree and size bounds
and the polynomial incidence of \(\mathcal X\). Apply
Lemma~\ref{lem:lll}.

\stephead{2}{replacing losses at high vertices}
Remove \(F\) from the working factor. Leave \(F\cap E(\mathcal R_0)\)
in the reserved factor. For each working edge lost at a high \(x\),
move a distinct unprotected reserved edge from \(x\) to a vertex of an
undersized core into the working factor. The edges from \(x\) to
undersized cores form a union of at most \(a=400/(\theta_1\gamma_1)+4\)
classes of the common refinement. Lemma~\ref{fd:split} allows an error
of six per class. Since \(a\) is fixed and \(f_x\le2\log^2\Delta\),
the initial number of options at \(x\) is at least
\[
  (\gamma_1/4)\theta \Delta-6a-f_x\ge \theta\gamma_1\Delta/8
\]
for large \(\Delta\).
Choose the replacements uniformly without replacement, independently
at the high vertices. No edge is available at two high vertices.

At the padding graph \(Q_S\) of an undersized core the expected number of edges received is
at most
\[
  \frac{8}{\theta\gamma_1}\sum_{x\ {\rm high}}f_x b(x,S)/\Delta.
\]
At a single vertex \(v\) the expectation is at most
\(\Delta\cdot2\log^2\Delta\cdot2\cdot8/(\theta\gamma_1\Delta)=32\log^2\Delta/(\theta\gamma_1)\), since each of the at most
\(\Delta\) high neighbors \(x\) makes \(f_x\le2\log^2\Delta\) choices and at most two of its options
end at \(v\). The same
exponential moment argument and Lemma~\ref{lem:lll} give at most
\((24\eta \Delta+9\Delta^{3/4})/(\theta\gamma_1)\) replacement edges per padding graph and at most
\(64\log^2\Delta/(\theta\gamma_1)\) per vertex. The reserved edges left form
\(\mathcal R\). The exchanges take place entirely in \(V\), so no
reserved edge incident with a bipartite core has changed. In particular \(\mathcal R\) still
satisfies the induced count of Lemma~\ref{fd:split} on restriction,
with \(24\Delta^{3/4}|U|\) in place of \(23\Delta^{3/4}|U|\) for large \(\Delta\).

\stephead{3}{restoring the degree before the first stage}
A vertex of an undersized core may now have degree above the prescribed working
degree. For each unit of excess delete one incident working virtual
edge. There are linearly many such edges by Lemma~\ref{fd:split}.
Use distinct short-side targets within each padding graph, possible since
the total excess there is at most \((24\eta \Delta+9\Delta^{3/4})/(\theta\gamma_1)<\Delta\), by the choice of \(n\) and for large \(\Delta\).
Every remaining deficit at a high vertex is zero. At each other
vertex the deficit is at most \(f_x\), except at these short-side
targets where it is one.

Take \(2\Delta\) identical copies of the entire result, including both
original copies together if \(\Delta\) is odd. If a vertex has deficit
\(h\), use \(h\) edge-disjoint perfect matchings of \(K_{\Delta,\Delta}\)
between two sets of \(\Delta\) copies of the vertex. These artificial edges are
simple and restore the working degree. Summing the induced count
bound over copies and allowing \(200\log^2\Delta\,|U|/(\theta\gamma_1)\) for all
changes preserves gap at least \(\beta_1/3\) for large \(\Delta\).
The selection tests bound how many of these edges are incident with each set. Any short-side
neighbors of one vertex lie in a single padding graph, so they contribute
at most \((24\eta \Delta+9\Delta^{3/4})/(\theta\gamma_1)\) more to a neighborhood.
They do not occur in the sets of \(\mathcal X\). This proves both
incidence bounds.
\end{proof}

\subsection{One stage and the density gap}\label{sec:onestage}

We now choose the early matchings in stages and show that the density
gap survives every stage, assuming the restoration of
Section~\ref{sec:restore}. Start with the modified working factor of Lemma~\ref{lem:protection}.
Set \(t_2=\lceil\log^6\Delta\rceil\) and take a power of two
\(\Delta/(2t_2)<q_0\le \Delta/t_2\). Select
\(q_0\) matchings per stage until \(r\) have been obtained, using
just the required \(q'\le q_0\) in the final stage. There are at
most \(2t_2+1\) stages. After each nonfinal stage we shall restore
regularity on copies, reducing the degree by exactly \(q_0\).
Since \(q_0\) is even and \(r=\Delta+2-p\), the degree
\(d_{\rm in}\) before each stage is even and satisfies
\[
 d_{\rm in}\ge (1-\gamma_1/4)\Delta-1-8/\gamma_1-r
 =p-3-8/\gamma_1-(\gamma_1/4)\Delta\ge\gamma_1\Delta/2,
\]
since \(p\ge\gamma_1\Delta\).

Suppose the current graph has gap \(g\ge\beta_1/6\). Take the
greatest even \(k\le d_{\rm in}/q_0\), so \(k\ge\gamma_1 t_2/3\).
Trim temporarily to \(kq_0\), dropping fewer than \(2q_0\) incidences
per vertex. Divide into \(q_0\) regular factors of degree \(k\).
Trimming increases the induced average divided by degree by at
most \(2/k\), and \eqref{fd:many} costs another \(43k^{-1/4}\).
Since \(k\ge\gamma_1t_2/3\), for large \(\Delta\) we have \(2/k+43k^{-1/4}\le\beta_1/12\) and
\(k\ge24/\beta_1+2\). Hence each factor has gap \(\beta_1/12\). Apply Lemmas~\ref{st:uniform}
and~\ref{st:round} to \(q'\) of them, with \(q'=q_0\) before
the final stage. The common edge probability in the distributions
is \(a_0=(1-1/n_0)/k\).

In each original copy test the singletons, original neighborhoods,
their intersections with \(V\), the sides of the padding graphs and the sets
in \(\mathcal X\). At \(y\) in the padding graph \(Q_S\) of a part of a bipartite core also test
the set \(N_\partial(y)\) of neighbors joined to \(y\) by a boundary
edge or an edge of \(M_{\rm aux}\). With every neighborhood test include the subset of neighbors
joined to the center by two of the indicated edges. Write
\(d_\partial(y)\) for the number of these edges incident with \(y\),
counting multiplicity. Include the level sets
\[
  \{y\in V(Q_S): d_\partial(y)\ge j\}\qquad(1\le j\le \Delta).
\]
All tests have at most \(n_{\rm pad}\) vertices, and they have polynomial incidence. Each vertex
belongs to just one original copy, however many copies we make.

After a nonfinal stage keep all unselected current edges, including the
trimmings. Degrees now equal \(d_{\rm in}-q_0+h_x\), with
\(h_x\le q_0/n_0+17\Delta^{3/4}\le18\Delta^{3/4}\) by the singleton tests. We claim that restoring degree
\(d_{\rm in}-q_0\) by copying and changing at most \(23\Delta^{3/4}\)
incidences per vertex suffices to continue the induction. Indeed,
for a set \(U\) of size at most \(n_0\) apply the induced count
of Lemma~\ref{st:round} to its part in each copy of the current
graph, then sum. The selected matchings take a fraction
\(a_0\) of the induced edges up to the error \(7\sqrt N\Delta^{7/8}|U|\) and the contribution
from trimming, and the restoration changes at most \(23\Delta^{3/4}\) incidences per vertex. Hence
\[
 2e_{\rm new}(U)\le
 \big((1-a_0)(1-g)d_{\rm in}+2a_0 q_0+
                         15\sqrt N\Delta^{7/8}\big)|U|.
\]
Here \(2a_0 q_0\) allows for the trimmed edges. Since
\(a_0 d_{\rm in}\ge(1-1/n_0)q_0\), \(a_0\le1/k\) and \(d_{\rm in}-q_0\ge\gamma_1\Delta/3\), the loss in gap is at most
\[
 \frac{2q_0/k+q_0/n_0+15\sqrt N\Delta^{7/8}}{d_{\rm in}-q_0}
              \le\frac{18}{\gamma_1^2t_2^2}+\frac{46\sqrt N}{\gamma_1\Delta^{1/8}},
\]
using \(2q_0/k\le6\Delta/(\gamma_1t_2^2)\). Over at most \(2t_2+1\) stages the total loss is at most
\(40/(\gamma_1^2t_2)+150\sqrt N\,t_2/(\gamma_1\Delta^{1/8})\le\beta_1/6\) for large \(\Delta\), since \(t_2=\lceil\log^6\Delta\rceil\). The larger error of
\eqref{fd:many} was needed only to obtain the uniform probabilities
within a stage. Thus the initial gap \(\beta_1/3\) suffices
throughout.

\subsection{Restoring the degree}\label{sec:restore}

After a stage, a vertex missed by \(h_x\) of the chosen matchings has \(h_x\) more remaining edges than a vertex
covered by all of them. Before the next stage we erase edges at such vertices and repair the resulting deficits, so
that the working factor is again regular on each copy.

At the end of a nonfinal stage, at each vertex \(x\) choose \(h_x\)
distinct incident edges uniformly from residual edges of its
original copy of \(\mathcal G\), independently between vertices. Erase the union
of the choices. A pair of choices is reciprocal only if both ends
choose the very same edge. Thus each vertex \(y\) has deficit below
\(d_{\rm in}-q_0\) equal to the number of incoming choices it did
not reciprocate. We shall fill nearly all
deficits in a padding graph of a bipartite core in opposite pairs by changing virtual
edges. Only the remaining deficits will need artificial edges to other copies.

There are at least \(\gamma_1 \Delta/3\) original options per vertex.
Indeed the cumulative number of added incidences at a vertex is at most
\(200\log^2\Delta/(\theta\gamma_1)+(2t_2+1)23\Delta^{3/4}\le\Delta^{4/5}\), by
Lemma~\ref{lem:protection} and inductively by the construction
below, while the current degree is at least \(d_{\rm in}-q_0\ge\gamma_1\Delta/2-\Delta/t_2\). Write \(h(A)=\sum_{x\in A}h_x\) as in
Lemma~\ref{st:round}. Write \(h^*(N(y))\) for the corresponding
sum over a neighborhood, counting each neighbor once per incident
edge to \(y\). It is the sum of the tests for \(N(y)\) and for the
subset joined by double edges. At \(y\) the expected number of
incoming choices is at most
\[
 \frac{3}{\gamma_1 \Delta}h^*(N_{\mathcal G}(y))
 \le\frac{3}{\gamma_1\Delta}\Bigl(\frac{2q_0\Delta}{n_0}+34\Delta^{3/4}\Bigr)
 \le \frac{12q_0}{N\gamma_1 \Delta}+\frac{102}{\gamma_1\Delta^{1/4}},
\]
since \(n_0=N\Delta\).
For a padding graph \(Q_S\) of a bipartite core the expected incoming and outgoing
counts on boundary edges and edges of \(M_{\rm aux}\) are bounded respectively by
\[
 \frac{3}{\gamma_1 \Delta}\sum_{y\in V(Q_S)}h^*(N_\partial(y)),\qquad
 \frac{3}{\gamma_1 \Delta}\sum_{y\in V(Q_S)}h_y d_\partial(y).
\]
Both are at most
\begin{equation}\label{st:bs}
 \frac{12q_0\beta_S}{N\gamma_1}+\frac{2\cdot10^5N\Delta^{3/4}}{\gamma_1}.
\end{equation}
Indeed \(\sum_{y\in V(Q_S)}d_\partial(y)\le \beta_S\Delta^2+2\Delta\), only the at most \(n_{\rm pad}\le1001N\Delta\) vertices of \(X_S\)
have \(d_\partial(y)>0\), and each test has error at most \(17\Delta^{3/4}\).
For the second sum use
\(\sum_{y}h_yd_\partial(y)=\sum_{j=1}^\Delta h(\{y\in V(Q_S):d_\partial(y)\ge j\})\).

Require at most the expectation plus \(\Delta^{3/4}\) for the incoming
total on every miss test and for the two separate padding graph
counts just estimated. All means are at most \(n_{\rm pad}\le1001N\Delta\).
Each count sums indicators of specified directed choices.
As in Lemma~\ref{lem:protection}, within a vertex we sample without
replacement, so the positive exponential moment is bounded by the
one for independent choices.
The failure probabilities are smaller than every inverse power of \(\Delta\), and
incidence with the vertex trials is polynomial. Fix choices by
Lemma~\ref{lem:lll}.

By the incoming tests on its sides, the deficits in the padding graph of a part of a bipartite core
total at most \(2n_{\rm pad}(12q_0/(N\gamma_1\Delta)+102/(\gamma_1\Delta^{1/4}))+2\Delta^{3/4}\le4\cdot10^4\Delta/(\gamma_1\log^6\Delta)\)
for large \(\Delta\), since \(q_0\le\Delta/t_2\).
Their two side totals differ by at most
\begin{equation}\label{st:ds}
 \frac{26q_0\beta_S}{N\gamma_1}+\frac{5\cdot10^5N\Delta^{3/4}}{\gamma_1}.
\end{equation}
Indeed the original difference of outgoing totals satisfies
\[
 \bigl|h(X_S)-h(Z_S)-q_0k_S/n_0\bigr|\le34\Delta^{3/4},
\]
and \(q_0k_S/n_0\le2q_0\beta_S/N+1\), since \(k_S<\beta_S\Delta+2\).
Virtual choices reverse this difference when counted as incoming,
and reciprocal virtual choices cancel in pairs. All exceptions
are covered by the two counts for boundary edges and \(M_{\rm aux}\), each at most the bound~\eqref{st:bs} plus \(\Delta^{3/4}\).

In each padding graph of a bipartite core pair the deficits on opposite
sides as far as possible. For a pair at \(x\in X_S\) and \(y\in Z_S\),
replace a remaining original virtual edge \(uv\), with \(u\in X_S\),
by \(xv\) and \(uy\). Choose these edges \(uv\) to form a matching
avoiding the vertices with a deficit. Require both new pairs to be absent from the
graph \(\mathcal G\) and from all additions so far, including earlier
matchings. This is possible since every short-side vertex originally
had only virtual edges and retains at least \(\gamma_1 \Delta/3\) of
them after the erasures, by the degree bound and the singleton
tests. Thus there were at least \(900N\Delta\cdot\gamma_1 \Delta/3=300N\gamma_1\Delta^2\)
candidate edges before the exchanges. Avoiding the vertices with a
deficit and the ends of the edges already chosen excludes at most
\(1.2\cdot10^5\Delta^2/(\gamma_1\log^6\Delta)\le\Delta^2\)
edges for large \(\Delta\). Avoiding the neighbors of \(x,y\) in \(\mathcal G\) and in all
additions excludes at most \(2(\Delta+\Delta^{4/5})\Delta\le3\Delta^2\) more. Since \(N\gamma_1\ge8\), fewer than
\(4\Delta^2<300N\gamma_1\Delta^2\) candidates are excluded. Here, by the singleton tests, the deficit at a vertex is at most
\(12q_0/(N\gamma_1\Delta)+102/(\gamma_1\Delta^{1/4})+\Delta^{3/4}\le2\Delta^{3/4}\). Each exchange
increases the degrees of \(x,y\) by one and preserves those of \(u,v\).
Since the new pairs were unused, the virtual edges remain simple
and the whole graph has multiplicity at most two. The working edges
remain disjoint from the matchings, the protected edges and the reserve.

Take \(2\Delta\) identical copies of the entire construction, including
the reserve and earlier matchings. For each vertex join its copies
by a simple regular graph of degree its remaining deficit, using
that many edge-disjoint perfect matchings of \(K_{\Delta,\Delta}\).
The deficit is at most \(2\Delta^{3/4}<\Delta\), and all these
artificial edges are new. They give degree \(d_{\rm in}-q_0\)
everywhere. Since the edges \(uv\) form a matching, each vertex loses its \(h_x\) chosen
edges, its deficit is refilled, and it gains at most two edges as an end of some \(uv\). Hence at most
\(h_x+2\cdot2\Delta^{3/4}+2\le23\Delta^{3/4}\)
incidences change there during this restoration. This proves
both inductive bounds. Later choices may differ across copies.

\subsection[Proof of Theorem~\ref*{prop:stages}]{Proof of Theorem~\ref{prop:stages}}\label{sec:stagesproof}

\begin{proof}[Proof of Theorem~\ref{prop:stages}]
Run the stages and keep the designated original copy. Erase from
the matchings all edges to other copies. A vertex loses at most one
edge joining the first two copies and at most its remaining deficit
at each restoration, including that in Lemma~\ref{lem:protection}.
The matchings remain edge-disjoint and avoid \(F\cup E(\mathcal R)\).
All new edges within the copy are virtual edges of padding graphs of parts of bipartite cores.
The total misses at a vertex and the possible extra virtual
incidences there are each at most
\[
  200\log^2\Delta/(\theta\gamma_1)+(2t_2+1)23\Delta^{3/4}\le \Delta^{4/5}.
\]
Unused original edges remain available for the late colors,
including those set aside during trimming or restoration.

For a test \(A\), the misses before restriction differ from
\(r|A|/n_0\) by at most \((2t_2+1)17\Delta^{3/4}\le51t_2\Delta^{3/4}\). The extra misses from the artificial edges added
after the stages are at most the sum of incoming counts there,
hence at most
\[
 \frac{12r|A|}{N\gamma_1 \Delta}+(2t_2+1)\Bigl(\frac{102|A|}{\gamma_1\Delta^{1/4}}+\Delta^{3/4}\Bigr)
 \le\frac{12r|A|}{N\gamma_1 \Delta}+\frac{3\cdot10^5Nt_2\Delta^{3/4}}{\gamma_1},
\]
since \(|A|\le n_{\rm pad}\). Deleting the edges between the first two copies costs at most \(2\Delta^{7/8}\) per original neighborhood,
at most \(2003N\Delta^{7/8}\) per padding graph, and at most \(|A|\) on \(A\in\mathcal X\).
By Lemma~\ref{lem:protection}, the artificial edges added before the stages
cost at most
\((4\theta+13\theta_1)\Delta+(24\eta \Delta+10\Delta^{3/4})/(\theta\gamma_1)\)
on \(V\cap N_{\mathcal G}(y)\), at most \(7(N+2)\Delta\) on a padding graph
and at most \(6|A|+\Delta^{3/4}\) on \(A\in\mathcal X\). Since \(\Delta^2/n_0\le2\Delta/N\),
\(4\theta+13\theta_1<1/N\) and \(24\eta/(\theta\gamma_1)\le1/N\) by the choices of \(\theta\), \(\theta_1\) and \(n\),
these bounds give, for large \(\Delta\),
\[
 \sum_{x\in V\cap N_{\mathcal G}(y)}a_x\le\Bigl(\frac2N+\frac{12}{N\gamma_1}+\frac2N\Bigr)\Delta+\Delta^{9/10}\le\frac{(20+30/\gamma_1)\Delta}N,
\]
at most \((7N+2\cdot10^4/\gamma_1)\Delta\) on each side of a padding graph, and
at most \(9|A|+\Delta^{4/5}\) on \(A\in\mathcal X\).

On the padding graph of a part \(S\) of a bipartite core, the misses created by the artificial edges added after the stages
differ between the two sides by at most \(26r\beta_S/(N\gamma_1)+5\cdot10^5N(2t_2+1)\Delta^{3/4}/\gamma_1\), by
summing~\eqref{st:ds} over the stages and using the opposite pairing. The original side difference of misses differs from \(rk_S/n_0\le2r\beta_S/N+1\) by at most
\(34(2t_2+1)\Delta^{3/4}\). The artificial edges added
before the stages cost at most \(6\eta \Delta+\Delta^{3/4}\), and the edges between the first two copies at most
\(2003N\Delta^{7/8}\). Since \(r\le\Delta\), \(\beta_S\le\eta\) and \(N\gamma_1\ge8\), the two side totals
differ by at most \(10\eta\Delta+\Delta^{9/10}\) after restriction, for large \(\Delta\).

Let \(h^{\rm aux}_S\) count the incidences at \(Q_S\) of edges of \(M_{\rm aux}\)
used by the matchings, counting both ends of an edge within \(Q_S\).
Subtract the number of covered vertices on the short side from the
number on the long side, summing over the matchings.
Every virtual edge cancels, including all new ones. Thus
\[
 \sum_{i=1}^r h_{S,i}+h^{\rm aux}_S
       =r k_S-\sum_{x\in X_S}a_x+\sum_{x\in Z_S}a_x .
\]
Since \(h^{\rm aux}_S<2\Delta\), \(\beta_S\Delta\le k_S<\beta_S\Delta+2\) and each side total is at most \((7N+2\cdot10^4/\gamma_1)\Delta\), this gives
\(\bigl|\sum_{i=1}^rh_{S,i}-r\beta_S\Delta\bigr|\le(14N+5\cdot10^4/\gamma_1)\Delta\). At a bipartite core \(k_A-k_B=s\) by \eqref{fd:balance} and
\(h^{\rm aux}_A=h^{\rm aux}_B\), since each edge of \(M_{\rm aux}\) meeting either padding graph joins the two. Subtracting these
two identities expresses \(\sum_i s_i\) as the difference of the
two signed side totals, so \(\bigl|\sum_{i=1}^rs_i\bigr|\le20\eta\Delta+2\Delta^{9/10}\).
\end{proof}

\section{Balancing the early colors}\label{sec:balance}

We prove Theorem~\ref{prop:balance}. After the auxiliary edges
at the bipartite cores have been removed, we first balance the
boundary counts there by Lemma~\ref{lem:counts}. We then spread the
vertices missed by each early color without losing the bounds on
these counts, choosing the interchanges by Lemma~\ref{lem:divide}.

\begin{proof}[Proof of Theorem~\ref{prop:balance}]
\stephead{1}{balancing the counts at bipartite cores}
Recall from Section~\ref{sec:layerstate} that
\(|V(M_i)\cap S|=h_{S,i}\) for every part \(S\) of a bipartite core,
where \(M_i\) is the matching of color \(i\). Apply Lemma~\ref{lem:counts} to the partite sets of all bipartite
cores, pairing the two sets of each core. Consequently \(|h_{S,i}-h_{S,j}|\le2\) for every part \(S\)
of a bipartite core and \(|s_i-s_j|\le2\) at every such core,
for all \(i,j\in[r]\). In the remainder of this section we interchange colors only
on the groups of paths given by the lemma.
Each boundary incidence at \(S\) is counted in at most one
\(h_{S,i}\). Thus \(\sum_{i=1}^r h_{S,i}\le \beta_S\Delta^2\).
Each term is within two of the mean, giving
\(h_{S,i}\le 2+\beta_S\Delta^2/r\).
Interchanging two colors on a set of edges does not change \(\sum_{i\le r}s_i\).
Hence \(|\sum_{i\le r}s_i|\le20\eta\Delta+2\Delta^{9/10}<r\) by
Theorem~\ref{prop:stages}, since \(r\ge\Delta/2\) and \(20\eta<1/4\). By~\eqref{eq:range}, \(\sum_{i\le r}|s_i|\le r\).
If some \(|s_i|\ge3\), then all \(s_j\) have the same sign and
\(|s_j|\ge1\). This gives \(|\sum_{j=1}^rs_j|\ge r\), contrary
to the preceding estimate. Thus \(|s_i|\le2\).

\stephead{2}{distributing the missing colors}

Choose \(j\) with \(2^j\le r<2^{j+1}\). Treat the
first \(2^j\) early colors and then, if \(2^j<r\), the last
\(2^j\) early colors. These sets cover \([r]\) and may overlap.
In each set divide the colors into two equal parts, pair the
colors in one part bijectively with those in the other and form
the groups of paths of Lemma~\ref{lem:counts} for each pair.
For each group a sign determines whether to interchange the two
colors. We choose the signs by Lemma~\ref{lem:divide} and repeat
the division within each part until each part is a singleton.

In a set of \(b\) colors take one element for each miss at
a vertex in \(V\). Each \(x\in V\) at which exactly one color of a pair
is missing is a path end outside all prescribed sets. Its element goes to the
part containing the missing color after the interchange. Each group
determines the choices for at most two elements. If both colors
are missing at a vertex, it contributes one miss to each part. Use a
separate sign to decide which of the two elements goes to which
part.

Set \(g=12b\). For each \(x\in V\) at which at least one of the
\(b\) colors is missing, give each element at \(y\) weight \(\omega(x,y)\) in the test at \(x\).
Also test each original neighborhood restricted to \(V\) and
each side of an ordinary padding graph with weight \(\Delta^{-1/3}\) per
included element. Count each neighbor only once. At the start
of the procedure for either set, \(b=2^j>r/2\), so
\(g=12b>6r>\Delta\). The total at such an \(x\) is at most
\(\sum_{y\in V}\omega(x,y)a_y\le\Delta\). Every other test has
total at most \((7N+2\cdot10^4/\gamma_1)\Delta^{2/3}<\Delta<g\) by Theorem~\ref{prop:stages}, for large \(\Delta\). These
bounds hold for the second set even if it overlaps the first,
since recoloring preserves the total number \(a_y\) of misses
at each \(y\) over all \(r\) colors.

Suppose all totals are at most \(g+100g^{3/4}\le2g\). Fix \(h\ge0\) and let \(\omega_{\rm s}=2^{-h}\). An element
at \(y\) occurs with weight in \((\omega_{\rm s}/2,\omega_{\rm s}]\) in at most \(4g/\omega_{\rm s}\) tests
defined by \(\omega\). Indeed, each such \(x\) contributes at least
one element of weight \(\omega(y,x)>\omega_{\rm s}/2\) to the test at \(y\).
The element also belongs to at most \(\Delta\) neighborhoods and
one ordinary side. These tests use it at most \(\Delta+1\) times, at
the scale with \(\omega_{\rm s}/2<\Delta^{-1/3}\le \omega_{\rm s}\), where \(\Delta+1\le16\omega_{\rm s}^{-3}\).
Thus the number of tests at this scale is at most
\(4g/\omega_{\rm s}+16\omega_{\rm s}^{-3}\le100g/\omega_{\rm s}^4\), as required by
Lemma~\ref{lem:divide}. Each test after a division is the
restriction of a preceding test. Indeed, a vertex covered by all
\(b\) matchings is still covered by each of them after the interchanges.
The lemma gives the
required bound with \(g/2\) in place of \(g\). When \(g<g_0\),
the totals are at most \(g_0+100g_0^{3/4}\le2g_0\), and we may
finish the divisions arbitrarily.

Consider the final division involving color \(i\). No later
interchange affects \(i\). At the singleton
\(\{i\}\) the vertices with a test are precisely those in \(X_i\). Hence
\(\sum_{y\in X_i}\omega(x,y)\le2g_0\) for \(x\in X_i\), and
the unweighted counts in the other tests are at most
\(2g_0\Delta^{1/3}\).

Finally, subtract the number of short-side vertices met from the
number of long-side vertices met in an ordinary padding graph, in one
color. Virtual edges cancel. Since each side has at most \(2g_0\Delta^{1/3}\) missed vertices, the result
differs from \(k_S\) by at most \(2g_0\Delta^{1/3}\),
and it counts the incidences on the long side of boundary edges and edges of \(M_{\rm aux}\).
Since \(k_S<\beta_S\Delta+2\), this gives \(h_{S,i}\le\beta_S\Delta+3g_0\Delta^{1/3}\).
\end{proof}

\section{Moving missing colors along alternating paths}\label{sec:walks}

We prove Theorem~\ref{prop:walks}. Recall \(\mathcal H\) from
Section~\ref{sec:layerstate}. The first and last edges of an
alternating path determine how an interchange changes the vertices
missed by \(M_i\). Starting at a missed vertex with a reserve edge
and ending with a matching edge transfers the miss to the other
end. Starting and ending with matching edges makes \(M_i\) miss
both ends. We choose the transfers so as to leave enough paths of
the second kind for Section~\ref{sec:holders}.

\begin{figure}[htbp]
\centering
\begin{tikzpicture}[of diagram,x=1.35cm,y=0.90cm,font=\small]
\foreach \x/\lab in {0/x,1/u,2/{v\in A},3/{z\in B},4/w,5/y}{
  \node[above] at (\x,1.10) {\(\lab\)};
}
\foreach \y/\txt in {1/Before,0/After}{
  \node[anchor=east] at (-.30,\y) {\txt};
}
\foreach \x in {0,4}{
  \draw[redge] (\x,1)--node[below]{\(i\)} ++(1,0);
  \draw[bedge] (\x,0)--++(1,0);
}
\foreach \x in {1,3}{
  \draw[bedge] (\x,1)--++(1,0);
  \draw[redge] (\x,0)--node[below]{\(i\)} ++(1,0);
}
\draw[black,densely dotted,line width=1pt] (2,1)--(3,1);
\foreach \y in {0,1}{
  \foreach \x in {0,...,5}{\node[vtx] at (\x,\y) {};}
}
\end{tikzpicture}
\caption{An interchange in \(M_i\), where \(x,u,w,y\in V\).
Solid red edges have color \(i\) and dashed blue edges are
uncolored. The dotted segment from \(v\) to \(z\) represents
a shortcut matching step. Replacing \(xu,wy\) by \(uv,zw\)
in \(M_i\) makes \(i\) missing at \(x,y\). Both \(h_{A,i}\)
and \(h_{B,i}\) increase by one, so \(s_i\) is unchanged.}\label{fig:crossing}
\end{figure}
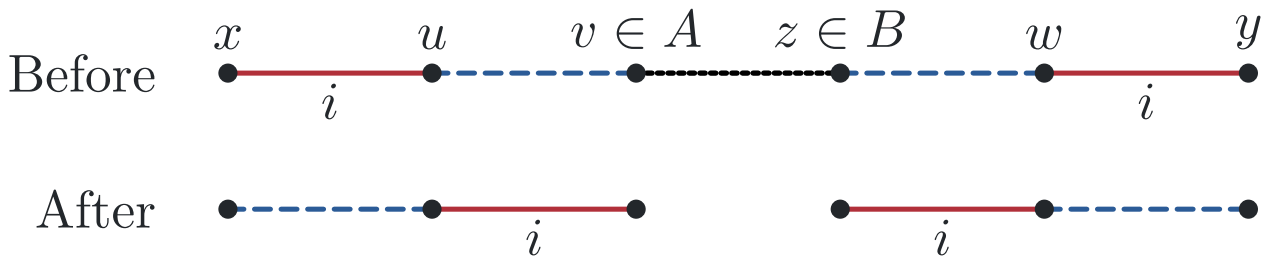

Suppose \(v\in A\) and \(z\in B\) are both free in the same
preliminary matching \(M_i\). As Figure~\ref{fig:crossing} shows,
we can use \(v,z\) consecutively in a walk without requiring
\(vz\) to be an edge of \(G\). The two new boundary edges of
color \(i\) cover one more vertex in each part.

We first describe two transition matrices and estimate the
edge-cuts of the reserve matrix. We shall use these estimates twice,
to move the initial misses apart and to spread the ends of the
paths that create new misses.
In Section~\ref{sec:exceptional} we set aside the starts from which
one reserve step enters a bipartite core with probability more than
\(\varepsilon_0\), and we bound the return probabilities from the
other starts. Section~\ref{sec:transferdist} gives the distributions
used for the transfers, and Section~\ref{sec:walksproof} proves
Theorem~\ref{prop:walks}.

\subsection{The two steps}

Fix a preliminary matching \(M_i\). At a bipartite core, exactly
\(h_{S,i}\) vertices of each part \(S\in\{A,B\}\) are covered by
\(M_i\). By Theorem~\ref{prop:balance}, \(|s_i|\le2\) and
\(h_{S,i}\le2+\beta_S\Delta^2/r\le2+2\eta\Delta\le3\eta\Delta\), since \(r\ge\Delta/2\) and \(\beta_S\le\eta\). Since \(m_S\ge m-\eta\Delta\) and \(m\ge0.49\Delta\),
the number \(f_S\) of free vertices in \(S\) satisfies
\(f_S=m_S-h_{S,i}\ge m-4\eta\Delta\ge m/2\).
In particular, \(f_A-f_B=s-h_{A,i}+h_{B,i}=-s_i\), so the two
numbers of free vertices differ by at most two.
Both matrices below have rows and columns indexed by \(V(\mathcal H)\).
An entry gives the probability of going from the vertex of its row
to the vertex of its column. We give all unspecified entries value
zero. If a row sum is less than one, we discard the walk with
probability equal to the difference.

The matrix \(\mathsf M=\mathsf M_i\) of matching steps gives weight
one to each edge of \(M_i\). In a bipartite core it gives weight
\(1/\max\{f_A,f_B\}\) to each pair of free vertices in opposite
parts. The row sum at a free vertex of \(A\) is therefore
\(f_B/\max\{f_A,f_B\}\), and similarly with \(A,B\) interchanged.
The deficit is zero on the smaller side and at most
\(2/\max\{f_A,f_B\}\le4/m\) on the larger side.

To define the \defn{reserve matrix} \(\mathsf Q\), first give each
edge of \(\mathcal R\) weight \(1/d_0\), adding the weights of parallel
edges. At a vertex \(x\) of a bipartite core let \(g_x\) be the
sum of these weights.
The exchanges in Theorem~\ref{prop:stages} change no reserve steps
into bipartite cores. Thus the boundary degree split
of Lemma~\ref{fd:split}, and the difference \(\Delta s\) of the boundary
degree sums, give
\[
 g_x\le 2\cdot10^{-4},\qquad \sum_{x\in S}g_x\le2\eta \Delta,\qquad
 \Bigl|\sum_{x\in A}g_x-\sum_{x\in B}g_x-s\Bigr|\le\frac{61(N+2)}{\gamma_1}.
\]
Indeed, by Lemma~\ref{fd:split} the reserved boundary degree at \(x\) is within \(6\) of \(\gamma_1/4\) times its boundary degree,
which is at most \(10^{-4}\Delta+1\); the parts have at most \((N+2)\Delta\) vertices; the boundary degree sums of
\(A\) and \(B\) differ by \(\Delta s\); and \(1\le(\gamma_1/4)\Delta/d_0\le1+13/(\gamma_1\Delta)\), \(d_0\ge\gamma_1\Delta/5\) and \(|s|\le\eta\Delta\).

Write \(b_x=1-g_x,\ b_S=\sum_{x\in S}b_x\). Complete \(\mathsf{Q}\)
by giving shortcut reserve steps between opposite vertices weight
\(b_xb_y/\max(b_A,b_B)\). This is at least \((1-2\cdot10^{-4})^2/m\ge0.99/m\). We have \(b_S\ge|S|-2\eta\Delta\ge m/3\) and
\(|b_A-b_B|\le61(N+2)/\gamma_1\), so the row deficits of \(\mathsf{Q}\)
at bipartite cores are at most \(183(N+2)/(\gamma_1m)\le380(N+2)/(\gamma_1\Delta)\). At a vertex in \(V\) the deficit
is at most \((1+64\log^2\Delta/(\theta\gamma_1))/d_0\le400\log^2\Delta/(\theta\gamma_1^2\Delta)\), by the loss of original reserved
edges in Theorem~\ref{prop:stages}. The row deficits of \(\mathsf{M}\)
are at most \(4/m\le9/\Delta\) except at missed vertices in \(V\), where the row
is zero. Both matrices are symmetric and substochastic, that is,
they have nonnegative entries and row sums at most one. Thus
neither increases the maximum norm of a vector. For either
matrix \(\mathsf A\) and any real vector \(f\), Cauchy--Schwarz
in each row and the bound on the column sums give
\[
 \|\mathsf A f\|_2^2
 \le\sum_x\sum_y\mathsf A(x,y)f(y)^2\le\|f\|_2^2.
\]
Since \(\mathsf{Q}(x,y)\le 2/d_0\) on actual adjacencies and
\(\mathsf{Q}(x,y)\le3/m\) on shortcut ones, we may use the common
bound \(\mathsf{Q}(x,y)\le 100/(\gamma_1\Delta)\).

\subsection{Small edge-cuts and a level set}

The following estimates use the constants \(N_0\) and \(\gamma_0\) of Section~\ref{sec:constants},
chosen before \(N>2N_0\), and the gap \(\beta_1\) of Lemma~\ref{fd:cover}. Let \(\beta_0=\gamma_0\beta_1/100\).
Let \(W\) consist of \(V\) and the occupied vertices of
bipartite cores in one preliminary matching. The estimate also
holds for \(W=V\). For a vertex \(x\) and a set \(U\) in
\(\mathcal H\), write \(\mathsf Q(x,U)=\sum_{y\in U}\mathsf Q(x,y)\).
We denote the total weight of reserve steps from \(U\) to its
complement by \(\partial_{\mathsf Q}(U)\).

\Needspace{5\baselineskip}
\begin{lemma}\label{walk:cut}
If \(40N_0\eta<\gamma_0/4\) and \(\Delta\) is large, then every \(U\subseteq V(\mathcal H)\) with
\(|U|\le N_0\Delta\) and \(|U\cap W|\ge\gamma_0\Delta\) satisfies
\[
   \partial_{\mathsf Q}(U)=\sum_{x\in U,y\notin U}\mathsf{Q}(x,y)\ge\beta_0\Delta
   .
\]
\end{lemma}
\begin{proof}
Suppose to the contrary that \(\partial_{\mathsf Q}(U)<\beta_0\Delta\). For a bipartite core \(A\cup B\)
let \(\phi_A=|A\cap U|/m_A\) and \(\phi_B=|B\cap U|/m_B\).
The shortcut steps leaving \(U\) in this core have total weight
at least
\[
\begin{aligned}
   \frac{0.99 m_A m_B}{m}(\phi_A+\phi_B-2\phi_A\phi_B)
   &\ge\frac{0.99 m_A m_B}{2m}\min(\phi_A+\phi_B,2-\phi_A-\phi_B)\\
   &\ge0.12\,m\min(\phi_A+\phi_B,2-\phi_A-\phi_B).
\end{aligned}
\]
For each bipartite core, add all its remaining vertices to \(U\)
or delete all its vertices from \(U\), whichever changes fewer
vertices. Since \(m_A,m_B\le m\), this changes at most \(m\min(\phi_A+\phi_B,2-\phi_A-\phi_B)\) vertices of
this core, and so fewer than \(9\beta_0\Delta\) vertices in all. Each change
alters the weight of the edge-cut by at most one, so the rounded set \(U'\) satisfies
\(\partial_{\mathsf Q}(U')<10\beta_0\Delta\).
It has size below \(N\Delta\)
and contains at most \(4N_0\) bipartite cores, since each has at least
\(0.49\Delta\) vertices. Even discounting
all their occupied vertices, at most \(6\eta \Delta\) per bipartite core, and the changed vertices,
at least \(\gamma_0\Delta-24N_0\eta\Delta-9\beta_0\Delta\ge\gamma_0\Delta/2\) vertices of \(U'\) lie in \(V\).

Every actual edge of \(\mathcal R\) has weight at least \(1/d_0\) in \(\mathsf Q\), so fewer than
\(10\beta_0\Delta d_0\) actual edges of \(\mathcal R\) leave \(U'\). In the graph \(\mathcal G\) the vertices of bipartite cores in \(U'\) all
lie on long sides and none of them is covered by \(M_{\rm aux}\). Thus no
discarded auxiliary edge is internal to the set.
By Lemma~\ref{fd:split} and the proof of Lemma~\ref{lem:protection}, \(2e_{\mathcal R}(U')\) differs from
\(\gamma_1/4\) times twice the number of actual edges inside \(U'\) by at most \(48\Delta^{3/4}|U'|\),
and the degree of each vertex of \(U'\) in \(\mathcal R\), counting only actual edges, differs from \(\gamma_1/4\) times its
number of actual edges by at most \(10+64\log^2\Delta/(\theta\gamma_1)\). Subtracting twice the induced count from the degree sum,
counting edges throughout with multiplicity, at most
\((4/\gamma_1)\bigl(10\beta_0\Delta d_0+49N\Delta^{7/4}\bigr)\le11\beta_0\Delta^2\)
actual edges leave \(U'\), for large \(\Delta\). Restore the
edges retained between the two partite sets. This restores degree \(\Delta\) there and
adds no edge to the edge-cut.

On every ordinary padding graph the virtual minimum degree is
at least \(0.9\Delta\) and twice the number of virtual edges inside a set of at most \(N\Delta\) vertices is at most \(0.05\Delta\) times its size.
Thus at least \(0.85\Delta\) virtual edges per vertex leave \(U'\) on average from its vertices in these graphs, so there are at most
\(13\beta_0\Delta\) such vertices. Delete them; this adds at most \(13\beta_0\Delta^2\) edges of \(G\) to the edge-cut. The remaining set \(U''\) consists
of whole bipartite cores and at least \(\gamma_0\Delta/2-13\beta_0\Delta\ge\gamma_0\Delta/4\) exterior vertices, and at most
\(24\beta_0\Delta^2\) edges of \(G\) leave it. Hence
\(2e_G(U'')\ge\Delta|U''|-24\beta_0\Delta^2\ge(1-96\beta_0/\gamma_0)\Delta|U''|>(1-\beta_1)\Delta|U''|\), contradicting
Lemma~\ref{fd:cover}.
\end{proof}

\Needspace{5\baselineskip}
\begin{lemma}\label{walk:level}
Let \(f\) be a nonnegative function on \(V(\mathcal H)\) with
\(\sum_xf(x)\le1\), and let \(g=\mathsf{Q}f\). Let \(N_0\ge4/t_0\), suppose that the hypotheses of
Lemma~\ref{walk:cut} hold, and let \(\gamma_2=(t_0\beta_0)^2/(16N_0)\). If \(\|f\|_2^2-\|g\|_2^2\le \gamma_2/\Delta\),
then for some \(t\in[t_0/(2\Delta),t_0/\Delta]\) the set
\(\{x:f(x)+g(x)>t\}\) contains \(\{x:g(x)>t_0/\Delta\}\),
has size at most \(N_0\Delta\), has edge-cut at most
\(2\sqrt{2N_0\gamma_2}\,\Delta/t_0=\beta_0\Delta/\sqrt2\), and
contains fewer than \(\gamma_0\Delta\) vertices of \(W\).
\end{lemma}
\begin{proof}
Write \(\phi=f+g\). Splitting \(\phi(x)-\phi(y)\) into
\(f(x)-g(y)\) and \(g(x)-f(y)\) gives
\[
  \sum_{x,y} \mathsf{Q}(x,y)(\phi(x)-\phi(y))^2\le 4\gamma_2/\Delta .
\]
Indeed, by symmetry and the row sum bound,
\[
 \sum_{x,y}\mathsf{Q}(x,y)(f(x)-g(y))^2
 \le\|f\|_2^2+\|g\|_2^2-2\langle \mathsf{Q}f,g\rangle
 =\|f\|_2^2-\|g\|_2^2.
\]
The other square has the same sum. For \(t_0/(2\Delta)\le t\le t_0/\Delta\),
the set \(U_t=\{x:\phi(x)>t\}\) has size at most \(N_0\Delta\), since
\(\sum_x \phi(x)\le2\). A pair \(x,y\) contributes to the edge-cut
only for levels between \(\phi(x)\) and \(\phi(y)\). Hence the integral
of \(\partial_{\mathsf Q}(U_t)\) over this interval of levels is at most
\[
  \tfrac12\sum_{\max(\phi(x),\phi(y))>t_0/(2\Delta)}
       \mathsf{Q}(x,y)|\phi(x)-\phi(y)|\le \sqrt{2N_0\gamma_2},
\]
by Cauchy--Schwarz with total weight at most \(2N_0\Delta\)
in this sum. Average over the interval of length \(t_0/(2\Delta)\) and apply Lemma~\ref{walk:cut}.
\end{proof}

\subsection{Exceptional starts and return probabilities}\label{sec:exceptional}

Recall the constants \(\lambda_2\), \(t_0\), \(N_0\), \(\gamma_0\) and \(\varepsilon_0\) of Section~\ref{sec:constants}. A possible transfer start
\(x\in V\) is \defn{exceptional} if some bipartite core with
partite sets \(A,B\) satisfies
\(\mathsf Q(x,A\cup B)>\varepsilon_0\).
Assign each such vertex to one such bipartite core. We can make the
assignments as soon as \(\mathcal R_0\) is chosen. The exchanges
that produce \(\mathcal R\) change only edges between ordinary
padding graphs or between \(V_{\rm ext}\) and ordinary padding graphs.

A short-side vertex of an ordinary padding graph has no reserve step to a
bipartite core. Each assigned vertex has more than \(\varepsilon_0 d_0\) edges
to its bipartite core, so each assigned set has size at most
\(2\eta \Delta^2/(\varepsilon_0 d_0)\le10\eta\Delta/(\varepsilon_0\gamma_1)\le\Delta\). These
disjoint sets form the family \(\mathcal X\) that we specify in
Theorem~\ref{prop:stages}. We shall send an exceptional
miss straight into its bipartite core. The next estimate is for
the remaining starts.

\Needspace{5\baselineskip}
\begin{lemma}\label{walk:return}
Let \(h=2+\lceil100/(\gamma_1\gamma_2)\rceil\). Then
\(\mathsf{Q}^{2h}(x,x)\le1/(\lambda_2\Delta)\) for every nonexceptional \(x\in V\).
\end{lemma}
\begin{proof}
By the choice of \(t_0\), \(\gamma_0\) and \(\varepsilon_0\),
\[
             t_0+2(100/\gamma_1)^2\gamma_0+600N_0\varepsilon_0/\gamma_1\le 1/\lambda_2 .
\]
For \(f=\mathsf{Q}^{j-1}\mathbf e_x\) and \(g=\mathsf{Q}f\), the squared norm losses
\(\|f\|_2^2-\|g\|_2^2\) for \(j\ge2\) sum to at most
\(\|\mathsf{Q}\mathbf e_x\|_2^2\le 100/(\gamma_1\Delta)\), so fewer than \(100/(\gamma_1\gamma_2)\) of them exceed \(\gamma_2/\Delta\).
Hence some odd \(j\) with \(3\le j\le3+200/(\gamma_1\gamma_2)\) has loss at most \(\gamma_2/\Delta\).
Use Lemma~\ref{walk:level} with \(W=V\). Its upper level set contains
fewer than \(\gamma_0\Delta\) vertices in \(V\). It also contains fewer
than \(\gamma_0\Delta\) vertices in total on bipartite cores where it contains
at most half the vertices. Indeed, by the proof of Lemma~\ref{walk:cut}, such vertices
number at most \(9\) times the edge-cut, so fewer than \(7\beta_0\Delta\le\gamma_0\Delta\).
There are at most \(6N_0\) other bipartite cores meeting the set,
since each contributes at least \(0.49\Delta/2\) vertices. Their total
first-step mass from \(x\) is at most \(6N_0\varepsilon_0\).
Outside the upper level set \(g\le t_0/\Delta\), and everywhere \(g\le 100/(\gamma_1\Delta)\).
Thus
\[
 \mathsf{Q}^{j+1}(x,x)=\sum_y \mathsf{Q}(x,y)g(y)
 \le \frac{t_0+2(100/\gamma_1)^2\gamma_0+600N_0\varepsilon_0/\gamma_1}{\Delta}
 \le\frac{1}{\lambda_2\Delta}.
\]
Even return probabilities decrease, being squared norms of successive
columns, and \(2h\ge4+200/(\gamma_1\gamma_2)\ge j+1\).
\end{proof}

\subsection{Distributions for the transfers}\label{sec:transferdist}

For each nonexceptional missed vertex we need a distribution on
paths whose terminal probabilities remain small even after summing
over all starts. The next lemma provides such distributions when the
missed vertices are spread out. We verify its hypothesis in Step~1 of
the proof of Theorem~\ref{prop:walks}.

\Needspace{5\baselineskip}
\begin{lemma}\label{walk:flow}
Let \(\ell_2=\lceil100h^2\lambda_2/\gamma_1\rceil\), with \(h\) as in Lemma~\ref{walk:return}.
Let \(M_i\) be a preliminary matching, and suppose that every set
\(X\) of nonexceptional vertices of \(V\) missed by \(M_i\) satisfies
\begin{equation}\label{walk:energy}
       \|\mathsf{Q}\mathbf1_X\|_2^2\le 200g_0|X|/(\gamma_1\Delta),\qquad
       \|\mathsf{Q}^h\mathbf1_X\|_2^2\le 2g_0|X|/(\lambda_2\Delta).
\end{equation}
Then the nonexceptional vertices of \(V\) missed by \(M_i\) admit
distributions on simple paths consisting of at most \(\ell_2\) pairs
of steps \(\mathsf{Q},\mathsf{M}\), where \(\mathsf M=\mathsf M_i\).
Each path uses at least one pair, avoids \(F\) and meets no
missed vertex in \(V\) after its start. At each vertex of \(\mathcal H\)
the sum of terminal
probabilities over these starts is at most \(\tau_2/\Delta\), where
\(\tau_2=2048g_0/\lambda_2\). Each path has probability at most twice
its probability in the walk with uniform length in pairs from
\(1\) to \(\ell_2\).
\end{lemma}
\begin{proof}
Let \(X\) be a set of nonexceptional vertices of \(V\) missed by
\(M_i\), and give one unit of mass to each start in \(X\). In the uniform mixture the density before
the last matching step is
\[
       f=\frac1{\ell_2}\sum_{j=0}^{\ell_2-1}(\mathsf{Q}\mathsf{M})^j\mathsf{Q}\mathbf1_X .
\]
For a unit vector \(g\) set \(g_j=(\mathsf{M}\mathsf{Q})^jg\). Telescoping and
contraction give
\[
 \|g_j-\mathsf{Q}^{2h}g_j\|_2\le h\|(I-\mathsf{Q}^2)g_j\|_2
 \le h\sqrt{\|g_j\|_2^2-\|g_{j+1}\|_2^2}.
\]
For the last inequality expand the square, using
\(\|\mathsf{Q}^2g_j\|_2\le\|\mathsf{Q}g_j\|_2\) and \(\|\mathsf{M}\mathsf{Q}g_j\|_2\le\|\mathsf{Q}g_j\|_2\).
By Cauchy--Schwarz and telescoping,
\[
 \frac{1}{\ell_2}\sum_{j=0}^{\ell_2-1}\|g_j-\mathsf Q^{2h}g_j\|_2
 \le \frac{h}{\sqrt{\ell_2}}
 \bigl(\|g\|_2^2-\|g_{\ell_2}\|_2^2\bigr)^{1/2}\le\frac{h}{\sqrt{\ell_2}}.
\]
Now \(\langle g,f\rangle\) is the average of
\(\langle g_j,\mathsf Q\mathbf1_X\rangle\).
Replacing \(g_j\) by \(\mathsf Q^{2h}g_j\) changes this average by
at most \(h\|\mathsf Q\mathbf1_X\|_2/\sqrt{\ell_2}\).
By symmetry we may move \(\mathsf Q^{2h}\) to the second argument.
Taking the supremum over unit vectors \(g\) gives
\[
 \|\mathsf{M}f\|_2\le\|f\|_2\le
 \|\mathsf{Q}^{2h+1}\mathbf1_X\|_2+\frac{h}{\sqrt{\ell_2}}\|\mathsf{Q}\mathbf1_X\|_2
 \le 2\sqrt{2g_0|X|/(\lambda_2\Delta)}
\]
by \eqref{walk:energy}, since \(h^2\cdot200g_0/(\gamma_1\ell_2)\le2g_0/\lambda_2\).

Discard walks using a protected edge, meeting a missed vertex
of \(V\) after the start or repeating a vertex of \(\mathcal H\). At each
reserve step the first two conditions cost at most \(10\log^2 \Delta/(\gamma_1\Delta)\) and
\(20g_0/(\gamma_1\Delta^{2/3})\), respectively. Indeed, at most
\(2\log^2\Delta\) edges of \(F\) meet a vertex, each edge of
\(\mathcal R\) has weight \(1/d_0\) in \(\mathsf Q\), at most
\(2g_0\Delta^{1/3}\) missed vertices of \(V\) lie in a neighborhood by
Theorem~\ref{prop:balance}, and \(d_0\ge\gamma_1\Delta/5\). Earlier vertices and their
deterministic matching partners cost at most \((4\ell_2+2)\cdot100/(\gamma_1\Delta)\) per reserve step,
and at a random matching step earlier vertices cost at most \(9(\ell_2+1)/\Delta\).
Including row deficits, and since \(\ell_2\) does not depend on \(\Delta\), this leaves mass at least \(1-\Delta^{-1/2}\) per start for large \(\Delta\).

We want a distribution of total mass one at each start with at
most \(\tau_2/\Delta\) mass arriving at any one vertex. To obtain
it, form a network with a vertex for each start and a vertex for
each possible last vertex. Use separate copies for these two roles.
Join the source to each start by an arc of capacity one. For each
surviving path add an arc from its start to its last vertex of
capacity twice its probability. Join each last vertex to the
sink by an arc of capacity \(\tau_2/\Delta\).

Consider a source-sink cut with sets \(X\) of starts and \(Y\)
of last vertices on the source side. The arcs leaving the source
account for every start outside \(X\). If \(|Y|\ge |X|\Delta/\tau_2\),
the arcs from \(Y\) to the sink have total capacity at least
\(|X|\). Otherwise, by Cauchy--Schwarz and the norm estimate,
the original probability from \(X\) of ending in \(Y\) is at most
\[
  \sqrt{|Y|}\,\|\mathsf{M}f\|_2
  \le 2\sqrt{2g_0/(\lambda_2\tau_2)}\,|X|=|X|/16.
\]
Thus the arcs from \(X\) to last vertices outside \(Y\) have total
capacity at least \(2(1-\Delta^{-1/2}-1/16)|X|\ge |X|\).
In either case the capacity of the cut is at least the total
number of starts. The max-flow min-cut theorem gives a flow
saturating every arc from the source. At each start assign each
surviving path the flow on its arc. These probabilities sum to
one, each is at most twice its original value, and the capacities
at the sink give the required bound at every last vertex.
\end{proof}

\subsection[Proof of Theorem~\ref*{prop:walks}]{Proof of Theorem~\ref{prop:walks}}\label{sec:walksproof}

\begin{proof}
\stephead{1}{choosing the weights for balancing}

For \(x,y\in V\), allowing \(x=y\), let
\[
 \omega(x,y)=
 \begin{cases}
 \Delta\max\{\gamma_1\mathsf{Q}^2(x,y)/100,\lambda_2\mathsf{Q}^{2h}(x,y)\}
       &\text{if neither vertex is exceptional},\\
 1 &\text{if both are assigned to the same core},\\
 0 &\text{otherwise}.
 \end{cases}
\]
These weights are symmetric and at most one by the bound on
\(\mathsf{Q}(x,y)\) and Cauchy--Schwarz on the columns of \(\mathsf{Q}^h\) in
Lemma~\ref{walk:return}. Extend the vector \(\mathbf a=(a_x)_{x\in V}\)
by zero. Each neighbor contributes at most two edges, and
shortcut reserve steps end outside \(V\). Hence Theorem~\ref{prop:stages}
and contraction give, for nonexceptional \(x\),
\[
 \sum_{y\in V}\omega(x,y)a_y
 \le \Delta(\gamma_1/100+\lambda_2)\|\mathsf{Q}\mathbf a\|_\infty
 \le \Delta(\gamma_1/100+\lambda_2)\frac{2(20+30/\gamma_1)\Delta}{Nd_0}\le \Delta
\]
since \(d_0\ge\gamma_1\Delta/5\) and \(N\ge10(1+\lambda_2)(20+30/\gamma_1)/\gamma_1\); this does not depend on \(h\). For exceptional
\(x\) the sum is at most \(9|A|+\Delta^{4/5}\le90\eta\Delta/(\varepsilon_0\gamma_1)+\Delta^{4/5}\le\varepsilon_c \Delta/10\) by the tests on the set \(A\in\mathcal X\)
assigned to the same core, by the choice of \(n\) and for large \(\Delta\).

Apply Theorem~\ref{prop:balance}. At most \(2g_0\) exceptional
starts for a given color are assigned to any one bipartite core.
For any set \(X\) of nonexceptional missed vertices for that color,
\(\sum_{x,y\in X}\omega(x,y)\le 2g_0|X|\). Since \(\mathsf{Q}\) is symmetric,
the two terms in the maximum give the inequalities~\eqref{walk:energy}
for every such \(X\). Thus the hypothesis of Lemma~\ref{walk:flow}
holds for every color.

\stephead{2}{creating two misses or stopping at a bipartite core}

A path will be used in either direction when both ends belong to
\(V\). We want its weight to be independent of that direction.
We also want very little total weight ending on a bipartite core,
even if many walks spend a long time there. Consequently
we reduce the stopping probability on vertices of bipartite cores. To preserve
reversal we first reduce the weights of the reserve steps symmetrically.

Recall that \(\delta'=\delta/(10\lambda_\beta)\), and let
\(\sigma=\tau\gamma_1\gamma_2/3300\), so that \(\sigma<\tau/100\). Multiply the actual entries of \(\mathsf{Q}\)
by \(1-\sigma\) and the shortcut ones by \(1-\sigma\delta'\),
giving \(\mathsf{Q}'\). Let
\[
 \sigma_x=\begin{cases}
       \sigma & x\in V,\\
       \sigma(\delta'+(1-\delta')g_x) & x\text{ on a bipartite core}.
             \end{cases}
\]
The sum of row \(x\) of \(\mathsf{Q}'\) plus \(\sigma_x\) is between
\(1-400(N+2)\log^2\Delta/(\theta\gamma_1^2\Delta)\) and one. Start in \(V\) with a
matching step. After each matching step to \(x\), stop with
probability \(\sigma_x\) or make a reserve step using the weights of
\(\mathsf{Q}'\), followed by another matching step. Lose any deficit
mass. Keep outcomes with \(2\le j\le \ell_3\) reserve steps,
where
\[
 \ell_3=\left\lceil\frac{\log(100/\tau)}{\sigma\delta'}\right\rceil .
\]
Thus \(\sigma \ell_3\le h_1\) for the number \(h_1=1+\log(100/\tau)/\delta'\) of Section~\ref{sec:constants}, which does not depend on \(\sigma\). From a matched start this keeps mass at least \(1-\tau/20-\Delta^{-1/2}\).
Indeed early stopping costs at most \(2\sigma\), late stopping
at most \((1-\sigma\delta')^{\ell_3+1}\le\tau/100\).
Each reserve step reaches missed vertices in \(V\) with probability
at most \(2g_0\Delta^{1/3}\cdot2/d_0\le20g_0/(\gamma_1\Delta^{2/3})\), since by Theorem~\ref{prop:balance} there are
at most \(2g_0\Delta^{1/3}\) such neighbors, each contributing at most \(2/d_0\).
Since \(\ell_3\) does not depend on \(\Delta\), the total loss
here and from row deficits is at most
\(\ell_3\cdot20g_0/(\gamma_1\Delta^{2/3})+(2\ell_3+2)400(N+2)\log^2\Delta/(\theta\gamma_1^2\Delta)\le\Delta^{-1/2}\) for large \(\Delta\).

Before the final stopping decision, the transition matrix for
\(j\) reserve steps is \(\mathsf L_j=\mathsf M(\mathsf Q'\mathsf M)^j\).
Transposing reverses the order of these symmetric factors and
gives the same product. For all starting vertices, including those
in bipartite cores, let
\(\mathsf L(x,y)=\sum_{j=2}^{\ell_3}\mathsf L_j(x,y)\sigma_y\).
This matrix is substochastic. It is symmetric on \(V\) since
\(\sigma_x=\sigma\) for \(x\in V\). For \(y\) in a bipartite core,
\[
  \sum_{x\in V}\mathsf L(x,y)=\frac{\sigma_y}{\sigma}\sum_{x\in V}\mathsf L(y,x)
                            \le\delta'+(1-\delta')g_y .
\]
Summing over a bipartite core gives at most \(2\delta'm+4\eta \Delta\),
which is at most \(3\delta'm\) since \(4\eta\le0.49\delta'\) by the choice of \(n\).

\subsubsection*{Spreading the ends in \(V\)}
Fix \(x\in V\) and set \(f_1=\mathsf{M}\mathbf e_x\),
\(f_{j+1}=\mathsf{M}\mathsf{Q}'f_j\). After one reserve step the maximum entry is at
most \(100/(\gamma_1\Delta)\), and \(\|f_2\|_2^2\le 100/(\gamma_1\Delta)\). Consequently
\[
 \sum_{j=2}^{\ell_3}(\|f_j\|_2^2-\|\mathsf{Q}f_j\|_2^2)
  \le\sum_{j=2}^{\ell_3}(\|f_j\|_2^2-\|f_{j+1}\|_2^2)
  \le 100/(\gamma_1\Delta) ,
\]
using \(\mathsf{Q}'f_j\le \mathsf{Q}f_j\) and contraction by \(\mathsf{M}\).
By the choices of \(t_0\) and \(\gamma_0\) in Section~\ref{sec:constants}, \(h_1t_0\le\tau_0/4\) and \(100h_1\gamma_0/\gamma_1<\tau/32\).
By Lemma~\ref{walk:level}, whenever the norm loss
at \(\mathsf{Q}\) is at most \(\gamma_2/\Delta\), fewer than \(\gamma_0\Delta\) vertices
of \(W\) have \(\mathsf{Q}f_j>t_0/\Delta\). Only vertices in \(W\) can enter \(V\)
on a matching step, and there the transition is a partial
matching. Hence the sum of positive excesses over \(t_0/\Delta\) in
the \(V\) entries of \(\mathsf{M}\mathsf{Q}'f_j\) is at most \(100\gamma_0/\gamma_1\).
At most \(100/(\gamma_1\gamma_2)\) lengths fail the norm test. The total excess
of \(\mathsf L(x,\cdot)\) on \(V\) over \(h_1t_0/\Delta\) is therefore at most
\[
             100h_1\gamma_0/\gamma_1+100\sigma/(\gamma_1\gamma_2) < \tau/32+\tau/32=\tau/16
\]
by the choice of \(\sigma\). At entries above
\(\tau_0/\Delta\ge4h_1t_0/\Delta\), more than half the mass is excess. Discard these
entries between vertices in \(V\); this loses at most \(2\cdot\tau/16=\tau/8\) in each row.

Finally discard walks using a protected edge or repeating a
vertex of \(\mathcal H\). At a reserve step the protected edges cost at most
\(2\log^2 \Delta/d_0\le10\log^2\Delta/(\gamma_1\Delta)\) by the singleton bounds on \(F\).
Earlier vertices and their mates on matching edges exclude probability at most
\((4\ell_3+4)\cdot100/(\gamma_1\Delta)\) by the entry bound. At a random matching step
earlier vertices cost at most \(2(2\ell_3+2)/m\le9(\ell_3+1)/\Delta\), since \(f_S\ge m/2\).
Over at most \(2\ell_3+1\) steps this loses at most \(\Delta^{-1/2}\) in a row for large \(\Delta\). All deletions are invariant
under reversal for paths with two ends in \(V\).
Identify the two orientations of each such path, using its
common weight once, and use the private leaves for the other paths.
Since \(\tau/20+\tau/8+2\Delta^{-1/2}<\tau\) for large \(\Delta\), this gives the row estimates of Theorem~\ref{prop:walks}.
To bound the weight of paths through a vertex, start one unit of mass at each vertex in \(V\).
The mass at a fixed vertex at any step is at most one by the
column sums, so the paths through a vertex have total weight at most \(2\ell_3+2\). A specified reserve edge
takes at most \(200/(\gamma_1\Delta)\) at each step, so the paths using it have total weight at most \(200\ell_3/(\gamma_1\Delta)\).
The bound \(100/(\gamma_1\Delta)\) at each reserve step shows that forbidding reserve steps on a set of actual edges
of maximum degree at most \(d\) costs at most \(100\ell_3d/(\gamma_1\Delta)\) in each row.
This completes part~(1).

\stephead{3}{a distribution for each transfer}

For an exceptional missed vertex insert a uniformly chosen
unprotected edge of \(\mathcal R\) to a free vertex of its
assigned bipartite core and stop. There are at least \(\varepsilon_0 d_0/2\)
choices. Indeed the two partite sets together have at most
\(4+(\beta_A+\beta_B)\Delta^2/r\le4+4\eta \Delta\) occupied vertices. Each
excludes at most two edges. The protected edges cost at most \(2\log^2\Delta\) more, and
\(\varepsilon_0 d_0-8-8\eta\Delta-2\log^2\Delta\ge\varepsilon_0 d_0/2\), since \(8\eta\Delta\le\varepsilon_0\gamma_1\Delta/20\le\varepsilon_0 d_0/4\) by the choice of \(n\), for large \(\Delta\). For the other missed vertices we use the distributions of
Lemma~\ref{walk:flow}. Its hypothesis holds for every color by Step~1.

\stephead{4}{choosing the transfers simultaneously}

Choose independently one outcome at each missed vertex in \(V\)
in each matching, using the single edge at exceptional starts and
Lemma~\ref{walk:flow} elsewhere. We impose the following conditions
on these choices. During the tests \(\mathcal T,T_i,Y_i\) refer
to the proposed terminals in \(V\), their exterior subsets by
matching and the corresponding neighborhoods in \(J\).

\subsubsection*{Specifications and conflicts}
A specification prescribes outcomes of \(k\) distinct variables.
Give it weight \(2^k\) times its probability. For a test counting
at most one hit per variable with mean \(m'\), forbidding all
specifications of \(k\) hits costs total weight at most
\[
           (2m')^k/k!\ \le\ (2\mathrm e m'/k)^k .
\]
This follows by expanding the power of the sum of the hitting
probabilities. To bound incident weight at one variable we may
fix its hitting outcome, apply the same bound to the other
\(k-1\) hits and average with twice the outcome probabilities.

For a fixed color the sum of probabilities of visits after the initial step at a
fixed vertex is at most
\begin{equation}\label{walk:visit}
 \frac{80g_0\ell_2}{\gamma_1\Delta^{2/3}}+\frac{40g_0}{\varepsilon_0\gamma_1\Delta}\le\frac{81g_0(\ell_2+1)}{\gamma_1\Delta^{2/3}}.
\end{equation}
Indeed, at the first reserve step at most
\(2g_0\Delta^{1/3}\) distinct neighbors can be starts and each sends
weight at most \(2/d_0\le10/(\gamma_1\Delta)\). Column sums at most one bound the
subsequent steps; a path has at most \(2\ell_2\) vertices after its start, and the flow costs a factor two.
For single-edge choices use the bound of \(2g_0\) starts assigned to the
bipartite core, the lower bound \(\varepsilon_0 d_0/2\ge\varepsilon_0\gamma_1\Delta/10\) on their choices and at most two edges to any one vertex. For any edge of \(\mathcal H\), the sum of the probabilities
that it is inserted, over all early colors, is at most \(41\Delta^{-1/5}/(\varepsilon_0\gamma_1)\).
Indeed, for first reserve steps use \(a_x\le\Delta^{4/5}\) at each end and probability
at most \(20/(\varepsilon_0\gamma_1\Delta)\) per edge; for later reserve steps multiply the bound~\eqref{walk:visit} at the two ends by
\(2\cdot10/(\gamma_1\Delta)\) and sum over at most \(\Delta\) matchings.

Forbid pairs meeting in \(\mathcal H\) for the same color or inserting the same
actual edge anywhere. Two different parallel edges are distinct
for the latter condition. Against any fixed path the conflicting
outcomes have total probability at most
\((2\ell_2+2)\cdot81g_0(\ell_2+1)/(\gamma_1\Delta^{2/3})+41\ell_2\Delta^{-1/5}/(\varepsilon_0\gamma_1)\le\Delta^{-1/6}\), since starts are distinct for a given color and no other path
can visit a start. Also forbid coincident terminals in \(V\)
anywhere and \(J\)-adjacent terminals for the same color. Against
one fixed outcome these cost at most
\((r+\Delta)\tau_2/\Delta\le2\tau_2\) by Lemma~\ref{walk:flow}.
Thus pairs so far cost at most \(8\tau_2+4\Delta^{-1/6}\) in incident
weight per variable.

\subsubsection*{Changed vertices and ends in bipartite cores}
Count paths meeting each original neighborhood, ordinary padding graph
or whole bipartite core for a given color, and paths meeting a given vertex
over all early colors. Such a set has at most \(2n_{\rm pad}\) vertices and contains at most \(4g_0\Delta^{1/3}\) starts,
so by~\eqref{walk:visit} the first means are at most \(2\cdot10^5Ng_0(\ell_2+1)\Delta^{1/3}/\gamma_1\). The last are at most
\(\Delta^{4/5}+\Delta\cdot81g_0(\ell_2+1)/(\gamma_1\Delta^{2/3})\le2\Delta^{4/5}\)
including the starts. Forbid counts at
\(\lfloor \Delta^{7/8}/(2\ell_2+2)\rfloor\). The weight per test is
smaller than every inverse polynomial in \(\Delta\), so we can
impose all the visit limits of Theorem~\ref{prop:walks}.

At a bipartite core the mean number of terminations from nonexceptional
starts for a fixed color is at most \(2\tau_2 m/\Delta\).
Forbid \(k=10\lceil m/\Delta\rceil\) of them. A fixed outcome has
at most one terminal bipartite core, so the incident weight is bounded by
\[
            2\left(\frac{4\mathrm e\tau_2 m}{\Delta(k-1)}\right)^{k-1}.
\]
This is at most \(2(4\mathrm e\tau_2/9)^9\le2(2\tau_2)^9\), since \(k-1\ge9m/\Delta\).
Over all matchings forbid \(\lceil\varepsilon_c m/2\rceil\) such
terminations there. Their mean is at most \(2\tau_2 m\), and since \(\tau_2\le\varepsilon_c/100\), the weight prescribing a variable is at most
\(2\cdot2^{1-\varepsilon_cm/2}\), smaller than every inverse power of \(\Delta\).
Exceptional starts cost at most \(2g_0\) per matching and at most
\(\varepsilon_c \Delta/10\) altogether there.

\subsubsection*{Bounding the light weight}
Recall from Section~\ref{sec:constants} that \(j_0\) is the least positive integer such that \(2^{-j_0}\le\lambda_0\), \(2^{j_0/2}\ge4000/\nu\) and
\[
 2\sum_{j\ge j_0}2^{j+1}10^{1-(\nu/400)2^{j/2}}\le\frac1{100}.
\]
At each tight or small part in each matching forbid two exterior
terminals of weight above \(2^{-j_0}\). A given terminal belongs
to at most \(2^{j_0}\) such tests, each involving at most \(2^{j_0}\cdot100\sqrt\beta\,\Delta\)
vertices by the bound on \(\sum_x \omega_S(x)\). Thus their incident weight is at most
\(400\cdot 2^{2j_0}\sqrt\beta\,\tau_2\).
For \(j\ge j_0\) let \(n_{Sj}\) count vertices with weight in
\((2^{-j-1},2^{-j}]\) at \(S\). Since \(\nu\ge2\tau_2\),
in each matching forbid \(k_{Sj}\) terminals in the interval, where
\[
      k_{Sj}=\left\lceil100\nu n_{Sj}/\Delta+(\nu/400)2^{j/2}\right\rceil .
\]
Once one terminal is fixed in this interval, the other \(k_{Sj}-1\) hits cost
at most \(10^{1-k_{Sj}}\) by the factorial bound, since their doubled
mean is at most \(\nu n_{Sj}/\Delta\) and \((\nu/400)2^{j/2}\ge10\) for \(j\ge j_0\).
Since a vertex occurs at most \(2^{j+1}\) times at scale \(j\),
the total incident weight here is at most
\[
          2\sum_{j\ge j_0}2^{j+1}10^{1-(\nu/400)2^{j/2}} .
\]
This is at most \(1/100\) by the choice of \(j_0\). At most one end has weight in
\((2^{-j_0},\lambda_0]\), contributing at most \(\lambda_0\).
Since \(\sum_j 2^{-j}n_{Sj}\le200\sqrt\beta\,\Delta\),
the light weight for a given color is at most
\[
        \lambda_0+2\cdot10^4\nu\sqrt\beta+\frac{\nu}{400}\sum_{j\ge j_0}2^{-j/2}<\frac\nu{16}+\frac\nu4+\frac\nu{100}<\nu,
\]
since \(\lambda_0<\nu/16\) and \(2\cdot10^4\sqrt\beta<200\rho<1/4\).

\subsubsection*{Protecting the weighted paths}
For each \(x\in V\) test \eqref{walk:avg}, bounding indicators
of unions by sums over terminals. A path ending at \(y\in V\)
for color \(i\) contributes at most \(2/r+\tau_0/\Delta\).
Indeed the first two terms use the neighbors of \(y\) in \(J\)
for this color only. The last uses \(r^{-1}\sum_j \mathsf F_j(x,y)\).
Each vertex in \(V\) has terminal probability sum at most \(\tau_2/\Delta\)
for a given color. By \(\Delta(J)\le\Delta\) and the row sums the
mean is at most \(2\tau_2+r\tau_2/\Delta\le3\tau_2\).
Rescale the coefficients into \([0,1]\) by dividing by
\(2/r+\tau_0/\Delta\). The rescaled target in \eqref{walk:avg} is
\(\tau_1=\tau/(2/r+\tau_0/\Delta)\ge\tau\Delta/5\).
Take \(\tau_2\) small so that the mean is at most
\(10^{-4}\tau_1\). At each distinct positive coefficient threshold
forbid \(\lceil16m'+\tau_1/4\rceil\) hits at or above the threshold,
where \(m'\) is their expected count. Integrating counts over
thresholds bounds the weighted sum by \(16\) times its mean plus
\(\tau_1/4\). The factorial bound gives exponentially small weight
at each of polynomially many thresholds per test.

\subsubsection*{Realizing the choices}
All the tests of vanishing weight have polynomial incidence.
Indeed in addition to adjacency in \(\mathcal G\) one may use edges of \(J\),
add cliques on individual padding graphs and bipartite cores, and link each
tight or small part to the exterior vertices with neighbors in it. These relations
have polynomial degrees. Walks and tests use at most \(2\ell_2+2\)
successive steps in them and at most \(\Delta\) matchings. In particular
this argument counts tests meeting a variable even when a test
itself has many specifications.

By the choices in Section~\ref{sec:constants}, \(\tau_2=2048g_0/\lambda_2\) satisfies
\(\tau_2\le\min\{\nu/2,\varepsilon_c/100,10^{-5}\tau\}\) and \(8\tau_2+2(2\tau_2)^9+400\cdot2^{2j_0}\sqrt\beta\,\tau_2<1/20\). Hence all the preceding incident weights sum to
less than \(1/20+1/100+1/100+4\Delta^{-1/6}<1/10\) per variable for large \(\Delta\). These choices
precede \(N\), \(n\) and the walk lengths, since \(2g_0\) is absolute and
the lengths enter only error terms with a negative power of \(\Delta\). Join specifications
sharing a variable. For one on \(k\) variables the complementary
product over neighbors is at least \(\exp(-k/5)>2^{-k}\).
Lemma~\ref{lem:lll} gives an outcome in which no forbidden event occurs.

Interchange along each chosen path, inserting reserve edges and
removing actual matching edges. Ignore shortcut steps.
A shortcut matching step certifies that its two vertices were
free, so every insertion is valid. The paths for a fixed color are
disjoint in \(\mathcal H\), and the actual insertions are distinct
edges of \(E(\mathcal R)\setminus F\). Thus the matchings remain
edge-disjoint. Every missed start is filled and only
terminals in \(V\) give new misses there. The terminal conditions
give the required independence in \(J\) and light weights.

Counting all steps of a transfer, internal incidence changes
cancel. Ignoring a shortcut step has zero signed effect
because it joins opposite partite sets. Thus only termination at a
bipartite core can change its discrepancy, by at most one, including
a single-edge transfer there. The cost at the bipartite core in one
matching is at most \(10\lceil m/\Delta\rceil+2g_0\), and the full cost
is at most
\(\varepsilon_c m/2+\varepsilon_c \Delta/10\le\varepsilon_c m\) since
\(m\ge0.49\Delta\). This proves Theorem~\ref{prop:walks}.
\end{proof}

\section{Choosing the paths simultaneously}\label{sec:holders}

We prove Theorem~\ref{prop:holders}. After the transfers every vertex in \(V\) is missed by at most
one color, and the missed exterior vertices are already colored.
We next give vertex colors to most of the remaining exterior vertices.
An interchange along one path of Theorem~\ref{prop:walks}(1) can free its color
at two of them at once.

We choose the paths in many small rounds. If a path frees color \(i\) at an end
\(x\in V\), then no earlier choice may use \(x\) as an end or
give \(i\) to a neighbor of \(x\) in \(J\). These two requirements
are nearly independent. The first round gives
a useful saving. If two nonadjacent neighbors of a vertex in
\(J\) receive the same color, together they forbid only one color
there. Lemma~\ref{lem:holes} supplies enough such pairs to
compensate for having fewer than \(\Delta\) early colors.

We first sample from the paths of Theorem~\ref{prop:walks}(1), postponing the
restrictions due to the transfers and the intersections in \(\mathcal H\).
This keeps the main errors independent of the number \(\ell_3\) of reserve steps.
We then bound the losses due to these restrictions and to the
limitation of the light weight. Finally, Lemma~\ref{lem:pathmoments} and Lemma~\ref{lem:lll} give
the bounds on the uncolored exterior neighbors simultaneously.

\begin{proof}[Proof of Theorem~\ref{prop:holders}]
\stephead{1}{trials and availability}

For a path \(P\), let \(X_P\) be the set of its ends in \(V\).
Thus \(X_P\) excludes the private leaf of a path ending in a
bipartite core.
Recall that \(J\) has isolated vertices outside \(V_{\rm ext}\), and
that \(\omega_S\) vanishes there. We use all the paths of Theorem~\ref{prop:walks}(1)
with nonadjacent ends, even at vertices of \(\mathcal T\).
Two paths \(P,P'\) \defn{conflict} if \(X_P\cap X_{P'}\ne
\emptyset\), in the same or in different colors, or if they belong to the same color and have adjacent
ends in \(J\). This is the conflict relation of Section~\ref{sec:experiments} for the paths.
We increase the probability of selecting a path in small steps,
as in the sampling argument of Bowen, M\'ath\'e and Pikhurko
\cite[Sections~3--4]{bmp}.

At the start of each round, for \(x\in V\), let \(I_x\) indicate that no path selected
in an earlier round has an end at \(x\). For \(i\in[r]\), let \(I_{ix}\)
indicate that no path selected earlier for color \(i\) has
an end in \(N_J[x]\). Let
\[
 I^*_{ix}=I_xI_{ix},\qquad b_x=\mathbb E I_x,\qquad
 a_{ix}=\mathbb E I_{ix},\qquad g_{ix}=\mathbb E I^*_{ix}.
\]
Thus \(I^*_{ix}\) indicates that \(x\) is \defn{available for color
\(i\)} in this round, and \(g_{ix}\) is the probability of this event.
At private leaves set all these quantities to one.

We raise a parameter \(t\) from zero to \(t_{\rm end}=(1-\varepsilon/8)\Delta/r\le1+\gamma\),
first by the increment \(10^{-3}\), and then by the smallest number of equal increments
of size at most \(10^{-7}\varepsilon^2\gamma^2\). The number \(k_{\rm end}\) of rounds
is therefore at most \(1.1\cdot10^7/(\varepsilon\gamma)^2\). Let
\[
 \ell_0=2k_{\rm end},\qquad d_{\rm conf}=5\lambda_\beta,\qquad
 \lambda_3=(2\ell_0+2)^{2\ell_0+4}(10\lambda_\beta)^{2\ell_0+2};
\]
these numbers depend only on \(\beta\).
In a round with increment \(\delta_t\), every path \(P\)
for color \(i\) with ends \(x,y\) receives a trial of probability
\[
                 q_P=\frac{2\delta_t f_P}{\Delta g_{ix}g_{iy}} ,
\]
and \(P\) attempts if its trial succeeds and both ends are
available, that is, if \(I^*_{ix}I^*_{iy}=1\). All attempts that conflict
with another attempt in the same round are discarded, and the others survive.
If \(P\) survives with unconditional probability \(s_P>0\), computed in advance,
then it is selected if its thinning coin, which succeeds with probability
\(\min\{1,\delta_t f_P/(\Delta s_P)\}\), succeeds.
A selected path stays selected in all later rounds.
All trials and thinning coins are independent, and their probabilities
are computed in advance from the distributions of the preceding rounds.
We group all variables by path: the variable of a path consists
of its trials and thinning coins in all rounds. In the rounds before a
given round, a path is open if at least one of its trials in these
rounds succeeds, whether or not it attempts, and its history is its
record, the list of its attempts and selections in these rounds.
The history is zero if the path is not open.

\begin{localclaim}\label{cl:pathinfluence}
Consider the \(t'\) rounds before a given round, with the paths as
objects and the variables, open events, conflict relation and histories
just described. They form an experiment in \(t'\) rounds, and its
influence length is at most \(2t'\).
\end{localclaim}

\begin{proof}
A path \(P\) for color \(i\) with ends \(x\) and \(y\) is available
in a round if \(I^*_{ix}I^*_{iy}=1\). This depends only on
the selections in earlier rounds of the paths with an end at \(x\) or
\(y\) and of the paths for color \(i\) with an end in
\(N_J[x]\cup N_J[y]\), and each of these paths is \(P\) or conflicts
with \(P\). The trials and thinning coins are as in an experiment in
rounds, so Lemma~\ref{lem:rounds} gives the claim.
\end{proof}

\begin{localclaim}\label{cl:pathvacancy}
At the start of each round, with \(t\) the sum of the previous increments,
every \(x\in V\) and every \(i\in[r]\) satisfy
\[
 b_x\ge1-tr/\Delta\ge\varepsilon/8,\qquad
 a_{ix}\ge\tfrac12\max(1-t,\gamma),\qquad
 |g_{ix}-a_{ix}b_x|\le\lambda_3/\Delta,
\]
and \(\sum_{y\in V}|\operatorname{Cov}(I^*_{ix},I^*_{iy})|\le3\lambda_3\Delta\).
The trial probabilities of every path \(P\) sum to at most
\(p_P=\lambda_\beta f_P/\Delta\), where \(\lambda_\beta=5000/(\gamma^2\varepsilon^2)\). For every \(x\in V\),
\[
  \sum_{P\text{ ending at }x}\Pr(P\text{ is selected at the end})
         \ge 1-\frac\varepsilon8-\tau-\Bigl(\frac{9216\lambda_3}{(\varepsilon\gamma)^2}+1\Bigr)\tau_0-2\Delta^{-1/5}.
\]
\end{localclaim}

\begin{proof}
We use induction on the rounds. Before the first round no path is
selected, so \(b_x=a_{ix}=g_{ix}=1\) and all covariances vanish. Suppose
that the three displayed bounds and the covariance bound hold at the start
of every round up to the current one. We first derive their consequences
for the current round, and then prove the bounds at the start of the next
round.

\parhead{Consequences of the bounds}
Since \(t\le t_{\rm end}\), we have \(b_x\ge1-t_{\rm end}r/\Delta=\varepsilon/8\) and
\(\max(1-t,\gamma)\ge\gamma\). Hence
\(a_{ix}b_x\ge b_x\max(1-t,\gamma)/2\ge\varepsilon\gamma/16\), and since
\(\lambda_3/\Delta\le\varepsilon\gamma/32\le b_x\max(1-t,\gamma)/4\) for large \(\Delta\),
\begin{equation}\label{hold:gbound}
 g_{ix}\ge a_{ix}b_x-\frac{\lambda_3}\Delta\ge\frac{b_x\max(1-t,\gamma)}4\ge\frac{\varepsilon\gamma}{32}.
\end{equation}
At private leaves this holds since all these quantities equal one there. In a round with increment \(\delta_t\), the trial
probability of a path \(P\) is therefore at most
\(2\delta_t(32/(\varepsilon\gamma))^2f_P/\Delta\), which is less than one for
large \(\Delta\), since \(\delta_t\le1\) and \(f_P\le1\). The increments up to the current
round sum to at most \(t_{\rm end}\le1+\gamma\le2\), so the trial probabilities of
\(P\) up to the current round sum to at most
\[
 2\cdot2\Bigl(\frac{32}{\varepsilon\gamma}\Bigr)^2\frac{f_P}\Delta
 =\frac{4096}{(\varepsilon\gamma)^2}\cdot\frac{f_P}\Delta\le\frac{\lambda_\beta f_P}\Delta=p_P .
\]

Next we bound the paths conflicting with a path \(P\) for color \(i\)
with ends \(x\) and \(y\). A conflicting path has an end at \(x\) or at \(y\),
for any color, or belongs to color \(i\) and has an end in
\(N_J(x)\cup N_J(y)\). For every vertex \(z\) and every color \(i'\),
the weights \(f_{P'}\) of the paths for color \(i'\) with an end at \(z\)
sum to at most one. Since there are \(r\le\Delta\) early colors
and \(J\) has maximum degree at most \(\Delta\) by Lemma~\ref{lem:holes},
the numbers \(f_{P'}/\Delta\) over the paths
\(P'\) conflicting with \(P\) sum to at most \(2(r+\Delta+1)/\Delta\le5\). Hence the numbers \(p_{P'}\) of these paths sum to at most
\(5\lambda_\beta=d_{\rm conf}\), which is the conflict bound \eqref{exp:conflict}.

Given the past, the availability of every path in the current round is
determined, and the trials of the round are independent. Hence a path conflicting with \(P\) attempts in the
same round with probability at most the sum of its trial probabilities, even given the
past and an attempt of \(P\).
In the first round this sum is at most \(2\cdot10^{-3}\cdot5=10^{-2}\), and
in a later round, with increment \(\delta_t\le10^{-7}\varepsilon^2\gamma^2\), it is at most
\(2\delta_t(32/(\varepsilon\gamma))^2\cdot5\le1.1\cdot10^{-3}\). In both cases
it is below \(1/10\), so an attempt of \(P\) survives with conditional
probability at least \(9/10\).

\parhead{The availability of a vertex}
In a round with increment \(\delta_t\), a path \(P\) is selected with probability
\(s_P\min\{1,\delta_t f_P/(\Delta s_P)\}\le\delta_t f_P/\Delta\). The paths ending at
\(x\) for color \(i\) have total weight at most one, so the
expected number of paths ending at \(x\) that are selected in the round is
at most \(\delta_t r/\Delta\). Now \(I_x=0\) exactly when some selected
path ends at \(x\), and the probability of this is at most the expected
number of such paths. Summing over the rounds, at the start of the next
round \(b_x\ge1-(t+\delta_t)r/\Delta\), which is the first bound.

\parhead{The saving in the first round}
Let \(Z\) be the number of ends in \(N_J[x]\) of the paths selected for color
\(i\) up to the start of the next round, counted with multiplicity.
As above, \(\mathbb EZ\le(t+\delta_t)|N_J[x]|/\Delta\le(t+\delta_t)(1+1/\Delta)\).
Since \(Z\) is a nonnegative integer,
\(\Pr(Z\ge1)\le\mathbb EZ-\Pr(Z\ge2)\). Hence
\begin{equation}\label{hold:abound}
 a_{ix}\ge1-(t+\delta_t)\Bigl(1+\frac1\Delta\Bigr)+\Pr(Z\ge2).
\end{equation}
Write \(\bar t=t+\delta_t\le1+\gamma\). If \(|N_J(x)|<(1-\beta/100)\Delta\), then
\(\mathbb EZ\le \bar t(1-\beta/100+1/\Delta)\), so
\(a_{ix}\ge1-\bar t+\bar t\beta/200\) for large \(\Delta\). If \(\bar t\le1-\gamma\), this is at
least \((1-\bar t)/2\); otherwise \(\bar t\beta/200\ge\beta/400\), and
\(1-\bar t+\beta/400\ge\beta/400-\gamma\ge\gamma/2\), since \(\gamma=10^{-13}\beta\). In
both cases \(a_{ix}\ge\frac12\max(1-\bar t,\gamma)\).

Now let \(|N_J(x)|\ge(1-\beta/100)\Delta\). By Lemma~\ref{lem:holes} and its proof,
\(N_J(x)=N_G(x)\cap V_{\rm ext}\), and this set contains at least \(\beta\Delta^2/4\) ordered
pairs of distinct nonadjacent vertices in \(J\). By Theorem~\ref{prop:balance}, at most \(2g_0\Delta^{1/3}\) of its vertices are
missed by the preliminary matching of color \(i\). Each vertex lies in at most
\(2\Delta\) ordered pairs, so removing these vertices leaves at least
\(\beta\Delta^2/4-4g_0\Delta^{4/3}\ge\beta\Delta^2/10\) ordered pairs,
and so at least \(\beta\Delta^2/20\) unordered ones. Their vertices are not
missed, so the rows of \(\mathsf F_i\) at them have sum at least \(1-\tau\).

For each of these unordered pairs fix an order \((y,z)\). Call a pair
\((P_1,P_2)\) of paths for color \(i\) \defn{suitable} for \((y,z)\) if
\(P_1\) has ends \(y\) and \(y'\) with \(y'\notin N_J[x]\cup N_J[y]\cup N_J[z]\),
and \(P_2\) has ends \(z\) and \(z'\) with
\(z'\notin N_J[x]\cup N_J[y]\cup N_J[z]\cup N_J[y']\); private leaves are allowed as
\(y'\) and \(z'\), since they lie in no neighborhood in \(J\). Then the ends
\(y,y',z,z'\) are distinct and pairwise nonadjacent in \(J\), so \(P_1\) and
\(P_2\) are distinct and do not conflict. Since \(\mathsf F_i(y,w)\le\tau_0/\Delta\) for
every vertex \(w\in V\) and each closed neighborhood in \(J\) has at most \(\Delta+1\)
vertices, the excluded ends remove weight at most
\(4(\Delta+1)\tau_0/\Delta\le5\tau_0\) from each of the two rows. Hence
\[
 \sum_{(P_1,P_2)\text{ suitable}}f_{P_1}f_{P_2}\ge(1-\tau-5\tau_0)^2\ge\frac14 .
\]

For a suitable pair \((P_1,P_2)\), let \(\mathcal E(P_1,P_2)\) be the
event that the first-round trials of \(P_1\) and \(P_2\) succeed and the
first-round trial of every other path that conflicts with \(P_1\) or
\(P_2\), or belongs to color \(i\) and has an end in \(N_J[x]\), fails. These
other paths have an end in one of the five closed neighborhoods
\(N_J[x],N_J[y],N_J[z],N_J[y'],N_J[z']\) for color \(i\), or an end at one
of \(y,z,y',z'\) for any color. In the first round every trial has
probability \(2\cdot10^{-3}f_P/\Delta\), since all the numbers \(g_{ix}\) equal one, so
their trial probabilities sum to at most
\(2\cdot10^{-3}(5(\Delta+1)+4r)/\Delta\le0.02\). Since the trials are independent,
\[
 \Pr\bigl(\mathcal E(P_1,P_2)\bigr)\ge\Bigl(\frac{2\cdot10^{-3}}\Delta\Bigr)^2f_{P_1}f_{P_2}\,(1-0.02)
 \ge\frac12\Bigl(\frac{2\cdot10^{-3}}\Delta\Bigr)^2f_{P_1}f_{P_2}.
\]
In the first round every path is available, so on \(\mathcal E(P_1,P_2)\)
both paths attempt and survive. A surviving path \(P\) is selected with
probability \(\min\{1,\delta_t f_P/(\Delta s_P)\}\ge1/2\), since
\(s_P\le q_P=2\delta_t f_P/\Delta\), and the thinning coins are independent of
the trials, so both paths are selected with probability at least
\(\frac14\Pr(\mathcal E(P_1,P_2))\). On \(\mathcal E(P_1,P_2)\), the paths for
color \(i\) with an end in \(N_J[x]\) whose first-round trials succeed are
exactly \(P_1\) and \(P_2\). Their ends in \(N_J(x)\) are \(y\) and \(z\), since
\(y',z'\notin N_J[x]\), and the fixed order of \(\{y,z\}\) tells which path
is \(P_1\). Hence the events \(\mathcal E(P_1,P_2)\) for different pairs and
different suitable pairs of paths are disjoint, and
\[
 \Pr(Z\ge2)\ge\frac{\beta\Delta^2}{20}\cdot\frac14\cdot\frac18\Bigl(\frac{2\cdot10^{-3}}\Delta\Bigr)^2
 =\frac{\beta}{1.6\cdot10^{8}}\ge\frac{\beta}{2\cdot10^{8}} .
\]
By \eqref{hold:abound}, \(a_{ix}\ge1-\bar t-2/\Delta+\beta/(2\cdot10^8)\). If
\(\bar t\le1-\gamma\), this is at least \((1-\bar t)/2\) for large \(\Delta\); otherwise it
is at least \(\beta/(2\cdot10^8)-\gamma-2/\Delta\ge\gamma/2\), since \(\gamma=10^{-13}\beta\). This proves the second bound.

\parhead{Dependence between availabilities}
By the induction hypothesis, every path \(P\) is open in the earlier
rounds with probability at most \(p_P\), and the conflict bound
\eqref{exp:conflict} holds with \(d_{\rm conf}=5\lambda_\beta\). Hence
Claim~\ref{cl:pathinfluence} shows that the earlier rounds form an
experiment with local influence whose influence length is at most
\(\ell_0\).

For \(x\in V\) and \(i\in[r]\), let \(\mathcal Q_x\) be the set of
paths with an end at \(x\), for any color, and let \(\mathcal
Q_{ix}\) be the set of paths for color \(i\) with an end in \(N_J[x]\).
For a set \(\mathcal Q'\) of paths write \(p(\mathcal Q')=\sum_{P\in\mathcal Q'}p_P\). Since the paths for a given color with a given end have total weight at most one, and \(J\) has maximum degree at most \(\Delta\),
\[
 p(\mathcal Q_x)\le\frac{\lambda_\beta r}{\Delta}\le2\lambda_\beta,\qquad
 p(\mathcal Q_{ix})\le\frac{\lambda_\beta(\Delta+1)}{\Delta}\le2\lambda_\beta .
\]
Moreover, the paths of \(\mathcal Q_x\) for color \(i\) have total
\(p\) at most \(\lambda_\beta/\Delta\), and for every path \(P\), the
paths for color \(i\) that share an end with \(P\) have total \(p\)
at most \(2\lambda_\beta/\Delta\).

The indicator \(I_x\) depends only on the histories of the
paths in \(\mathcal Q_x\), and \(I_{ix}\) only on those in
\(\mathcal Q_{ix}\). By Lemma~\ref{lem:pathcov},
\(|\operatorname{Cov}(I_x,I_{ix})|\) is at most
\(\ell_0+1\) times the sum, over \(j\le2\ell_0\) and over sequences
\(P_0,\dots,P_j\) of paths with consecutive paths conflicting,
\(P_0\in\mathcal Q_x\) and \(P_j\in\mathcal Q_{ix}\), of the products of
\(2p_P\) over the distinct paths of the sequence. Fix \(j\). For a
sequence in this sum let \(k\) be the least index for which \(P_k\)
belongs to color \(i\); it exists, since \(P_j\) does. We bound the part of
the sum with a given \(k\), and we apply
Lemma~\ref{lem:linkedsum} with \(\bar p_P=2p_P\), with position \(0\) as
the only root, and with each position \(k'\ge1\) having parent
\(k'-1\).
\begin{itemize}
\item If \(k=0\), then \(P_0\) is a path of \(\mathcal Q_x\) for color
\(i\). With the indicator of these paths as the root weight and the
conflict relation at every other position, the part of the sum with
\(k=0\) is at most \((j+1)^{j+1}(2\lambda_\beta/\Delta)(2d_{\rm conf})^j\).
\item If \(k\ge1\), then \(P_{k-1}\) does not belong to color \(i\), so
\(P_k\) shares an end with \(P_{k-1}\). Moreover \(P_k\) differs
from \(P_0,\dots,P_{k-1}\), so position \(k\) is a first occurrence in
every pattern of coincidences that occurs. We take the indicator of
\(\mathcal Q_x\) as the root weight, at position \(k\) the relation
that \(P_k\) belongs to color \(i\) and shares an end with
\(P_{k-1}\), and the conflict relation elsewhere. Summing the second
assertion of Lemma~\ref{lem:linkedsum} over the patterns in which
position \(k\) is a first occurrence bounds the part of the sum with
this \(k\) by \((j+1)^{j+1}\cdot4\lambda_\beta\cdot(4\lambda_\beta/\Delta)
\cdot(2d_{\rm conf})^{j-1}\).
\end{itemize}
Both bounds are at most \((j+1)^{j+1}\cdot16\lambda_\beta^2(2d_{\rm conf})^j/\Delta\).
Summing over the at most \(j+1\) values of \(k\) and over \(j\le2\ell_0\),
and multiplying by \(\ell_0+1\), gives
\(|\operatorname{Cov}(I_x,I_{ix})|\le\lambda_3/\Delta\), since \(2d_{\rm conf}=10\lambda_\beta\). Since \(g_{ix}=b_xa_{ix}+
\operatorname{Cov}(I_x,I_{ix})\), this gives the
estimate for \(g_{ix}\).

The indicator \(I^*_{ix}\) depends only on the histories of the
paths in \(\mathcal Q_x\cup\mathcal Q_{ix}\), whose total \(p\) is at
most \(4\lambda_\beta\). A path \(P\) belongs to \(\mathcal
Q_y\cup\mathcal Q_{iy}\) only if \(y\) is an end of \(P\), or \(P\)
belongs to color \(i\) and \(y\in N_J[z]\) for an end \(z\) of \(P\); there
are at most \(2(\Delta+2)\) such vertices \(y\). Hence
Lemma~\ref{lem:pathcov}, summed over \(y\), bounds
\(\sum_y|\operatorname{Cov}(I^*_{ix},I^*_{iy})|\) by
\(2(\Delta+2)(\ell_0+1)\) times the sum over \(j\le2\ell_0\) and over
sequences of conflicting paths that start in \(\mathcal
Q_x\cup\mathcal Q_{ix}\), with no condition on the last path. By
Lemma~\ref{lem:linkedsum}, as above, this sum is at most
\((j+1)^{j+1}\cdot8\lambda_\beta\cdot(2d_{\rm conf})^j\) for each \(j\). Since
\(2(\Delta+2)\le3\Delta\), this gives the bound \(3\lambda_3\Delta\) on the sum of
covariances and completes the induction.

\parhead{Exact selection probabilities}
Consider a round with increment \(\delta_t\) and a path \(P\) for color \(i\)
with ends \(x\) and \(y\). The path attempts exactly when its trial succeeds and
\(I^*_{ix}I^*_{iy}=1\), and its trial is independent of the past. If
\(\operatorname{Cov}(I^*_{ix},I^*_{iy})\ge-g_{ix}g_{iy}/3\), then
\(\mathbb E[I^*_{ix}I^*_{iy}]\ge\frac23g_{ix}g_{iy}\), and since an attempt
survives with conditional probability at least \(9/10\),
\[
 s_P\ge q_P\cdot\frac23g_{ix}g_{iy}\cdot\frac9{10}=\frac{6}{5}\cdot\frac{\delta_t f_P}\Delta>\frac{\delta_t f_P}\Delta .
\]
Then \(P\) is selected in this round with probability exactly
\(\delta_t f_P/\Delta\). This holds for all paths ending in private leaves, since
\(I^*_{iy}\) is constant at a leaf. Call \(y\) a \defn{bad partner} of \(x\) in
the round if the condition fails. By \eqref{hold:gbound},
\(g_{ix}g_{iy}/3\ge(\varepsilon\gamma/32)^2/3\), so by the covariance bound at most
\(3\lambda_3\Delta\cdot3(32/(\varepsilon\gamma))^2=9216\lambda_3\Delta/(\varepsilon\gamma)^2\) vertices
are bad partners of \(x\). Since \(\mathsf F_i(x,y)\le\tau_0/\Delta\), the paths from \(x\) to
bad partners have total weight at most \(9216\lambda_3\tau_0/(\varepsilon\gamma)^2\), and
the paths whose ends are adjacent in \(J\), which we do not use, have total
weight at most \(|N_J(x)|\tau_0/\Delta\le\tau_0\).

A selected path is never available again, since \(I_x\) vanishes at its
ends, so the events that \(P\) is selected in different rounds are disjoint.
Let \(x\in V\), and let \(i\) be a color whose preliminary matching covers \(x\), so that the row of \(\mathsf F_i\) at \(x\) has sum at least \(1-\tau\). In each round, the paths
for color \(i\) ending at \(x\), other than those just excluded, are
selected with total probability at least
\((\delta_t/\Delta)\bigl(1-\tau-(9216\lambda_3/(\varepsilon\gamma)^2+1)\tau_0\bigr)\). The vertex \(x\)
is missed by at most \(\Delta^{4/5}\) preliminary matchings, by
Theorem~\ref{prop:stages}. Summing over the rounds and over at least
\(r-\Delta^{4/5}\) colors, and using \(t_{\rm end}r/\Delta=1-\varepsilon/8\) and
\(t_{\rm end}\Delta^{4/5}/\Delta\le2\Delta^{-1/5}\), we obtain
\[
 \sum_{P\text{ ending at }x}\Pr(P\text{ is selected at the end})
 \ge\frac{t_{\rm end}(r-\Delta^{4/5})}\Delta\Bigl(1-\tau-\Bigl(\frac{9216\lambda_3}{(\varepsilon\gamma)^2}+1\Bigr)\tau_0\Bigr),
\]
which is at least the bound in the claim.
\end{proof}

\stephead{2}{restrictions on the interchanges}

For each early color \(i\), delete a selected path if any of
the following conditions holds.
\begin{enumerate}
\item An end belongs to \(\mathcal T\cup Y_i\).
\item The path meets a transfer or another selected path for
color \(i\) at a vertex of \(\mathcal H\), or uses as a reserve step an actual edge inserted by a transfer.
\item The path would insert an edge of \(\mathcal H\) also inserted
by another selected path, even for a different color.
\item More than \(\lceil m/\Delta\rceil\) selected paths for \(i\) end
in the same bipartite core as this path.
\end{enumerate}
All these deletions and the deletions for the light weight below are decided
from the selections before any deletion.

At every \(x\in V\setminus\mathcal T\), these deletions reduce the sum
of the selection probabilities of the paths ending at \(x\) by at most
\(\tau+3\lambda_\beta\delta/10+\Delta^{-1/10}\). Recall that a path \(P\) is selected
with probability at most \(t_{\rm end}f_P/\Delta\), that \(t_{\rm end}r/\Delta<1\), and that
\(t_{\rm end}\le2\). We bound the losses by the reasons for deletion.
\begin{enumerate}
\item \emph{Ends in \(\mathcal T\cup Y_i\).} If \(x\in Y_i\), all paths ending at
\(x\) for color \(i\) are deleted, and their selection probabilities sum
to at most \(t_{\rm end}/\Delta\). Otherwise the deleted paths ending at \(x\) for color
\(i\) have their other end in \(\mathcal T\cup Y_i\), and their selection
probabilities sum to at most \((t_{\rm end}/\Delta)\bigl(\mathsf F_i(x,Y_i)+\mathsf F_i(x,\mathcal T)\bigr)\).
Summing over \(i\) and using \eqref{walk:avg}, the loss is at most
\((t_{\rm end}r/\Delta)\tau\le\tau\).
\item \emph{Colors in which a transfer visits \(x\).} The paths
ending at \(x\) for one color have total selection probability at most
\(t_{\rm end}/\Delta\le2/\Delta\), and by Theorem~\ref{prop:walks}(2) the transfers
visit \(x\) in at most \(\Delta^{7/8}\) matchings. These colors cost
at most \(2\Delta^{-1/8}\).
\item \emph{Paths meeting transfers or inserted edges, in the other colors.}
Fix a color \(i\) in which no transfer visits \(x\), and
follow the walk of Step~2 of Section~\ref{sec:walks} from \(x\), before the deletions made there. The weight of a path is at most its probability in this walk, which is the same
from both ends by reversal. An actual matching step from a vertex not visited by
a transfer leads to a vertex not visited by a transfer, since a transfer
visiting either end of an edge of \(M_i\) uses that edge. A reserve step
leads from its vertex \(u\) into \(N_{\mathcal G}(u)\) or, if \(u\) lies in a bipartite
core, possibly into that core. Each of these at most two sets
contains at most \(\Delta^{7/8}\) vertices visited for color \(i\),
by Theorem~\ref{prop:walks}(2), and every entry of the reserve matrix, including both parallel copies, is
at most \(100/(\gamma_1\Delta)\). Hence a reserve step reaches a visited vertex with probability at
most \(2\Delta^{7/8}\cdot100/(\gamma_1\Delta)=200\Delta^{-1/8}/\gamma_1\). A shortcut matching step chooses among at least
\(m/2\) free vertices and reaches one of the at most \(\Delta^{7/8}\) visited ones
with probability at most \(2\Delta^{7/8}/m\le5\Delta^{-1/8}\), since \(m\ge0.49\Delta\). The
actual edges inserted by transfers form a graph of maximum degree at most
\(2\Delta^{7/8}\), since a vertex is visited in at most \(\Delta^{7/8}\)
matchings and each transfer through it inserts at most two edges at it. So a reserve step
uses one of them with probability at most \(200\Delta^{-1/8}/\gamma_1\).
A path has at most \(\ell_3\) reserve steps and \(\ell_3+1\) matching steps, so the paths
ending at \(x\) for color \(i\) that meet a transfer or use an inserted edge have total
weight at most
\(400\ell_3\Delta^{-1/8}/\gamma_1+5(\ell_3+1)\Delta^{-1/8}\le405(\ell_3+1)\Delta^{-1/8}/\gamma_1\).
Their selection probabilities, summed over the colors, are at most
\((t_{\rm end}r/\Delta)\cdot405(\ell_3+1)\Delta^{-1/8}/\gamma_1\le405(\ell_3+1)\Delta^{-1/8}/\gamma_1\).
\item \emph{Two selected paths meeting in \(\mathcal H\) or inserting the same
edge.} If such a path \(P\) is deleted because of a path \(P'\), then both are
open, and since their variables are independent this has probability at most
\(p_Pp_{P'}\). By Theorem~\ref{prop:walks}(1), the paths through a vertex of \(\mathcal H\)
for one color have total weight at most \(2\ell_3+2\), so their
numbers \(p_{P'}=\lambda_\beta f_{P'}/\Delta\) sum to at most
\(\lambda_\beta(2\ell_3+2)/\Delta\le200\lambda_\beta(\ell_3+1)/(\gamma_1\Delta)\). The paths
inserting a given actual edge have total weight at most \(200\ell_3/(\gamma_1\Delta)\)
for each color, so over the \(r\le\Delta\) colors their numbers
\(p_{P'}\) also sum to at most \(200\lambda_\beta(\ell_3+1)/(\gamma_1\Delta)\). A path
has at most \(2\ell_3+2\) vertices and \(\ell_3\) reserve steps, and the numbers \(p_P\) of
the paths ending at \(x\) sum to at most \(\lambda_\beta r/\Delta\le\lambda_\beta\).
The loss is therefore at most
\[
 \lambda_\beta(3\ell_3+2)\cdot\frac{200\lambda_\beta(\ell_3+1)}{\gamma_1\Delta}
 =\frac{200\lambda_\beta^2(3\ell_3+2)(\ell_3+1)}{\gamma_1\Delta}.
\]
\item \emph{Too many paths at a bipartite core.} Let \(P\) end in a bipartite
core whose larger part has size \(m\), for color \(i\), and let \(k=\lceil m/\Delta\rceil\).
If \(P\) is deleted for this reason, then \(P\) is open and at least \(k\) other
paths ending there for color \(i\) are open. By
Theorem~\ref{prop:walks}(1), these other paths have total weight at most
\(3\delta'm=3\delta m/(10\lambda_\beta)\), so the expected number of them that are open is at
most \(3\delta m/(10\Delta)\). They are independent of \(P\), so by Markov's
inequality the probability is at most
\(p_P\cdot3\delta m/(10\Delta k)\le3\delta p_P/10\). Summing over the paths ending at
\(x\) gives a loss of at most \(3\lambda_\beta\delta/10\).
\end{enumerate}
Since \(\ell_3\) does not depend on \(\Delta\), the losses other than \(\tau\) and
\(3\lambda_\beta\delta/10\) total at most
\(2\Delta^{-1/8}+405(\ell_3+1)\Delta^{-1/8}/\gamma_1+200\lambda_\beta^2(3\ell_3+2)(\ell_3+1)/(\gamma_1\Delta)\le\Delta^{-1/10}\)
for large \(\Delta\).

\stephead{3}{bounding the light weight at a part}

By Claims~\ref{cl:pathinfluence} and~\ref{cl:pathvacancy}, all rounds
together form an experiment with local influence, with conflict bound
\(d_{\rm conf}\) and influence length at most \(\ell_0\); the
history of a path is its record in all rounds.

For a tight or small part \(S\), a color \(i\) and \(\omega_{\rm s}>0\), let \(L_{i,S}(\omega_{\rm s})\) be the sum of
\(\omega_S(z)\) over the ends \(z\in V\) of the paths selected for color
\(i\) before the deletions with \(\omega_S(z)\le \omega_{\rm s}\). A vertex \(x\) may have
neighbors in many parts. We therefore bound the probability of deleting
its path because of \(S\) by a multiple of \(\omega_S(x)\). We use both bounds
\(\sum_x \omega_S(x)\le 100\sqrt\beta\,\Delta\) and \(\sum_S \omega_S(x)\le1\) from
Section~\ref{sec:comparisons}. Recall from Section~\ref{sec:constants} that \(\lambda_0=(\log(1/\beta))^{-8}<\nu/16<10^{-11}\); hence \(\log(1/\beta)\ge23\).
Let
\[
 \lambda_4=\frac{256}{\varepsilon^2\gamma},\qquad
 \lambda_5=2\cdot10^{-5}\beta^{-2}\lambda_4^2\Bigl(\Phi'_2+\bigl((\ell_0+1)d_{\rm conf}^{\ell_0}\bigr)^4\Bigr),
\]
where \(\Phi'_2\) is the constant of Lemma~\ref{lem:pathmoments} for \(k=2\), with \(d_{\rm conf}+1\) and \(m_{\rm sum}+1\) in place of \(d_{\rm conf}\) and \(m_{\rm sum}\), and with \(m_{\rm sum}=\lambda_\beta\lambda_4\). These numbers depend only on \(\beta\).
In this step we use the following requirements on \(\beta\) and \(\tau_0\), which were imposed in Section~\ref{sec:constants}:
\begin{equation}\label{hold:require}
\begin{gathered}
 2\cdot10^5\sqrt\beta\log\frac1\beta\le\nu,\qquad
 \Bigl(\log\frac1\beta\Bigr)^8\exp\Bigl(-\frac\nu{16}\Bigl(\log\frac1\beta\Bigr)^8\Bigr)\le10^{-32}\beta^8,\\
 \tau_0\le\min\Bigl\{\frac{\varepsilon^4\gamma^2}{2\cdot10^5\lambda_3},\frac{\varepsilon}{200\lambda_\beta k_{\rm end}\lambda_5}\Bigr\}.
\end{gathered}
\end{equation}
The first two hold for small \(\beta\), since \(\nu\) is chosen before \(\beta\).

\begin{localclaim}\label{cl:pathlight}
Let \(S\) be a tight or small part, let \(i\) be a color and let
\(0<\omega_{\rm s}\le\lambda_0\). Then
\[
          \Pr(L_{i,S}(\omega_{\rm s})>\nu/2)\le\varepsilon \omega_{\rm s}/(100\lambda_\beta).
\]
The same bound holds conditional on the success of any single trial
of any path in any round, provided this event has positive probability.
\end{localclaim}

\begin{proof}
Fix \(i\), \(S\) and \(\omega_{\rm s}\), and for \(x\in V\) let
\(\omega^-_x=\omega_S(x)\) if \(\omega_S(x)\le \omega_{\rm s}\) and \(\omega^-_x=0\) otherwise.
Thus \(\sum_{x\in V}\omega^-_x\le100\sqrt\beta\,\Delta\). We count the
weight of the attempts, round by round. Leaving aside the specified
trial, we shall bound the conditional expectation of the weight of
the attempts in a round by \(8\delta_tZ/\max(1-t,\gamma)\), where \(Z\) is
defined below. The quantity \(Z\) keeps the indicator \(I_x\) of the first
end inside the sum and averages over the partners at the other end, so
that only one factor of inverse availability remains to be integrated over
the rounds. At the start of each round let
\[
 Z_x=\sum_y \mathsf F_i(x,y)\frac{I^*_{iy}}{g_{iy}},\qquad
 Z=\frac1\Delta\sum_{x\in V} \omega^-_x\frac{I_x}{b_x}Z_x ,
\]
where the sum over \(y\) includes private leaves.

\parhead{The mean of \(Z\)}
Without conditioning, \(\mathbb E[I^*_{iy}/g_{iy}]=1\), so
\(\mathbb EZ_x\le1\). The terms of private leaves are constant, and
for vertices \(y,y'\) we have \(\mathsf F_i(x,y')\le\tau_0/\Delta\) and
\(g_{iy},g_{iy'}\ge\varepsilon\gamma/32\), by \eqref{hold:gbound}. By the covariance
bound in Claim~\ref{cl:pathvacancy},
\[
 \operatorname{Var}Z_x=\sum_{y,y'}\mathsf F_i(x,y)\mathsf F_i(x,y')\frac{\operatorname{Cov}(I^*_{iy},I^*_{iy'})}{g_{iy}g_{iy'}}
 \le\sum_y\mathsf F_i(x,y)\frac{\tau_0}\Delta\Bigl(\frac{32}{\varepsilon\gamma}\Bigr)^2\cdot3\lambda_3\Delta
 \le\frac{3072\lambda_3\tau_0}{(\varepsilon\gamma)^2}.
\]
Since \(\mathbb E[I_x/b_x]=1\) and
\(\operatorname{Var}(I_x/b_x)=(1-b_x)/b_x\le8/\varepsilon\), the
Cauchy--Schwarz inequality gives
\[
 \mathbb E\Bigl[\frac{I_x}{b_x}Z_x\Bigr]
 =\mathbb EZ_x+\operatorname{Cov}\Bigl(\frac{I_x}{b_x},Z_x\Bigr)
 \le1+\sqrt{\frac8\varepsilon\cdot\frac{3072\lambda_3\tau_0}{(\varepsilon\gamma)^2}}
 \le1+\frac{222\sqrt{\lambda_3\tau_0}}{\varepsilon^2\gamma}\le\frac32,
\]
by \eqref{hold:require}. Hence \(\mathbb EZ\le\frac32\cdot100\sqrt\beta=150\sqrt\beta\).

\parhead{The changes of \(Z\)}
For a vertex \(y\) let \(\bar\omega_y=\sum_x \omega^-_x\mathsf F_i(x,y)\). Since \(\mathsf F_i\) is
symmetric on \(V\) with row sums at most one and entries between vertices at most
\(\tau_0/\Delta\),
\[
 \sum_y \bar\omega_y\le\sum_x\omega^-_x\le100\sqrt\beta\,\Delta,\qquad
 \bar\omega_y\le\min\Bigl\{\omega_{\rm s},\frac{\tau_0}\Delta\sum_x\omega^-_x\Bigr\}\le\min\{\omega_{\rm s},100\sqrt\beta\,\tau_0\}.
\]
For a path \(P'\) for color \(i'\) let
\[
 \omega_{P'}=\frac{\lambda_4}{\Delta}\sum_{z\in X_{P'}}
   \Bigl(\omega^-_z+\bar\omega_z+\mathbf1_{i=i'}\sum_{y\in N_J[z]}\bar\omega_y\Bigr).
\]
A change of the history of \(P'\) can change \(I_z\) at its ends \(z\in V\),
and, if \(i'=i\), the indicators \(I_{iy}\) for \(y\in N_J[z]\); it changes
no other indicator. We use \(1/b_x\le8/\varepsilon\), \(1/g_{iy}\le32/(\varepsilon\gamma)\)
and \(Z_x\le\sum_y\mathsf F_i(x,y)/g_{iy}\le32/(\varepsilon\gamma)\), and note that
\((8/\varepsilon)(32/(\varepsilon\gamma))=\lambda_4\). A change of \(I_z\) changes the
factor \(I_z/b_z\) of the term of \(x=z\), by at most
\(\lambda_4\omega^-_z/\Delta\) in \(Z\), and the factor \(I^*_{iz}\) in every
\(Z_x\), by at most \((1/\Delta)\sum_x\omega^-_x(8/\varepsilon)\mathsf F_i(x,z)(32/(\varepsilon\gamma))=\lambda_4\bar\omega_z/\Delta\)
in \(Z\). Similarly, a change of \(I_{iy}\) changes \(Z\) by at most
\(\lambda_4\bar\omega_y/\Delta\). Hence \(Z\) satisfies \eqref{exp:lipschitz}
with the weights \(\omega_{P'}\), the outputs being the histories. Each end
contributes at most \((\lambda_4/\Delta)(2\omega_{\rm s}+(\Delta+1)\min\{\omega_{\rm s},100\sqrt\beta\,\tau_0\})\), so
for large \(\Delta\) every weight is at most \(\omega_{\max}=3\lambda_4\min\{\omega_{\rm s},\tau_0\}\), since \(100\sqrt\beta\le1\). By \eqref{hold:require},
\(\omega_{\max}\le3\lambda_4\tau_0=768\tau_0/(\varepsilon^2\gamma)\le768\varepsilon^2\gamma/(2\cdot10^5\lambda_3)<1\),
as Lemma~\ref{lem:pathmoments} requires.

To bound \(\sum_{P'}p_{P'}\omega_{P'}\), recall that the numbers \(p_{P'}\) of the
paths with a given end \(z\) sum to at most \(\lambda_\beta\) over all colors,
and to at most \(\lambda_\beta/\Delta\) for color \(i\). Summing over the ends, the
first two terms contribute at most
\((\lambda_4/\Delta)\lambda_\beta\sum_z(\omega^-_z+\bar\omega_z)\le200\sqrt\beta\,\lambda_\beta\lambda_4\).
In the last term each \(\bar\omega_y\) is counted for at most \(\Delta+1\) vertices
\(z\), so it contributes at most
\((\lambda_4/\Delta)(\lambda_\beta/\Delta)(\Delta+1)\sum_y\bar\omega_y\le101\sqrt\beta\,\lambda_\beta\lambda_4\).
Hence \(\sum_{P'}p_{P'}\omega_{P'}\le301\sqrt\beta\,\lambda_\beta\lambda_4\le\lambda_\beta\lambda_4=m_{\rm sum}\).

By Claims~\ref{cl:pathinfluence} and~\ref{cl:pathvacancy}, the earlier rounds
form an experiment with local influence, with conflict bound \(d_{\rm conf}\) and
influence length at most \(\ell_0\). The
conditional form of Lemma~\ref{lem:pathmoments}, applied to the event that the specified
trial succeeds, gives
\[
 \mathbb E\bigl[(Z-\mathbb EZ)^4\bigm|\text{the trial succeeds}\bigr]
 \le8\Bigl(\Phi'_2+\bigl((\ell_0+1)d_{\rm conf}^{\ell_0}\bigr)^4\Bigr)\omega_{\max}^2 .
\]
If \(Z>200\sqrt\beta\), then \(Z-\mathbb EZ>50\sqrt\beta\). By Markov's
inequality and \(\omega_{\max}^2=9\lambda_4^2\min\{\omega_{\rm s},\tau_0\}^2\le9\lambda_4^2\tau_0\omega_{\rm s}\),
\[
 \Pr\bigl(Z>200\sqrt\beta\bigm|\text{the trial succeeds}\bigr)
 \le\frac{72\lambda_4^2\bigl(\Phi'_2+((\ell_0+1)d_{\rm conf}^{\ell_0})^4\bigr)\tau_0\omega_{\rm s}}{(50\sqrt\beta)^4}
 \le\lambda_5\tau_0\omega_{\rm s} .
\]
This applies when the specified trial belongs to an earlier round. If it
belongs to the current round or a later one, it is independent of the trials and thinning coins of
the earlier rounds, which determine \(Z\), so the unconditional form of the
lemma gives the same bound. The same bound holds without any conditioning.

\parhead{An exponential moment}
Let \(Y\) be the sum of \(\omega^-_x\) over the ends \(x\) of all attempts for color
\(i\), leaving out the specified trial and counting nothing in the
rounds that start with \(Z>200\sqrt\beta\); call the other rounds
\defn{counted}. Consider a counted round with increment \(\delta_t\), started at
parameter \(t\). Given the past, the other trials of the round are independent,
and a path \(P\) with ends \(x,y\) attempts with probability
\(q_PI^*_{ix}I^*_{iy}\). Counting every path from both of its ends,
the conditional expectation of the contribution of the round to \(Y\) is
\[
 \sum_{x\in V}\omega^-_x\sum_y\sum_{P}q_PI^*_{ix}I^*_{iy}
 =\frac{2\delta_t}{\Delta}\sum_{x\in V} \omega^-_x\frac{I^*_{ix}}{g_{ix}}Z_x
 \le\frac{8\delta_tZ}{\max(1-t,\gamma)}
 \le\frac{1600\sqrt\beta\,\delta_t}{\max(1-t,\gamma)} ,
\]
where the inner sum is over the paths for color \(i\) with ends \(x\) and
\(y\); here we used \(I^*_{ix}\le I_x\) and \eqref{hold:gbound}. The function
\(t\mapsto1/\max(1-t,\gamma)\) is nondecreasing, so
\(\delta_t/\max(1-t,\gamma)\) is at most its integral over \([t,t+\delta_t]\). Summing over
the rounds,
\[
 \sum_{\text{rounds}}\frac{\delta_t}{\max(1-t,\gamma)}
 \le\int_0^{1-\gamma}\frac{\mathrm d t}{1-t}+\int_{1-\gamma}^{1+\gamma}\frac{\mathrm dt}\gamma
 =\log\frac1\gamma+2 .
\]
Since \(\log(1/\gamma)=\log(1/\beta)+13\log10\) and \(\log(1/\beta)\ge23\), the conditional means of the
counted rounds sum to at most
\(m_Y=1600\sqrt\beta(\log(1/\beta)+32)\le4000\sqrt\beta\log(1/\beta)\).

Every trial contributes \(0\) or the sum of \(\omega^-_x\) at the ends of its path,
a value in \([0,2\omega_{\rm s}]\). Let \(h=\log(\nu/(16m_Y))\); by \eqref{hold:require}, \(h\ge\log(2\cdot10^5/64000)\ge1\).
For \(s\in[0,1]\) we have \(\mathrm e^{hs}\le1+(\mathrm e^h-1)s\) by
convexity. Conditional on the past, a contribution \(Y'\in[0,2\omega_{\rm s}]\)
therefore satisfies
\(\mathbb E[\mathrm e^{hY'/(2\omega_{\rm s})}]\le1+(\mathrm e^h-1)\mathbb EY'/(2\omega_{\rm s})\le\exp((\mathrm e^h-1)\mathbb EY'/(2\omega_{\rm s}))\).
Multiplying over the independent trials of a round and then iterating over the
rounds, we obtain
\(\mathbb E\,\mathrm e^{hY/(2\omega_{\rm s})}\le\exp\bigl((\mathrm e^h-1)m_Y/(2\omega_{\rm s})\bigr)\le\exp(\nu/(32\omega_{\rm s}))\).
By Markov's inequality,
\[
 \Pr(Y>\nu/4)\le\exp\Bigl(\frac{\nu}{32\omega_{\rm s}}-\frac{h\nu}{8\omega_{\rm s}}\Bigr)\le\exp\Bigl(-\frac{h\nu}{16\omega_{\rm s}}\Bigr).
\]

\parhead{Conclusion}
The other trials are independent of the specified trial, and the bounds on
the conditional means above use only that the round is counted, so the bound
on \(\Pr(Y>\nu/4)\) also holds conditional on the success of the specified
trial. Every end in \(V\) of a selected path is an end of an attempt. Unless
\(Z>200\sqrt\beta\) at the start of some round, every such end other than
those of the specified trial contributes to \(Y\). The specified trial
contributes at most \(2\omega_{\rm s}\le2\lambda_0<\nu/4\), since \(\lambda_0<\nu/16\). Summing the
bound for \(Z\) over the \(k_{\rm end}\) rounds,
\[
\Pr(L_{i,S}(\omega_{\rm s})>\nu/2)\le\exp\Bigl(-\frac{h\nu}{16\omega_{\rm s}}\Bigr)+k_{\rm end}\lambda_5\tau_0\omega_{\rm s}.
\]
For the first term, the function \(\omega_{\rm s}\mapsto\mathrm e^{-a/\omega_{\rm s}}/\omega_{\rm s}\) is
increasing on \((0,a)\), and \(a=h\nu/16>\lambda_0\), so for \(\omega_{\rm s}\in(0,\lambda_0]\) the first
term divided by \(\omega_{\rm s}\) is at most \(\mathrm e^{-h\nu/(16\lambda_0)}/\lambda_0\). Since
\(\lambda_0=(\log(1/\beta))^{-8}\) and \(h\ge1\), this is at most
\(\exp(-\nu(\log(1/\beta))^8/16)(\log(1/\beta))^8\le10^{-32}\beta^8\), by \eqref{hold:require}. On the other hand,
\(\varepsilon/\lambda_\beta=\varepsilon^3\gamma^2/5000=2\cdot10^{-30}\beta^8\), since
\(\varepsilon=\beta^2\) and \(\gamma=10^{-13}\beta\). The first term is
therefore at most \(\varepsilon \omega_{\rm s}/(200\lambda_\beta)\), and so is the second, by
the bound on \(\tau_0\) in \eqref{hold:require}. This proves the claim.
\end{proof}

\stephead{4}{simultaneous bounds and interchanges}

We list the requirements, show that each
fails with probability smaller than every inverse power of \(\Delta\), and
then combine them with Lemma~\ref{lem:lll}.

\parhead{Small light weights}
We require \(L_{i,S}(\Delta^{-1/16})\le\nu/2\) for every color \(i\) and
every tight or small part \(S\). A path is selected with probability at most
\(t_{\rm end}f_P/\Delta\), and the paths ending at a vertex for color \(i\) have total
weight at most one, so
\[
 \mathbb E\,L_{i,S}(\Delta^{-1/16})\le\frac{t_{\rm end}}\Delta\sum_{x\in V}\omega_S(x)\le100\sqrt\beta\,t_{\rm end}<\frac\nu4 ,
\]
since \(t_{\rm end}\le2\) and \(100\sqrt\beta<\lambda_0^3/100<\nu/8\). In
Lemma~\ref{lem:pathmoments} we take the outputs to be the histories, and as
\(\omega_P\) the sum of the weights \(\omega_S(x)\le\Delta^{-1/16}\) of the
ends \(x\in X_P\) if \(P\) belongs to color \(i\), and zero otherwise. A change
of the history of \(P\) changes \(L_{i,S}(\Delta^{-1/16})\) by at most \(\omega_P\), so
\eqref{exp:lipschitz} holds. These weights are at most
\(\omega_{\max}=2\Delta^{-1/16}\), and \(\sum_Pp_P\omega_P\le(\lambda_\beta/\Delta)\sum_x\omega_S(x)\le100\sqrt\beta\,\lambda_\beta\),
so we may take \(m_{\rm sum}=\lambda_\beta\). For every \(k\ge1\), the lemma and Markov's
inequality give
\[
 \Pr\Bigl(L_{i,S}(\Delta^{-1/16})>\frac\nu2\Bigr)
 \le\Pr\Bigl(\bigl|L_{i,S}(\Delta^{-1/16})-\mathbb EL_{i,S}(\Delta^{-1/16})\bigr|>\frac\nu4\Bigr)
 \le\Phi_k\bigl(2\Delta^{-1/16}\bigr)^k\Bigl(\frac4\nu\Bigr)^{2k} .
\]
Taking \(k\) large, this is smaller than any given inverse power of \(\Delta\).

\parhead{Larger light weights}
Now let \(P\) be a path selected for color \(i\), let \(z\in X_P\), and let \(S\) be a
tight or small part with \(\omega_{\rm s}=\omega_S(z)\in(\Delta^{-1/16},\lambda_0]\). We delete the
path if \(L_{i,S}(\omega_{\rm s})-L_{i,S}(\Delta^{-1/16})>\nu/2\). Then the remaining
ends with weights in \((\Delta^{-1/16},\lambda_0]\) have total weight at most
\(\nu/2\). Otherwise let \(\omega_{\rm s}\) be the largest weight of such a remaining
end; the remaining ends with weights in \((\Delta^{-1/16},\omega_{\rm s}]\) have total
weight more than \(\nu/2\), so the path with this end was deleted. Together
with the weights at most \(\Delta^{-1/16}\), the light weight of the remaining
ends for color \(i\) at \(S\) is at most \(\nu\).

A path \(P\) is selected only if one of its trials succeeds. For a trial of \(P\), an
end \(x\in X_P\) and a part \(S\) with
\(\omega_S(x)\in(\Delta^{-1/16},\lambda_0]\), Claim~\ref{cl:pathlight}, conditional on the
success of this trial, gives \(\Pr(L_{i,S}(\omega_S(x))>\nu/2)\le\varepsilon \omega_S(x)/(100\lambda_\beta)\),
and this bounds the probability of the deletion rule at this end, since
\(L_{i,S}(\Delta^{-1/16})\ge0\).
The trial probabilities of \(P\) sum to at most \(p_P\), and
\(\sum_S\omega_S(x)\le1\) for each of the two ends, so \(P\) is selected and deleted in
this way with probability at most
\[
       p_P\frac{\varepsilon}{100\lambda_\beta}
            \sum_{x\in X_P}\sum_S \omega_S(x)
                    \le \frac{\varepsilon f_P}{50\Delta} .
\]
Summed over the paths ending at a vertex \(x\), this is at most
\(\varepsilon r/(50\Delta)\le\varepsilon/50\).

\parhead{Uncolored neighbors}
Let \(I_P^*\) be the indicator that \(P\) is selected and not deleted. Let
\(x\in V\setminus\mathcal T\). By Claim~\ref{cl:pathvacancy}, by the loss bound in Step~2
and by the last estimate,
\[
 \sum_{P\text{ ending at }x}\mathbb E\,I_P^*
 \ge1-\frac\varepsilon8-2\tau-\Bigl(\frac{9216\lambda_3}{(\varepsilon\gamma)^2}+1\Bigr)\tau_0-\frac{3\lambda_\beta\delta}{10}
 -2\Delta^{-1/5}-\Delta^{-1/10}-\frac\varepsilon{50}
 \ge1-\frac\varepsilon3,
\]
where, as required in Section~\ref{sec:constants},
\begin{equation}\label{hold:taus}
 2\tau+\Bigl(\frac{9216\lambda_3}{(\varepsilon\gamma)^2}+1\Bigr)\tau_0+\lambda_\beta\delta\le\frac\varepsilon6,
\end{equation}
and \(\Delta\) is so large that \(2\Delta^{-1/5}+\Delta^{-1/10}\le\varepsilon/50\); indeed
\(1/8+1/6+1/50+1/50<1/3\).

Let \(A\) be the neighborhood in \(J\) of a vertex of \(V_{\rm ext}\), or the
set of distinct neighbors in \(V_{\rm ext}\) of a vertex of a tight or small part; in both cases
\(|A|\le\Delta\). Let
\[
 Z_A=\sum_P \omega_PI_P^*,\qquad
 \omega_P=\frac{|X_P\cap(A\setminus\mathcal T)|}{\Delta}.
\]
Then \(\mathbb EZ_A\ge(1-\varepsilon/3)|A\setminus\mathcal T|/\Delta\),
\(\omega_P\le2/\Delta\) and \(\sum_P p_P\omega_P\le|A|\lambda_\beta/\Delta\le\lambda_\beta\). The
output \(I_P^*\) is a function of the histories of \(P\) and of the paths
\(P'\) whose histories enter its deletion rules. We therefore apply
Lemma~\ref{lem:pathmoments} with the following second relation. Two
paths are related if (i) they belong to the same color and meet in \(\mathcal H\),
(ii) they insert the same actual edge, (iii) they belong to the same color and end in the same bipartite core,
or (iv) they belong to the same color and have ends of weight more than
\(\Delta^{-1/16}\) at a common tight or small part. The transfers are fixed and introduce
no dependence. By Theorem~\ref{prop:walks}(1), the paths related to a given path by
(i), (ii) and (iii) have total \(p\) at most \((2\ell_3+2)^2\lambda_\beta/\Delta\),
\(200\lambda_\beta\ell_3^2/(\gamma_1\Delta)\) and \(3\delta m/(10\Delta)\le\delta(N+2)\), respectively, since \(m\le(N+2)\Delta\).
For (iv), a path has ends of weight more than
\(\Delta^{-1/16}\) at no more than \(2\Delta^{1/16}\) parts. Each such part has at most
\(\Delta^{1/16}\cdot100\sqrt\beta\,\Delta\) vertices of such weight, and each of
these is an end of paths with total \(p\) at most \(\lambda_\beta/\Delta\) for the
color. These paths have total \(p\) at most \(200\sqrt\beta\,\lambda_\beta\Delta^{1/8}\), so
\(d_{\rm rel}=\lambda_\beta\Delta^{1/8}\) suffices for large \(\Delta\). The lemma, with
\(\omega_{\max}=2/\Delta\) and \(m_{\rm sum}=\lambda_\beta\), gives
\(\mathbb E|Z_A-\mathbb EZ_A|^{2k}\le\Phi_k(2\lambda_\beta^2\Delta^{-3/4})^k\), and by Markov's
inequality
\[
 \Pr\bigl(Z_A<\mathbb EZ_A-\Delta^{-1/4}\bigr)\le\Phi_k(2\lambda_\beta^2)^k\Delta^{-k/4} .
\]
Hence \(Z_A\ge(1-\varepsilon/3)|A\setminus\mathcal T|/\Delta-\Delta^{-1/4}\) except with
probability smaller than any given inverse power of \(\Delta\).

\parhead{Open paths}
We also require that at most \(\log^2\Delta\) open paths visit each vertex of \(\mathcal H\)
over all early colors, that at most \(\log^2\Delta\) open paths for a given color visit each
part, and that at most \(4\delta m\) open paths end in each
bipartite core over all early colors. The events that different paths are open are independent, and for a sum \(Z'\) of independent indicators and every \(k\ge1\),
\(\Pr(Z'\ge k)\le(\mathbb EZ')^k/k!\le(\mathrm e\,\mathbb EZ'/k)^k\). By
Theorem~\ref{prop:walks}(1), the open paths through a vertex of \(\mathcal H\) have
expected number at most \(r\lambda_\beta(2\ell_3+2)/\Delta\le\lambda_\beta(2\ell_3+2)\), and
those through a part for one color at most
\((N+2)\lambda_\beta(2\ell_3+2)\), since a part has size at most
\((N+2)\Delta\). These bounds do not depend on \(\Delta\), so with
\(k=\lfloor\log^2\Delta\rfloor\) we have \(\mathrm e\,\mathbb EZ'/k\le1/\log\Delta\) for large \(\Delta\),
and the failure probabilities are at most \((\log\Delta)^{1-\log^2\Delta}\). The open paths ending in a bipartite
core have expected number at most \(r\cdot3\delta m/(10\Delta)\le3\delta m/10\), so with
\(k=\lceil4\delta m\rceil\) the failure probability is at most
\((3\mathrm e/40)^{4\delta m}\le2^{-4\delta\Delta}\), since \(m\ge0.49\Delta\).

\parhead{Applying the local lemma}
Each requirement concerns a set of paths described by a bounded number
of steps, starting from a vertex, a part or a bipartite core. Each step uses
one of the relations above: sharing an end, adjacency in \(J\) or in
\(\mathcal G\), membership in a part or a bipartite core, or being an
exterior vertex of positive weight at a part. Each of these
relations has polynomial degree in \(\Delta\), and the number of rounds and
\(\ell_3\) do not depend on \(\Delta\). By the definition of influence length,
changing the variable of one path changes the histories only of paths joined to
it by open conflict sequences of length at most \(\ell_0\). Changing, one at a
time, the variables of all paths that are not joined to a given set of paths by
conflict sequences of length at most \(\ell_0\), we never change the histories of
that set. So these histories are determined by the variables of the paths joined
to the set by conflict sequences of length at most \(\ell_0\). The paths with
positive weight have polynomial incidence, by Theorem~\ref{prop:walks}, so
the conflict relation has polynomial degree, and \(\ell_0\) does not depend on
\(\Delta\). Hence every requirement is determined by the variables of polynomially
many paths, and each path is involved in polynomially many requirements. Hence there is an integer
\(d\), depending only on the parameters, such that every requirement shares variables with at most
\(\Delta^d\) others, and the failure of a requirement is independent of the
failures of all requirements with which it shares no variable. Choosing \(k\)
above with failure probabilities at most \(\Delta^{-d-2}\), the numbers
\(t_j=\Delta^{-d-1}\) satisfy
\(\Delta^{-d-2}\le\Delta^{-d-1}(1-\Delta^{-d-1})^{\Delta^d}\) for large \(\Delta\), and
Lemma~\ref{lem:lll} gives an outcome satisfying all requirements
simultaneously.

\parhead{Interchanges}
For each color \(i\), remove from \(M_i\) the edges used
in matching steps of the remaining selected paths for \(i\) and insert the
edges used in their reserve steps. Ignore all shortcut steps.
For each \(i\) the remaining paths are vertex-disjoint in \(\mathcal H\)
and avoid the vertices used in transfers for \(i\). The inserted
edges are distinct, belong to no matching obtained by the transfers
and lie outside \(F\). Since shortcut matching steps use free
vertices, we again have pairwise edge-disjoint matchings.
Each internal vertex in \(V\) keeps its incidence. The ends in \(V\) are
distinct over all colors and lie outside \(\mathcal T\), and each of them gains just
one miss. Together with \(T_i\), the new exterior ends for
color \(i\) form an independent set in \(J\), because selected paths do not conflict and no end lies in \(Y_i=N_J(T_i)\). Their combined light weight at every tight or small part is at most
\(2\nu\). Since the exterior vertices of \(\mathcal T\) already
have vertex colors, at most \(|A\setminus\mathcal T|-\Delta Z_A\le\varepsilon\Delta/3+\Delta^{3/4}<\varepsilon \Delta\)
exterior vertices remain uncolored in each tested set \(A\).

In the interchange along a path each end loses one incidence and all
internal incidences balance. Ignoring a shortcut step has
zero signed effect since its vertices are on opposite partite sets. Each
end in a bipartite core therefore changes its discrepancy by at most one.
A path with an end in a bipartite core has only one such end. Hence the
remaining paths change the discrepancy by at most \(\lceil m/\Delta\rceil\) for
one color and by at most \(4\delta m\) in total over all colors. A
vertex changes only in the colors of the paths through it, and
these are among the at most \(\log^2\Delta\) open paths visiting it. This proves the remaining
assertions of Theorem~\ref{prop:holders}.
\end{proof}

\section{Finishing with the late colors}\label{sec:fresh}

We prove Theorem~\ref{prop:fresh}. Each uncolored exterior vertex is
covered by all \(r\) early matchings, so exactly \(p-2\) of its
incident edges remain uncolored. We must leave two late colors
missing at each such vertex and make it possible to choose one
of them as its vertex color. At the same time we must control
the parity and the discrepancies at the cores.

In Section~\ref{sec:afterearly} we collect the bounds that hold after
the early colors. We then construct the graph to be colored with the
late colors in Sections~\ref{sec:uncolored} and~\ref{sec:freshgroups},
and in Section~\ref{sec:freshodd} we verify that this graph satisfies
the odd-set condition of Theorem~\ref{thm:gs}. In Section~\ref{sec:freshdivide} we color
this graph and divide the set of late colors to choose the remaining
exterior vertex colors. We keep the added edges until these choices are
made. Section~\ref{sec:freshproof} completes the proof.

\subsection{The state after the early colors}\label{sec:afterearly}

Recall that \(\varepsilon_c+4\delta<10^{-4}\gamma_1\).
Combining Theorems~\ref{prop:stages}, \ref{prop:balance},
\ref{prop:walks} and~\ref{prop:holders}, at every bipartite core and every part \(S\)
we have
\begin{equation}\label{eq:afterearly}
\begin{aligned}
 \sum_{i\le r}|s_i|&\le r+(\varepsilon_c+4\delta)m,&
 \left|\sum_{i\le r}s_i\right|&\le(\varepsilon_c+4\delta)m+20\eta\Delta+2\Delta^{9/10},\\
 h_{S,i}&\le \beta_S\Delta+\eta\Delta\quad(i\le r),&
 \Bigl|\sum_{i\le r}h_{S,i}-r\beta_S\Delta\Bigr|&\le\Delta^{19/10},
\end{aligned}
\end{equation}
and \(h_{S,i}\le\beta_S\Delta+3\Delta^{7/8}\) for \(i\le r\) if \(S\) is an ordinary core.
Indeed, for one color the transfers change at most
\(\Delta^{7/8}\) vertices of each part, by Theorem~\ref{prop:walks}(2),
and the interchanges at most \((2\ell_3+2)\log^2\Delta\le\Delta^{7/8}\), by
Theorem~\ref{prop:holders}. Hence they alter each count \(h_{S,i}\) by at most \(2\Delta^{7/8}\).
With Theorem~\ref{prop:balance} this gives \(h_{S,i}\le\beta_S\Delta+3g_0\Delta^{1/3}+2\Delta^{7/8}\le\beta_S\Delta+3\Delta^{7/8}\) at an ordinary core,
and \(h_{S,i}\le2+\beta_S\Delta^2/r+2\Delta^{7/8}\) at a partite set of a bipartite core. In the latter case \(\beta_S\le\eta\), and
\(\Delta/r\le1/(1-\gamma/4)\le1+\gamma/2\), so
\(\beta_S\Delta^2/r\le\beta_S\Delta+\eta\gamma\Delta/2\), and \(h_{S,i}\le\beta_S\Delta+\eta\Delta\) for large \(\Delta\).
Every vertex of a part \(S\) is changed in at most
\(\Delta^{7/8}+\log^2\Delta\le2\Delta^{7/8}\) colors, and \(|S|\le(N+2)\Delta\),
so the sum \(\sum_{i\le r}h_{S,i}\), which the interchanges of
Theorem~\ref{prop:balance} do not change, changes by at most
\(2(N+2)\Delta^{15/8}\). With the bound \(|\sum_{i\le r}h_{S,i}-r\beta_S\Delta|\le(14N+5\cdot10^4/\gamma_1)\Delta\) of Theorem~\ref{prop:stages} this gives the
last bound in \eqref{eq:afterearly} for large \(\Delta\). The bounds on the discrepancies follow
from Theorems~\ref{prop:balance}, \ref{prop:walks}(2)
and~\ref{prop:holders}. At every bipartite core we also have
\[
 |s_i|\le2+(12+2g_0)\lceil m/\Delta\rceil\le g_1\lceil m/\Delta\rceil
 \qquad(i\le r).
\]

All protected edges survive for the late colors. At each
vertex of \(\mathcal H\), the exchanges of Section~\ref{sec:protect}, the
transfers and the final interchanges together use at most
\[
  \frac{200\log^2\Delta}{\theta\gamma_1}+2\Delta^{7/8}+2\log^2\Delta\le3\Delta^{7/8}
\]
edges of \(\mathcal R_0\) incident with that vertex. Thus the lower
bounds on the numbers of reserved edges from an exterior vertex to
individual parts hold for uncolored edges up to an error of \(3\Delta^{7/8}\).

\subsection{The uncolored edges}\label{sec:uncolored}

Take all uncolored edges of \(\mathcal G\) within \(V\) and all uncolored
original boundary edges incident with vertices of bipartite cores. In particular we include
edges left out during trimming or restoration. At a vertex in \(V\)
missed in \(t\in\{0,1\}\) early matchings the remaining degree is
\(\Delta-r+t=p-2+t\). Every uncolored exterior vertex has \(t=0\).

Fix an original vertex \(x\) of a bipartite core. Let \(d_{\rm v}(x)\)
be the number of virtual edges at \(x\) in \(\mathcal G\), and let
\(d_{\rm res}(x)\) count those in the reserve \(\mathcal R_0\).
The boundary degree of \(x\) is \(\Delta-d_{\rm v}(x)\), where
\(d_{\rm v}(x)\ge\Delta-10^{-4}\Delta-1\). By Theorem~\ref{prop:stages},
\(|d_{\rm res}(x)-(\gamma_1/4)d_{\rm v}(x)|\le6\). Before we deleted
the auxiliary vertices of the padding graph, at least \(r-\Delta^{4/5}\)
early matchings covered \(x\). By the same theorem, at most
\(d_{\rm v}(x)-d_{\rm res}(x)+\Delta^{4/5}\) of their edges at \(x\)
were virtual, and none belonged to \(M_{\rm aux}\). The interchanges in
Section~\ref{sec:balance} preserved the set of colored boundary edges.
Thus the number of uncolored boundary edges at \(x\) was at most
\[
 \Delta-d_{\rm v}(x)
  -\bigl(r-d_{\rm v}(x)+d_{\rm res}(x)-2\Delta^{4/5}\bigr)
  =p-2-d_{\rm res}(x)+2\Delta^{4/5}.
\]
Transfers and path changes affected \(x\) in at most \(\Delta^{7/8}+\log^2\Delta\le2\Delta^{7/8}\)
matchings, by Theorems~\ref{prop:walks} and~\ref{prop:holders}. Since \(p<2\gamma_1 \Delta\) and \(d_{\rm res}(x)\ge(\gamma_1/4)(0.9999\Delta-1)-6\), its remaining degree is at most
\(p-2-d_{\rm res}(x)+4\Delta^{7/8}\le p-p/10\) for large \(\Delta\).

All protected edges survive. Moreover, at most \(3\Delta^{7/8}\) edges of the original
reserved factor \(\mathcal R_0\) at any vertex have been used, by Section~\ref{sec:afterearly}.
Two consequences of the split in Lemma~\ref{fd:split} will be useful.
If an exterior vertex sends \(b\ge \theta_1 \Delta/4\) edges into a small
part, at least \((\gamma_1/4)b-4\Delta^{7/8}\) of them survive, since the class counts of \(\mathcal R_0\) are within \(6\) of \(\gamma_1/4\) times those in \(\mathcal G\). If it sends
at least \(\theta_1 \Delta/2\) edges outside a given small core, at least
\(\theta_1 p/20\) of these survive. Indeed, when the number of edges
into the core reaches the split threshold \(\theta_1\gamma_1 \Delta/100\),
we need an upper bound on the number reserved into the core.
There are at most two classes, one per part. In the proof of
Lemma~\ref{fd:split}, trimming and restriction to one copy only
decrease the counts. Thus the excess over the proportional count
is at most \(2+3\gamma_1/4\) per class and less than six in total.
Subtracting from the full reserve leaves at least \((d_0-1)-(\gamma_1/4)(1-\theta_1/2)\Delta-6\ge\theta_1\gamma_1 \Delta/8-10\) reserved edges outside. Below
the threshold we lose at most \(\theta_1\gamma_1 \Delta/100\) from the full
reserve. In both cases at most \(3\Delta^{7/8}\) of these edges were used, and
\(\theta_1\gamma_1\Delta/8-10-3\Delta^{7/8}\ge\theta_1p/20\), since \(p<2\gamma_1\Delta\).

In particular, at each exposed core at least \(p/25\) surviving
edges go to \(V_{\rm ext}\). We call a small bipartite core
\defn{dominated} if
some \(x\in V_{\rm ext}\) sends at least \((1-\theta_1/2)\Delta\) edges into its two
partite sets together. By absorption no more than \((1-\theta_1)\Delta\) go to
either partite set, so at least \(\theta_1 \Delta/2\) go to each. In this case
we can use \(x\) itself to change the counts in the two partite sets.

\subsection{Grouping the vertices of small cores}\label{sec:freshgroups}

We now replace certain cores in the graph of uncolored edges.
For each uncolored boundary edge we record its original ends in \(G\),
including which copy it is if there are parallel edges.
Let \(b\) count the incidences of uncolored boundary edges at the
core under consideration. An edge within one part of a bipartite
core contributes two to \(b\).
\begin{enumerate}
\item At each exposed small ordinary core and each undersized
ordinary core discard the padding graph. If \(b<p/50\) identify
all its vertices to one vertex and add no edges. Otherwise use the
ordinary construction below.
\item At each exposed small bipartite core that is not dominated use
the construction for bipartite cores below.
\end{enumerate}
Elsewhere keep the graph unchanged, including the auxiliary
edges of the other ordinary padding graphs. The new vertices for one core
form its \defn{replacement group}.

In each construction with more than one new vertex the group
consists of a set \(X_z\) of new vertices and one additional
vertex \(z\). Each vertex of \(X_z\) is the \defn{representative} of a class of original
vertices, and we assign all original boundary incidences of a class
to its representative. All uncolored boundary edges
at a given original vertex then meet the same representative.
Consequently, a proper coloring at the representatives gives
distinct colors to those edges when we restore their original ends. In the bipartite case partition \(X_z\)
into sets corresponding to the two partite sets,
of sizes \(k_A,k_B\) with \(k_A-k_B=s\). At an ordinary core set
\(s=0\) for the choice of sizes. Let
\[
 k=\left\lceil1000(1+b/p+\sqrt{2b})\right\rceil+1001|s|.
\]
Use \(k\) representatives at an ordinary core. At a bipartite core
take \(k\) for the larger part and \(k-|s|\) for the smaller, so
\(\max\{k_A,k_B\}=k\) and \(k_A-k_B=s\).
These numbers satisfy \(1000\le k\le p/100\). Indeed, a small core has \(\beta_S\le\eta\) at each part, so \(b\le2\eta\Delta^2\),
and \(|s|\le\eta\Delta\). Since \(p\ge\gamma_1 \Delta\),
\[
 k\le1001+\Bigl(\frac{2000\eta}{\gamma_1}+2000\sqrt\eta+1001\eta\Bigr)\Delta\le1001+\frac{5000\sqrt\eta}{\gamma_1}\Delta\le\frac p{100}
\]
for large \(\Delta\), because \(\eta\le\gamma_1^4/10^{12}\) by the choice of \(n\) in Section~\ref{sec:constants}.

Assign each vertex to a representative of its part, giving each representative at most \(p/100\) boundary incidences. We must also separate
the ends of each uncolored edge within a partite set. Form a simple
graph on the vertices by taking one edge from each parallel class of
such edges. Every nonempty subgraph has a vertex of degree at
most \(\sqrt{2b}\), since minimum degree \(h\) requires at least
\(h(h+1)/2\) edges. Repeatedly delete a vertex of minimum degree
and order the vertices in reverse order of deletion. Each vertex now has
at most \(\sqrt{2b}\) earlier neighbors in its partite set.
Assign the vertices in this order. At most \(200b/p\)
representatives already carry more than \(p/200\) incidences, and
at most \(\sqrt{2b}\) have an earlier neighbor of the current
vertex. Since \(k-|s|>200b/p+\sqrt{2b}\), some representative
avoids both restrictions. The vertex adds at most
\(2\theta_1\Delta<p/200\) incidences, so the new total is at most
\(p/100\). This separates the ends of every uncolored boundary
edge within a partite set. All edges between the two partite
sets and all edges internal to an ordinary core were retained for
the last step. Thus the identification creates no loops.

The \defn{slack} of a vertex of degree \(d\) is \(p-d\), the
number of colors missing there in an edge \(p\)-coloring.
Join \(z\) only to representatives and prescribe
\(d_z=\lfloor(1/2-\theta_2)p\rfloor\) edges at \(z\). Let \(\tau_z\)
be the total prescribed slack in \(X_z\). The sum of the degrees
still to be supplied by edges within \(X_z\) must be even.
Since \(p\) is even, this requires \(b+d_z+\tau_z\) to be even.
Choose the largest integer \(\tau_z\le d_z-\theta_2p\) with this parity.
Then \(d_z-\theta_2p-2<\tau_z\le d_z-\theta_2p\), so
\((1/2-2\theta_2)p-3<\tau_z\le(1/2-2\theta_2)p\) and
\begin{equation}\label{eq:freshslack}
 d_z-\tau_z\ge \theta_2p,\qquad p-d_z-\tau_z\ge p-2d_z+\theta_2p\ge 3\theta_2p .
\end{equation}
The first inequality leaves a positive difference at a bipartite core.
The second ensures that at an ordinary core even the \(p-d_z\)
colors missing at \(z\) cannot all be missing at vertices of \(X_z\) as well.

At an ordinary core distribute the \(d_z\) edges and the \(\tau_z\)
units of slack as equally as possible over the representatives.
For any bipartite core let \(b_A,b_B\) be the two late incidence totals
and let \(s_F=b_A-b_B-ps\). In any proper coloring of the
remaining boundary edges with the late colors, the sum of
\(s_i\) over \(r<i\le q\) is \(s_F\). By
\eqref{fd:balance} and \eqref{eq:afterearly},
\begin{equation}\label{eq:freshsigned}
 s_F=-2s-\sum_{i\le r}s_i,\qquad |s_F|\le(\varepsilon_c+4\delta)m+23\eta\Delta,
\end{equation}
since \(|s|\le\eta\Delta\) and \(2\eta\Delta+20\eta\Delta+2\Delta^{9/10}\le23\eta\Delta\) for large \(\Delta\).
In the construction for bipartite cores \(m\le \Delta\), so \(|s_F|\le(10^{-4}+23\eta/\gamma_1)p<p/100\).
Split \(d_z=d_{z,A}+d_{z,B}\) with \(|d_{z,A}-d_{z,B}|\le1\). Choose
\(\tau_A,\tau_B\) with
\[
 \tau_A+\tau_B=\tau_z,\qquad \tau_A-\tau_B=-s_F-d_{z,A}+d_{z,B} .
\]
These are integers because \(p\) is even and \(b+d_z+\tau_z\) is even.
Both are at least \((\tau_z-|s_F|-1)/2\ge p/5\). Distribute the edges and
the slack as equally as possible within each side. The degree
sums still needed on the two sides now agree, since
\[
 (k_A-k_B)p-(b_A-b_B)-(d_{z,A}-d_{z,B})-(\tau_A-\tau_B)=0.
\]

Every representative has prescribed slack at least one since
\(k\le p/100<\tau_z\). Its remaining required degree is between
\(0.98p\) and \(p\), since it has at most \(p/100\) boundary incidences
and each part has at least \(k-|s|\ge1000\) representatives.
Add \(\lfloor0.9p/k\rfloor\) parallel edges on each pair in \(X_z\) in
the ordinary case, or on each pair in opposite parts of \(X_z\) at a bipartite core.
At a bipartite core pair the remaining incidences across the two sides.
In the ordinary case the residual sum is even, by the parity of
\(kp-b-d_z-\tau_z\). Each residual degree is between \(0.07p\) and
\(0.12p\), since \(1000\le k\le p/100\) and \(|s|\le k/1000\), so none exceeds half the sum.
If the residual sum is \(2h>0\), join two distinct vertices of
largest residual degrees and reduce each degree by one. Every
vertex of residual degree \(h\) is among the two chosen. Thus
the new maximum is at most \(h-1\) and the sum is \(2(h-1)\).
Repeating gives the required loopless multigraph.

\subsection{Odd sets in the remaining graph}\label{sec:freshodd}

We first check that the late colors suffice for a proper coloring of the remaining uncolored edges after the
replacements.

\Needspace{5\baselineskip}
\begin{lemma}\label{lem:freshedges}
The graph after the replacements of Section~\ref{sec:freshgroups}
has a proper edge coloring with the \(p\) late colors.
\end{lemma}

\begin{proof}
Denote the graph by \(G_F\). It has maximum degree at most \(p-1\).
For a vertex set \(U\) let
\[
 \Phi(U)=p|U|-2e_{G_F}(U)
   =\sum_{y\in U}\bigl(p-d_{G_F}(y)\bigr)+|\partial_{G_F}(U)|.
\]
For odd \(|U|\ge3\), the inequality \(\Phi(U)\ge p\) is
equivalent to \(e_{G_F}(U)\le p(|U|-1)/2\). Since
\(\Delta(G_F)+1\le p\), Theorem~\ref{thm:gs} reduces the proof to
this inequality. We count the slack in \(U\) and the edges in
\(\partial_{G_F}(U)\) separately. Recall that the vertices outside the
replacement groups include the unreplaced vertices of bipartite cores.

\stephead{1}{sets disjoint from all replacement groups}
Suppose first that \(U\) meets no replacement group. If \(|U|\ge p\)
use the slack of at least one everywhere. For \(|U|<p\) compare the edge-cut
with the edge-cut of \(U\) in the restriction of the \(d_0\)-factor
\(\mathcal R_0\) to one copy. Apart from at most \(3\Delta^{7/8}\) used edges per vertex, every
reserved edge leaving \(U\) still contributes to the edge-cut, except
for virtual edges of vertices of bipartite cores. An edge to a replaced vertex
still goes outside \(U\). At a vertex \(x\) of a bipartite core the slack is at
least \(d_{\rm res}(x)-4\Delta^{7/8}\), accounting for all its lost reserved
virtual incidences up to that error. No removed virtual edge
of an ordinary padding graph has an end in \(U\). Restriction to one
original copy costs at most one incidence per vertex. Since
\(p<N\Delta\), the gap \(\beta_1/2\) of Lemma~\ref{fd:split} gives \(|\partial_{\mathcal R_0}(U)|\ge(d_0-1)|U|-(1-\beta_1/2)d_0|U|\), and hence
\[
 \Phi(U)\ge \bigl(\beta_1d_0/2-2-7\Delta^{7/8}\bigr)|U|\ge\frac{\beta_1\gamma_1\Delta}{20}|U|
\]
for large \(\Delta\), since \(d_0\ge\gamma_1\Delta/5\).
Since \(p<2\gamma_1\Delta\), this gives \(\Phi(U)\ge p\) when \(|U|\ge40/\beta_1\).
For \(3\le|U|<40/\beta_1\) use
\(2e_{G_F}(U)\le2|U|(|U|-1)\), since the multiplicity between
vertices outside the groups is at most two. Then \(\Phi(U)\ge|U|(p-2|U|+2)\ge p\) for large \(\Delta\).

\stephead{2}{the contribution of one replacement group}
Count only the slack in \(U\) at this group and the added edges
of the group in the edge-cut. Suppose the group contains \(z\). Let
\(j\) be the smaller of the numbers of representatives in \(U\) and
outside \(U\). Before
multiplying by the multiplicity \(\lfloor0.9p/k\rfloor\), the
number of pairs joined across the division is \(j(k-j)\) in the
ordinary case. In the bipartite case, with \(j_A+j_B=j\) on the
smaller side, it is
\[
 j_Ak_B+j_Bk_A-2j_Aj_B
 \ge j\min(k_A,k_B)-j^2/2\ge j(0.999k-j/2),
\]
since \(|k_A-k_B|=|s|\le k/1000\).
For \(j\ge2\) both lower bounds are at least \(1.99k\).
Indeed, the first is increasing up to \(k/2\), and the second
is concave on \([2,k]\), so it suffices to check the endpoints.
Since \(1000\le k\le p/100\), the added edges alone
contribute at least \(1.99k\lfloor0.9p/k\rfloor\ge1.99(0.9p-k)>1.7p\).

An edge-cut isolating one representative costs at least \(0.88p\) in
added edges within \(X_z\) by the same counts with \(j=1\). If \(U\)
contains all but that vertex it also contains more than
\(0.45p\) in slack on \(X_z\), since the total is \(\tau_z\) and each
individual slack is at most \(\tau_z/1000+1\). If it contains just
one representative and \(z\) it also has the slack \(p-d_z\) of \(z\).
When \(z\) alone belongs to \(U\) the slack and the edges from
\(z\) to \(X_z\) contribute \(p\).

If \(U\) contains all of \(X_z\), its contribution is at least
\(\tau_z+d_z\) when \(z\) is outside \(U\), or \(\tau_z+p-d_z\) when \(z\)
is inside. Both are at least \((1-3\theta_2)p-4\ge(1-4\theta_2)p\), since \(\theta_2p\ge4\).
A one-vertex replacement has slack above \(0.98p\).
Consequently each group met contributes at least \(0.88p\),
and two groups already suffice.

\stephead{3}{sets meeting just one group}
Write \(Y\) for the vertices of \(U\) outside the groups. The preceding estimates
leave two possibilities. First suppose \(U\setminus Y\) is a
single representative or the unique vertex of a one-vertex replacement. Its contribution of \(0.88p\) suffices with the slack on
\(Y\) if \(|Y|\ge0.12p\). Otherwise \(2\le |Y|<0.12p\), and
at most \(p/50\) boundary incidences at that vertex can go to
\(Y\). The multiplicity bound within \(Y\) gives
\[
 \Phi(U)\ge p+|Y|\bigl(p-2(|Y|-1)\bigr)-2p/50>p .
\]

It remains that \(U\) contains all of \(X_z\), with or without
\(z\). We need only \(4\theta_2p\) more. If \(Y=\emptyset\), at
least \(p/50\) original boundary edges leave the group, by the construction
threshold at an ordinary core and by exposure at a bipartite core.
If \(|Y|\ge4\theta_2p\) use the slack on \(Y\). Otherwise take
\(y\in Y\). A vertex of a bipartite core already has slack at least \(p/10\).
A vertex in a surviving ordinary padding graph has at least \(0.8d_0\)
unused reserved virtual edges, by its original virtual degree
and the split and visit bounds. At an exterior vertex at least
\(\theta_1 \Delta/2\) original edges go outside this core by absorption
in the ordinary case and by the exclusion of dominated
bipartite cores in the other case. At least \(\theta_1 p/20\) of these
survive. In the last two cases the indicated edges avoid the
group and at most \(2|Y|\) of them stay in \(Y\). The rest add
at least \(4\theta_2p\) to the edge-cut, since \(\theta_2=\theta_1/10^5\),
\(d_0\ge(\gamma_1/4)\Delta-3\) and \(p<2\gamma_1\Delta\). This proves the odd-set inequality.
\end{proof}

\subsection{Balancing and dividing the late colors}\label{sec:freshdivide}

We now color the remaining edges with the late colors, balance how often each late color occurs at the boundary of
each part, and then divide the late colors repeatedly so that each uncolored exterior vertex can take one of its two
missing late colors as its vertex color.

Color the edges by Lemma~\ref{lem:freshedges}. Keep all replacement
groups intact, including their added edges, and discard the other
auxiliaries. None of the discarded edges meets an uncolored exterior vertex.
Apply Lemma~\ref{lem:counts} to the unreplaced parts and to the
set of all representatives of each replaced bipartite core, excluding
its extra vertex \(z\). Pair the two partite sets of each
unreplaced bipartite core. At each prescribed set the numbers
of vertices covered by individual late colors differ by at most two. At an unreplaced part these numbers
are the boundary incidence counts. In a replaced bipartite core
the total number of misses on the representatives is \(\tau_z<p\).
Some color therefore misses no representative, so each misses at
most two. We preserve these bounds in all subsequent divisions.

At an unreplaced part \(S\) the total number of late incidences
is \(\beta_S\Delta^2-\sum_{i\le r}h_{S,i}\). By \eqref{eq:afterearly}, \(\Delta-r=p-2\)
and \(p\ge\gamma_1 \Delta\), for \(i>r\) we have
\[
 h_{S,i}\le 2+\frac{(\Delta-r)\beta_S\Delta+\Delta^{19/10}}{p}
          \le \beta_S\Delta+2+\frac{\Delta^{9/10}}{\gamma_1}.
\]
At a replaced part \(h_{S,i}\le k\le1001+5000\sqrt\eta\,\Delta/\gamma_1\) after expansion, since
each new vertex receives at most one incidence of color \(i\).
At an unreplaced bipartite core the \(s_i\) for \(i>r\)
have range at most two and sum \(s_F\) by \eqref{eq:freshsigned}.
Averaging and applying \eqref{eq:range} give
\begin{equation}\label{eq:freshaverage}
 |s_i-s_F/p|\le2\quad(i>r),\qquad
 \sum_{i>r}|s_i|\le\max\{p,|s_F|\}.
\end{equation}

Each uncolored exterior vertex \(x\) is missing two late colors.
Replace \(x\) by two nonadjacent copies in the subgraph of \(J\)
induced by these vertices. For each edge \(xy\) of this subgraph,
join both copies of \(x\) to both copies of \(y\). Denote the resulting
graph by \(J'\) and give the two copies of \(x\) its two missing colors,
one each. We shall arrange that the monochromatic edges of \(J'\)
form a matching.

By Theorem~\ref{prop:holders}, \(\Delta(J')\le2\varepsilon\Delta\).
Give each copy of \(x\) weight \(\omega_S(x)\) at each tight or small
part \(S\). Their sum at \(S\)
is at most \(2|S|\varepsilon\le 4\varepsilon\Delta\), since each vertex of \(S\)
has at most \(\varepsilon\Delta\) distinct uncolored exterior neighbors.
For each copy the sum over all parts is at most one.

Index the \(p\) late colors by binary strings of equal length.
At each division pair the colors differing only in the next bit.
For each group of paths in Lemma~\ref{lem:counts}, use an independent
fair sign to decide whether to interchange the paired colors.
If exactly one color of a pair is missing at \(x\), the copy with that color
receives the color missing after the interchange. If both colors
are missing, use a separate sign to decide whether to interchange
them on the two copies. Thus the half containing the color of each
copy is determined by one sign, up to a fixed factor \(\pm1\).
Since uncolored exterior vertices belong to none of the prescribed
sets, each sign affects at most two copies. For each copy, either half is chosen with probability \(1/2\).

First divide the late colors into sets of size \(b_1=2^{80g_0^2}\).
For a set of \(b\ge b_1\) colors let \(g=g_0b/b_1\). Consider the
subgraph of \(J'\) induced by the copies whose colors belong to this set.
Use the following tests in Lemma~\ref{lem:divide}.
\begin{enumerate}
\item For each vertex of this subgraph give each of its neighbors
in the subgraph weight one.
\item For each tight or small part \(S\), give a copy of \(x\) in the
subgraph weight \(\omega_0\omega_S(x)\) if \(\omega_S(x)\le\lambda_0\), and zero
otherwise, where \(\omega_0=4g_0/\nu\).
\end{enumerate}
Initially the two totals are at most \(2\varepsilon\Delta\) and
\(4\omega_0\varepsilon\Delta\), respectively. Both are less than
\(g_0p/b_1\), since \(\varepsilon=\beta^2\),
\(p\ge\gamma_1\Delta>\gamma\Delta/32=10^{-13}\beta\Delta/32\), \(\omega_0=4g_0/\nu\) and \(\beta\le10^{-16}\nu/b_1\) by the choice of \(\beta\).

If totals are at most \(2g\), a copy occurs in at most
\(2g\) neighbor tests by symmetry. At scale \(\omega_{\rm s}=2^{-j}\) it
occurs with weight in \((\omega_{\rm s}/2,\omega_{\rm s}]\) in at most \(2\omega_0/\omega_{\rm s}\) part tests
since \(\sum_S \omega_S(x)\le1\). Such an occurrence has
\(\omega_{\rm s}<2\omega_0\lambda_0\le2/\omega_0\), since \(\lambda_0\le\nu^2/(16g_0^2)=\omega_0^{-2}\), so
this count is at most \(4/\omega_{\rm s}^2\). These bounds imply the incidence condition of
Lemma~\ref{lem:divide}. Each test on either half is the restriction
of a test on the original set. Apply the lemma until \(b=b_1\).
Then \(g=g_0\), so the maximum degree is at most \(4g_0\), and the total light weight at each
part is at most \(2g_0/\omega_0=\nu/2\). These bounds persist under
further division.

\subsubsection*{The last \(80g_0^2\) divisions}
Fix a set of \(b_1\) colors. In the corresponding subgraph of \(J'\)
we must ensure that no path of length two is monochromatic after the
last division. Each vertex lies on at most
\(\binom{4g_0}{2}+4g_0(4g_0-1)\) such paths, according as it is the
middle vertex or an end. Thus each path meets fewer than \(80g_0^2\)
others. Greedily partition the paths into \(80g_0^2\) classes of
vertex-disjoint paths, allowing empty classes. Use one class at
each division. We need only consider the paths in that class whose
three vertices still have colors in the same set. Once separated,
they remain separated.

Recall that each sign affects at most two copies. In an auxiliary graph
on the copies, join two copies if the same sign determines their
choices. These edges form a matching. For each of the paths under
consideration, add an edge joining two of its vertices in different
components of the auxiliary graph. Such a pair always exists.
Indeed, the components are paths or isolated vertices. Since the
paths under consideration are vertex-disjoint, all three vertices
still have degree at most one in the auxiliary graph. They cannot
all belong to the same component. Adding the edge therefore leaves
a \defn{linear forest}, that is, a graph in which each component is a path or an isolated vertex.

In each component choose either half for the first vertex and
proceed along the path. On an edge of the initial matching the
fixed factors determine whether the ends receive colors from the
same half or from opposite halves. On each added edge choose
opposite halves. This determines the signs consistently and
separates the colors on at least two vertices of every path under
consideration.

The monochromatic edges of \(J'\) now form a matching. Add the
perfect matching joining the two copies of each original vertex.
Every cycle in the union alternates between the two matchings and
hence is even. Choose one partite set of each component. This
selects exactly one copy of each original vertex and never both
ends of a monochromatic edge. Give each uncolored exterior vertex
the color of its selected copy. The resulting vertex coloring is
proper on \(J\), since all previously colored vertices have early colors.

At each tight or small part each late color contributes light
weight at most \(\nu/2\), and each early color at most \(2\nu\)
by Theorem~\ref{prop:holders}. By the definition of \(J\), at most
one exterior vertex \(x\) of any color has \(\omega_S(x)>\lambda_0\).
Moreover, \(\omega_S(x)\le1-\lambda\) for a tight part and
\(\omega_S(x)\le0.4\) for a part of an unexposed small core.
Multiplying by \(\Delta\) proves the stated bounds on vertices excluded by
exterior vertex colors.

\subsection[Proof of Theorem~\ref*{prop:fresh}]{Proof of Theorem~\ref{prop:fresh}}\label{sec:freshproof}

\begin{proof}[Proof of Theorem~\ref{prop:fresh}]
Sections~\ref{sec:uncolored}--\ref{sec:freshdivide} color the
remaining boundary and exterior edges with the late colors, once the
replacement groups are expanded, and give each remaining exterior
vertex one of its missing late colors. The resulting coloring keeps
the early colors and is proper, and the exterior vertex colors are
proper on \(J\). Property~(1) was proved at the end of
Section~\ref{sec:freshdivide}. We now prove~(3), then~(4), and
finally~(2).

In an ordinary replacement with extra vertex \(z\), exactly \(p-d_z\) colors
are missing at \(z\). Each of the \(\tau_z\) misses in \(X_z\)
changes the parity for one color. Thus the number of late
colors missing at an odd number of new vertices is between
\(p-d_z-\tau_z\) and \(p-d_z+\tau_z\). By \eqref{eq:freshslack} these bounds
are at least \(3\theta_2p\) and at most \((1-\theta_2)p\), respectively.
For each late color, its boundary incidence count has the parity
of the number of new vertices minus its number of misses, since
each added edge contributes twice. The parity of \(m-h_{S,i}\),
which decides whether \(i\in T\), therefore agrees with the parity of the number of misses for
every late color or disagrees for every late color. In either
case both \(T\) and its complement have size at least \(\theta_2p/2\).
Every exposed small ordinary core uses this construction.

For an undersized ordinary core \(S\) of size \(m\) recall that
at least \(t_S=q-2m\) edges were protected, and \(t_S\le3\eta\Delta\) by the proof of Lemma~\ref{lem:protection}. In the construction with \(z\) we have
\(q-|T|\ge \theta_2p/2\ge\theta_2\gamma_1\Delta/2\ge t_S\), since \(2000g_1\eta\le\theta_2\gamma_1\) by the choice of \(n\). In a one-vertex replacement the \(b\)
boundary incidences have distinct late colors, so \(b\) colors
have count one and \(p-b\) have count zero. Both numbers are
at least \(t_S\) by protection and \(b<p/50\). Again
\(q-|T|\ge t_S\), giving \(|T|\le 2m\). This last inequality
is automatic for \(m\ge q/2\).

At a replaced bipartite core let \(a_{A,i},a_{B,i}\) count the representatives of each partite set missing the late color \(i\). Let \(s^z_i\)
be \(1\) if an edge of color \(i\) joins \(z\) to a representative of
\(A\), \(-1\) if to a representative of \(B\), and zero if \(z\) misses
\(i\). Subtracting the numbers of covered representatives, the
added edges between the partite sets cancel, while both incidences
of an original boundary edge within a partite set count. Thus
\[
 s-a_{A,i}+a_{B,i}=h_{A,i}-h_{B,i}+s^z_i,\qquad
 s_i=a_{B,i}-a_{A,i}-s^z_i .
\]
Since \(a_{A,i}+a_{B,i}\le2\), we obtain \(|s_i|\le3\).
Since \(\sum_{i>r}|s^z_i|=d_z\) and \(\sum_{i>r}(a_{A,i}+a_{B,i})=\tau_z\), the triangle inequalities and
\eqref{eq:freshslack} give
\begin{equation}\label{eq:freshcore}
 \theta_2p\le d_z-\tau_z\le\sum_{i>r}|s_i|\le d_z+\tau_z\le p .
\end{equation}

Expand all replacement groups and discard their added edges.
It remains to ensure the lower bound for \(s_0\) at an exposed
dominated bipartite core. If \(s_0<\theta_2p\), take an exterior
vertex \(x\) sending at least \((1-\theta_1/2)\Delta\) edges into the
bipartite core, as in the definition of a dominated bipartite core. At least \(\theta_1 p/20\) late edges from \(x\) go to
each partite set. We make \(\lfloor \theta_2p\rfloor\) exchanges, each
interchanging the colors of an edge from \(x\) to \(A\) and
one from \(x\) to \(B\). Use distinct colors throughout, all
having initial discrepancy zero.

To see that these choices are possible, avoid the at most \(2N\Delta/n\)
absorbed vertices, costing at most \(4N\Delta/n\le2\eta\Delta\) edges at \(x\).
Fewer than \(2\theta_2p\) colors start with nonzero discrepancy and
at most \(2\theta_2p\) more have been used. Each excludes at most
one edge at \(x\). Choose a remaining edge \(xy\) of color
\(i\) with \(y\in A\). The late colors at \(y\) exclude at
most \(\Delta/n\) opposite choices, by its original retained degree.
Vertices of \(B\) already seeing \(i\) exclude at most
\(2h_{B,i}\le2\eta\Delta+6+2\Delta^{9/10}/\gamma_1\le3\eta\Delta\) opposite edges, by the bound on \(h_{B,i}\) at unreplaced parts. Altogether at most
\(4\theta_2p+\Delta/n+5\eta\Delta+2\le4\theta_2p+6\eta\Delta\) of the at least \(\theta_1p/20\) late edges from \(x\) to \(B\) are excluded. Since \(\theta_2=\theta_1/10^5\) and \(2000g_1\eta\le\theta_2\gamma_1\) by the choice of \(n\), an opposite edge remains. The
exchange preserves properness and the set of edge colors at \(x\).
Thus each exterior vertex has the same missing colors as before. The two
discrepancies become \(-2\) and \(+2\). No vertex sends \((1-\theta_1/2)\Delta\) edges
into each of two bipartite cores, since \(2(1-\theta_1/2)\Delta>\Delta\). Each affected count \(h_{S,i}\) changes by one.
Each exchange increases \(s_0\) by two, so the final value
satisfies \(\theta_2p/2\le2\lfloor \theta_2p\rfloor\le s_0<3\theta_2p\).

For cores requiring no exchange, \eqref{eq:afterearly},
\eqref{eq:freshsigned}, \eqref{eq:freshaverage} and
\eqref{eq:freshcore} give
\[
 2s_0\le r+(\varepsilon_c+4\delta)m+\max\{p,|s_F|\}
 \le \Delta+2+2(\varepsilon_c+4\delta)m+23\eta\Delta\le1.1\Delta+0.02m .
\]
Here \(r+p=\Delta+2\) and \(\varepsilon_c+4\delta<10^{-4}\gamma_1\). At an exposed
small bipartite core the lower bound \(s_0\ge \theta_2p/2\) follows
from \eqref{eq:freshcore} or the choice to omit the exchanges.
At an unreplaced core \eqref{eq:freshaverage} gives
\(|s_i|\le 2+((\varepsilon_c+4\delta)m+23\eta\Delta)/p\le3+m/\Delta\) for every late color, since
each exchange changes two zero discrepancies to \(-2,+2\), \(p\ge\gamma_1 \Delta\) and \(23\eta<\gamma_1\).
This and \(|s_i|\le3\) at replaced cores give the individual bounds for late colors. The early
bounds are those of Section~\ref{sec:afterearly}.

Finally, the exchanges change each count \(h_{S,i}\) by at most one. With \eqref{eq:afterearly} and the bounds above,
\(h_{S,i}\le \beta_S\Delta+\eta\Delta+5000\sqrt\eta\,\Delta/\gamma_1+1001\le\beta_S\Delta+10^4\sqrt\eta\,\Delta/\gamma_1\le\beta_S\Delta+\sqrt\beta\,\Delta\) for every \(i\in[q]\), since \(10^8\eta\le\gamma_1^2\beta\) by the choice of \(n\). At a part
of type \(j\), \(\beta_S\le (N+2)\alpha_j\), and no part of type \(j\) is replaced. For late colors the bound before the exchanges is
\(\beta_S\Delta+2+\Delta^{9/10}/\gamma_1\), and for early colors Section~\ref{sec:afterearly} gives
\(h_{S,i}\le\beta_S\Delta+3\Delta^{7/8}\) at an ordinary core and
\(h_{S,i}\le2+\beta_S\Delta^2/r+2\Delta^{7/8}\le(1+\gamma/2)\beta_S\Delta+3\Delta^{7/8}\) at a partite set. Thus for every \(i\in[q]\),
\[
 h_{S,i}\le(1+\gamma)(N+2)\alpha_j\Delta+\Delta^{19/20}\le2(N+2)\alpha_j\Delta<\eta_j\Delta
\]
for large \(\Delta\), since \((N+3)\alpha_j<\eta_j/100\) and only finitely many types occur.
\end{proof}

\section{Vertex and unused colors in tight and small cores}\label{sec:return}

We prove Theorem~\ref{prop:tight}. We keep the coloring of all boundary edges and exterior vertices
fixed. At a vertex \(x\) of the retained graph \(H\) of a core, exactly
\(d_H(x)+2\) colors are available after the boundary edges have
been colored. We must omit two of them from the palette for
\(H\). One will color \(x\), and the other will be unused at \(x\).
Only the vertex color must differ from the colors of neighboring
vertices.

In Section~\ref{sec:slots} we prescribe how often each color occurs as
a vertex color, and at bipartite cores also as an unused color. In
Section~\ref{sec:placing} we place the vertex colors simultaneously at
all tight and small cores. This is necessary because a boundary edge
may join two vertices whose colors have yet to be chosen. In
Section~\ref{sec:tightproof} we choose the unused colors and complete
the proof.

\subsection{How often each color occurs as a vertex color}\label{sec:slots}

A \defn{vertex slot} prescribes one occurrence of a vertex color
on a class of vertices. A class consists of one vertex
or, in an ordinary core, two nonadjacent vertices which will receive
the same vertex color. An \defn{unused-color slot} prescribes the
unused color at one vertex. Throughout this section
we count slots with repetitions of their colors. Thus three slots
of color \(i\) are distinct and must all be assigned. For now a
color is forbidden at a vertex if
it occurs on an incident boundary edge or is the vertex color of an
exterior neighbor. Each boundary incidence forbids at most two
choices, one from the edge and one from the neighbor. Hence at
most \(2\beta_S\Delta^2\) pairs \((x,i)\) with \(x\in S\) are forbidden.
At most \(200\beta_S\Delta\le200\eta\Delta\) colors are therefore forbidden
at more than \(\Delta/100\) vertices of a small part \(S\).

\parhead{Ordinary cores}
In a tight ordinary core of size \(m\) take
\(p'=(m-q)^+\) disjoint pairs of nonadjacent vertices. To see
that these exist when \(p'>0\), let \(S\) be the vertex set of this core. The complement
of \(G^s[S]\) has minimum degree at least \(m-1-\Delta\). If a maximum
matching of size \(j\) leaves two vertices uncovered, they have
no uncovered neighbor. Together they have at most two edges
to the ends of each matched edge, since otherwise there is an
augmenting path of length three. Thus \(2j\ge2(m-1-\Delta)>2p'\).
If at most one vertex is uncovered, \(j=\lfloor m/2\rfloor\)
suffices since \(m<2q\). In a small ordinary core set \(p'=0\).
The pairs and the remaining singletons are our classes.

Choose \(m-p'\) distinct colors for the vertex slots, including
at least \(\lceil |T|/2\rceil\) colors of \(T\). Indeed
\(m-p'=\min(m,q)\) and \(|T|\le2m\) by
Theorem~\ref{prop:fresh}. In an exposed core first exclude
all colors forbidden at more than \(\Delta/100\) vertices. The at most \(200\eta\Delta\)
exclusions leave enough choices in \(T\) since \(|T|\ge \theta_2p/2\ge\theta_2\gamma_1\Delta/2\ge400\eta\Delta\),
and in \([q]\) since \(m\le(1-\rho/2)\Delta\) and \(200\eta<\rho/2\).

Let \(I\) be the set of colors assigned to singletons. A color
assigned to a pair is omitted twice and its parity is unchanged.
Each color in \(I\) changes parity once. At most \(p'\) of the
chosen colors of \(T\) go to pairs, so \(|I\cap T|\ge |T|/2-p'\).
Since \(|I|=m-2p'\), the number of odd supports remaining is
\begin{equation}\label{eq:ownerparity}
 |T|+|I|-2|T\cap I|
 \le |T|+m-2p'-2\bigl(|T|/2-p'\bigr)=m .
\end{equation}

\parhead{Bipartite cores}
For color \(i\), the numbers of vertices at which \(i\) is available
in \(A\) and \(B\) are \(m_A-h_{A,i}\) and \(m_B-h_{B,i}\), respectively.
Their difference is \(s-h_{A,i}+h_{B,i}=-s_i\).
We must omit \(i\) more often on the side where it is available
more often. Give \(A\) exactly \((-s_i)^+\) initial slots of
color \(i\) and \(B\) exactly \((s_i)^+\). These are the minimum
numbers of omissions needed to equalize the two support sizes.
Let \(t_A,t_B\) count the initial slots. Since
\(t_A+t_B=\sum_i|s_i|=2s_0\) and \(t_A-t_B=-\sum_i s_i=2s\), we have
\begin{equation}\label{eq:ownershore}
 t_A=s_0+s,\qquad t_B=s_0-s .
\end{equation}
We designate
\[
 \ell_A=\lfloor t_A/2\rfloor,\qquad
 \ell_B=s_0-\ell_A=\lceil t_B/2\rceil
\]
of them as vertex slots on the respective partite sets. The remaining
initial slots will be unused-color slots. At an exposed bipartite core exclude
from these designations on each partite set all colors forbidden at
more than \(\Delta/100\) vertices there. This excludes at most \(200\eta\Delta\cdot2g_1\) slots
by the individual discrepancy bounds of
Theorem~\ref{prop:fresh}, since \(m\le1.01\Delta\). Since \(s_0\ge \theta_2p/2\ge\theta_2\gamma_1\Delta/2\) there,
\(|s|\le\eta\Delta\) and \(2000g_1\eta\le\theta_2\gamma_1\), enough slots remain on each partite set.

Here \(m\le1.01\Delta\), so \(s_0\le0.5601\Delta\) and
\(\ell_A,\ell_B\le(s_0+|s|)/2+1\le0.29\Delta\).
Choose two disjoint sets of \(\lfloor \Delta/6\rfloor\) colors,
one for each partite set, avoiding the designated vertex colors
and the exclusions just made. This is possible since at most
\(s_0+400\eta\Delta\le0.57\Delta\) colors are excluded. On partite set \(S\) add
\(m_S-\ell_S\) more vertex slots, using the colors of its set in cyclic order.
For every such slot add an unused-color slot of the same color to the
opposite partite set. Each partite set \(S\) now has \(m_S\) vertex slots
and \(m_S\) unused-color slots. Indeed, the numbers of unused-color
slots on \(A\) and \(B\) are, respectively,
\[
 t_A-\ell_A+m_B-\ell_B=m_A,\qquad
 t_B-\ell_B+m_A-\ell_A=m_B .
\]
Every added vertex slot has a corresponding unused-color slot
of the same color on the opposite side. Thus the difference of
the omission counts remains \(-s_i\) for each \(i\). No color
has initial slots on both sides, and the two sets of additional
vertex colors are disjoint from each other and from the designated
vertex colors. Each additional color occurs on at most
\(\lceil1.01\Delta/\lfloor\Delta/6\rfloor\rceil\le7\) added vertex
slots. Since \(m_S-\ell_S\ge(0.49-0.29)\Delta\), each side receives
at least \(0.18\Delta\) unused-color slots from the other side.

\subsection{Placing the vertex colors simultaneously}\label{sec:placing}

We must give distinct colors to the ends of each boundary edge
between the vertices under consideration, even when both ends lie
in the same part. The ends belong to different classes. On
retained edges, distinct vertex colors already follow from the
choice of nonadjacent pairs and the disjoint colors on opposite
partite sets.

Set \(\lambda_1=\lambda/8\). We use the requirement
\begin{equation}\label{eq:ownerbeta}
 4\cdot10^9g_1\sqrt\beta\le\lambda^2,
\end{equation}
which is part of the choice of \(\beta\) in Section~\ref{sec:constants}; in particular \(5\cdot10^7g_1\sqrt\beta\le\lambda_1^2\).
Recall that a tight part \(S\) has \(\beta_S\le100\sqrt\beta\), and every other part considered here has \(\beta_S\le\eta\le\sqrt\beta\). By Theorem~\ref{prop:fresh},
\[
 h_{S,i}\le101\sqrt\beta\,\Delta\quad\text{at a tight part},\qquad h_{S,i}\le2\sqrt\beta\,\Delta\quad\text{at the other parts}.
\]
At each part the number \(n_S\) of classes equals the number of
vertex slots and satisfies \(0.48\Delta\le n_S\le1.01\Delta\). By the
preceding constructions and Theorem~\ref{prop:fresh}, each
color has at most \(2g_1+10\le 3g_1\) vertex slots per part, since
\(m\le1.01\Delta\).

For each part form a bipartite graph with the classes on one
side and the vertex slots on the other. Join a class to a slot
if the color of the slot is allowed at every vertex of the class.
A perfect matching assigns one slot to each class. We will delete
some edges so that we can later exchange the slots assigned to two
classes without creating a forbidden assignment.

\Needspace{5\baselineskip}
\begin{lemma}\label{lem:ownerallowed}
At each part we can restrict the allowed assignments of vertex
slots to classes so that a perfect matching exists. We can also choose
numbers \(\omega_v\) for the slots \(v\), all equal to \(20\) except
for at most \(1.3\cdot10^4g_1\sqrt\beta\,\Delta\) slots where \(\omega_v=20/\lambda_1\), with the following
property. In every allowed
perfect matching the class holding \(v\) can exchange its slot
with at least \(2\Delta/\omega_v\) other classes while preserving all
these restrictions.
\end{lemma}

\begin{proof}
In this bipartite graph every slot has at least \(\lambda_1 \Delta\)
available classes, as we now verify. In tight parts count only
singletons. Outside the family \(\mathcal A\) of Theorem~\ref{prop:pieces} there are at least
\((1-2\rho)\Delta\) of them, since \(m-2(m-q)^+\) has this
lower bound in the ordinary case. In \(\mathcal A\) the
corresponding bound is \((1-100\sqrt\beta)\Delta\). Exterior vertex colors exclude at
most \((1-\lambda+2\nu)\Delta\) vertices and boundary edges of the given color exclude
at most \(101\sqrt\beta\,\Delta\). Since \(201\sqrt\beta<4\rho\), \(\rho<\lambda/100\) and \(\nu=\lambda/20\), at least \((\lambda-4\rho-2\nu)\Delta\ge\lambda_1\Delta\) classes remain. In an unexposed small core use
\(m_S\ge0.49\Delta\), the exterior bound \((0.4+2\nu)\Delta\) and the
bound \(h_{S,i}\le2\sqrt\beta\,\Delta\). In an exposed small core the explicit
exclusions ensure that each chosen slot loses at most \(\Delta/100\)
vertices.

Call a color \defn{rare} if fewer than \(0.9n_S\) classes of its
part admit it. There are at most \(2\beta_S\Delta^2\le200\sqrt\beta\,\Delta^2\) forbidden class-color
pairs by the total boundary bound. Each rare color is forbidden at more than \(0.1n_S\ge0.048\Delta\) classes, so at most
\(4200\sqrt\beta\,\Delta\) colors are
rare, accounting for at most \(3g_1\cdot4200\sqrt\beta\,\Delta\le1.3\cdot10^4g_1\sqrt\beta\,\Delta\) slots by the multiplicity bound.
The total number of forbidden class-slot pairs is at most
\(600g_1\sqrt\beta\,\Delta^2\).

A class contains at most two vertices and each vertex forbids at most
\(2\alpha\Delta\) colors. Thus a class initially loses at most \(12\alpha g_1\Delta\)
slots. Now forbid rare slots at classes already losing more
than \(\lambda_1 \Delta/8\) slots. These classes number at most \(4800g_1\sqrt\beta\,\Delta/\lambda_1\le0.1\lambda_1\Delta\) by
the total forbidden count and~\eqref{eq:ownerbeta}, so this costs at most \(0.1\lambda_1\Delta\) further
choices per slot and at most \(1.3\cdot10^4g_1\sqrt\beta\,\Delta\) per class. Every class loses fewer than
\(0.01\Delta\) slots, and a class admitting a rare slot loses at
most \(\lambda_1 \Delta/8\). Every rare slot sees at least
\(0.9\lambda_1 \Delta\) classes and every nonrare one at least \(0.89n_S\).

Hall's condition follows. Any nonempty collection of at most
\(\lambda_1 \Delta/2\) slots sees at least that many classes by the
slot bounds. Larger collections up to size \(0.89n_S\) include
a nonrare slot and see at least \(0.89n_S\) classes. Above size
\(0.89n_S\) they see every class by the bound on class losses.
In any resulting matching give a rare slot \(v\) the value
\(\omega_v=20/\lambda_1\) and a nonrare one \(\omega_v=20\). From the
number of classes admitting \(v\) subtract the slots lost at
the class holding \(v\) and its own slot. This leaves at least
\(2\Delta/\omega_v\) possible exchanges in both cases.
\end{proof}

We use the exchanges to avoid equal colors on adjacent vertices. In each
part choose a uniform allowed perfect matching, independently
between parts. For each such boundary edge forbid assigning two
specified slots \(v,w\) of the same color to the classes of its ends.
Use only specifications allowed at both classes, and require
distinct slots within a part. Give each such event weight
\(4\omega_v\omega_w/\Delta^2\).

\Needspace{5\baselineskip}
\begin{lemma}\label{lem:ownerexchanges}
Suppose every allowed perfect matching in each part admits at
least \(2\Delta/\omega_v\) exchanges for each slot \(v\), where \(0<\omega_v\le\Delta/4\). If the total weight of events
involving any one class or slot is below \(1/100\), then
there are allowed matchings avoiding
all the events.
\end{lemma}

\begin{proof}
Declare two events neighbors if they share a class or a slot.
Consider the event assigning \(v,w\) to classes \(x,y\), and
condition on avoidance of any collection of nonneighbors with
positive probability. In any tuple of matchings realizing the
event and the conditioning, exchange the slot of \(x\) with
that of a class other than \(y\). Also exchange the slot of
\(y\) with that of a class disjoint from the first exchange.
We have at least \(2\Delta/\omega_v-3\ge\Delta/\omega_v\) choices for the first exchange
and, for each of these, at least \(2\Delta/\omega_w-4\ge\Delta/\omega_w\) for the second.
Indeed, we exclude at most four classes, even when
\(x,y\) lie in the same part. Every new assignment either uses
one of the classes \(x,y\) or assigns one of the slots \(v,w\).
It cannot create any event on whose avoidance we conditioned.

The resulting tuple of matchings determines both exchanges.
Locate \(v\) and \(w\) and return them to \(x\) and \(y\),
respectively, by reversing the exchanges. Thus each tuple in
the conditioning event arises at most once. Since the tuples
are equiprobable, the conditional probability is at most
\(\omega_v\omega_w/\Delta^2\), one quarter of the assigned weight.

The weight of all neighbors of an event is below \(4/100\).
Thus the product of their complementary weights exceeds \(1/4\).
The conditional local lemma, Lemma~\ref{lem:lll}, gives simultaneous
avoidance.
\end{proof}

We verify the weights with \(\omega_v\) as in
Lemma~\ref{lem:ownerallowed}; note that \(\omega_v\le20/\lambda_1\le\Delta/4\). At a fixed slot of one color at
a part \(S\), each of at most \(\beta_S\Delta^2\) boundary incidences
allows at most \(3g_1\) opposite slots of that color. The total
weight is at most
\[
 \frac{4800g_1}{\lambda_1^2\Delta^2}\,\beta_S\Delta^2\le\frac{4.8\cdot10^5g_1\sqrt\beta}{\lambda_1^2}<\frac1{100},
\]
by~\eqref{eq:ownerbeta}. At a fixed class, events for one boundary edge involving a rare slot
on either side contribute at most \(2\cdot1.3\cdot10^4g_1\sqrt\beta\,\Delta\cdot3g_1\cdot1600/(\lambda_1^2\Delta^2)\le1.3\cdot10^8g_1^2\sqrt\beta/(\lambda_1^2\Delta)\), by the number of rare
slots and the multiplicity bound. In the remaining events each
of at most \(1.01\Delta\) slots has at most \(3g_1\) partners of the
same color, and each event has weight \(1600/\Delta^2\). A class
meets at most \(2\alpha\Delta\) boundary edges. Its total weight is therefore
at most \(9696\alpha g_1+2.6\cdot10^8\alpha g_1^2\sqrt\beta/\lambda_1^2<1/100\), by the choice of \(\alpha\) and~\eqref{eq:ownerbeta}.
Lemma~\ref{lem:ownerexchanges}
now gives the simultaneous placement of the vertex colors.

\subsection[Proof of Theorem~\ref*{prop:tight}]{Proof of Theorem~\ref{prop:tight}}\label{sec:tightproof}

\begin{proof}[Proof of Theorem~\ref{prop:tight}]
Choose the vertex slots as in Section~\ref{sec:slots} and place them
as in Section~\ref{sec:placing}. The resulting vertex coloring,
together with the exterior vertex colors, is proper. It remains to
choose the unused colors.

For each part \(S\) we construct \(|S|\) unused-color slots.
Form a bipartite graph with partite sets \(S\) and the set of slots,
joining \(x\in S\) to each slot whose color differs from the color
of \(x\) and the colors of the boundary edges incident with \(x\).
It suffices to find a perfect matching in this graph.

In an ordinary core, \eqref{eq:ownerparity} gives at most \(m\)
odd supports after omitting the vertex colors. At this point the
sum of the support sizes is \(\sum_{x\in V(H)}(d_H(x)+1)=2e(H)+m\).
Thus the number of odd supports has the parity of \(m\).
Give each color of odd support one unused-color slot. Fill the
remaining slots in pairs, using one color per pair and distinct
colors for distinct pairs. This is possible since \(m<2q\).
Each color now has at most three unused-color slots, and assigning
all the slots will make every support even.
Each vertex loses at most \(3(\alpha\Delta+1)\) slots to its boundary edges
and its vertex color, and each slot loses at most \(101\sqrt\beta\,\Delta+2\)
vertices by the bounds on \(h_{S,i}\) and on the number of vertices of color \(i\).

At a partite set at least \(0.18\Delta\) unused-color slots come from
the color set chosen for the other partite set, with multiplicity at most seven among these
slots. Each vertex has at least \(0.18\Delta-7(\alpha\Delta+1)\) choices among
them. Each unused-color slot, including an initial slot, is forbidden
on at most \(2\sqrt\beta\,\Delta+3g_1\) vertices by the boundary and the vertex colors.
In both cases the sum of the minimum degrees on the two sides
is at least \(|S|\). The consequence of Hall's theorem in
Section~\ref{sec:hall} gives the required perfect matching.

Let \(H\) be the retained graph of a core. At \(x\in V(H)\),
omitting the vertex color and the unused color from the \(d_H(x)+2\)
available colors leaves \(|\mathcal P(x)|=d_H(x)\).
In an ordinary core every support has even size. In a bipartite
core the difference between the two omission counts for \(i\) is
\(-s_i\), exactly the difference between the two availability counts.
Thus the two support sizes agree. At most \(\alpha\Delta+2\) colors
are absent at any vertex. For each color \(i\) and part \(S\),
at most \(h_{S,i}\) vertices lose \(i\) to a boundary edge and
at most \(6g_1+10\) more lose it as a vertex color or an unused
color. The bounds now follow from the bounds on \(h_{S,i}\) above.
\end{proof}

\section{Vertex and unused colors in cores of type \texorpdfstring{\(j\)}{j}}\label{sec:large}

We prove Theorem~\ref{prop:large}. We process the remaining cores one at a time in any order.
At each vertex we exclude as vertex colors the colors on incident
boundary edges and the colors of already colored neighbors
outside the core. In an ordinary core we use the density
bound outside \(\mathcal A\). In a bipartite core each
nonedge between the two partite sets lets us replace one
prescribed vertex color by a color of our choice.

\begin{proof}[Proof of Theorem~\ref{prop:large}]
Each part has size between \(0.49\Delta\) and \((N+2)\Delta\), boundary degree
at most \(\alpha_j\Delta\), and \(h_{S,i}\le \eta_j\Delta\) for each part \(S\) and color \(i\)
by Sections~\ref{sec:extract} and~\ref{sec:fresh}. Each vertex
has at most \(2\alpha_j\Delta\) forbidden vertex colors from its boundary
edges and already assigned neighbors across these edges. This
bound also applies during a greedy assignment on a single partite set.
Recall from Section~\ref{sec:constants} that \(\eta_j\le1/10\), \((N+3)\alpha_j<\eta_j/100\) and \(2000g_1(N+3)^3\alpha_j\le\beta\rho\). In each of the constructions
each color occurs at most \(6g_1(N+3)^3/\beta\) times as a vertex color or
an unused color.

\parhead{Ordinary cores}

Let \(H\) be the retained graph of order \(m\). We first choose
the vertex colors so that at most \(m\) colors have odd support
afterwards. This is automatic if \(m\ge q\).

\emph{Case \(m\ge q\).} Consider the neighborhood \(U=N_H(x)\) of a vertex \(x\). Suppose
\(|U|\ge(1-\beta)\Delta\). Since \(U\) is disjoint from the cores of \(\mathcal A\) and \(|U|\le\Delta\), Lemma~\ref{fd:first} gives
\[
 \binom{|U|}{2}-e_{G^s}(U)
 \ge \tfrac12|U|\bigl(|U|-1-(1-50\beta)\Delta\bigr)
 \ge 20\beta \Delta^2 .
\]
Thus the same density bound used in the exterior supplies the
nonedges needed inside the core.

Take a uniform random permutation of \(V(H)\) and pair
its first \(2\lfloor\Delta/4\rfloor\) entries consecutively.
Each pair is uniform among the \(\binom m2\) pairs of vertices.
For \(\sigma=\beta/(N+2)^2\), the expected number of nonedges in \(U\)
among the chosen pairs is at least
\(\lfloor\Delta/4\rfloor\,20\beta\Delta^2/\binom m2\ge2\sigma\Delta\).
A transposition changes the count by at most two. By the bounded
differences inequality for permutations in Section~\ref{sec:prelim}, with \(m\le(N+2)\Delta\) exposures of range at most four, the probability that the count is below \(\sigma\Delta\)
is at most \(2\exp(-\sigma^2\Delta^2/(8m))\le2\exp(-\sigma^2\Delta/(8(N+2)))\). A union bound over at most
\((N+2)\Delta\) neighborhoods gives one choice working for all of them, for large \(\Delta\).

Keep the pairs that are nonedges and give them distinct vertex
colors, one per pair. This is possible greedily since each pair
forbids at most \(4\alpha_j\Delta\) colors and there are at most \(\Delta/4\)
pairs. Color the remaining vertices greedily. At any such vertex either
there are fewer than \((1-\beta)\Delta\) neighbors in \(H\), or at
least \(\sigma\Delta\) pairs of neighbors already have the same color within
each pair. Hence we have at least \(q-2\alpha_j\Delta-\Delta+\sigma\Delta>\sigma\Delta/2\) choices, since \(4\alpha_j<\sigma\).
Using each color on at most \(\lceil4(N+2)/\sigma\rceil\) vertices excludes at most
\(\sigma\Delta/4\) more choices.

\emph{Case \(m<q\).} By the classification in Section~\ref{sec:extract}, more than
\(\rho\Delta^2\) pairs are nonedges. The minimum degree of \(H\)
gives a lower bound on \(2e(H)\), and each adjacent pair
contributes at most four to this sum. Hence
\[
 (1-1/n)\Delta m\le 2e(H)\le 2m(m-1)-4\rho\Delta^2 .
\]
Dividing by \(2m\) and using \(m<q=\Delta+2\) gives
\(m\ge(1/2-1/(2n))\Delta+2\rho\Delta^2/(\Delta+2)\ge(1/2+1.5\rho)\Delta\), since \(n\ge4N/\theta_1\ge400/\rho\) and \(\Delta\) is large.
A maximal matching in the complement of \(H^s\) has size at
least \(\rho \Delta^2/(2m)\), since its ends meet every nonedge.
Take \(p'=\lfloor\rho \Delta/5\rfloor\) of its edges. As in
Section~\ref{sec:return}, these pairs and the remaining singletons
give \(m-p'\) classes. We have
\((1/2+\rho/10)\Delta\le m-p'\le(1-\rho/10)\Delta\).

Exclude the at most \(200(N+2)\alpha_j\Delta<p'\) colors forbidden at more
than \(\Delta/100\) vertices. Choose \(m-p'\) distinct remaining colors.
If \(|T|\ge2p'\), include at least \(\lceil|T|/2\rceil\) colors
of \(T\), possible by the bounds just given. Each class loses
at most \(4\alpha_j\Delta\) colors and each color at most \(\Delta/100\) classes.
Hall's theorem assigns the colors. For \(|T|\ge2p'\) apply
\eqref{eq:ownerparity}. Otherwise at most \(|T|+m-2p'<m\)
supports are odd since only singletons change parity.

\emph{Unused colors.} In both cases give one slot to each odd color. As in
Section~\ref{sec:return}, the remaining number of slots is even.
Fill them with pairs of equal colors, cycling through \([q]\).
Each color has at most \(1+2\lceil m/(2q)\rceil\le N+5\) slots. A vertex loses at most \((N+5)(\alpha_j\Delta+1)\)
slots, and a slot loses at most \(\eta_j\Delta+5(N+2)^3/\beta\) vertices.
These losses sum to less than \(m\), since \(m\ge0.49\Delta\), so Hall's theorem applies.

\parhead{Bipartite cores}

Write \(m'\) for the smaller size of the two partite sets.
We have \(m-m'\le\eta \Delta\). At least \(\rho \Delta^2/2\) opposite
pairs are nonedges. This follows from the classification if
\(m\le(1+\rho)\Delta\). Otherwise each of the \(m'\) vertices in the
smaller partite set misses at least \(m-\Delta\) vertices opposite it.
Choose a maximal matching of these nonedges. Its ends meet
every nonedge between the two sets. Each matched pair accounts
for at most \(m_A+m_B\le2(N+2)\Delta\) nonedges, so the matching
has size at least \(\rho\Delta/(4(N+2))\).

Recall the \(t_A=s_0+s\) and \(t_B=s_0-s\) initial slots from
\eqref{eq:ownershore}. We would like to designate
\(\ell_A=\lfloor t_A/2\rfloor\) and \(\ell_B=\lceil t_B/2\rceil\)
as vertex slots. A color may be forbidden at many vertices. For each
designation we have to give up, we will instead color both ends
of a nonedge with one color.

On each side \(S\), list the colors with initial slots in order
of nonincreasing multiplicity, keeping all slots of a color
together. Select the first \(\ell_S\) slots. If the list has
\(k\) colors, its first \(\lceil k/2\rceil\) colors account for
at least \(\lceil t_S/2\rceil\) slots. Since the two lists of colors
are disjoint, at most \(q/2+1\) colors are selected in all.
Cancel the selections of colors forbidden at
more than \(\Delta/100\) vertices of their partite set by boundary edges
or previously colored outside neighbors. Let \(a_A,a_B\) be the
numbers still selected. Since each partite set has at most
\(200(N+2)\alpha_j\Delta\) such colors, Theorem~\ref{prop:fresh} gives
\[
 t=s_0-a_A-a_B\le400(N+2)\alpha_j\Delta\,g_1(N+2) <\rho \Delta/(4(N+2)).
\]
Use every unselected initial slot as an unused-color slot.

Choose \(t\) of the matched nonedges. Give the two ends of each
pair the same vertex color, using distinct colors on distinct
pairs. Avoid the selected colors. At each choice at least
\(q-(q/2+1)-t-4\alpha_j\Delta>0\) colors remain, since the ends
together forbid at most \(4\alpha_j\Delta\) colors. Now place
the selected slots greedily on the remaining vertices of their
partite sets. Indeed, for \(S=A,B\),
\[
 m_S-\ell_S\ge m-\eta\Delta-\frac{s_0+\eta\Delta}2-1
 \ge0.995m-0.275\Delta-2\eta\Delta>0.18\Delta .
\]
Apart from the \(t\) paired vertices and the at most \(\Delta/100\)
forbidden vertices, we need only avoid neighbors of vertices already
given this color. These exclude at most \(g_1(N+2) \alpha_j\Delta\)
vertices, since edges within a partite set are boundary edges.
Thus every selected slot can be placed.

Choose disjoint sets of \(\lfloor \Delta/6\rfloor\) colors for \(A,B\)
avoiding the selected colors and the \(t\) colors of the pairs.
Use the respective sets greedily on all remaining vertices, capping
each color at \(40(N+2)\) uses. At most \(\Delta/40\) colors
are at capacity and at most \(2\alpha_j\Delta\) are forbidden at each vertex.
Only the paired nonadjacent vertices have equal colors across the
two sides.

For each vertex color chosen in this last step give the opposite
partite set an unused-color slot of that color. The unused-color
slots on \(A\) now number
\[
 t_A-a_A+m_B-t-a_B=t_A+m_B-s_0=m_A ,
\]
and similarly on \(B\). At least \(0.18\Delta-t\) slots on each side
come from the last step, with multiplicity at most \(40(N+2)\). Each vertex
can use all but \(40(N+2)(\alpha_j\Delta+1)\) of these slots. Each slot loses
at most \(\eta_j\Delta+g_1(N+2)+40(N+2)+2\) vertices. Since \(t<\rho\Delta/(4(N+2))\), \(\eta_j\le1/10\) and \((N+3)\alpha_j<\eta_j/100\), these losses are less than \(0.18\Delta-t\) for large \(\Delta\). Thus the two minimum degrees
in the bipartite graph of allowed assignments sum to at least the
size of the partite set being colored. Hall's theorem again applies.

For each \(i\) the initial slots contribute \(-s_i\) to the
number of omissions on \(A\) minus the number on \(B\), whether
a slot is used for a vertex color or an unused color. Each matched
pair contributes one omission on each side for its color. So
does each remaining vertex color together with its opposite
unused color. Thus the difference of omission counts equals the
difference of availability counts, and the two supports have the
same size. In every core the two omissions at \(x\) leave
\(d_H(x)\) colors for the retained graph \(H\). The bounds on
boundary colors and on both kinds of slots give the claimed
bounds per vertex and per color.
\end{proof}

\section[Proof of Theorem~\ref*{thm:fixed}]{Proof of Theorem~\ref{thm:fixed}}\label{sec:fixed}

In this section we prove Theorem~\ref{thm:fixed}. We first reduce it to
regular multigraphs whose chromatic index exceeds their degree by at
most one, and then outline the changes to the proof of
Theorem~\ref{thm:two}.

Let \(\mu_0\) be fixed and let \(d=\max\{\Delta(G),\chi'(G)-1\}\).
If \(d>\Delta(G)\), let \(G'\) be the disjoint union of \(G\) and the star \(K_{1,d}\);
otherwise let \(G'=G\). Then \(\Delta(G')=d\), \(\chi'(G')=\chi'(G)\le d+1\) and \(\mu(G')\le\max\{1,\mu(G)\}\le \mu_0\).
By Lemma~\ref{lem:regular}, \(G'\), and hence \(G\), is an induced subgraph of a
\(d\)-regular multigraph \(H\) with \(\mu(H)\le \mu_0\) and
\(\chi'(H)=\chi'(G)\le d+1\). A total \((d+2)\)-coloring of \(H\) restricts
to a total coloring of \(G\) with the required number of colors,
since \(d+2=\max\{\Delta(G)+2,\chi'(G)+1\}\). Thus it suffices
to prove the theorem for regular graphs of sufficiently large
degree whose chromatic index exceeds their degree by at most one.

Suppose that for this \(\mu_0\) there are regular counterexamples
of arbitrarily large degree. As in Section~\ref{sec:tools}, let
\(G\) now denote such a regular counterexample and \(\Delta\) its degree.
Write \(q=\Delta+2\) and let \(\mu=\max\{4,\mu_0\}\), a fixed upper
bound on \(\mu(G)\). The hypothesis \(\chi'(G)\le\Delta+1\) gives
a lower bound on every odd edge-cut. Indeed, for every odd set
\(U\subseteq V(G)\), each of the \(\Delta+1\) matchings in an
edge \((\Delta+1)\)-coloring contains at most \((|U|-1)/2\) edges
of \(G[U]\). Thus
\begin{equation}\label{fx:oddcut}
 |\partial_G(U)|=\Delta|U|-2e_G(U)
 \ge\Delta|U|-(\Delta+1)(|U|-1)=\Delta+1-|U|.
\end{equation}
We use \eqref{fx:oddcut} in Section~\ref{fx:layers} to check the
odd-set inequalities in Edmonds' theorem. This is the only
information we need from the edge \((\Delta+1)\)-coloring.

\subsection{Proof outline}\label{fx:outline}

We follow the seven steps of the proof of Theorem~\ref{thm:two}. The new
difficulty is that a part may have size close to \(\Delta/\mu\). At an
ordinary core of size \(m\), each color available at an odd number of
vertices needs an omission, and there are only \(2m\) omissions. At a
bipartite core, with \(s=m_A-m_B\) and \(s_0\) as in
Section~\ref{sec:piecestate}, the
omissions needed on \(A\) and \(B\) are \(s_0+s\) and \(s_0-s\) by
\eqref{eq:ownershore}, and both fit only if \(s_0\le m_A+m_B\). The
bounds of Section~\ref{sec:fresh} may be too large for such parts.
We therefore group the vertices of each part of a smaller core
\emph{before} choosing the early matchings, and count missed
representatives of groups instead of missed vertices. The rest of this
section describes only the following changes.
\begin{enumerate}
\item \emph{Cores} (Section~\ref{fx:setup}). The parameters depend on
\(\mu\). A core is grouped if its largest part has at most \(0.52\Delta\)
vertices before absorption. Every part has at least \(0.8\Delta/\mu\) vertices,
and Theorem~\ref{thm:lists} is used with multiplicity bound \(\mu\).
\item \emph{Early color classes} (Sections~\ref{fx:division}
and~\ref{fx:layers}). At each grouped core we replace the vertices by
representatives carrying few boundary incidences, and
Lemma~\ref{fx:split} keeps the edge-cut estimates for unions of whole
grouped cores. An auxiliary matching edge covers two representatives
of an ordinary core or one on each side of a bipartite core, so it
changes neither the parity nor the difference of the two counts.
\item \emph{Balancing} (Section~\ref{fx:balance}). Counting at the
representatives keeps the number of early colors of odd availability
at a grouped ordinary core, and the total discrepancy at a grouped
bipartite core, below fixed multiples of \(m\).
\item \emph{Early vertex colors} (Section~\ref{fx:walks}). A path may
also step between two free representatives of a grouped ordinary core,
as between free opposite vertices of a bipartite core.
\item \emph{Late colors} (Section~\ref{fx:fresh}). We choose new groups
at the grouped cores for the late colors and use a lower threshold for
exposed cores.
\item \emph{Vertex and unused colors} (Section~\ref{fx:owners}). The
choices leave enough room when a part has fewer than \(\Delta/2\)
vertices.
\item \emph{Retained edges} (Section~\ref{fx:completion}).
Theorem~\ref{thm:lists} is applied with multiplicity bound \(\mu\).
\end{enumerate}

\subsection{The cores and their boundaries}\label{fx:setup}

Use the notation and order of choice in Sections~\ref{sec:constants}--\ref{sec:pieces}
with the changes below. All constants may depend on \(\mu\). Let
\(\lambda_\mu=1/(10\mu)\le1/40\).
\begin{enumerate}
\item Keep the same \(g_0\) and \(g_1\).
Choose \(\alpha<1/(1000\mu)\) so small that \(3\cdot10^{10}\alpha g_1<\lambda_\mu^2\)
and Theorem~\ref{thm:lists} applies with multiplicity bound
\(\mu\), length three, coefficient \(\lambda_\mu^2\) and at most \(\alpha/\lambda_\mu\)
times the part size in both omission bounds.
Take \(\lambda=\alpha/4,\ \nu=\lambda/20\) and
\(\rho<\min\{\lambda/100,\lambda_\mu^2/100\}\).
\item Again take \(b_1=2^{80g_0^2}\) and \(\omega_0=4g_0/\nu\). Choose \(\beta\) satisfying the requirements of Section~\ref{sec:constants} and \(10^{10}g_1\sqrt\beta\le\lambda^2\lambda_\mu^2\). In particular, \(\gamma_1<10^{-5}\lambda_\mu\). Keep \(r,p\) and the bound
\(\varepsilon_c+4\delta<10^{-4}\gamma_1\).
\item Use the entry bound \(100\mu/(\gamma_1\Delta)\) in the reserve matrix and
\(100+100/\gamma_1\) in the neighborhood estimates. Choose \(\lambda_2\), \(\delta'\) and \(h_1\) as in Section~\ref{sec:constants}, and let
\[
 t_0=\min\Bigl\{\frac1{3\lambda_2},\frac{\tau_0}{5h_1}\Bigr\},\quad N_0=\lceil4/t_0\rceil,\quad
 \gamma_0=\min\Bigl\{\frac{\gamma_1^2}{6\cdot10^4\mu^2\lambda_2},\frac{\tau\gamma_1}{3300\mu h_1}\Bigr\},\quad
 \varepsilon_0=\frac{\lambda_\mu\gamma_1}{600\mu N_0\lambda_2}.
\]
Thus \(\gamma_0<10^{-3}/\mu\). Then take an integer
\(N\ge\max\{2N_0+1,\,100,\,8/\gamma_1,\,10^3\mu(1+\lambda_2)/\gamma_1^2\}\), define \(\theta\) as in Section~\ref{sec:constants}, and decrease \(\theta_1\) so that
\[
 10^6\theta_1<\min\{\lambda_\mu\gamma_1,\alpha,\lambda^2/(3\cdot10^5g_1)\},\qquad \theta_2=\theta_1/(10^5\mu).
\]
\item For each type \(j\) apply Theorem~\ref{thm:lists} with
multiplicity bound \(\mu\), coefficient \(1/j\) and each allowed
length. Choose \(\eta_j\) with \(0<\eta_j\le1/10\) and \(4\eta_j\le\lambda_\mu\eta_0(\mu,1/j,\ell)\) for every odd \(\ell\) with \(3\le\ell\le j\). Then choose \(\alpha_j\) with \(0<\alpha_j<\theta_1\),
\((N+3)\alpha_j<\eta_j/100\), \(2000g_1(N+3)^3\alpha_j\le\beta\rho\) and \(10^{12}\mu^2(N+2)^2\alpha_j\le\theta_1^2\eta_j^2\). Finally choose \(n\) as in Section~\ref{sec:constants}, so large that in addition
\[
 2\cdot10^{10}g_1\mu^3(N+2)\sqrt\eta\le\theta_1\theta_2\gamma_1,\qquad 8\cdot10^5\mu N_0\sqrt\eta\le\theta_1\gamma_0\lambda_\mu,\qquad 4\eta\le\lambda_\mu\delta',
\]
and take \(\Delta\) large. We write \(\bar\eta=10^5\mu\sqrt\eta/\theta_1\); thus
\(10^4g_1\mu i_0\bar\eta\le\theta_2\gamma_1\) for the integer \(i_0=10(N+1)\mu\) used in Section~\ref{fx:layers}, and \(8N_0\bar\eta\le\gamma_0\lambda_\mu\).
\end{enumerate}

Take the family \(\mathcal A\) of Lemma~\ref{fd:first}, whose proof
uses only \(G^s\) and the degree bound. Apply Lemma~\ref{fd:cover}
with \(t=\mu\). We call a core outside \(\mathcal A\) a
\defn{grouped core} if its largest part has size at most
\(0.52\Delta\) before absorption. Every grouped core is small
or of type \(j\). We call all other cores \defn{ungrouped}.

\begin{proposition}\label{fx:extract}
After absorption each part has size at least \(8\lambda_\mu\Delta\).
A grouped core has \(m\le0.53\Delta\), and an ungrouped core
has \(m>0.52\Delta\). The two density bounds of
Lemma~\ref{fd:cover} hold, in particular the second for unions of
whole grouped cores and whole bipartite cores together with at least
\(\gamma_0\Delta/4\) exterior vertices. The boundary and exterior
neighbor bounds following that lemma still hold. In every tight
or small core there are at least \(\lambda_\mu^2m^2\) retained walks of
length three between each required pair of vertices.
\end{proposition}
\begin{proof}
As in Section~\ref{sec:extract}, each part outside \(\mathcal A\)
gains at most \(2N\Delta/n\) vertices. An exterior vertex gains at
most \(\mu\) times that many edges to a part. Thus the absorption
rule gives the same bounds on edges and neighbors from exterior vertices to a part and the asserted
upper bounds on part orders. The boundary degree is at most
\(\alpha\Delta\) in a tight part, \(2\theta_1\Delta\) in a small part and
\(\alpha_j\Delta\) in a part of type \(j\). Outside \(\mathcal A\)
we still have \(\beta_S\le\eta=3N/n\) and \(|s|\le\eta\Delta\)
by~\eqref{fd:balance}.

Every retained neighborhood contains at least
\((1-\alpha)\Delta/\mu\ge8\lambda_\mu\Delta\) distinct vertices. For tight and small
cores outside \(\mathcal A\) the two end neighborhoods therefore
give at least
\((8\lambda_\mu\Delta)^2-2\rho\Delta^2-4\mu N\Delta^2/n-\Delta\ge \lambda_\mu^2m^2\)
ordered pairs joined by a retained edge. For a core in
\(\mathcal A\) the calculation after Lemma~\ref{fd:cover} applies
unchanged.
\end{proof}

Use all tight and small parts to form the graph \(J\).
The weights \(\omega_S(x)\) count distinct neighbors divided by \(\Delta\).
The bounds on the two sums of weights in Section~\ref{sec:comparisons}
and the proof of Lemma~\ref{lem:holes} apply without change.

\subsection{Dividing the edges at grouped cores}\label{fx:division}

When we choose the early matchings, we temporarily identify
the vertices of each group with its representative. We need a
bounded error in the size of the edge-cut of a grouped core
together with certain exterior vertices. In a bipartite core
we also need a bounded error in the difference of the two
boundary counts. Errors bounded separately at each representative
would add up. We extend the division argument of
Lemma~\ref{fd:division} to control these sums directly.

\parhead{The counts to preserve}
Fix \(0<\lambda'\le1\) and a positive integer \(a'\). Let
\(\mathcal H\) be a loopless multigraph with vertex partition
\(V_0,W_{\rm h},\mathcal B\). We call the vertices of \(V_0\cup W_{\rm h}\)
\defn{regular vertices} and those of \(\mathcal B\)
representatives, as in Section~\ref{sec:fresh}. Each regular vertex has the same even
degree \(d\), where \(\lambda'\log^6\Delta\le d\le \Delta\). Each representative
has degree at most \(d\). At each regular vertex prescribe at
most \(a'\) classes of incident edges, allowing overlaps.

Partition \(\mathcal B\) into sets \(\mathcal B_i\), one per grouped core.
At a grouped bipartite core give each representative \(y\)
a sign \(\sigma_y\in\{1,-1\}\) according to its partite set.
Call the vertices of \(W_{\rm h}\) \defn{high vertices}. Assign each
\(x\in W_{\rm h}\) to a grouped core \(i(x)\) and specify a set \(F_x\)
of at least \(\lambda'd\) edges from \(x\) to \(\mathcal B_{i(x)}\). If this
core is bipartite the representatives met by \(F_x\) must have
the same sign, denoted by \(\sigma_x\).
Write \(W_i=\{x\in W_{\rm h}:i(x)=i\}\) and \(U_i=\mathcal B_i\cup W_i\).
We call \(U_i\) the \defn{cell} of \(i\). Some edges between
regular vertices may be designated as artificial edges. We omit
them from the counts in (3) below, but include them in degrees
and allow them in the prescribed classes.

\Needspace{5\baselineskip}
\begin{lemma}\label{fx:split}
Let \(a_0=8a'+97\), \(a_1=2^{a'+2}(a_0+1)/\lambda'\) and \(b_0=\lceil(a_0+1)/\lambda'\rceil\). In the above setting suppose that \(\Delta\) is large, and let \(d'\) be even with
\(b_0\le d'\le d-b_0\), or let \(d'\in\{0,d\}\).
There is a spanning subgraph \(\mathcal H'\)
of degree exactly \(d'\) at each regular vertex in which each of the following
counts differs from \(d'/d\) times its original value by at most
\(a_1\).
\begin{enumerate}
\item The number of selected edges in each prescribed class and in
each \(F_x\).
\item Each representative degree and, at each grouped bipartite core \(i\), the sum
\(\sum_{y\in \mathcal B_i}\sigma_y d_{\mathcal H'}(y)\).
\item At each regular vertex, the numbers of edges to \(\mathcal B\),
to each \(\mathcal B_i\), to each side of each grouped bipartite core, to each
individual representative and to each \(U_i\). We also count the edges
leaving each cell and the edges joining each pair of distinct cells.
\end{enumerate}
Moreover,
\[
 \big|e_{\mathcal H'}(U)-(d'/d)e_{\mathcal H}(U)\big|
 \le 3d^{3/4}|U|\qquad(U\subseteq V_0,\ |U|\le N\Delta).
\]
The complementary subgraph satisfies the same conclusions with
\(d-d'\) in place of \(d'\).
\end{lemma}

\begin{proof}
For \(d'=0\) or \(d'=d\) take the edgeless spanning subgraph or \(\mathcal H\) itself. For the other choices we
set aside the edges in the disjoint sets \(F_x\). We can then
separate all incidences at high vertices and representatives, leaving only
the vertices in \(V_0\) with exact degree requirements. This allows
us to round along paths on which only the end edges can affect
the counts at grouped cores. The edges set aside will restore the degrees
at the high vertices.

\stephead{1}{accounting for the edges set aside}
Write \(\mathcal H_0=\mathcal H-\bigcup_{x\in W_{\rm h}}F_x\).
Suppose the edges selected in \(\mathcal H_0\) give degree
\(k_v\) at \(v\). To complete the degree of a high vertex \(x\)
we need \(f_x=d'-k_x\) edges from \(F_x\). At a grouped bipartite
core \(i\), every edge of \(F_x\), \(x\in W_i\), meets a
representative of sign \(\sigma_x\). Thus the contribution of
these \(f_x\) edges is \(\sigma_x(d'-k_x)\), whichever edges
we take. The final signed sum at \(i\) is therefore
\begin{equation}\label{dv:sign}
 d'\sum_{x\in W_i}\sigma_x+
 \left(\sum_{y\in \mathcal B_i}\sigma_y k_y-\sum_{x\in W_i}\sigma_x k_x\right).
\end{equation}
The term in parentheses is a linear form in the edge indicators on
\(\mathcal H_0\). At the constant fractional choice \(d'/d\)
we have \(f_x=(d'/d)|F_x|\), so \eqref{dv:sign} gives precisely
the desired proportion.

Use these linear forms as tests, along with the degrees at
\(W_{\rm h}\cup\mathcal B\), the prescribed classes at \(W_{\rm h}\), and all
counts in part~(3), each restricted to \(\mathcal H_0\).
Only edges touching \(W_{\rm h}\cup\mathcal B\) occur in the tests.
In the matrix of tests the sum of absolute coefficients in any
edge column is at most \(a_2=2a'+24\). Each end accounts
for at most one degree, \(a'\) classes, one signed form, five
counts of edges to specified vertices or sets and one cell edge-cut.
An edge also joins at most one pair of distinct cells.
We handle the classes at \(V_0\) separately.

\stephead{2}{rounding with the degrees on \(V_0\) fixed}
In \(\mathcal H_0\) detach each incidence at \(W_{\rm h}\cup
\mathcal B\) to a separate leaf, retaining the labels of its edge.
All other vertices belong to \(V_0\) and have even degree \(d\),
so the number of leaves is even. Pair the leaves and add an edge
for each pair. Orient an Euler tour of each component, then delete
the added edges. Split each vertex of \(V_0\) into two copies, one
incident with its outgoing edges and one with its incoming edges.
The outgoing copies and leaves with outgoing edges form one partite
set, and the incoming copies and remaining leaves form the other.
Each copy has degree \(d/2\). If the selected edges give
each copy degree \(d'/2\), then the original vertex has degree \(d'\).

We use the integrality of flows from Section~\ref{sec:hall} twice.
In a network with integral lower and upper arc bounds, a feasible
fractional circulation implies an integral one. Indeed, subtract
the lower bounds and supply the resulting integral imbalances by
arcs from a new source and to a new sink. The fractional solution
saturates these arcs, so an integral maximum flow does also.

Choose a positive integer \({j_1}\) with
\(a_2 |E(\mathcal H_0)|2^{-{j_1}}<1\). Direct the bipartite graph
from the outgoing to the incoming side. Feed the first side from a
source and drain the second to a sink, with a return arc from sink
to source. Bound each original edge flow by the floor and ceiling
of \(2^{j_1}d'/d\), and prescribe the flow at each copy to be
\(2^{j_1}d'/2\). The leaf arcs and the return arc may have any
sufficiently large integral capacity. The constant fractional
choice realizes these bounds. Divide an integral solution by
\(2^{j_1}\) to obtain values in \([0,1]\) with the prescribed
sums at the copies and error less than one on every test, class and induced count.

For \(j={j_1},{j_1}-1,\ldots,1\), consider just the edges whose current
numerator at denominator \(2^j\) is odd. Each copy is incident with
an even number of such edges since its sum is integral. Group these
incidences by their membership in the prescribed classes at the
original vertex. There are at most \(2^{a'}\) groups. Pair the groups
of odd size and move one incidence from the first to the second of
each pair. Split this copy into one vertex for each resulting group of even size.

We shall give the edges under consideration signs \(+1,-1\)
in equal numbers at each resulting vertex. Then the absolute signed sum
on each original class at a vertex in \(V_0\) is at most \(2^{a'}\),
since only the moved incidences at the two copies can contribute
an error. Adding the signs times \(2^{-j}\) to the current values
keeps them in \([0,1]\), preserves the sum at each copy and reduces
the denominator to \(2^{j-1}\).

\stephead{3}{choosing the signs on cycles and paths}
Use the short cycles in the proof of Lemma~\ref{fd:division},
with \(\ell=\lceil2\log_2\Delta\rceil\). They avoid the leaves. Alternate
signs on each, choosing the first sign independently and uniformly.
For a set of \(t\le N\Delta\) vertices inducing a connected
subgraph of \(\mathcal H[V_0]\),
the sum of squared influences on the signed internal count
is at most \(4\ell dt\), since a cycle meeting \(j\) tested edges
has influence at most \(2j\). Thus the probability of a deviation
above \(d^{3/4}t\) is at most \(2\exp(-\sqrt d\,t/(2\ell))\).
The same weights \(\Delta^{-10t}\) work since
\(\sqrt d/\ell\ge\sqrt{\lambda'}\log^2\Delta/5\) and \(\Delta\) is large. For an arbitrary set,
sum the bounds over the components of the subgraph it induces.

In the remaining graph these \(t\) vertices have at most
\(2^{a'+1}t\) split copies. The girth argument of the same lemma
bounds the edges among them by \(2^{a'+2}t\le d^{3/4}t\), regardless
of their signs. The arguments use only the degree bound on
\(V_0\) and the number of split copies.

Pair incidences at each remaining vertex of even degree and
separate cycles from the resulting trails. This partitions the
edges into cycles and paths between leaves. Alternate signs
around the cycles and along the paths. All cycles are even and
avoid every test of Step~1. On a path only the first and last
edges can enter those tests, possibly just one edge. Fix one of
its two alternations as a reference. The column of its signed
contributions to the tests has sum of absolute entries at most
\(2a_2\).

Give each path column a multiplier in \([-1,1]\), initially
zero. At either endpoint fix the multiplier permanently.
If \(j>0\) multipliers are still free, the sum of the absolute
coefficients in their columns is at most \(2a_2 j\). Hence
fewer than \(j\) rows have sum of absolute coefficients greater
than \(2a_2\) on these columns. Require the signed test sums
in these rows to stay fixed. This homogeneous system of fewer
than \(j\) equations in \(j\) variables has a nonzero solution.
Move the free multipliers along this direction until one more
reaches an endpoint.

The set of constrained rows can only shrink. When a row first
becomes unconstrained, its test sum is still zero. The remaining
coefficients have absolute sum at most \(2a_2\), and each
multiplier changes by at most two. Thus the final error is at most
\(4a_2\), also for rows unconstrained from the start. The final
sign of each multiplier specifies the alternation on its path.

This completes one reduction of the denominator. Since
\(\sum_{j=1}^{j_1}2^{-j}<1\), the final errors including the initial
approximation are at most \(4a_2+1=a_0\) on the tests and
\(2^{a'}+1\) on each class at \(V_0\). On a nonempty tested set
the induced error is at most \(1+2d^{3/4}t\le3d^{3/4}t\).
For the empty set the error is zero. The two copies of each vertex
of \(V_0\) contribute \(d'/2\) each, giving degree \(d'\) as required.

\stephead{4}{restoring the degrees at the high vertices}
The degree test at \(x\in W_{\rm h}\) gives
\[
 \bigl|f_x-(d'/d)|F_x|\bigr|\le a_0.
\]
Recall that \(b_0=\lceil(a_0+1)/\lambda'\rceil\). Both \((d'/d)|F_x|\)
and \((1-d'/d)|F_x|\) are at least \(\lambda'b_0\), so
\(0\le f_x\le |F_x|\). Give every edge in \(F_x\) fractional
value \(f_x/|F_x|\). The change from \(d'/d\) is at most
\(a_0/(\lambda'd)\) per edge, hence at most \(a_0/\lambda'\) in the sum at
any representative. It is at most \(a_0\) in any subset of \(F_x\).

Send \(f_x\) units of flow from a source to each high vertex \(x\).
Route this flow first through vertices for the membership patterns
in its classes, then through vertices for pairs \((x,y)\) and
finally through the representatives \(y\) to a sink. Each edge of \(F_x\)
to \(y\) gives a separate arc of capacity one from its pattern at
\(x\) to \((x,y)\). On the arcs from \(x\) to its patterns,
from pairs to representatives and from representatives to the sink use the floor
and ceiling of the corresponding fractional sums as bounds.
Complete the circulation by an arc from the sink to the source
carrying \(\sum_x f_x\), summed over the high vertices. The values
\(f_x/|F_x|\) on the individual edge arcs give a feasible fractional
circulation. In an integral one, select the edges whose arcs carry
one unit. This gives degree \(d'\) at every high vertex. The rounding
costs at most one more at each representative and each pair
\((x,y)\), and at most \(2^{a'}\) more in a class at \(x\), since
the class is a union of at most \(2^{a'}\) membership patterns.

All edges of \(F_x\) lie inside one cell. They go to one core
and, if it is bipartite, to one of its partite sets. Thus \(f_x\) controls all their
contributions to part~(3) except counts of edges to individual representatives,
which the pair bounds control. The signed sum is exactly
\eqref{dv:sign}, and no edge just added meets \(V_0\).
Collecting the errors, each count changes by at most \(2a_0+a_0/\lambda'+2^{a'}+1\le a_1\) from \(d'/d\) times its original value. This proves the estimates. Subtraction gives the complementary
ones.
\end{proof}

\parhead{Repeated divisions}
The size of the edge-cut of a union of \(j\) cells is
the sum of the sizes of their edge-cuts less twice the sum of the intervening edge
counts. It therefore changes by at most \(a_1(j+j^2)\) in one application of Lemma~\ref{fx:split}.
Normalize each count by the regular degree of its graph.
In a division from \(d\) to \(d'>0\) the normalized counts in
parts~(1)--(3) change by at most \(a_1/d'\), and the normalized
induced count on \(U\subseteq V_0\), \(|U|\le N\Delta\), changes by at
most \(3d^{3/4}|U|/d'\). In successive halvings down to an even
\(k\ge \lambda'\log^6\Delta\) the respective bounds sum geometrically to at most
\(2a_1/k\) and \(32k^{-1/4}|U|\), since \(\sum_{i\ge1}2^{-i/4}<5.3\). Suppose that initially
\(|F_x|\ge2\lambda'd\) for every high vertex \(x\) and every
representative has degree at most \((1-\lambda')d\). Since \(2a_1/k\le\lambda'\) for large \(\Delta\), these
bounds hold with \(\lambda'\) in place of \(2\lambda'\) and with \(d\) in place of \((1-\lambda')d\) at every intermediate step. Hence each
division is permissible.

\subsection{Choosing the early matchings}\label{fx:layers}

We follow Section~\ref{sec:stages}, but at each grouped core we first replace the vertices by representatives
carrying few boundary incidences. Lemma~\ref{fx:split} then controls the edge-cuts of unions of whole grouped cores
while the matchings are chosen.

\parhead{The auxiliary multigraph}
At each ungrouped core form the padding graph \(Q_S\) of
Section~\ref{sec:extract} for each part \(S\). Its long and short
sides are \(X_S\) and \(Z_S\), respectively. Add \(M_{\rm aux}\)
and the simple bipartite graphs of virtual edges as before. The boundary degrees are at most
\(\max\{\alpha,2\theta_1\}\Delta<10^{-4}\Delta\), so Lemma~\ref{fd:pad} applies.
The nonvirtual degree in a padding graph is at most \(\Delta/(100\mu)\).
The regular vertices of Section~\ref{fx:division} are the exterior
vertices and the vertices of these padding graphs. Let \(V\) be the
union of \(V_{\rm ext}\) and the vertex sets of the ordinary padding graphs.

At a grouped core \(i\) of size \(n_i\) write \(b\) for the total
number of boundary incidences there. Thus
\[
 \Delta/(2\mu)\le n_i\le 1.06\Delta,\qquad b\le 2\eta \Delta^2.
\]
Replace the vertices of each such part by representatives,
each carrying at most \(8\theta_1 \Delta\) boundary incidences. Keep both
original ends on record for every edge.
\begin{itemize}
\item In a grouped ordinary core start a new representative whenever the next
vertex would exceed the bound. Every representative closed before
the last has at least \(6\theta_1\Delta\) incidences. For the part
\(S\) let \(r_S\) be the number of representatives. Add empty
representatives until \(r_S\ge10^4\mu\) and \(r_S\equiv n_i\pmod2\).
Thus \(r_S\le10^4\mu+2+b/(6\theta_1\Delta)\).
\item At a bipartite core choose the numbers \(r_A,r_B\) of
representatives so that \(r_A-r_B=s\) and
\[
 \min\{r_A,r_B\}=\left\lceil10^4\mu
 \left(1+|s|+\sqrt{2b}+\frac{b}{\theta_1\Delta}\right)\right\rceil .
\]
On each side order the vertices so that each has at most
\(\sqrt{2b}\) preceding neighbors on that side. Indeed every
subgraph of the simple graph there has minimum degree at most
\(\sqrt{2b}\), by counting edges, so use reverse deletion order.
Place vertices in turn, avoiding the representatives of those neighbors
and the at most \(b/(6\theta_1 \Delta)\) representatives with more than \(6\theta_1 \Delta\) boundary incidences.
Every vertex adds at most \(2\theta_1 \Delta\). Thus even a boundary edge
within a side has distinct representatives at its ends.
\end{itemize}
As in Section~\ref{fx:division}, \(\mathcal B_i\) denotes the representative
set of grouped core \(i\), while \(\beta_S\) denotes the normalized
boundary sum at a part \(S\). In both
cases \(|\mathcal B_i|\equiv n_i\pmod 2\). Since \(\Delta|s|\le b\le2\eta\Delta^2\) at a bipartite core,
\[
 |\mathcal B_i|\le2\cdot10^4\mu\Bigl(2+2\eta\Delta+2\sqrt\eta\,\Delta+\frac{2\eta\Delta}{\theta_1}\Bigr)+2\eta\Delta\le\bar\eta\Delta
\]
for large \(\Delta\), where \(\bar\eta=10^5\mu\sqrt\eta/\theta_1\) as in Section~\ref{fx:setup}. For a type \(j\) grouped core the same count with
\(b\le2(N+2)\alpha_j\Delta^2\) gives \(|\mathcal B_i|\le10^5\mu(N+2)\sqrt{\alpha_j}\,\Delta/\theta_1\).
Denote the resulting auxiliary multigraph by \(\mathcal G\). Its regular vertices
have degree \(\Delta\), and its representatives have just their boundary
edges. Only pairs involving representatives can have multiplicity above
\(\mu\).

\parhead{Which exterior vertices belong with a grouped core}

An odd set whose edge-cut has small weight may contain
all representatives of several grouped cores. We determine most of the exterior
vertices on their side of the edge-cut from the following fixed
assignment. In this section \(W_{\rm h}\) consists
of the exterior vertices \(x\) sending at least \(0.75\Delta\) edges
of \(G\) to the union of at most \(4\mu\) grouped cores.
For each \(x\in W_{\rm h}\) choose one of these cores receiving at
least \(3\Delta/(16\mu)\) edges from \(x\) as its \defn{home core}.
Some part of the home core receives at least \(3\Delta/(32\mu)\)
edges from \(x\). Take all edges from \(x\) to this part as the
reserve \(F_x\) of Lemma~\ref{fx:split}.

Write \(W_i\) for the set of high vertices assigned to core \(i\).
Each contributes at least \(3\Delta/(16\mu)\) incidences there, so
\(|W_i|\le 32\mu\eta\Delta/3\le11\mu\eta\Delta\).
The cell \(U_i=\mathcal B_i\cup W_i\) consists of the representatives
of core \(i\) and the high vertices assigned to it. The regular
vertices outside the cells form \(V_0\). For a set \(I\) of indices
of grouped cores, write
\[
 \mathcal U_I=\bigcup_{i\in I}U_i,\qquad \mathcal W_I=\bigcup_{i\in I}W_i.
\]
As in Section~\ref{sec:stages}, let \(n_0=N\Delta\).
We shall consider unions of at most \(i_0=10(N+1)\mu\) cells.

\parhead{The reserve and the matchings}

At each regular vertex distinguish the boundary edges, the virtual
edges and the edges of \(M_{\rm aux}\). At each exterior vertex,
also distinguish the edges to each small core receiving at least
\(\theta_1\gamma_1 \Delta/100\) edges from it, separating the sides of
such a bipartite core. There are at most \(\lceil400/(\theta_1\gamma_1)\rceil+8\) such classes per
vertex, including the class of artificial edges. Let \(\mathcal R\) denote the reserved factor restricted
to one original copy. In this construction \(F=\emptyset\).
Here and below an edge between two representatives added
only for a matching is called an \defn{auxiliary pair}.

\Needspace{5\baselineskip}
\begin{proposition}\label{fx:stages}
Under the assumptions of Section~\ref{fx:setup} the auxiliary multigraph
\(\mathcal G\) has a spanning subgraph \(\mathcal R\) and an even
integer \(d_0\) with \(|d_0-(\gamma_1/4)\Delta|\le1\) and the following
properties. Let \(a_1\) be the constant of Lemma~\ref{fx:split} for \(\lambda'=\gamma_1/20\) and \(a'=\lceil400/(\theta_1\gamma_1)\rceil+8\).
\begin{enumerate}
\item In \(\mathcal R\) each regular vertex has degree \(d_0\) or \(d_0-1\).
The specified class counts differ from \(d_0/\Delta\) times their original
values by at most \(a_1+5\), and each high vertex has at least
\(7d_0/(40\mu)\) edges to its home core. At each representative the analogous
degree error is at most \(a_1+2+\log^2\Delta\). Thus the number of boundary
incidences of \(\mathcal R\) in each part \(S\) of a grouped core
differs from \(d_0\beta_S\Delta\) by at most \(\Delta\log^3\Delta\),
and the signed difference at a grouped bipartite core differs from \(sd_0\) by at most \(\Delta\log^3\Delta\).
\item For every set \(U\) of at most \(n_0\) regular vertices the reserved factor
satisfies \(2e_{\mathcal R}(U)\le(1-\beta_1/8)d_0|U|\), where \(\beta_1\) is the constant of Lemma~\ref{fd:cover}.
For \(U=\mathcal U_I\cup Y\), \(Y\subseteq V_0\), \(|I|\le i_0\),
\(|U|\le n_0\), we have
\[
 \bigl|e_{\mathcal R}(U)-(d_0/\Delta)e_{\mathcal G}(U)\bigr|\le4N\Delta^{7/4}.
\]
\end{enumerate}
After choosing \(\mathcal R\), prescribe any family \(\mathcal X\) of
subsets of \(V\), each of at most \(\Delta\) vertices, with polynomial
incidence. There are \(r\) edge-disjoint matchings avoiding
\(\mathcal R\) with the following properties.
\begin{enumerate}[start=3]
\item Apart from new virtual edges on previously unused pairs at ungrouped
bipartite cores and auxiliary pairs inside grouped cores, all edges
belong to \(\mathcal G\). The virtual edges used at a
vertex of an ungrouped bipartite core number at most its original virtual degree
less its reserved virtual degree, plus \(\Delta^{4/5}\).
\item The number \(a_x\) of misses at each regular vertex
is at most \(\Delta^{4/5}\), with sum at most \((1100+4100/\gamma_1)\Delta\) on
each side of a padding graph and at most \(4|A|+\Delta^{4/5}\) on each member \(A\)
of \(\mathcal X\). We have
\[
 \sum_{x\in V\cap N_{\mathcal G}(y)}a_x\le (100+100/\gamma_1)\Delta/N
\]
for every vertex \(y\), including representatives. The same holds for
the original neighbors in \(V\) of each individual vertex of a grouped core.
\item The following estimates hold for each part \(S\) of an
ungrouped core and for each ungrouped bipartite core, respectively.
\[
 \Bigl|\sum_{i=1}^r h_{S,i}-r \beta_S\Delta\Bigr|\le\Bigl(2300+\frac{8200}{\gamma_1}\Bigr)\Delta,
 \qquad \Bigl|\sum_{i=1}^r s_i\Bigr|\le\frac{4\eta\Delta}{\gamma_1}+4\Delta^{4/5}.
\]
\item At a grouped ordinary core the total number of misses
at representatives is at most \(1.4m\). At a grouped bipartite core the total
on both sides together is at most \(2.9m\), every auxiliary
pair joins opposite sides and \(|\sum_{i=1}^r s_i|\le5\bar\eta\Delta\).
Different matchings can use distinct copies of the same
auxiliary pair.
\end{enumerate}
\end{proposition}

We prove the proposition in three parts. First we give a
distribution on matchings in a factor satisfying three estimates. Then we choose many matchings at once
while controlling the counts in these estimates. Finally we
show that the estimates persist when we remove the matchings
and restore regularity between stages.

\parhead{Estimates for a single factor}

As in Section~\ref{sec:stages}, we may take copies and add
artificial edges between regular vertices of different copies. All representative
sets, assignments and classes are copied with the original
auxiliary multigraph. Additional virtual edges use previously
unused pairs in padding graphs of bipartite cores, and artificial edges use new pairs. The multiplicity
on regular vertices stays at most \(\mu\). In a factor of regular
degree \(k\) normalize counts by dividing by \(k\). The original
normalization is by \(\Delta\). Within one original copy omit artificial edges
from edge-cuts and counts of edges between sets, and let
\[
 t_I=|\partial_{\mathcal G}(\mathcal U_I)|/\Delta,\qquad
  d^\pm_i=\sum_{x\in \mathcal B_i\text{ on }A}d_{\partial}(x)
           -\sum_{x\in \mathcal B_i\text{ on }B}d_{\partial}(x)
\]
where \(d^\pm_i\) is used only at a grouped bipartite core and
\(d_{\partial}\) counts boundary incidences in the current graph.
Originally \(d^\pm_i=\Delta s\). We require the following estimates
in each copy, including at the initial degree \(k=\Delta\).

\begin{enumerate}[label=(\roman*)]
\item Normalized counts differ from the originals by at most
\(1/\log\Delta\) for the classes specified above, the class of artificial edges
(initially empty), each \(F_x\) and the degree of each representative.
The same holds for the numbers of edges from each regular vertex to
all grouped cores together, to each grouped core and to each cell.
\item For \(Y\subseteq V_0\), \(|Y|\le n_0\), the normalized
induced count differs from the original by at most \(|Y|/\log\Delta\).
\item For grouped bipartite cores and for sets of \(|I|\le i_0\)
grouped cores, respectively,
\begin{equation}\label{ly:counts}
 \Bigl|\frac{d^\pm_i}{k}-s\Bigr|\le3\bar\eta+\frac1{\log\Delta},\qquad
 \Bigl|\frac{|\partial(\mathcal U_I)|}{k}
   -t_I\Bigr|\le3|I|\bar\eta+\frac{1+t_I}{\log\Delta}.
\end{equation}
\end{enumerate}
Here \(t_I\le|I|(2\eta+11\mu\eta)\Delta\le13\mu i_0\eta\Delta\), since a grouped core has at most \(2\eta\Delta^2\) boundary incidences and \(|W_i|\le11\mu\eta\Delta\).
The order of the errors matters. The error \(3|I|\bar\eta\) does not depend on \(\Delta\) and is small by the choice of \(n\), while the error
\((1+t_I)/\log\Delta\) is small compared with \(\Delta\) even when \(t_I\) is of order \(\Delta\).

These estimates give
\[
 g=\min\{\beta_1,0.48\}/2
\]
such that every nonempty set of at most \(n_0\) regular
vertices induces a subgraph of average degree at most \((1-g)k\), for large \(\Delta\). On \(V_0\) use
(ii) and the proof of Lemma~\ref{fd:host}, charging to vertices of padding graphs at most \(0.05+2/(100\mu)\) per vertex in the original
sum of internal degrees divided by \(\Delta\). On these vertices alone the
resulting bound is below \(0.08\) per vertex, and on exterior vertices of \(V_0\) it is at most \(1-\beta_1\) by Lemma~\ref{fd:cover}. Each high vertex
sends at least \((3/4-1/\log\Delta)k\ge0.74k\) edges to grouped cores by (i), so all
internal edges touching high vertices cost at most \(0.52\)
per high vertex in the same count. Sum over copies and allow
\(2/\log\Delta\) more per vertex for the errors in (i) and (ii) and for artificial edges; this is at most \(g\) for large \(\Delta\).

\Needspace{5\baselineskip}
\begin{lemma}\label{ly:distribution}
In a factor of regular degree \(k\ge\log^5\Delta\) satisfying \textup{(i)--(iii)},
we can add auxiliary pairs inside grouped cores,
opposite at bipartite cores, and choose a distribution on matchings.
Every edge present before adding these pairs, including each
artificial edge, has probability \((1-1/n_0)/k\). Each regular vertex has
miss probability \(1/n_0\). At each grouped core the miss
probabilities sum to \(\bar a_i=1.25n_i/\Delta\). They are equal within
each part. At a grouped bipartite core the sums \(\bar a_A,\bar a_B\) on the
two sides satisfy
\begin{equation}\label{ly:miss}
 \bar a_A-\bar a_B=s-(1-1/n_0)d^\pm_i/k.
\end{equation}
\end{lemma}

\begin{proof}
Give every existing edge weight \((1-1/n_0)/k\) and every
regular vertex miss weight \(1/n_0\). At a grouped ordinary core
divide \(\bar a_i\) equally among the representatives. At a grouped
bipartite core first solve \(\bar a_A+\bar a_B=\bar a_i\) and \eqref{ly:miss}
for \(\bar a_A,\bar a_B\). By \eqref{ly:counts} and \(|s|\le2\eta\Delta\),
\(|\bar a_A-\bar a_B|\le|s|/n_0+|s-d^\pm_i/k|+|d^\pm_i|/(kn_0)\le4\bar\eta\). Since
\(\bar a_i\ge1.25/(2\mu)>8\bar\eta\), both totals are positive. Divide each
equally among the representatives on its side.

For a representative \(x\) let \(b_x'\) be the additional incident
edge weight needed to make its miss weight and incident edge weights
sum to one. We have
\[
 1-1/(20\mu)\le b_x'\le 1,\qquad b_x'\ge0.99
\]
by (i), which bounds the normalized degree of a representative by \(8\theta_1+1/\log\Delta\), the upper bound \(8\theta_1\Delta\) on the original degree of each representative,
\(\theta_1<10^{-5}/\mu\) and at least \(10^4\mu\) representatives per part.

In a grouped ordinary core \(S\) give each pair \(x,y\) of distinct
representatives a new edge of weight
\[
 \frac{b_x'+b_y'-\sum_z b_z'/(r_S-1)}{r_S-2}.
\]
Summing over \(y\ne x\) gives \(b_x'\), and every weight is at
least \(0.95/r_S\). At a grouped bipartite core the sum of the
residual weights on \(A\) minus the sum on \(B\) equals
\[
 (r_A-r_B)-(1-1/n_0)d^\pm_i/k-(\bar a_A-\bar a_B)=0
\]
by \(r_A-r_B=s\) and \eqref{ly:miss}. Let \(b_{\rm tot}\) be the common
sum. Give each pair \(x,y\) of representatives on opposite sides
weight \(b_x'b_y'/b_{\rm tot}\). Summing over the opposite side gives
exactly \(b_x'\) at \(x\).

Write \(\omega_e\) for the weight of an edge \(e\) and \(\bar a_x\) for
the miss weight at \(x\). Define the \defn{cost} of a vertex set
\(U\) to be the sum of the weights on its edge-cut and the miss
weights at its vertices. Summing the weight one at each vertex
of \(U\) counts each internal edge twice. Thus
\[
 |U|=2\sum_{e\text{ internal to }U}\omega_e+
 \underbrace{\sum_{e\in\partial(U)}\omega_e+\sum_{x\in U}\bar a_x}_{\text{cost of }U}.
\]
By Lemma~\ref{lem:edmonds} it remains to prove that each odd
set has cost at least one.

\stephead{1}{regular vertices and split sets of representatives}
Every nonempty
set of regular vertices alone, of either parity, costs at least
one. Above size \(n_0\) use the misses. Up to \(n_0\) the gap
gives at least \(k\) edges leaving the set for sizes at least \(1/g\).
For smaller sizes \(j\) use
\(j(k-\mu(j-1))=k+(j-1)(k-\mu j)\ge k\), since \(k\ge\log^5\Delta\ge\mu/g\).

If each side of an edge-cut contains at least two representatives of a grouped core,
the auxiliary edges alone have weight above one. In a
grouped ordinary core use \(2(r_S-2)\cdot 0.95/r_S>1\).
In a bipartite core let \(r_{\max}=\max(r_A,r_B)\) and let \(j\le r_{\max}\)
be the smaller number of representatives on a side of the edge-cut.
Both partite sets have at least \(0.999r_{\max}\) representatives, and at most
\(j^2/4\) opposite pairs lie on the smaller side. At least
\(j(0.999r_{\max}-j/2)\) opposite pairs therefore cross, each of
weight at least \(0.98/r_{\max}\). This suffices for \(j=2\),
and for \(j\ge3\) use \(j/2\le r_{\max}/2\).

If the edge-cut separates just one representative from the others, the auxiliary edges contribute at least
\(1-1/(20\mu)\) to its weight. Two such splits suffice,
as do a split and the misses of one whole grouped core. If all
but one representative of a grouped core belong to the set, their misses
are at least \(\bar a_i(1-1/(10^4\mu))\), also sufficient.
If just one representative is included and no other grouped core occurs,
adding it to the regular part increases its cost by one
less twice the weight joining the representative to that part.
The increase is positive by (i) and the bound on the degree of the representative, and
equals one when the regular part is empty.

\stephead{2}{locating an odd set of cost below one}
Such a set now contains only whole representative sets and regular
vertices. It contains at least one grouped core and at most \(4\mu\)
by their miss weights. There are fewer than \(n_0\) regular
vertices. If at least two are padding graph vertices, their virtual
edge-cut already costs more than one, since their normalized virtual
degrees are at least \(1-1/(100\mu)-1/\log\Delta\) by (i) and their
sum of internal degrees divided by \(k\) is at most \(0.08\) per
vertex. One padding-graph vertex gives virtual edge-cut weight at least
\(1-1/(50\mu)\), enough with a whole grouped core.

Separate the set by original copies and omit all artificial edges.
The sum of the costs can only decrease. Some part has odd
size. A nonempty part without grouped cores costs at least
\(1-2/(g\log\Delta)\) even after omitting artificial edges. Indeed, by (i) each vertex has at most \(k/\log\Delta\) artificial edges, so the argument
of Step~1 works with gap \(g/2\) above size \(2/g\), and
below this size the loss from deleting artificial edges is at most \(2/(g\log\Delta)\).
Together with a grouped core elsewhere, of miss weight at least \(1.25/(2\mu)>2/(g\log\Delta)\), this rules out such a
part. Fix an odd part, writing \(I\) for its grouped cores and
\(X\) for its exterior vertices. Let
\(f=\sum_{i\in I}n_i/\Delta\). Since \(|X|/n_0+1.25 f<1\), we have
\(f<0.8\) and the expanded size \(|X|+f\Delta\) is at most \(n_0\).

The normalized edge-cut is less than \(1/(1-1/n_0)\le1+2/n_0\). Every high
vertex separated from its home core contributes at least
\(3/(16\mu)-1/\log\Delta\ge7/(40\mu)\) by (i), on disjoint edges. Thus the high vertices
in \(X\) differ from \(\mathcal W_I\) in fewer than \(6\mu\) places.
Write \(Y=X\cap V_0\). We show that \(|Y|\le5\).

First \(|X|<0.001\Delta/\mu\). Indeed, add to the edge-cut of
\(\mathcal U_I\) the degree sum on \(Y\) less twice its internal edges
and twice the number of edges from \(Y\) to \(\mathcal U_I\). By (i)--(iii), the normalized edge-cut of \(\mathcal U_I\cup Y\) differs from its
original normalized edge-cut by at most
\(3i_0\bar\eta+(1+t_I+(2i_0+3)|Y|)/\log\Delta\), including
\(|Y|/\log\Delta\) for omitted artificial edges. Moving the fewer than \(6\mu\) exceptional high
vertices changes either normalized edge-cut by at most \(12\mu\). In
the original graph the resulting edge-cut is exactly the edge-cut in
\(G\) of the expanded grouped cores together with \(X\), since all
retained edges there are internal. If \(|X|\ge0.001\Delta/\mu\), then \(|X|\ge\gamma_0\Delta/4\), and
the second density bound of Proposition~\ref{fx:extract} shows that this original normalized edge-cut is at least
\(\beta_1\Delta/(1000\mu)\). Since \(t_I\le13\mu i_0\eta\Delta\) and \(|Y|\le N\Delta\), the normalized edge-cut in the factor would then be at least
\[
 \frac{\beta_1\Delta}{1000\mu}-3i_0\bar\eta-24\mu-\frac{1+13\mu i_0\Delta+(2i_0+3)N\Delta}{\log\Delta}>2
\]
for large \(\Delta\), a contradiction.

Each vertex of \(Y\) originally sent fewer than \(0.75\Delta\)
edges into the grouped cores of \(I\) and at most
\(\mu|\mathcal W_I|\le11\mu^2i_0\eta\Delta\le0.01\Delta\) more into \(\mathcal W_I\).
By (i) at most \((0.76+2i_0/\log\Delta)k\le0.8k\) edges now join it to \(\mathcal U_I\).
The edges to exceptional high vertices contribute at most \(6\mu^2/k\)
more per vertex after division by \(k\), by the multiplicity bound
on regular vertices. By (ii)
the sum of internal degrees in \(Y\) divided by \(k\) is at most
\((\mu|Y|/\Delta+2/\log\Delta)|Y|\le(0.001+2/\log\Delta)|Y|\). Allowing \(1/\log\Delta\) per vertex for artificial edges, the edges from \(Y\) leaving
the tested set contribute at least \(0.18|Y|\) to the
normalized edge-cut. Since this is less than \(1+2/n_0\), we get \(|Y|\le5\).

\stephead{3}{using the original edge coloring}
The odd set in the chosen copy differs from \(\mathcal U_I\) at fewer than
\(6\mu+6\) regular vertices. Each of them changes the normalized edge-cut by at most two, so the normalized edge-cut of \(\mathcal U_I\) in the factor is at most \(13\mu+13\),
and \eqref{ly:counts} gives \(t_I\le14\mu+14\) for large \(\Delta\). We compare its normalized
edge-cuts in the factor and in the original auxiliary multigraph.
Starting from \(\mathcal U_I\), change the membership of the exceptional
vertices one at a time. Adding a vertex increases the edge-cut size
by its degree within the copy minus twice its number of edges to
the current set. Removing a vertex reverses this change. Estimate
(i) controls the degrees and the numbers of edges to the cells, with error at most \((2i_0+1)/\log\Delta\) per vertex.
Edges between exceptional vertices contribute at most \(\mu(6\mu+6)/k\) per vertex
after normalization, by the multiplicity bound. Together with \eqref{ly:counts} and \(t_I\le14\mu+14\), the comparison
error is at most \(3i_0\bar\eta+100\mu i_0/\log\Delta\) for large \(\Delta\).

We now use the odd edge-cut bound in the original graph.
Replace each whole set \(\mathcal B_i\), \(i\in I\), by all
vertices of its core in \(G\), keeping \(X\). Let \(U'\) be
the resulting vertex set. Since \(|\mathcal B_i|\equiv n_i\pmod2\),
\(|U'|=|X|+\sum_{i\in I}n_i=|X|+f\Delta\) is odd.
This expansion preserves the original edge-cut size. Every
retained edge of an expanded core has both ends in \(U'\), and
each boundary edge keeps its incidences. By \eqref{fx:oddcut},
\[
 |\partial_G(U')|/\Delta\ge
 (\Delta+1-|U'|)/\Delta\ge1-f-|X|/\Delta .
\]
Here \(|X|\le|\mathcal W_I|+6\mu+5\), so \(|X|/\Delta\le11\mu i_0\eta+(6\mu+5)/\Delta\).
The grouped cores contribute total miss weight \(1.25 f\).
Allowing for the factor \(1-1/n_0\) on the edge-cut weights, the
cost is at least
\[
 \Bigl(1-f-\frac{|X|}\Delta\Bigr)\Bigl(1-\frac1{n_0}\Bigr)+1.25 f-3i_0\bar\eta-\frac{100\mu i_0}{\log\Delta}
 \ge1+0.25 f-11\mu i_0\eta-3i_0\bar\eta-\frac{100\mu i_0+1}{\log\Delta}>1,
\]
since \(f\ge1/(2\mu)\) and \(11\mu i_0\eta+3i_0\bar\eta\le4i_0\bar\eta\le1/(16\mu)\) by the choice of \(n\). This contradiction proves the lemma.
\end{proof}

\parhead{Choosing several matchings at once}

We need to approximate the expected edge counts on every
small induced set in \(V_0\). For edge-cuts it suffices to test a
local family. In each original copy form a simple graph on the
indices of the grouped cores. Join two indices if an edge of
\(\mathcal G\) joins their cells. Its maximum degree is
at most \(\Delta^2\), since a cell has at most \((\bar\eta+11\mu\eta)\Delta\le\Delta\) vertices, each of degree at most \(\Delta\). Each index lies in polynomially many connected
sets \(I\) of at most \(i_0\) indices, since a spanning tree of
each such set can be traversed from the index in at most
\(2(i_0-1)\) steps. Test the edge-cuts only for these connected sets.
No later operation adds edges between different cells of the same
copy. Hence for disconnected \(I\) the edge-cut size of
\(\mathcal U_I\) is the sum of the sizes for its components, with
at most \(i_0\) summands.

\Needspace{5\baselineskip}
\begin{lemma}\label{ly:round}
Suppose \(q'\le \Delta\) edge-disjoint factors of common regular
degree \(k\) satisfy \textup{(i)--(iii)} in a multigraph of
maximum degree at most \(\Delta\), with the distributions of
Lemma~\ref{ly:distribution}. Choose any tests of regular
vertices, each of at most \(n_{\rm pad}\) vertices, with polynomial incidence. If \(\Delta\) is large, then one
matching per factor can be chosen with the following
deviations from the sums of the prescribed expectations.
\begin{enumerate}
\item Miss totals on the regular tests and on the representatives
of each part of a grouped core deviate by at most \(17\Delta^{3/4}\). The usage
of each count in \textup{(i)} deviates by at most \(17\Delta^{3/4}\).
\item On \(Y\subseteq V_0\), \(|Y|\le n_0\), the number of
selected internal edges deviates by at most \(7\sqrt N\,\Delta^{7/8}|Y|\).
\item For each connected index set \(I\) tested above, the number of
selected edges leaving \(\mathcal U_I\) deviates by at most \(44k(1+t_I)\Delta^{3/4}\). At each grouped
bipartite core the selected signed difference deviates by at most
\(34\Delta^{3/4}\).
\end{enumerate}
The auxiliary edge copies in different factors are distinct.
\end{lemma}

\begin{proof}
Halve lists of matchings as in the proof of Lemma~\ref{st:round},
with separate auxiliary edges for each distribution, and include all singletons, representatives included, as tests.
The initial lists can approximate all the indicated sums
to within \(\Delta^{-3}\) by finiteness. At list length \({\ell_1}\)
split the long alternating components as in Lemma~\ref{st:round},
using erasure intervals of length between \((\Delta\ell_1)^6\)
and \(2(\Delta\ell_1)^6\). Include all singletons,
the indicated miss tests and the edges of every tested
edge-cut in the erasure estimates. Each has at most \(i_0\Delta^2{\ell_1}\)
occurrences. For the edge-cuts use the at most \(i_0\Delta\) vertices of their
cells and edge-disjointness of the factors. For the miss
tests each entry is a matching, even at the representatives.
Thus we can keep all erasures per test below
\(\log^2(\Delta {\ell_1})\) by the same tail bound and Lemma~\ref{lem:lll}.

The initial expected miss sum for each test is at most \(1001\Delta\),
also for a whole part since \(\bar a_i\le1.33\). Each changed miss
is at an endpoint, so the proof of Lemma~\ref{st:round}
gives tolerance \((\Delta {\ell_1})^{3/4}\) per halving and the total deviation \(17\Delta^{3/4}\). For each count at a vertex in (i), at most one component
per pair of entries affects the count, by at most one. There are at most \(\Delta {\ell_1}\) pairs, so the same
tolerance works. For a tested edge-cut expose all signs of
one pair at a time for the probability estimate. By
\eqref{ly:counts} and \(3i_0\bar\eta\le1\), each factor has at most \(2k(1+t_I)\)
edges of the edge-cut. The auxiliary pairs
never cross it. Thus the influence of a pair is at most \(4k(1+t_I)\),
and the tolerance \(4k(1+t_I)(\Delta {\ell_1})^{3/4}\) gives failure
probability at most \(2\exp(-4\sqrt{\Delta {\ell_1}})\), since at most \(\Delta\ell_1/2\) pairs occur. Dividing by the new list length and summing over the halvings gives at most \(43k(1+t_I)\Delta^{3/4}\), and the erasures add at most \(3\log^2\Delta\).

Use the adjacency matrices in the same proof only on \(V_0\).
The centered change has entries of absolute value at most
\(\mu\), since all edges on \(V_0\) have that multiplicity
bound. Each pair still contributes absolute row sum at most
\(2/{\ell_1}\), so the expectation of the square has absolute row sums
at most \(2\Delta/{\ell_1}\). The influence on a row inner product is at
most \(8\mu/{\ell_1}\) per pair. This gives the same tolerance
\(\Delta^{3/4}{\ell_1}^{-1/4}\) as before, with failure probability at most \(2\exp(-\sqrt{\Delta\ell_1}/(32\mu^2))\), and the same quadratic form
bound \((\sqrt{2\Delta/\ell_1}+\sqrt N\,\Delta^{7/8}{\ell_1}^{-1/8})|Y|\) at each halving.

For simultaneous avoidance the independent variables are the
individual component signs. The length bound after cutting
and the polynomial number of tests meeting an edge give
polynomial incidence in \(\Delta {\ell_1}\) in both directions. Here the
matrix tests use only pairs at distance at most two on
\(V_0\), and we omit tests on empty sets of edges. Lemma~\ref{lem:lll}
therefore applies. Sum the errors for totals divided by
the new list length and the quadratic form bounds as in
Lemma~\ref{st:round}. At length one this gives the stated
bounds except for the signed difference. In a single
matching the difference is exactly \(s\) minus the
difference of the two counts of misses on the two sides, since auxiliary
pairs cancel. Applying the two tests on the sides and
\eqref{ly:miss} gives the error \(2\cdot17\Delta^{3/4}\) without adding
one error per representative.
\end{proof}

\begin{proof}[Proof of Proposition~\ref{fx:stages}]
We first make the regular degree even and set aside the
reserved factor. For the matchings we divide temporarily at each
stage, select matchings and return all unselected edges.
Only the selection and the restoration of regularity can
change the counts carried to the next stage.

\stephead{1}{the even degree and the reserved factor}
For even \(\Delta\) start directly with \(\mathcal G\). For odd
\(\Delta\) use Lemmas~\ref{ly:distribution} and~\ref{ly:round}
once with \(k=\Delta\). Include as tests the original regular
neighbors of each vertex and of each original vertex of a grouped core.
The missed regular vertices form a set \(X\) meeting each such
neighborhood in at most \(\Delta/n_0+17\Delta^{3/4}\le18\Delta^{3/4}\) vertices, by Lemma~\ref{ly:round}. Delete the matching,
discarding its auxiliary pairs. This preliminary matching
does not count among the \(r\) matchings.

Sample regular vertices independently with probability
\(\Delta^{-1/8}\), requiring deviation at most \(\Delta^{3/4}\) on the
same neighborhoods and on the padding graphs. Chernoff's
bound and Lemma~\ref{lem:lll} apply by polynomial incidence.
For each \(x\in X\) with at least \(\Delta/2\) edges to regular
vertices there are at least \(\Delta/(2\mu)\) distinct regular
neighbors. Among them at least
\(\Delta^{7/8}/(2\mu)-19\Delta^{3/4}\ge\Delta^{7/8}/(3\mu)\)
are sampled and outside \(X\), for large \(\Delta\). Each sampled vertex has at most
\(18\Delta^{3/4}\) neighbors in \(X\). Counting adjacent pairs
as in Section~\ref{sec:stages} gives Hall's condition. Match all
these \(x\) into the sample outside \(X\) and delete the matching.
Each remaining \(x\in X\) has at least \(\Delta/2\) edges to
representatives. Independently at each such \(x\), delete one
of these edges chosen uniformly.

A representative expects at most two such deletions by its degree.
A whole grouped core expects at most
\[
 \frac{2\mu}{\Delta}
 \sum_{y\text{ a vertex of the grouped core}} |N_G(y)\cap X|
 \le\frac{2\mu}\Delta\cdot1.06\Delta\cdot18\Delta^{3/4}\le39\mu\Delta^{3/4}
\]
by the tests at the original vertices of the grouped core.
Here we identify a vertex of an ungrouped core with its
copy on the long side of the corresponding padding graph. Require at most
\(\log^2\Delta\) deletions per representative and at most \(40\mu\Delta^{3/4}\) per grouped core. The independent
tail bound and polynomial incidence again suffice.
Take two copies and join the two copies of each used sample vertex,
restoring regular degree \(\Delta-1\). These artificial edges cost
at most \(2\Delta^{7/8}\) incidences per neighborhood and at most \(2002N\Delta^{7/8}\) per padding graph, by the sampling bounds.

This preparation changes at most four incidences per regular
vertex and at most \(\log^2\Delta+1\) per representative. For an edge-cut of \(\mathcal U_I\)
or a signed difference the preliminary matching uses at
most the number of representatives there plus \(|\mathcal W_I|\) edges
touching the cells. The matching into the sample touches
at most \(|\mathcal W_I|\) high vertices there. The additional
deletions touch at most \(40\mu\Delta^{3/4}\) representatives counted with
multiplicity per grouped core and at most \(|\mathcal W_I|\) further
regular vertices there. Since \(|\mathcal B_i|\le\bar\eta\Delta\) and \(|W_i|\le11\mu\eta\Delta\), the total normalized change of an edge-cut of \(\mathcal U_I\),
including the change of denominator, is at most
\(|I|(\bar\eta+33\mu\eta+40\mu\Delta^{-1/4})+2t_I/\Delta\le2|I|\bar\eta\), and that of a signed difference is at most \(\bar\eta+40\mu\Delta^{-1/4}+3\eta\le2\bar\eta\). For the
denominator we used \(t_I\le13\mu i_0\eta\Delta\) and \(|s|\le2\eta \Delta\). The other normalized counts change by at most \((\log^2\Delta+5)/(\Delta-1)\).

Apply Lemma~\ref{fx:split} with
\(\lambda'=\gamma_1/20<1/(40\mu)\), with \(a'=\lceil400/(\theta_1\gamma_1)\rceil+8\), which bounds the number of
prescribed classes at a vertex including artificial edges, and with the remaining
edges of each \(F_x\). Sign the grouped bipartite cores by their
sides. Each reserve still has at least \(7\Delta/(80\mu)\) edges
and the representative degrees are well below the regular degree.
Split off an even degree \(d_0\) with \(|d_0-(\gamma_1/4)\Delta|\le1\).
Both output degrees are at least \(\gamma_1\Delta/5\). The lemma gives (i)--(iii)
on both sides, since it changes each count by at most \(a_1\), each edge-cut of a union of at most \(i_0\) cells by at most \(2a_1i_0^2\), and each induced count by at most \(3\Delta^{3/4}|Y|\), before normalization. The gap
argument following \eqref{ly:counts} gives \(2e_{\mathcal R}(U)\le(1-g)d_0|U|\) in the reserved factor, and after restriction to one copy, which removes at most one edge at each vertex, \(2e_{\mathcal R}(U)\le(1-g/2)d_0|U|\le(1-\beta_1/8)d_0|U|\). The possible loss of
one edge joining the copies and the preparatory estimates give part~(1) of
the proposition: a class count changes by at most four in the preparation, by at most \(a_1\) in the split, and by at most \(d_0/(\Delta-1)\le1\) when \(d_0/(\Delta-1)\) is replaced by \(d_0/\Delta\), since every original count is at most \(\Delta\).

For \(U=\mathcal U_I\cup Y\) as in part~(2), use the induced estimate
of the division on \(Y\) and sum the estimates for the edges
from \(Y\) to the cells in \(\mathcal U_I\). On \(\mathcal U_I\) take half its
degree sum less half its edge-cut within the original copy.
On \(Y\) the error is at most \((3\Delta^{3/4}+4)|Y|+(a_1+5)i_0|Y|\). The degree errors on \(\mathcal U_I\), which has at most \(i_0\Delta\) vertices, sum to at most \((a_1+\log^2\Delta+5)i_0\Delta\), and
the edge-cut error is at most \(2a_1i_0^2+2i_0\bar\eta\Delta\) including preparation. Since \(|Y|\le N\Delta\), the total is at most \(4N\Delta^{7/4}\) for large \(\Delta\). This
proves part~(2). We may now prescribe \(\mathcal X\).
All remaining work uses the complementary factor.

\stephead{2}{one stage}
Use \(t_2=\lceil\log^6\Delta\rceil\) and a power of two
\(\Delta/(2t_2)<q_0\le \Delta/t_2\). Choose \(q_0\) matchings per stage,
except possibly in the last, where we choose just the
number still needed. There are at most \(2t_2+1\) stages.
After each nonfinal stage the regular degree will drop
by exactly \(q_0\), so the degree at the start of the stage \(d_{\rm in}\)
is even and at least \(\gamma_1 \Delta/2\), by \(p\ge\gamma_1 \Delta\)
and our choice of \(d_0\).

Assume (i)--(iii) at entry. Let
\(k=2(\lfloor d_{\rm in}/(2q_0)\rfloor-1)\). Then
\(\gamma_1 t_2/3\le k\le2t_2\) for large \(\Delta\).
Subtracting one inside the parentheses ensures that
\(2q_0\le d_{\rm in}-kq_0<4q_0\), even when \(2q_0\) divides
\(d_{\rm in}\). Thus Lemma~\ref{fx:split} allows us to set aside
\(d_{\rm in}-kq_0\) incidences at every regular vertex. Divide
the remaining graph by successive halvings into \(q_0\) factors
of degree \(k\) at the regular vertices. The estimates at the
end of Section~\ref{fx:division} apply. At entry each \(F_x\)
has normalized count at least \(7/(80\mu)\) by (i), and
each representative has normalized degree at most \(8\theta_1+1/\log\Delta\).
The trim and halvings thus preserve the margins required in Section~\ref{fx:division}.
They cost at most \(5a_1i_0^2/k\) in the normalized counts of (i) and (iii)
and at most \(33k^{-1/4}|Y|\) in (ii). Since \(k\ge\gamma_1t_2/3\ge\gamma_1\log^6\Delta/3\), these costs are at most \(1/(2\log\Delta)\) and \(|Y|/(2\log\Delta)\) for large \(\Delta\). Hence we can use
Lemmas~\ref{ly:distribution} and~\ref{ly:round} on as many
of the factors as required. Keep the auxiliary pairs of the
chosen matchings with the matchings only.

In every original copy use the following regular miss tests.
Include singletons, the two sides of every padding graph,
the sets \(W_i\) and the prescribed family \(\mathcal X\).
Test the original regular neighbors of each vertex or original
vertex of a grouped core, and their intersections with \(V\). For a vertex
\(y\) of a padding graph \(Q_S\) of an ungrouped bipartite core also test its original
regular neighbors joined to it by boundary edges or edges of \(M_{\rm aux}\). For these
neighborhood tests at regular vertices and original vertices
include the subsets with at least \(j\) edges of the indicated
kind to the center for \(1\le j\le\mu\). Finally, writing
\(d_\partial(y)\) for the original number of boundary edges and edges of
\(M_{\rm aux}\) at \(y\in V(Q_S)\), including edges to representatives, use
\[
 \{y\in V(Q_S):d_\partial(y)\ge j\}\qquad(1\le j\le \Delta).
\]
These tests all have at most \(n_{\rm pad}\) vertices and polynomial incidence,
regardless of the number of copies.

\stephead{3}{restoring the regular degree}
After a full nonfinal stage keep all unselected edges, including
the trimmings. If \(h_x\) counts the stage misses at a regular
vertex \(x\), its remaining degree is \(d_{\rm in}-q_0+h_x\)
and \(h_x\le q_0/n_0+17\Delta^{3/4}\le18\Delta^{3/4}\) by the singleton tests. Choose \(h_x\) distinct remaining
original auxiliary multigraph edges there uniformly, independently between
regular vertices, counting copies separately and allowing edges
to representatives. Representatives make no choices. There are at least
\(\gamma_1 \Delta/3\) options at each regular vertex, since all earlier
additions there total at most \(4+(2t_2+1)23\Delta^{3/4}\le\Delta^{4/5}\) by induction.
Erase the union. As in Section~\ref{sec:restore}, the
deficit below \(d_{\rm in}-q_0\) is the number of incoming
choices that were not reciprocated on the identical edge.

Recall that \(\mu_G(x,y)\) is the number of edges of \(G\) joining
\(x\) and \(y\). At each regular vertex \(y\) the expected incoming
count is at most
\begin{equation}\label{ly:incoming}
 \frac{3}{\gamma_1 \Delta}\sum_{x\text{ regular}}\mu_G(x,y)h_x
 \le \frac{4q_0}{N\gamma_1 \Delta}+\frac{51\mu}{\gamma_1\Delta^{1/4}}.
\end{equation}
Indeed, a given edge copy at \(x\) is chosen with probability at most \(h_x/(\gamma_1\Delta/3)\). Summing the \(\mu\) neighborhood tests counts each
neighbor with its multiplicity, and gives at most
\(\Delta q_0/n_0+17\mu\Delta^{3/4}\) for the sum, where \(n_0=N\Delta\). At a representative use the singleton
bound on \(h_x\) and representative degree at most \(\Delta\) to obtain
expectation at most \(54\Delta^{3/4}/\gamma_1\).

Two aggregate estimates matter for \eqref{ly:counts}. At
a whole grouped core the expected incoming total is at most
\[
 \frac{3}{\gamma_1 \Delta}\sum_{y\text{ a vertex of the grouped core}}
                       \sum_{x\text{ regular}}\mu_G(x,y)h_x
       \le\frac{8\eta q_0}{N\gamma_1}+\frac{55\mu\Delta^{3/4}}{\gamma_1}.
\]
Here the neighborhood tests at original vertices give the main
term, since at most \(2\eta\Delta^2\) edges of \(G\) join the grouped core to regular vertices, and their errors
sum over at most \(1.06\Delta\) vertices before division by \(\Delta\). At \(W_i\)
the outgoing total is at most \(q_0|W_i|/n_0+17\Delta^{3/4}\le15\mu\eta q_0/N+17\Delta^{3/4}\), by the miss test there, and
the expected incoming total is at most \(44\mu\eta q_0/(N\gamma_1)+\Delta^{3/4}\), by
\(|W_i|\le11\mu\eta \Delta\) and \eqref{ly:incoming}.

For each padding graph \(Q_S\) of an ungrouped bipartite core, the expected
incoming and outgoing totals on boundary edges and edges of
\(M_{\rm aux}\) are each at most \(4q_0\beta_S/(N\gamma_1)+6\cdot10^4\mu N\Delta^{3/4}/\gamma_1\). For the first use
the multiplicity tests on regular neighbors on these
edges. For the second sum \(h_y d_\partial(y)\) by the
level sets of \(d_\partial\) and multiply by \(3/(\gamma_1 \Delta)\).
Both main terms use
\(\sum_{y\in V(Q_S)}d_\partial(y)\le \beta_S\Delta^2+\Delta\).

Require at most the expectation plus \(\Delta^{3/4}\) on incoming
totals at every regular miss test, each representative, each grouped core
and the two directed counts just estimated for each
padding graph of a bipartite core. All means are at most \(10^4N\Delta/\gamma_1\). These are sums
of indicators of specified directed choices. The exponential
moment bound for sampling without replacement in
Section~\ref{sec:restore} applies to the distinct edge
copies, and all incidences with the independent vertex choices
are polynomial. Lemma~\ref{lem:lll} gives simultaneous choices.

In each padding graph of an ungrouped bipartite core pair opposite deficits and
use the virtual exchanges of Section~\ref{sec:restore}.
Indeed the side difference of outgoing counts differs from
\(q_0k_S/n_0\) by at most \(34\Delta^{3/4}\), by the miss tests on \(X_S,Z_S\).
Virtual choices reverse this difference for incoming counts
and reciprocal virtual choices cancel. The two directed
exception counts just bounded therefore leave at most
\(q_0 \beta_S/\gamma_1+1.3\cdot10^5\mu N\Delta^{3/4}/\gamma_1\) unmatched deficits, since
\(\beta_S\Delta\le k_S<\beta_S\Delta+2\) and \(N\gamma_1\ge8\). Total deficits on a padding graph are
at most \(n_{\rm pad}(4q_0/(N\gamma_1\Delta)+51\mu\Delta^{-1/4}/\gamma_1)+\Delta^{3/4}\le\Delta/\log^5\Delta\) by \eqref{ly:incoming} and the
incoming tests, since \(q_0\le\Delta/t_2\). The required virtual edges exist by the same count as in
Section~\ref{sec:restore}. Each short-side vertex retains at
least \(\gamma_1 \Delta/3\) original virtual edges, so there are
at least \(900N\Delta\cdot\gamma_1 \Delta/3\) candidates before excluding
the vertices with a deficit, the ends of previously chosen edges
and the neighbors on previously used pairs. We exclude at most
\(3\Delta^2/\log^5\Delta+2(\Delta+\Delta^{4/5})\Delta\le4\Delta^2\) edges, fewer
than the \(300N\gamma_1\Delta^2\ge2400\Delta^2\) available. Thus the virtual edges
we replace form a matching, and each new pair was unused.

For the remaining regular deficits take \(2\Delta\) identical
copies of the entire construction, including all representatives,
earlier matchings and the reserve. Join corresponding regular
vertices by the required number of disjoint perfect matchings
of \(K_{\Delta,\Delta}\) between the two halves of the copies.
Each deficit is at most the incoming count, hence at most \(2\Delta^{3/4}<\Delta\), and all pairs joined by artificial edges are
new. This restores the degree with at most \(h_x+2\cdot2\Delta^{3/4}+2\le23\Delta^{3/4}\) incidence
changes per vertex, justifying the bound on earlier additions.
No new edge meets a representative. Its original degree is already less than
\(d_{\rm in}-q_0\). Virtual exchanges
touch no cell and artificial edges are omitted from its edge-cuts. Hence
the entire restoration of a stage costs at most
\(|I|(70\mu\eta q_0/(N\gamma_1)+80\mu\Delta^{3/4}/\gamma_1)\) in each
tested edge-cut of \(\mathcal U_I\), and the bound with \(|I|=1\) in each signed difference, by the grouped core and high vertex estimates and the incoming tests.

\stephead{4}{accumulation of the errors}
For an entry count \(a\) in (i) or (iii), the sum of its
expectations in the \(q_0\) selected matchings is
\[
 \frac{1-1/n_0}{k}
   \left(\frac{kq_0}{d_{\rm in}}a\pm e_a\right)
 =\frac{q_0}{d_{\rm in}}a\pm
 \left(\frac{e_a}k+\frac{q_0|a|}{n_0d_{\rm in}}\right),
\]
where \(e_a\le a_1\) for a count in (i), \(e_a\le2a_1i_0^2\) for a count in (iii), and \(e_a\le3d_{\rm in}^{3/4}|Y|\) for an induced count on \(Y\subseteq V_0\).
This error comes from the single
proportional trim. The subsequent division uses the whole
trimmed graph, so its errors on individual factors do not
accumulate. For an induced count the \(1/n_0\) loss is at most \((q_0/n_0)|Y|\).

Subtract the selected counts using Lemma~\ref{ly:round},
allow for restoration and divide by \(d_{\rm in}-q_0\ge\gamma_1\Delta/3\).
The main term thus leaves the normalized count unchanged.
For a count in (i), the change is at most
\(3(a_1+1+17\Delta^{3/4}+23\Delta^{3/4})/(\gamma_1\Delta)\le130\Delta^{-1/4}/\gamma_1\). For (ii) it is at most
\(3(3\Delta^{3/4}+1+7\sqrt N\Delta^{7/8}+46\Delta^{3/4})|Y|/(\gamma_1\Delta)\le24\sqrt N\Delta^{-1/8}|Y|/\gamma_1\), since a restoration changes at most \(23\Delta^{3/4}\) incidences at each vertex of \(Y\). For (iii) the changes
are at most
\[
 \begin{aligned}
 &\frac{220\mu\eta q_0}{N\gamma_1^2\Delta}+\frac{350\mu}{\gamma_1^2\Delta^{1/4}} &&\text{for a signed difference},\\
 &|I|\frac{220\mu\eta q_0}{N\gamma_1^2\Delta}+\frac{350\mu t_2(1+t_I)}{\gamma_1^2\Delta^{1/4}}
                                &&\text{for a connected set of cells}.
 \end{aligned}
\]
Here we used \(k\le2t_2\), \(|d^\pm_i|/d_{\rm in}\le |s|+1\le2\eta\Delta+1\) and
\(|\partial(\mathcal U_I)|/d_{\rm in}\le 2(1+t_I)\) at entry, so that the \(1/n_0\) losses are at most \(2\eta q_0/N+1\) and \(2(1+t_I)\), respectively.

Summing over at most \(2t_2+1\) stages, with at most \(r\le\Delta\)
matchings in all, the changes are at most \(400t_2\Delta^{-1/4}/\gamma_1\le\Delta^{-1/5}\) in (i) and at most \(\Delta^{-1/10}|Y|/2\) in (ii), for large \(\Delta\).
In (iii) the additional errors are at most
\(220\mu\eta/(N\gamma_1^2)+\Delta^{-1/5}\le\bar\eta/2+\Delta^{-1/5}\) for a signed difference and
\(|I|\bar\eta/2+(1+t_I)\Delta^{-1/5}\) for a connected set of cells.
Add over components for disconnected edge-cuts. The initial errors of Step~1 are at most \((\log^2\Delta+5)/(\Delta-1)\) in (i) and \(8|Y|/\Delta\) in (ii), and at most \(2|I|\bar\eta\) and \(2\bar\eta\) in (iii); the split in Step~1 adds at most \(10a_1i_0^2/(\gamma_1\Delta)\) to the normalized counts and \(6\Delta^{-1/4}|Y|\) to the induced ones. Hence at the entry of every stage the errors are at most \(2\Delta^{-1/5}\) in (i), \(\Delta^{-1/10}|Y|\) in (ii), and
\(2.5\bar\eta+2\Delta^{-1/5}\) and \(2.5|I|\bar\eta+2(1+t_I)\Delta^{-1/5}\) in (iii). Adding the costs of Step~2 of
passing to a single factor, at most \(1/(2\log\Delta)\) and \(|Y|/(2\log\Delta)\), we obtain (i)--(iii) in every factor for large \(\Delta\). The same bounds keep the
margins for the gap, the degrees of the representatives and the sets \(F_x\).
This proves (i)--(iii) throughout, including in the last
possibly partial stage.

\stephead{5}{restriction to one original copy}
Remove artificial edges from the matchings on restriction. At a regular
vertex the misses and the added virtual incidences are each
at most \(4+(2t_2+1)23\Delta^{3/4}\le \Delta^{4/5}\). All original edges used
were outside the reserve. For a regular miss test \(A\)
the total before restriction differs from
\(r|A|/n_0\) by at most \((2t_2+1)17\Delta^{3/4}\). By \eqref{ly:incoming} and the
incoming tests the extra loss from artificial edges added in Step~3
is at most
\[
 \frac{4r|A|}{N\gamma_1 \Delta}+(2t_2+1)\Bigl(\frac{51\mu|A|}{\gamma_1\Delta^{1/4}}+\Delta^{3/4}\Bigr).
\]
Deleting the edges between the first two copies costs at most \(2\Delta^{7/8}\) on a neighborhood, at most \(2002N\Delta^{7/8}\) on a
padding graph and at most \(|A|\) on \(A\in\mathcal X\). For a side of a padding graph, \(|A|\le n_{\rm pad}\) gives the total at most \(1001\Delta+4004\Delta/\gamma_1+\Delta^{9/10}\le(1100+4100/\gamma_1)\Delta\). For \(A\in\mathcal X\), \(|A|\le\Delta\), \(r\le\Delta\) and \(N\gamma_1\ge8\) give at most \(4|A|+\Delta^{4/5}\), and for a neighborhood they give at most \((2+4/\gamma_1)\Delta/N+\Delta^{9/10}\le(100+100/\gamma_1)\Delta/N\).
This proves parts~(3) and~(4), including the neighborhood bound.

In a padding graph of an ungrouped bipartite core the artificial edges
added after the first doubling account for at most
\(r\beta_S/\gamma_1+\Delta^{4/5}\) further misses by opposite
pairing, by the bound on unmatched deficits in Step~3. The two side totals of misses before restriction
differ from \(rk_S/n_0\le\eta\Delta\) by at most \((2t_2+1)34\Delta^{3/4}\). Since \(\beta_S\le\eta\), each side difference of misses is at most
\(2\eta\Delta/\gamma_1+2\Delta^{4/5}\). At any ungrouped
part subtract short-side from long-side coverage as in the
proof of Theorem~\ref{prop:stages}. If \(h^{\rm aux}_S\) counts the incidences at
\(Q_S\) of the edges of \(M_{\rm aux}\) used by the matchings, this gives
\[
 \sum_{i=1}^r h_{S,i}+h^{\rm aux}_S
   =rk_S-\sum_{x\in X_S}a_x+\sum_{x\in Z_S}a_x .
\]
The virtual edges cancel, \(h^{\rm aux}_S<2\Delta\) and \(\beta_S\Delta\le k_S<\beta_S\Delta+2\). With the side sums of part~(4) this gives the first bound in part~(5).
At a bipartite core \(h^{\rm aux}_A=h^{\rm aux}_B\) and \(k_A-k_B=s\), so subtraction
leaves just the two side differences of misses, each at most
\(2\eta\Delta/\gamma_1+2\Delta^{4/5}\). This proves part~(5).

Finally, no artificial edge meets a representative. Its grouped core has
total misses within \((2t_2+1)17\Delta^{3/4}\) of \(1.25n_i r/\Delta\), below \(1.4m\)
in the ordinary case and \(2.9m\) at a bipartite core since
\(r\le \Delta\) and \(m\ge \Delta/(2\mu)\). At a bipartite core the
difference of the two totals is at most \(r(4\bar\eta)+(2t_2+1)34\Delta^{3/4}\le5\bar\eta\Delta\), by the tests on the two partite sets, \eqref{ly:miss} and the bound \(|\bar a_A-\bar a_B|\le4\bar\eta\) in the proof of Lemma~\ref{ly:distribution}. The opposite auxiliary pairs
cancel in each matching, so \(\sum_{i\le r}s_i\) is minus this difference, proving the signed estimate in
part~(6).
\end{proof}

\subsection{Balancing the early colors}\label{fx:balance}

At each ungrouped bipartite core discard the auxiliary edges and
vertices of its two padding graphs as in Section~\ref{sec:balance}.
Keep all auxiliary pairs between representatives at the grouped
cores. Recall that \(r_S\) is the number of representatives
of part \(S\) and \(r\) is the number of early colors. In
\(h_{S,i}\) and \(s_i\), the index \(i\) always denotes a color.

\Needspace{5\baselineskip}
\begin{lemma}\label{fw:balance}
For weights \(\omega\) as in Theorem~\ref{prop:balance}, the early
matchings can be recolored to satisfy its conclusions on \(V\)
and at all ungrouped cores, with \(4\eta\Delta/\gamma_1+4\Delta^{4/5}\) in place of \(20\eta\Delta+2\Delta^{9/10}\) in the bound on \(|\sum_{i\le r}s_i|\). For a grouped core use the neighborhood
in \(V\) of each representative. There \(h_{S,i}\le r_S\).
At an ordinary grouped core at most \(1.4m\) early colors have
\(h_{S,i}\not\equiv m\pmod 2\). At a grouped bipartite core,
\[
  |s_i|\le 2,\qquad \sum_{i\le r}|s_i|\le\min\{r,2.9m\},
     \qquad \Bigl|\sum_{i\le r}s_i\Bigr|\le5\bar\eta\Delta.
\]
\end{lemma}
\begin{proof}
Apply Lemma~\ref{lem:counts} as in Section~\ref{sec:balance}.
For each grouped bipartite core include the two sets of
representatives as one more pair of sets in that lemma.
Each auxiliary pair covers one vertex in each set, so these
edges cancel in the difference of coverage counts. Thus the
\(s_i\) have range at most two at every bipartite core. Their
sum is fixed by the boundary degrees in the union. Its absolute value is at most \(5\bar\eta\Delta<r\) at a grouped bipartite core and at most \(4\eta\Delta/\gamma_1+4\Delta^{4/5}<r\) at an ungrouped one,
by parts~(5) and~(6) of Proposition~\ref{fx:stages}. As in~\eqref{eq:range} we get
\(|s_i|\le2\) and \(\sum_{i\le r}|s_i|\le r\).

Fix an early color \(i\). Let \(a_{S,i}\) count the representatives
of \(S\) missed by its matching and \(e^{\rm aux}_i\) the auxiliary pairs
of this color at the core. Every covered representative is incident
with a boundary edge or an auxiliary pair of color \(i\).
At an ordinary core each pair covers two representatives, so
\(r_S=h_{S,i}+2e^{\rm aux}_i+a_{S,i}\). Since \(r_S\equiv m\pmod2\),
\(h_{S,i}\not\equiv m\pmod2\) implies \(a_{S,i}\ge1\).
At a bipartite core each pair covers one representative in each
part, giving \(r_S=h_{S,i}+e^{\rm aux}_i+a_{S,i}\) for \(S=A,B\). Subtracting
and using \(r_A-r_B=s\) gives
\(s_i=h_{A,i}-h_{B,i}-s=a_{B,i}-a_{A,i}\).
Consequently \(|s_i|\le a_{A,i}+a_{B,i}\).
Recoloring does not change the total number of misses at a
representative, since this number is \(r\) minus its degree in
the union. At an ordinary core the number of colors of the
wrong parity is at most \(\sum_{i=1}^r a_{S,i}\). At a bipartite
core we have \(\sum_{i=1}^r|s_i|\le\sum_{i=1}^r(a_{A,i}+a_{B,i})\).
Part~(6) of Proposition~\ref{fx:stages} bounds these two sums
of misses by \(1.4m\) and \(2.9m\), respectively.

The groups of paths in Lemma~\ref{lem:counts} still have at
most two ends in \(V\). Each vertex of \(V\) occurs in at most
\(\Delta\) neighborhood tests, using a single neighborhood for each
representative. Hence the divisions in the proof of
Theorem~\ref{prop:balance} give all the required bounds on \(V\)
and on ordinary padding graphs, preserving the preceding estimates.
\end{proof}

\parhead{Returning to the original vertices}
Delete the auxiliary pairs. For each remaining boundary edge,
restore the two original ends recorded in Section~\ref{fx:layers}.
Two edges of the same color cannot acquire a common end, since
the representative of that end would have been covered twice
by the same matching. For each original vertex the test at its
representative included all its neighbors in \(V\).

Let \(\mathcal U\) consist of the grouped ordinary cores and all
bipartite cores. Restore the original vertices of each core in
\(\mathcal U\) and the original ends of its boundary edges.
The actual edges we use are these boundary edges and the edges
of \(\mathcal G[V]\). For a fixed matching and a core
\(U\in\mathcal U\), a vertex of \(U\) is occupied if
a boundary edge in the matching covers it and free otherwise.

\subsection{Choosing the alternating paths}\label{fx:walks}

We can now use two distinct free vertices in a grouped ordinary core in
the same way as a free opposite pair in a bipartite core. Ignoring
such a step when we interchange preserves parity in the first case
and the signed count in the second. We must show
that paths can still spread out and that sufficiently few of
them end in any one core.

\Needspace{5\baselineskip}
\begin{proposition}\label{fw:early}
The early matchings can be chosen and changed so that each vertex
of \(V\) is missed at most once. Giving each missed exterior
vertex its missing color gives a proper partial coloring of \(J\)
of light weight at most \(2\nu\) per color at every tight or small
part. Each exterior vertex has at most \(\varepsilon\Delta\) uncolored
neighbors in \(J\). Each vertex of a tight or small part has at most
\(\varepsilon\Delta\) distinct uncolored exterior neighbors in \(G\).

At a grouped ordinary core at most \((1.4+\varepsilon_c+4\delta)m\) early colors have
\(h_{S,i}\not\equiv m\pmod 2\). At every bipartite core,
\[
 \sum_{i\le r}|s_i|\le
  \begin{cases}
    (2.9+\varepsilon_c+4\delta)m & \text{at a grouped core},\\
    r+(\varepsilon_c+4\delta)m & \text{otherwise},
  \end{cases}
 \qquad
 \begin{aligned}
 \left|\sum_{i\le r}s_i\right|&\le5\bar\eta\Delta+(\varepsilon_c+4\delta)m,\\
 |s_i|&\le g_1\lceil m/\Delta\rceil\quad(i\le r).
 \end{aligned}
\]
For the boundary counts we have
\[
 h_{S,i}\le 3\Delta^{7/8}+
 \begin{cases}
    r_S & \text{at a part of a grouped core},\\
    \beta_S\Delta & \text{at an ungrouped ordinary core},\\
    2+\beta_S\Delta^2/r & \text{at a side of an ungrouped bipartite core}
 \end{cases}
 \qquad(i\le r).
\]
At every part \(S\) of an ungrouped core \(|\sum_{i\le r}h_{S,i}-r\beta_S\Delta|\le\Delta^{19/10}\).
After balancing, the transfers and interchanges affect each vertex in
at most \(2\Delta^{7/8}\) matchings and use at most \(3\Delta^{7/8}\) of its reserved
incidences.
\end{proposition}
\begin{proof}
We verify the changes to the proofs of Theorems~\ref{prop:walks}
and~\ref{prop:holders}. Throughout the two proofs use
\(F=\emptyset\). We first define the transitions, prove the
edge-cut estimate, and specify the tests for the matchings and their
balancing. Then we check the two path constructions and their
simultaneous use.

\stephead{1}{the matching and reserve matrices}

Consider any preliminary matching \(i\) satisfying the conclusions
of Lemma~\ref{fw:balance}. In each core of \(\mathcal U\)
let \(f_S=m_S-h_{S,i}\) count the free vertices of part \(S\).
By the lemma and the representative bounds there are
at most \(2\bar\eta\Delta\) occupied vertices per core, since \(h_{S,i}\le r_S\le\bar\eta\Delta\) at a grouped core and \(h_{S,i}\le2+2\eta\Delta\) at an ungrouped bipartite core.
Thus \(f_S\ge m-\eta\Delta-2\bar\eta\Delta\ge m/2\), since
\(m_S\ge m-\eta \Delta\), \(m\ge8\lambda_\mu\Delta\) and \(3\bar\eta\le4\lambda_\mu\). At a bipartite core,
\(|f_A-f_B|=|s_i|\le2\).
Give actual matching edges weight one in \(\mathsf M_i\). Give distinct
free vertices at a grouped ordinary core shortcut matching weight
\(1/(f_S-1)\) per pair. At a bipartite core use
\(1/\max(f_A,f_B)\) per opposite free pair.

The reserve matrix \(\mathsf{Q}\) depends only on the choice of the reserve. In
particular, its construction does not use \(\mathsf M_i\). Use weight
\(1/d_0\) on each actual edge of the reserve \(\mathcal R\).
At a vertex \(x\) of a member of \(\mathcal U\) write \(g_x\)
for its total actual reserve weight. As in Section~\ref{sec:walks} let \(b_x=1-g_x\) and \(b_S=\sum_{x\in S}b_x\).
Add shortcut reserve weights
\[
  \frac{b_xb_y}{b_S}\quad(x\ne y\text{ in a grouped ordinary core }S),
  \qquad
  \frac{b_xb_y}{\max(b_A,b_B)}
        \quad(x,y\text{ on opposite sides}).
\]
At a grouped core \(g_x\le2\theta_1 \Delta/d_0<10^{-3}\). At an ungrouped
bipartite core the proportional boundary split and the vertex boundary
bound give \(g_x\le10^{-3}\) as well. On each whole core in
\(\mathcal U\) the sum of the \(g_x\) is at most \(4\eta \Delta\), by the boundary counts of Proposition~\ref{fx:stages}(1), for large \(\Delta\).
At a bipartite core the signed split of Proposition~\ref{fx:stages}(1), or the class counts at an ungrouped bipartite core, give
\[
 |b_A-b_B|=\Bigl|s-\frac{d^\pm_{\mathcal R}}{d_0}\Bigr|\le\frac{\Delta\log^3\Delta+2(a_1+5)(N+2)\Delta}{d_0}\le\log^4\Delta,
\]
where \(d^\pm_{\mathcal R}\) is the signed difference of the reserved boundary incidences.
The reserve matrix row deficits there are at most \(|b_A-b_B|/\max\{b_A,b_B\}\le\log^4\Delta/(2\lambda_\mu\Delta)\), since
\(\max\{b_A,b_B\}\ge0.49m\cdot0.999\). At a grouped ordinary core the deficit is \(b_x^2/b_S\le1/(7\lambda_\mu\Delta)\),
and on \(V\) the reserve degree gives deficit at most \(1/d_0\le5/(\gamma_1\Delta)\).
Both matrices are symmetric and substochastic. Matching row
deficits are at most \(4/m\le1/(2\lambda_\mu\Delta)\) except at missed vertices of \(V\).
After expansion at most \(\mu\) actual copies join any pair.
The smallest part has at least \(8\lambda_\mu\Delta\) vertices, so
\(\mathsf{Q}(x,y)\le\mu/d_0+1/(0.999\cdot8\lambda_\mu\Delta)\le 100\mu/(\gamma_1\Delta)\).

\stephead{2}{an edge-cut on the original vertices}

We need the conclusion of Lemma~\ref{walk:cut} with \(W\) equal either to \(V\)
or to \(V\) together with all occupied vertices of members of
\(\mathcal U\) in one matching. Let \(\beta_0=\gamma_0\beta_1/(1000\mu)\), with \(\beta_1\) as in Lemma~\ref{fd:cover}. We claim that, for large \(\Delta\),
\[
  \partial_{\mathsf Q}(U)\ge\beta_0 \Delta
         \quad\text{if}\quad |U|\le N_0\Delta,\quad
                               |U\cap W|\ge\gamma_0\Delta.
\]
Suppose instead that \(\partial_{\mathsf Q}(U)<\beta_0\Delta\). If \(t\) vertices of a grouped ordinary core belong to
\(U\), its edge-cut in shortcut steps is at least \(0.99t(m-t)/m\ge0.49\min\{t,m-t\}\).
At a bipartite core with fractions \(\phi_A,\phi_B\) of its sides included, the
lower bound is
\[
\begin{aligned}
     \frac{0.99m_A m_B}{m}(\phi_A+\phi_B-2\phi_A\phi_B)
         &\ge \frac{0.99m_A m_B}{2m}\min(\phi_A+\phi_B,2-\phi_A-\phi_B)\\
         &\ge0.12m\min(\phi_A+\phi_B,2-\phi_A-\phi_B).
\end{aligned}
\]
Round each member of \(\mathcal U\) wholly
in or out, whichever changes fewer vertices. Both sides of a bipartite core have size at least \(m/2\). Therefore this changes fewer than \(9\beta_0\Delta\) vertices, each costing at most
one in the edge-cut, and the edge-cut becomes less than \(10\beta_0\Delta\).

Next place each high exterior vertex on the side of its home core. Each vertex requiring a move sends reserve weight at least \(7/(40\mu)\)
across the rounded edge-cut to its home core, by
Proposition~\ref{fx:stages}(1). These contributions use disjoint
edges. Thus fewer than \(58\mu\beta_0\Delta\) vertices change. The resulting set \(Y\) has edge-cut less than \(68\mu\beta_0\Delta\), size below \(N\Delta\) and at most
\(N_0/\lambda_\mu\) whole members of \(\mathcal U\), since each has at
least \(8\lambda_\mu\Delta\) vertices. By Step~1 and the choice of \(n\), the
occupied vertices in these cores together number at most
\(2\bar\eta N_0\Delta/\lambda_\mu\le\gamma_0\Delta/4\). Since \(67\mu\beta_0\le\gamma_0/4\), at least \(\gamma_0\Delta/2\)
vertices of \(V\) remain in \(Y\).

Represent each included grouped core by all its representatives. At each
included ungrouped bipartite core use just its original vertices. This
set in \(\mathcal G\) has size at most \(N\Delta\), since each
grouped core has fewer representatives than original vertices. The move of the high vertices
makes it a union of whole cells and regular vertices outside all
cells, with at most \(N_0/\lambda_\mu\le i_0\) cells. Its induced edges
correspond exactly, with multiplicity, to the actual edges in
\(Y\). Indeed, there are no auxiliary pairs at grouped cores in the split,
and at an ungrouped bipartite core we have included neither short-side
vertices nor the extra long-side vertices covered by \(M_{\rm aux}\). Thus the
induced estimate of Proposition~\ref{fx:stages} shows that the number
of reserved actual edges in \(Y\) differs from \(d_0/\Delta\) times
the number of actual edges in \(Y\) by at most \(4N\Delta^{7/4}\).
For the degree sum on \(Y\) use the full degrees on \(V\), the boundary
split at each vertex of an ungrouped bipartite core and the boundary totals at
each included grouped core. These give the same proportional estimate
with error at most \(N\Delta(a_1+5)+(2N_0/\lambda_\mu)\Delta\log^3\Delta\le\Delta^{7/4}\). The use of whole grouped cores here avoids
any assumption on how the reserved incidences of one representative
are distributed among the vertices it represents.

The actual reserved edge-cut is at most \(d_0\partial_{\mathsf Q}(Y)<68\mu\beta_0\Delta d_0\).
Subtract twice the induced counts from the degree sums. Since
\(d_0\ge\gamma_1\Delta/5\), the original actual edge-cut is at most \(68\mu\beta_0\Delta^2+45N\Delta^{7/4}/\gamma_1\le69\mu\beta_0\Delta^2\).
Return the retained edges in the included members of \(\mathcal U\).
This restores degree \(\Delta\) there without adding edges leaving the set.
In each ordinary padding graph the virtual minimum degree is at
least \(0.9\Delta\) and the induced virtual average through size
\(N\Delta\) is below \(0.05\Delta\). Thus each included padding graph vertex costs
at least \(0.85\Delta\) outgoing virtual incidences on average.
There are at most \(82\mu\beta_0\Delta\) of them; delete them, adding at most \(82\mu\beta_0\Delta^2\) edges to the edge-cut.
We obtain a set \(U'\) of whole grouped cores and bipartite cores with at least
\(\gamma_0\Delta/2-82\mu\beta_0\Delta\ge\gamma_0\Delta/4\) exterior vertices and at most \(151\mu\beta_0\Delta^2\) edges leaving it in the original graph. Hence
\(2e_G(U')\ge(1-604\mu\beta_0/\gamma_0)\Delta|U'|>(1-\beta_1)\Delta|U'|\), which contradicts the mixed
gap of Proposition~\ref{fx:extract} and proves the claim.

\stephead{3}{tests for the initial misses}

The level-set proof of Lemma~\ref{walk:level} uses only symmetry,
substochasticity and the edge-cut estimate, so it applies with either
choice of \(W\). Use \(W=V\) first. In this case Step~2 needs
no occupancy bound, so we can carry out the following choices
before balancing. For the threshold \(\varepsilon_0\) of Section~\ref{fx:setup}, call
\(x\in V\) exceptional if \(\mathsf{Q}(x,U)>\varepsilon_0\) for some \(U\in\mathcal U\)
and assign it to one such \(U\). These disjoint assigned sets
are known just after the choice of the reserve. They contain no short-side
vertices and each has size at most \(4\eta\Delta/\varepsilon_0\le\Delta\),
by the bound on the sum of the \(g_x\) in Step~1 and \(8\eta\le\varepsilon_0\gamma_1/20\). Use them as the additional tests
of Proposition~\ref{fx:stages}.

Consider the level set of Lemma~\ref{walk:level} in the proof
of the return estimate. Cores of which at most half the vertices are included contribute
at most \(9\beta_0\Delta<\gamma_0\Delta\) vertices altogether, by the edge-cut bounds for shortcut steps of Step~2 and the edge-cut bound \(\beta_0\Delta/\sqrt2\) of the level set. At most
\(2N_0/\lambda_\mu\) cores are more than half included. Hence in the
proof of Lemma~\ref{walk:return} it suffices to take
\[
 t_0+2(100\mu/\gamma_1)^2\gamma_0+200\mu N_0\varepsilon_0/(\lambda_\mu\gamma_1)\le 1/\lambda_2 ,
\]
and this holds by the choices in Section~\ref{fx:setup}. In Step~5 we bound the sum of the
probabilities of ending at a given vertex by \(\tau_2/\Delta\), with \(\tau_2=2048g_0/\lambda_2\) as in Section~\ref{sec:constants}.
The return bound \(\mathsf{Q}^{2h}(x,x)\le1/(\lambda_2\Delta)\) follows for all
nonexceptional \(x\in V\) with \(h=2+\lceil100\mu/(\gamma_1\gamma_2)\rceil\) and \(\gamma_2=(t_0\beta_0)^2/(16N_0)\).
This argument uses no information about the early matchings.

Use the single weight function \(\omega\) in Step~1 of the proof of
Theorem~\ref{prop:walks} with this reserve matrix. For the vector
\(\mathbf a=(a_x)_{x\in V}\) extended by zero, we have
\[
 \|\mathsf Q\mathbf a\|_\infty\le \frac{\mu(100+100/\gamma_1)\Delta}{Nd_0},
 \qquad
 \sum_{y\in V}\omega(x,y)a_y
 \le \Delta(\gamma_1/100\mu+\lambda_2)\|\mathsf Q\mathbf a\|_\infty\le \Delta
\]
where the second bound is for nonexceptional \(x\).
Indeed, each neighbor contributes at most \(\mu\) copies, \(d_0\ge\gamma_1\Delta/5\)
and \(N\ge10^3\mu(1+\lambda_2)/\gamma_1^2\); the choice of \(N\) does not depend on \(h\).
For exceptional \(x\) the test on its assigned set gives
a sum of at most \(\varepsilon_c \lambda_\mu\Delta\). Lemma~\ref{fw:balance} yields
at most \(2g_0\) exceptional starts per core in each matching and
both estimates in~\eqref{walk:energy} on every subset of the
nonexceptional starts, by the same maximum of the two weights.

\stephead{4}{paths that create misses}

Use Step~2 of the proof of Theorem~\ref{prop:walks} on the
expanded vertices. As there, recall \(\delta'=\delta/(10\lambda_\beta)\)
and take \(\sigma=\tau\gamma_1\gamma_2/(3300\mu)\), with \(\gamma_2\) as in Step~3; thus \(\sigma<\tau/100\). Scale actual reserve steps by
\(1-\sigma\) and shortcut ones by
\(1-\sigma\delta'\), and stop after a matching step with
probability \(\sigma\) in \(V\) and
\(\sigma(\delta'+(1-\delta')g_x)\) at a core vertex \(x\).
Keep walks with between two and
\(\ell_3=\lceil\log(100/\tau)/(\sigma\delta')\rceil\) reserve steps.
The scaled reserve matrix is symmetric. Reversing the walks
from \(V\) to \(x\) changes only the stopping factor. Since
the reverse walks have total weight at most one, the forward
weight is at most \(\delta'+(1-\delta')g_x\). Thus the
terminal weight from \(V\) at each \(U\in\mathcal U\) is at most
\[
      2\delta'm+\sum_{x\in U}g_x\le3\delta'm
\]
since \(\sum_{x\in U}g_x\le4\eta\Delta\le\lambda_\mu\delta'\Delta\le\delta'm\) by Step~1, the choice of \(n\) and \(m\ge8\lambda_\mu\Delta\). Give each path ending there a private leaf.

For the entry estimate only \(V\) and occupied vertices can enter
\(V\) on a matching step, and there the transition is a partial
matching. This is the second choice of \(W\) in Step~2.
With \(h_1=1+\log(100/\tau)/\delta'\) as in Section~\ref{sec:constants}, \(\sigma \ell_3\le h_1\).
By the choices of \(t_0\) and \(\gamma_0\) in Section~\ref{fx:setup}, \(h_1t_0<\tau_0/4\) and \(100\mu h_1\gamma_0/\gamma_1<\tau/32\).
For a fixed start, the squared norm losses after the first reserve step
sum to at most \(100\mu/(\gamma_1\Delta)\) by the same telescoping estimate.
At all but at most \(100\mu/(\gamma_1\gamma_2)\) lengths the loss at \(\mathsf{Q}\) is
at most \(\gamma_2/\Delta\). At each such length fewer than \(\gamma_0\Delta\) vertices
of \(W\) have incoming reserve weight above \(t_0/\Delta\), and each has
mass at most \(100\mu/(\gamma_1\Delta)\). Thus in the terminal row the sum of
positive excesses over \(h_1t_0/\Delta\) on \(V\) is at most
\(100\mu h_1\gamma_0/\gamma_1+100\mu\sigma/(\gamma_1\gamma_2)<\tau/32+\tau/32=\tau/16\), by the choice of \(\sigma\). Discard entries above \(\tau_0/\Delta\)
between vertices of \(V\), as in that proof.

A reserve step hits a missed vertex of \(V\) with probability
at most \(2g_0\Delta^{1/3}\cdot2\mu/d_0\le20\mu g_0/(\gamma_1\Delta^{2/3})\) by the neighborhood bound of
Lemma~\ref{fw:balance}. Each previously visited vertex or
deterministic matching partner costs at most \(100\mu/(\gamma_1\Delta)\) at a reserve step,
and each previously visited vertex costs at most \(2/m\le1/(4\lambda_\mu\Delta)\) at a
shortcut matching step, since \(m\ge8\lambda_\mu\Delta\). Since \(\ell_3\) does not depend on \(\Delta\), these losses and the row deficits cost
at most \(\Delta^{-1/2}\) in each row for large \(\Delta\).
Consequently the simple paths have all the bounds in
Theorem~\ref{prop:walks}(1) with bipartite cores replaced by
members of \(\mathcal U\). In particular the row lower bound
at a matched vertex is \(1-\tau\). Each column sum is at most one and each actual copy of an edge
has weight \(1/d_0\). Thus the paths through a given vertex have total
weight at most \(2\ell_3+2\), and those through a given reserve edge have total
weight at most \(2\ell_3/d_0\le10\ell_3/(\gamma_1\Delta)\).

\stephead{5}{moving the initial misses}

At each exceptional missed vertex choose uniformly an actual
reserved edge to a free vertex of the assigned core and stop.
At least \(\varepsilon_0 d_0/2\) choices remain, since each occupied
vertex excludes at most \(\mu\) edges, the number of such vertices
is at most \(2\bar\eta\Delta\) by Step~1, and
\(2\mu\bar\eta\Delta\le\gamma_0\Delta/(40N_0)\le\varepsilon_0\gamma_1\Delta/10\le\varepsilon_0 d_0/2\), since \(8N_0\bar\eta\le\gamma_0\lambda_\mu\), \(\lambda_\mu=1/(10\mu)\) and \(\gamma_0\le\gamma_1^2/(6\cdot10^4\mu^2\lambda_2)\). At the other missed vertices use Lemma~\ref{walk:flow}.
Its norm proof uses symmetry, contraction and \eqref{walk:energy}.
For walks with at most \(\ell_2\) pairs of steps, each pair a reserve step
followed by a matching step, the exclusions in Step~4 again cost
at most \(\Delta^{-1/2}\) per start for large \(\Delta\). This verifies the surviving mass needed
in the flow argument. Summed over nonexceptional starting vertices,
the probability of ending at any given vertex is at most \(\tau_2/\Delta\).
Each path has probability at most twice its probability when the
\(\ell_2\) lengths are chosen uniformly.

Choose the transfers simultaneously as in Step~4 of the proof
of Theorem~\ref{prop:walks}. We give the estimates needed
for the additional cores and the parallel copies.

\begin{itemize}
\item For a fixed matching, the sum of the probabilities of visiting a given vertex after the initial step is
at most \(81\mu g_0(\ell_2+1)/(\gamma_1\Delta^{2/3})\), as in~\eqref{walk:visit}. At the first reserve step from nonexceptional starts
there are at most \(2g_0\Delta^{1/3}\) possible neighboring starts, sending
at most \(2\mu/d_0\le10\mu/(\gamma_1\Delta)\) each. Subsequent steps use the column
bounds. At most \(2g_0\) exceptional starts are assigned to a
given core, each hitting any vertex with probability at most
\(2\mu/(\varepsilon_0 d_0)\). For a fixed edge, the sum over all matchings of the probabilities of inserting it is at most \(41\mu\Delta^{-1/5}/(\varepsilon_0\gamma_1)\) for large \(\Delta\). For the first reserve step, use the bound of \(\Delta^{4/5}\) starts at each end. For later steps, multiply the bound on the probability of a visit by \(20\mu/(\gamma_1\Delta)\) and sum over the at most \(\Delta\) matchings. Inserting different parallel edges causes no conflict.
Thus the conflicting outcomes against any fixed path have total probability at most \(\Delta^{-1/6}\) for large \(\Delta\), since \(\ell_2\) does not depend on \(\Delta\).
The numbers of paths in a matching visiting a neighborhood, an
ordinary padding graph or a core have expectations at most \(2\cdot10^5\mu Ng_0(\ell_2+1)\Delta^{1/3}/\gamma_1\),
including starts. For a single vertex over the matchings the mean
is at most \(2\Delta^{4/5}\). This gives the visit bounds \(\Delta^{7/8}\)
of Theorem~\ref{prop:walks} also for the grouped cores.

\item For \(U\in\mathcal U\) the mean number of terminations
from nonexceptional starts in one matching is at most \(2\tau_2 m/\Delta\).
With \(k=10\lceil m/\Delta\rceil\), forbidding \(k\) terminations
costs at most
\[
       2\left(\frac{4\mathrm e\tau_2 m}{\Delta(k-1)}\right)^{k-1}
\]
in incident weight, since an outcome ends at most once.
The test at \(\lceil\varepsilon_c m/2\rceil\) over all matchings
has exponentially small weight for small \(\tau_2\), since
the mean is at most \(2\tau_2 m\). Including the exceptional
starts, we allow at most \((10+2g_0)\lceil m/\Delta\rceil\) terminations
per matching and at most
\(\varepsilon_c m/2+\varepsilon_c \lambda_\mu\Delta\le\varepsilon_c m\) altogether.

\item For terminals in \(V\), coincidences and adjacencies in \(J\)
cost at most \((r+\Delta)\tau_2/\Delta\) in probability against one
fixed outcome. The tests for the light weight use all tight and
small parts and the two weight sums of
Section~\ref{sec:comparisons}. The test of \eqref{walk:avg}
still has mean at most \(3\tau_2\). Each end contributes at most
\(2/r+\tau_0/\Delta\) by the bounds on the probabilities of ending
at a given vertex, the degrees in \(J\) and the entries of the path matrices.
\end{itemize}

The enlarged tests have polynomial incidence, since the cores
have size at most \((N+2)\Delta\) and \(\ell_2\) does not depend on \(\Delta\). Thus the local lemma argument there applies with
\(\lambda_2\) chosen as above before \(N\). The transfers are
vertex-disjoint in each matching. Their actual insertions
are distinct across all matchings, as are their terminals in \(V\).
We obtain \eqref{walk:avg} with \(\mathcal T\) the set of
these terminals, \(T_i\) the exterior terminals in matching \(i\),
and \(Y_i=N_J(T_i)\).
Each \(T_i\) is independent in \(J\) and has light weight at
most \(\nu\) at each tested part.

\stephead{6}{selecting the other paths and interchanging}

We have moved the initial misses. We now use the weighted paths
of Step~4 to create further misses. As in Theorem~\ref{prop:walks},
\(f_P\) denotes the weight of a path \(P\). Its end in a
core of \(\mathcal U\), if any, is represented by a private
leaf during selection. Use the trials and deletions in the proof
of Theorem~\ref{prop:holders}, testing terminations at each
\(U\in\mathcal U\). Only paths surviving the deletions are used
in the interchange. The vacancy calculation of
Claim~\ref{cl:pathvacancy} uses the row sums and entry bounds
of Step~4 and the graph \(J\). In particular large
neighborhoods in \(J\) consist of original neighbors, and deleting the
at most \(2g_0\Delta^{1/3}\) preliminary misses there still leaves at least
\(\beta \Delta^2/10\) ordered pairs of nonadjacent vertices in the first round.

For a vertex outside \(\mathcal T\), the loss due to forbidden
ends is bounded by \eqref{walk:avg}. In testing intersections
with transfers, an actual matching step from an unvisited vertex
goes to another unvisited vertex. A reserve step or a shortcut matching
step hits a visited vertex with probability at most \(200\mu\Delta^{-1/8}/\gamma_1+\Delta^{-1/8}/(4\lambda_\mu)\) by the
visit bounds \(\Delta^{7/8}\) on neighborhoods and whole cores,
the entry bound \(100\mu/(\gamma_1\Delta)\) for reserve steps and \(m\ge8\lambda_\mu\Delta\). The
transfer insertions have maximum degree at most \(2\Delta^{7/8}\) across
matchings. As in Step~2 of the proof of Theorem~\ref{prop:holders}, the resulting loss is at most \(\Delta^{-1/10}\) for large \(\Delta\), allowing
also for the at most \(\Delta^{7/8}\) matchings visiting the start.

For distinct paths \(P,P'\), the probability that both are open is
at most \(p_Pp_{P'}\) by independence, where \(p_P=\lambda_\beta f_P/\Delta\).
The \(p_P\) sum to at most \(\lambda_\beta(2\ell_3+2)/\Delta\) through a vertex in one matching
and to at most \(10\lambda_\beta\ell_3/(\gamma_1\Delta)\) through one actual insertion across matchings. At an end in
\(U\) the bounds \(p_{P'}\) for the other paths in that matching sum to at most
\(3\lambda_\beta\delta'm/\Delta\). Delete all paths ending there in the
matching if their selected number exceeds \(\lceil m/\Delta\rceil\).
Each deleted path has at least that many others, so divide
the sum over pairs by \(\lceil m/\Delta\rceil\). This bounds the
loss by \(3\lambda_\beta\delta/10\) even for large \(m/\Delta\).
The mean number of open paths ending there across all matchings
is at most \(3\lambda_\beta\delta'm=3\delta m/10\). The open-path
indicators are independent, so the probability of exceeding
\(4\delta m\) is at most
\((3\mathrm e/40)^{4\delta m}\). Since \(m\ge8\lambda_\mu\Delta\)
and \(\mu\) is fixed, this is smaller than every inverse power of
\(\Delta\) for large \(\Delta\), as required for the local lemma.

For the counts of uncolored exterior neighbors, the extra relation in
Lemma~\ref{lem:pathmoments} still has bounded weighted degree
for intersections at vertices, common insertions and common end
cores, by the preceding bounds and \(m\le(N+2)\Delta\). The
deletions used to control the light weight use the same \(\omega_S(x)\) as in
Claim~\ref{cl:pathlight} and contribute at most \(200\sqrt\beta\,\lambda_\beta\Delta^{1/8}\)
to this weighted degree, so \(d_{\rm rel}=\lambda_\beta\Delta^{1/8}\) again suffices.
Thus Step~4 of the proof of Theorem~\ref{prop:holders}
applies with all tight and small parts included. It gives the
bounds on uncolored exterior neighbors and light weights, and at most \(\log^2 \Delta\)
additional paths visiting each vertex over all matchings or each part
in a matching.

Interchange first along the transfers and then along the surviving paths,
ignoring shortcut steps throughout. Shortcut matching steps
use free vertices. Disjointness in each matching and distinct actual
insertions preserve the edge-disjoint matchings. All transfer
starts are filled. The ends in \(V\) of the later paths are distinct
across matchings and avoid \(\mathcal T\), so each vertex of \(V\)
now has at most one miss. The conflicts and exclusion of \(Y_i\)
give the asserted partial coloring.

Counting all steps, the two incidence changes at an internal
vertex cancel. Ignoring a shortcut step contributes zero modulo
two at a grouped ordinary core and zero to the signed count at a
bipartite core. Hence only a termination there can affect either
quantity, by at most one, also for the single-edge transfers.
The total cost per core is at most
\((\varepsilon_c+4\delta)m\), and in a matching it is at
most \((11+2g_0)\lceil m/\Delta\rceil\). Together with
Lemma~\ref{fw:balance} these give the claimed parity and
discrepancy bounds since \(13+2g_0\le g_1\). The visit
bounds give at most \(\Delta^{7/8}\) changed vertices
per part in each matching and at most \(\Delta^{7/8}\) affected matchings per vertex.
This proves the estimates on boundary counts and reserved edges. Over \(r\le \Delta\)
matchings the changes in boundary counts sum to at most \(2(N+2)\Delta^{15/8}\) at each part.
Adding the initial error in part~(5)
of Proposition~\ref{fx:stages} gives the stated totals at ungrouped cores.
\end{proof}

\subsection{The late colors}\label{fx:fresh}

At the grouped cores we now use the original ends of all
remaining boundary edges. We choose new groups for the late
colors. We need not preserve the earlier grouping. For the rest of
this section call a small core exposed if some exterior
vertex has at least \(2\lambda_\mu\Delta\) distinct neighbors in one of
its parts. In the bipartite case we treat both sides as exposed
even when only one side satisfies this condition.

\parhead{The graph of uncolored edges}
Use Section~\ref{sec:fresh} on the vertices of \(V\) and the
vertices of bipartite cores outside the grouped cores. Include all remaining boundary
edges at the grouped cores. By Proposition~\ref{fw:early}, the residual
degree on \(V\) is at most \(p-1\), and equals \(p-2\) at each uncolored exterior vertex. At a vertex \(x\) of an ungrouped bipartite core the
calculation in Section~\ref{sec:fresh} gives at most
\(p-2-d_{\rm res}(x)+4\Delta^{7/8}\le p-p/10\), where \(d_{\rm res}(x)\) is its reserved
virtual degree in \(\mathcal R\). At any vertex of a grouped core the remaining degree is at
most \(2\theta_1 \Delta<\lambda_\mu p/100\).

The split in Proposition~\ref{fx:stages} and the loss of at most
\(3\Delta^{7/8}\) reserved incidences at a vertex give the following
two estimates. Of \(b'\ge\theta_1 \Delta/4\) edges from an exterior
vertex to a small part at least \((\gamma_1/4)b'-4\Delta^{7/8}\)
remain for large \(\Delta\). If at least \(\theta_1 \Delta/2\) edges went outside a given
small core, at least \(\theta_1 p/20\) of those remain. For the
second assertion subtract the proportional count into the
core from the whole reserve, or subtract the total number of edges into the core
if below \(\theta_1\gamma_1 \Delta/100\). Thus at least \(\lambda_\mu p/8\) late
edges go from each exposed core to \(V_{\rm ext}\). As before a small
bipartite core is dominated if an exterior vertex sends at least
\((1-\theta_1/2)\Delta\) edges into it. By absorption at least \(\theta_1 \Delta/2\)
of these edges go to each side.

Use the replacement with representatives \(X_z\) and the extra
vertex \(z\) of Section~\ref{sec:freshgroups} at each exposed
small ordinary core and each exposed small
bipartite core that is not dominated. Make no other replacements. Discard the
padding graph of a replaced ordinary core if present.
Let \(b\) count the remaining boundary incidences at the core.
Use the same values of \(d_z,\tau_z\) as in~\eqref{eq:freshslack}.
The construction uses at most \(1001+2001\sqrt\eta\,\Delta+2002\eta\Delta/\gamma_1\le\bar\eta\Delta\le p/100\) representatives in each part, each with at most
\(p/100\) boundary incidences, as in Section~\ref{sec:freshgroups}, since \(b\le2\eta\Delta^2\), \(|s|\le2\eta\Delta\), each
vertex adds at most \(2\theta_1 \Delta<p/200\) incidences and the
underlying simple graph of these edges on either side has
degeneracy at most \(\sqrt{2b}\). At every bipartite core
the difference of the late boundary counts less \(ps\) is
\[
 s_F=-2s-\sum_{i\le r}s_i,\qquad |s_F|\le(\varepsilon_c+4\delta)m+6\bar\eta\Delta
\]
by Proposition~\ref{fw:early} and \(4\eta\le\bar\eta\). At a small bipartite core this is less
than \(p/100\) in absolute value, since \(m\le1.06\Delta\), \(\varepsilon_c+4\delta<10^{-4}\gamma_1\) and \(\bar\eta\le\gamma_1/10^4\). Thus the split of \(d_z,\tau_z\)
between the sides in Section~\ref{sec:freshgroups} still gives
integer slacks with the required difference for either sign of
\(s\). Complete the degrees of the representatives as in
Section~\ref{sec:freshgroups}.

\Needspace{5\baselineskip}
\begin{lemma}\label{fx:color}
The resulting multigraph \(G_F\) has a proper edge coloring
with the \(p\) late colors.
\end{lemma}
\begin{proof}
The maximum degree is at most \(p-1\). As in
Lemma~\ref{lem:freshedges}, write
\[
 \Phi(U)=p|U|-2e_{G_F}(U)
   =\sum_{y\in U}(p-d_{G_F}(y))+|\partial_{G_F}(U)|.
\]
First we show that \(\Phi(Y)\ge p\) for every nonempty set \(Y\)
disjoint from the replacement groups, regardless of its parity.
Let \(j=|Y|\). If \(j\ge p\), each vertex contributes at least one
to the sum. If \(j\le p/\mu\), the multiplicity bound on \(G_F[Y]\) gives
\[
 \Phi(Y)\ge pj-\mu j(j-1)=p+(j-1)(p-\mu j)\ge p .
\]
Suppose \(p/\mu<j<p\). If \(Y\) contains a vertex of a grouped
core, this vertex has slack at least \(p-\lambda_\mu p/100\). The others
supply at least \(j-1\ge \lambda_\mu p/100\) for large \(p\), since
\(\lambda_\mu=1/(10\mu)\).

Otherwise use the induced gap of Proposition~\ref{fx:stages} on
regular vertices. Reserved edges leaving \(Y\) survive up to
at most \(3\Delta^{7/8}\) losses per vertex, including edges ending in a new
group or a restored vertex of a grouped core. No removed auxiliary edge of
an ordinary padding graph meets \(Y\). The slack at each vertex of a bipartite core
accounts for its lost reserved virtual incidences up to \(4\Delta^{7/8}\).
By Proposition~\ref{fx:stages}(2) at least \((\beta_1d_0/8-1)|Y|\) reserved edges leave \(Y\). With \(d_0\ge\gamma_1\Delta/5\), we obtain
\[
 \Phi(Y)\ge(\beta_1d_0/8-2-7\Delta^{7/8})|Y|\ge\frac{\beta_1\gamma_1\Delta}{50}|Y|\ge p
 \qquad(p/\mu<|Y|<p)
\]
for large \(\Delta\).

Now consider an odd set \(U\) of size at least three, with
\(Y\) the set of vertices of \(U\) outside the groups. The internal edge-cuts in Step~2 of the proof of
Lemma~\ref{lem:freshedges} use only the added edges and the
prescribed slack. Each group met contributes at least \(0.88p\),
so two groups suffice. If just one is met, the same edge-cuts leave
only a single representative or all of \(X_z\) with or without \(z\).
For a single representative \(v\), \(Y\ne\emptyset\) and
\[
 \Phi(Y\cup\{v\})=p+\Phi(Y)-2e_{G_F}(v,Y)\ge 2p-2p/100.
\]

The set \(X_z\) contributes at least \((1-4\theta_2)p\). If \(Y\) is
empty, use the \(\lambda_\mu p/8\) boundary edges into \(V_{\rm ext}\). If
\(|Y|\ge4\theta_2p\), use its slack. Otherwise take \(y\in Y\).
An original vertex of a grouped core or a bipartite core has slack at least \(p/10\). A vertex
in a surviving ordinary padding graph has at least \(0.8d_0\) surviving
reserved virtual incidences. At an exterior vertex at least
\(\theta_1 p/20\) incidences outside the core survive, by absorption
and the exclusion of dominated bipartite cores. In the last two
cases at most \(\mu|Y|\) of the indicated incidences stay in
\(Y\). The remaining edges contribute at least \(4\theta_2p\) into the edge-cut, since
\(\theta_2=\theta_1/(10^5\mu)\). Theorem~\ref{thm:gs} proves the lemma.
\end{proof}

\parhead{Balancing the late colors}
Color \(G_F\) by Lemma~\ref{fx:color}. Apply
Lemma~\ref{lem:counts} exactly as in Section~\ref{sec:fresh},
using the unreplaced parts and the set \(X_z\) of representatives
of each replaced bipartite core. Pair the two parts of each
unreplaced bipartite core. At a replaced bipartite core the total
number of misses on \(X_z\) is \(\tau_z<p/2\). Since the numbers of
misses have range at most two, each color misses at most two
representatives. The groups of paths given by the lemma preserve
all these bounds.

At an unreplaced part \(S\) of a grouped core, averaging gives
\(h_{S,i}\le 2+\beta_S\Delta^2/p\le2+\eta\Delta/\gamma_1\le\bar\eta\Delta\) for \(i>r\).
At a part of type \(j\) this is less than \(\eta_j\Delta/10\), since \(\beta_S\le (N+2)\alpha_j\)
and \((N+2)\alpha_j\le\gamma_1\eta_j/20\) by the choice of \(\alpha_j\).
At other unreplaced parts the early total in
Proposition~\ref{fw:early} gives
\(h_{S,i}\le \beta_S\Delta+2+\Delta^{9/10}/\gamma_1\).
A replaced part has at most \(\bar\eta\Delta\) representatives, so \(h_{S,i}\le\bar\eta\Delta\) there for \(i>r\).
At every unreplaced bipartite core~\eqref{eq:freshaverage}
still holds, since the discrepancies have range at most two.

As in Section~\ref{sec:fresh}, form \(J'\) with two copies of each
uncolored exterior vertex. Proposition~\ref{fw:early} gives the same
bounds on the number of uncolored exterior neighbors. Each group of
paths still determines the choices for at most two copies. The same
divisions and the same choice of one copy per vertex therefore give a proper
vertex coloring of \(J\) by choosing one of the two missing late
colors at each uncolored vertex. For
each color the light weight is at most \(2\nu\) at each tight or
small part \(S\), and at most one exterior vertex \(x\) of that color has
\(\omega_S(x)>\lambda_0\). Consequently the number of vertices of the
part excluded by exterior neighbors of any one color is at most
\((1-\lambda+2\nu)\Delta\) in a tight part and
\((2\lambda_\mu+2\nu)\Delta\) in an unexposed small part.

At a replaced ordinary core the parity count using
\eqref{eq:freshslack} gives \(|T|\ge \theta_2p/2\). At a replaced
bipartite core, at most two representatives miss any given late
color, so \(|s_i|\le3\) for \(i>r\) and~\eqref{eq:freshcore}
holds. Expand the replacement groups. If an exposed dominated
bipartite core has \(s_0<\theta_2p\), make the \(\lfloor \theta_2p\rfloor\)
exchanges of Section~\ref{sec:fresh} at an exterior vertex sending at least \((1-\theta_1/2)\Delta\) edges into it. Each side offers at least \(\theta_1 p/20\) edges. Avoiding
the at most \(2N\Delta/n\) absorbed vertices costs at most \(2\mu N\Delta/n\le\mu\eta\Delta\) edges, and
avoiding colors of nonzero discrepancy and colors already used
costs at most \(4\theta_2p\) more. After choosing the first edge of
color \(i\) to \(A\), we lose at most \(\Delta/n\) choices at
its other end and at most \(\mu h_{B,i}\le\mu\bar\eta\Delta\) edges to
vertices of \(B\) already seeing \(i\), by the bounds on \(h_{S,i}\) for \(i>r\) above. Since \(4\theta_2p+\Delta/n+\mu\eta\Delta+\mu\bar\eta\Delta<\theta_1p/20\) by the choice of \(n\), the exchanges are
possible. They preserve the set of edge colors at each exterior vertex and give
\(s_0\ge \theta_2p/2\) at every exposed small bipartite core.

\parhead{The bounds needed inside the cores}
At a grouped ordinary core,
\[
 |T|\le(1.4+\varepsilon_c+4\delta)m+p<1.5m
\]
by Proposition~\ref{fw:early}. At the other ordinary cores
\(|T|\le q<2m\). At a grouped bipartite core, the same
proposition, the bound on \(|s_F|\), \eqref{eq:freshaverage}
and~\eqref{eq:freshcore} give
\[
 2s_0\le(2.9+2\varepsilon_c+8\delta)m+(1+4\theta_2)p+6\bar\eta\Delta<3m .
\]
Here we allow \(4\theta_2p\) for exchanges and use \(m\ge8\lambda_\mu\Delta\)
and \(p<2\cdot10^{-5}\lambda_\mu\Delta\). For an ungrouped bipartite core
replace \(2.9m\) by \(r\) to obtain \(s_0\le0.55\Delta+0.01m\).
Consequently \(s_0\le0.80\Delta\) at all tight and small bipartite
cores, since \(m\le0.53\Delta\) at a grouped core. Furthermore
\(|s_i|\le g_1\lceil m/\Delta\rceil\) for every color, by
\eqref{eq:freshaverage} and \((\varepsilon_c+4\delta)/\gamma_1<10^{-4}\).

For every part \(S\) and color \(i\) we have \(h_{S,i}\le\beta_S\Delta+2\bar\eta\Delta\), by Proposition~\ref{fw:early}, the bounds above and \(r_S\le\bar\eta\Delta\), for large \(\Delta\).
Hence \(h_{S,i}\le101\sqrt\beta\,\Delta\) in tight parts and \(h_{S,i}\le3\bar\eta\Delta\) in all parts outside
\(\mathcal A\), since \(2\bar\eta\le\sqrt\beta\). At a part of type \(j\) we also have
\(h_{S,i}\le \eta_j\Delta\). For early colors at a grouped core use
\(h_{S,i}\le r_S+3\Delta^{7/8}\) in Proposition~\ref{fw:early}, where
\(r_S\le10^5\mu(N+2)\sqrt{\alpha_j}\,\Delta/\theta_1<\eta_j\Delta/10\)
by Section~\ref{fx:layers} and the choice of \(\alpha_j\). For ungrouped parts of type \(j\) the argument at the end of Section~\ref{sec:fresh} applies, since only finitely many types occur.

\subsection{Choosing the vertex colors and the unused colors}\label{fx:owners}

We give the changes needed in Sections~\ref{sec:return}
and~\ref{sec:large}. The point is to retain enough choices for
each assignment when a part has fewer than \(\Delta/2\) vertices.
At every bipartite core the designations
\(\ell_A=\lfloor t_A/2\rfloor,\ \ell_B=\lceil t_B/2\rceil\)
in~\eqref{eq:ownershore} satisfy \(\ell_A+\ell_B=s_0\).
Since \(m_S\ge m-2\eta\Delta\) and \(\ell_S\le s_0/2+\eta\Delta+1\),
we have \(m_S-\ell_S\ge m-s_0/2-3\eta\Delta-1\) on each side. Substituting
\(s_0<1.5m\) at a grouped core and \(s_0\le0.55\Delta+0.01m\)
at an ungrouped core gives
\begin{equation}\label{fx:menu}
 m_S-\ell_S\ge
 \begin{cases}
  0.25m-3\eta\Delta-1&\text{at a grouped core},\\
  0.995m-0.275\Delta-3\eta\Delta-1&\text{at an ungrouped core}.
 \end{cases}
\end{equation}
Both bounds exceed \(\lambda_\mu\Delta\), since \(m\ge8\lambda_\mu\Delta\) in the
first case and \(m>0.52\Delta\) in the second.

\parhead{Tight and small cores}
Use the vertex classes and slots of Section~\ref{sec:return}.
At an exposed part \(S\) exclude from vertex slots all colors
forbidden at more than \(\lambda_\mu\Delta\) vertices. There are at most
\(2\beta_S\Delta/\lambda_\mu\le2\eta\Delta/\lambda_\mu\) such colors, and \(2\eta\Delta/\lambda_\mu\le\theta_2p/4\) by the choice of \(n\). At an ordinary core
the same choice of \(m-p'\) distinct vertex colors works by
\(|T|\le2m\) and, in the exposed case, \(|T|\ge \theta_2p/2\) and
\(m\le(1-\rho/2)\Delta\). Equation~\eqref{eq:ownerparity}
leaves at most \(m\) odd supports.

At an exposed bipartite core the exclusions cost at most \(4g_1\eta\Delta/\lambda_\mu\)
initial slots by the individual discrepancy bound. There are
enough left for the designations since \(s_0\ge \theta_2p/2\),
\(|s|\le2\eta\Delta\) and \(100g_1\mu\eta\le\theta_2\gamma_1/2\). Use two disjoint sets of
\(\lfloor\Delta/16\rfloor\) additional colors avoiding the
designated and excluded colors, possible since \(s_0\le0.80\Delta\).
Cycling as in Section~\ref{sec:return} gives at most 18 uses per
additional color and, by~\eqref{fx:menu}, more than \(\lambda_\mu\Delta\)
additional slots on each side. Hence each color occurs in at most
\(2g_1+30\le3g_1\) vertex slots in a part.

We check the simultaneous placement. Write \(n_S\) for the number
of classes in one part and \(\lambda_1=\lambda/8\). We have
\(7\lambda_\mu\Delta\le n_S\le1.01\Delta\). Every slot has at least
\(\lambda_1\Delta\) available classes. For a tight part use the
singleton count of Section~\ref{sec:return}. For an unexposed
small part use
\(8\lambda_\mu\Delta-(2\lambda_\mu+2\nu)\Delta-3\bar\eta\Delta\), and for an exposed part
use the exclusions above.

As in Lemma~\ref{lem:ownerallowed}, call a slot rare if it has
fewer than \(0.9n_S\) available classes. The number of forbidden pairs
of slots and classes in \(S\) is at most \(6g_1\beta_S\Delta^2\le600g_1\sqrt\beta\,\Delta^2\).
A rare slot is forbidden at more than \(0.1n_S\ge0.7\lambda_\mu\Delta\) classes, so at most \(900g_1\sqrt\beta\,\Delta/\lambda_\mu\) slots are rare. Each class initially loses at most
\(12\alpha g_1\Delta\) slots. Forbid rare slots at classes losing more
than \(\lambda_1\Delta/8\) slots. These classes number at most \(4800g_1\sqrt\beta\,\Delta/\lambda_1\le0.07\lambda_1\lambda_\mu\Delta\), so this costs at most that many
choices per slot and at most \(900g_1\sqrt\beta\,\Delta/\lambda_\mu\) per class, by the choice of \(\beta\). Each class now loses fewer than
\(\lambda_\mu\Delta/100\) slots and each one still admitting a rare slot
loses at most \(\lambda_1\Delta/8\). Rare slots have at least
\(0.9\lambda_1\Delta\) available classes and all others at least
\(0.89n_S\). Hall's condition follows. A collection of at most
\(\lambda_1\Delta/2\) slots has enough neighbors by the first
bound, a larger one contains a nonrare slot, and one of size
greater than \(0.89n_S\) meets every class.

Use \(\omega_v=20/\lambda_1\) for rare slots and \(\omega_v=20/\lambda_\mu\)
for the others. In any allowed perfect matching there are at
least \(2\Delta/\omega_v\) exchanges at \(v\), by subtracting the
loss at its assigned class and one from its number of available
classes. Give each forbidden pair of assignments the weight
\(4\omega_v\omega_w/\Delta^2\) of Lemma~\ref{lem:ownerexchanges}.
At a slot the incident sum is at most
\(4800g_1\beta_S/\lambda_1^2\le4.8\cdot10^5g_1\sqrt\beta/\lambda_1^2<1/200\). At a class, assignments
involving a rare slot on either side contribute at most
\(9\cdot10^6g_1^2\sqrt\beta/(\lambda_\mu\lambda_1^2\Delta)\) per boundary edge, since each color has at most
\(3g_1\) slots per part. The remaining contribution per boundary edge
is at most \(4848g_1/(\lambda_\mu^2\Delta)\). Each class has at
most \(2\alpha\Delta\) incident boundary edges. The sums are below \(1/100\)
by our choices of \(\alpha,\beta\), so Lemma~\ref{lem:ownerexchanges}
places all vertex slots.

The unused colors are assigned by Hall's theorem as in
Section~\ref{sec:return}. In an ordinary core a vertex loses
at most \(3(\alpha\Delta+1)\) slots and a slot loses at most
\(101\sqrt\beta\,\Delta+2\) vertices. In a bipartite core a
vertex has at least \(\lambda_\mu\Delta-18(\alpha\Delta+1)\) choices from the
additional colors of the other side and each slot loses at
most \(3\bar\eta\Delta+3g_1\) vertices. In each case the two minimum
degrees sum to at least the size of the part.

\parhead{Cores of type \(j\)}
Process the cores of type \(j\) in any order as in Section~\ref{sec:large}.
In an ordinary core with \(m\ge q\), the proof there applies
unchanged. The supply of nonadjacent pairs follows from
Lemma~\ref{fd:first} in the underlying simple graph, and the
greedy coloring uses only the degree bound.

For \(m<q\) there are more than \(\rho\Delta^2\) nonedges.
As in Section~\ref{sec:large}, choose \(p'=\lfloor\rho\Delta/5\rfloor\)
disjoint nonadjacent pairs. This time use
\[
 |T|/2+\lambda_\mu\Delta/2\le m-p'\le(1-\rho/10)\Delta.
\]
At a grouped core this follows from \(|T|<1.5m\) and
\(m\ge8\lambda_\mu\Delta\). Otherwise use \(|T|\le q\), \(m>0.52\Delta\)
and \(\lambda_\mu\le1/40\). Exclude the at most \(2(N+2)\alpha_j\Delta/\lambda_\mu<p'\)
colors forbidden at more than \(\lambda_\mu\Delta\) vertices.
These inequalities allow the same selection of \(m-p'\) colors
as before, including at least \(\lceil |T|/2\rceil\) colors of
\(T\) if \(|T|\ge2p'\). Each class loses at most \(4\alpha_j\Delta\)
colors and each color loses at most \(\lambda_\mu\Delta\) classes.
Hall's theorem and~\eqref{eq:ownerparity} give the required
assignment. If \(|T|<2p'\), only \(m-2p'\) singletons can
change parity, which suffices. The unused-color argument of
Section~\ref{sec:large} uses only \(m\ge8\lambda_\mu\Delta\),
\(\eta_j\le1/10\) and \((N+3)\alpha_j<\eta_j/100\).

In a bipartite core the matching of at least \(\rho\Delta/(4(N+2))\)
nonadjacent opposite pairs in Section~\ref{sec:large} is still
available. Use the same initial selections of slots in decreasing
order of multiplicity. Cancel those whose colors are forbidden
at more than \(\lambda_\mu\Delta/4\) vertices of their part. The number
of cancellations is at most
\[
  (16(N+2)\alpha_j\Delta/\lambda_\mu)\,g_1(N+2)
     <\min\{\lambda_\mu\Delta/4,\rho\Delta/(4(N+2))\}.
\]
Use one matched pair per cancellation. By~\eqref{fx:menu},
after setting aside these pairs and avoiding the forbidden
vertices, each selected slot still has at least
\(\lambda_\mu\Delta/2-g_1(N+2) \alpha_j\Delta>0\) choices when placed
greedily. As before, the selections use at most \(q/2+1\)
colors. Thus we can choose the two disjoint sets of
\(\lfloor\Delta/6\rfloor\) further colors and complete the vertex
coloring as in Section~\ref{sec:large}. Each side contributes
at least \(3\lambda_\mu\Delta/4\) additional unused-color slots with
multiplicity at most \(40(N+2)\) to the other side. A vertex loses at most \(40(N+2)(\alpha_j\Delta+1)\)
of these and a slot loses at most \(\eta_j\Delta+g_1(N+2)+40(N+2)+2\)
vertices. Hall's theorem places the unused colors. The calculation
in Section~\ref{sec:large} again gives equal support sizes.

\subsection{Completing the proof}\label{fx:completion}

\begin{proof}[Completion of the proof of Theorem~\ref{thm:fixed}]
Let \(H\) be the retained graph of a core. For \(x\in V(H)\)
obtain \(\mathcal P(x)\) from \([q]\) by deleting the colors of the
boundary edges at \(x\), its vertex color and its unused color.
These \(\Delta-d_H(x)+2\) colors are distinct, so
\(|\mathcal P(x)|=d_H(x)\). Every support has even size in an
ordinary core and meets both parts equally in a bipartite core.
In a tight or small part each vertex omits at most \(\alpha\Delta+2\)
colors and
each color is omitted at most at \(102\sqrt\beta\,\Delta\) vertices in a tight part and at most \(4\bar\eta\Delta\) vertices in a small part. In
a part of type \(j\) the corresponding bounds are \(\alpha_j\Delta+2\)
and \(\eta_j\Delta+6g_1(N+3)^3/\beta\). Since
\(m\ge8\lambda_\mu\Delta\), the choices in Section~\ref{fx:setup} give the
tolerances of Theorem~\ref{thm:lists} for large \(\Delta\): in a tight or small part all these bounds are at most \(8\alpha\Delta\le(\alpha/\lambda_\mu)m\), and in a part of type \(j\) they are at most \(2\eta_j\Delta\le\eta_0(\mu,1/j,\ell)m\). Apply that theorem with
multiplicity bound \(\mu\) to each retained graph, using
Proposition~\ref{fx:extract} and the walk bounds for type \(j\).
At each \(x\) the edges of \(H\) use exactly \(\mathcal P(x)\),
so they avoid the vertex color and all boundary colors at \(x\).
The retained graphs are vertex-disjoint. Combining their edge
colorings with the vertex and boundary colors therefore gives a
total \((\Delta+2)\)-coloring of the regular counterexample \(G\).
This contradiction proves the theorem.
\end{proof}

\section*{AI Statement}
ChatGPT Astra 6.1 was used to assist with developing the proof ideas, and Claude Opus 5.5 was used, under the direction of the authors, to revise the paper. The authors take full responsibility for the content of the manuscript.

\end{document}